\documentclass[10pt,a4paper,leqno]{amsart}
\usepackage[a4paper,margin=1.3in,headsep=12pt,headheight=14pt]{geometry}
\usepackage{iftex}
\ifPDFTeX\usepackage[T1]{fontenc}\usepackage{lmodern}\usepackage[expansion=false]{microtype}\fi
\usepackage{amsmath,amssymb,amsthm}
\usepackage[colorlinks=true,linkcolor=blue,citecolor=blue,urlcolor=blue,bookmarksopen=true,bookmarksopenlevel=1]{hyperref}
\hypersetup{pdftitle={Positive sectional curvature on the product of two fifteen-spheres},
  pdfauthor={Xiaolong Li, Peter Petersen, Dennis Wulle},pdfsubject={A metric on the standard product of two fifteen-spheres}}
\newtheorem{theorem}{Theorem}[section]
\newtheorem{proposition}[theorem]{Proposition}
\newtheorem{lemma}[theorem]{Lemma}
\newtheorem{corollary}[theorem]{Corollary}
\theoremstyle{definition}

\numberwithin{equation}{section}
\renewcommand{\paragraph}[1]{\par\smallskip\noindent\textbf{#1.}\enspace\ignorespaces}
\newcommand{\R}{\mathbb R}
\newcommand{\C}{\mathbb C}
\newcommand{\Z}{\mathbb Z}
\newcommand{\ii}{\mathrm i}
\newcommand{\eps}{\varepsilon}
\newcommand{\pr}{\operatorname{pr}}
\newcommand{\av}{\operatorname{av}}

\newcommand{\Id}{\operatorname{Id}}
\newcommand{\tr}{\operatorname{tr}}
\newcommand{\ip}[2]{\langle #1,#2\rangle}
\newcommand{\SO}{\mathrm{SO}}
\newcommand{\Spin}{\mathrm{Spin}}
\newcommand{\Gr}{\operatorname{Gr}}

\allowdisplaybreaks[2]
\title[Positive curvature on the product of two fifteen-spheres]{Positive sectional curvature on $S^{15}\times S^{15}$}
\author{Xiaolong Li}
\address{Department of Mathematics and Statistics, Auburn University, Auburn, AL 36849, USA}
\email{xil0005@auburn.edu}
\thanks{Xiaolong Li's research was supported in part by NSF grant DMS-2553660
and a start-up grant from Auburn University.}
\author{Peter Petersen}
\address{University of California, Los Angeles, 520 Portola Plaza, Los Angeles, CA 90095, USA}
\email{petersen@math.ucla.edu}
\author{Dennis Wulle}
\address{Universit\"at M\"unster, Einsteinstra\ss e 62, M\"unster, Germany}
\email{dennis.wulle@uni-muenster.de}
\thanks{Dennis Wulle received support from the Alexander von Humboldt Foundation
through Gustav Holzegel's Alexander von Humboldt Professorship, endowed by the
Federal Ministry of Education and Research. He also received support from the
Deutsche Forschungsgemeinschaft (DFG, German Research Foundation) under
Germany's Excellence Strategy through Mathematics M\"unster: Dynamics--Geometry--Structure
(EXC 2044/2, project number 390685587).}
\date{}
\begin{document}
\begin{abstract}
We construct a Riemannian metric of positive sectional curvature on
the standard smooth product $S^{15}\times S^{15}$.
To our knowledge, this is the first closed simply connected
manifold of dimension greater than $24$ to admit such a metric
without being homeomorphic to a compact rank-one symmetric space.
We deform the round product along the diagonal $\SO(16)$ action and
use the octonionic Hopf fibration $S^7\to S^{15}\to S^8$ to describe
the remaining flat planes. We then perturb the metric near these
planes and estimate the curvature as both the point and the plane vary.
\end{abstract}
\maketitle
\markboth{POSITIVE CURVATURE ON THE PRODUCT OF TWO FIFTEEN-SPHERES}{POSITIVE CURVATURE ON THE PRODUCT OF TWO FIFTEEN-SPHERES}

\section{Introduction}\label{sec:intro}\label{sec:product}

In dimensions greater than $25$, every previously known closed simply
connected manifold admitting a metric of positive sectional curvature
is homeomorphic to a compact rank-one symmetric space (CROSS). In this
range the simply connected CROSSes are spheres and complex or
quaternionic projective spaces. Wilking observed that in every dimension
above $24$ the simply connected examples then known were diffeomorphic
to CROSSes \cite[p.~607]{Wil06}. At dimension $24$ itself, Wallach's
flag manifold $F_4/\Spin(8)$ admits positive sectional curvature
\cite[\S8]{Wal72}. Galaz-Garc\'ia constructed positively curved exotic spheres in
infinitely many odd and even dimensions \cite{GG26odd,GG26even}.
K.~Liu, Z.~Liu and Yau obtained strongly positively curved examples
in infinitely many odd dimensions \cite[Corollary~9.3]{LLY26}.
In dimension $30$, every homotopy sphere admits positive sectional
curvature \cite[Theorem~C]{GG26even}, and each is homeomorphic to $S^{30}$.

We construct a metric on the standard smooth product $S^{15}\times S^{15}$
and prove that it has positive sectional curvature.
This $30$-dimensional product is, to our knowledge, the first
closed simply connected example above dimension $24$ with a
homeomorphism type outside the CROSSes. Indeed, the K\"unneth formula
gives $H^{15}(S^{15}\times S^{15};\Z)\cong\Z\oplus\Z$. The only simply
connected CROSSes of dimension $30$ are $S^{30}$ and $\mathbb{C}P^{15}$,
and both have vanishing integral cohomology in degree $15$.

\begin{theorem}\label{thm:positive-product}
The standard smooth manifold $S^{15}\times S^{15}$ admits a
Riemannian metric of positive sectional curvature.
\end{theorem}

Since $\chi(S^{15}\times S^{15})=0$, Theorem~\ref{thm:positive-product}
gives a counterexample in dimension $30$ to Hopf's conjecture that a
closed even-dimensional manifold of positive sectional curvature has
positive Euler characteristic. The same calculation bounds the symmetry
of every positively curved metric on this product. By Nienhaus and Wulle
\cite[Theorem~A]{NW26}, an effective isometric action of a three-torus
on a closed even-dimensional positively curved manifold forces its
Euler characteristic to be positive. Hence a maximal torus in the
isometry group has dimension at most two.

Hopf's famous product problem asks whether $S^2\times S^2$ admits a
metric of positive sectional curvature. In the product of the round
metrics, every plane spanned by one direction from each factor has
curvature zero. Bettiol constructed metrics for which each pair of
orthogonal two-planes has positive average sectional curvature
\cite{Bet14}. Brendle and Hung constructed a metric with $\sec>0$
\cite{BH26}, and Fang and Wu gave an explicit one by second variation
\cite{FW26}. Li and Petersen constructed a real-analytic deformation of
the round product into positive sectional curvature, with both
projections remaining Riemannian submersions \cite{LPDeform26}.
They also constructed such a deformation with both projections onto
the fixed unit round spheres \cite{LPRound26}. Viewing
$S^2\times S^3$ as a circle bundle over $S^2\times S^2$,
Guo, Fang and Lu obtained positive sectional curvature on its total
space \cite{GFL26mixed}. Liu and Xu obtained positive
sectional curvature on $S^6\times S^7$ \cite{LX26}, and Cavenaghi
et al.\ constructed a metric with $\sec>0$ for which the projection
onto the round $S^6$ is a Riemannian submersion \cite{CGLPS26}.

For equal factors, Guo, Fang and Lu constructed a positively curved
metric on $S^3\times S^3$ \cite{GFL26}. Deng, Hu and Li obtained
positive curvature on the same product by a second variation that
allows both the base point and the plane to move \cite{DHL26}.
Li and Petersen treated every $S^n\times S^n$ with $2\le n\le7$,
constructing metrics with $\sec>0$ for which both projections are
Riemannian submersions \cite{LP26}. Wulle showed that every positively curved
metric on $S^n\times S^n$ has finite isometry group for $n=2,3$ and
constructed positively curved metrics with an isometric
$\mathrm{SU}(2)$-action for $n=6,7$
\cite[Theorem~A and the remark following it]{Wu26}.
The pairs $(4,4)$ and $(5,5)$ already lie outside the six dimension
pairs in Liu and Xu's restricted conjecture \cite[Conjecture~1.2]{LX26}.
Theorem~\ref{thm:positive-product} gives another such pair, $(15,15)$.

\subsection{Construction and proof outline}\label{sec:strategy}
We construct the metric in two pieces. The first is a quotient operation
$G$ that makes most planes positively curved and describes the planes
that remain flat. The second is a perturbation $h_{\rm sph}$ of the round
product $h_0$, inserted in the sphere block of that quotient. The desired
metric is $G(h_{\rm sph})$. We first describe the flat planes of $G(h_0)$,
then specify the terms of $h_{\rm sph}$ by the families they treat.
Throughout, a curvature estimate must hold as both the base point and
the two-plane vary.

\paragraph{Step 1. Build the quotient and identify its flat planes}
Write a point of the product as $(p,q)$ and a tangent vector there as
$v=(v_1,v_2)$, with $v_1\in T_pS^{15}$ and $v_2\in T_qS^{15}$.
For a covector $\alpha=(\alpha_1,\alpha_2)$ let $v=h_0^{-1}\alpha$
be its dual with respect to the round product. Its total moment is
$M=p\wedge v_1+q\wedge v_2$. Use the diagonal actions of the nested groups
\[
 \thickmuskip=2mu
 \SO(16)\supset\Spin(9)\supset\Spin(8)\supset\Spin(7)\supset\Spin(6)
 \supset\Spin(5)\supset\Spin(4)\supset\Spin(3)\supset\Spin(2).
\]
Here $\Spin(9)$ acts on $\R^{16}$ by the real spin representation.
Within $\Spin(9)$ each successive subgroup fixes one additional
coordinate axis in $\R^9$ under the vector representation. With $\pi_i$
the orthogonal projection onto the $i$th Lie algebra, starting at $i=0$,
the prescription for any sphere block $h$ is
\[
 \begin{gathered}
 G(h)^{-1}(\alpha,\alpha)=h^{-1}(\alpha,\alpha)+
       \sum_{i=0}^8 t_i|\pi_i M|^2,\\
 (t_0,t_1)=(2,b),\qquad t_{j+1}=c\,2^{1-j}\quad(1\le j\le7).
 \end{gathered}
\]
Keep the covectors fixed when changing $h$. For $h=h_0$ the quotient
has nonnegative curvature. Represent a flat tangent plane by its
$G(h_0)$-dual covector plane. Under the round identification, O'Neill's
formula forces both factor projections of this covector plane to have
rank one. It thus has a basis $(x,0),(0,y)$ with
$|x|=|y|=1$ and $[p\wedge x,q\wedge y]=0$. The great circles
with initial data $(p,x)$ and $(q,y)$
therefore have the same supporting two-plane in $\R^{16}$ or perpendicular
supporting planes. In the latter case the spin moments and all their
successive projections must also commute. Conversely, exponentiating
the commuting lifts develops the two directions into a totally geodesic
flat. This supplies both the list of flats and the two angular flows
used below (Section~\ref{sec:1}).

\paragraph{Step 2. Reduce the nonvertical case to equal speeds}
Write $\widehat z\in S^8$ for the octonionic Hopf image of $z\in S^{15}$.
Let $\Omega_1,\Omega_2$ be the spin moments of $(p,x)$ and $(q,y)$
defined in Section~\ref{sec:spin-projection}. As $p$ and $q$ run along
their unit-speed great circles, the Hopf images have velocities
$2\Omega_1\widehat p$ and $2\Omega_2\widehat q$, respectively.

Put $u=p\cdot q$ and add the mixed tensor $-\tau uU_S$ to the sphere
metric. On the split pair $(x,0),(0,y)$ the mixed entry of $U_S$ is
\[
 S=\langle\Omega_1\widehat p,\Omega_2\widehat p\rangle
  +\langle\Omega_1\widehat q,\Omega_2\widehat q\rangle .
\]
Along a perpendicular flat, $u$ vanishes. Its transverse derivative
gives a curvature gain of order $\tau^2S^2$ even when the plane moves
(Proposition~\ref{thm:6.1} and Section~\ref{sec:36}).
It remains to identify the flats on which $S=0$.

A circle is vertical if it lies in a Hopf fibre. For a nonvertical
circle the spin moment rotates one plane, its
\emph{primary plane}, at speed one. Its other three rotation blocks
have a common secondary speed. If two nonvertical circles have the same
primary plane, or if exactly one circle is vertical, then $S\ne0$
(Section~\ref{sec:4}). For two nonvertical circles with distinct
primary planes, orient the rotations as in Section~\ref{sec:4.1} and
denote their signed secondary speeds by $t,w\in(-1,1)$. Then
\[
 \widehat p\cdot\widehat q=tw,\qquad S=(t-w)(1+tw).
\]
Since $1+tw>0$, the gain vanishes exactly when $t=w$. After reorientation
the common speed lies in $0\le t<1$. The Hopf images then travel at speed
$2\sqrt{1-t^2}$ and their separation is
$r=|\widehat p-\widehat q|=\sqrt{2(1-t^2)}$. At $t=0$ both circles
are horizontal. As $t\to1$, they approach vertical circles with the
same Hopf image. Vertical pairs with antipodal images form a separate
family, treated in Step~3.

\paragraph{Step 3. Remove the common-circle and antipodal families}
For a common support $E$, the flat lies on $S(E)\times S(E)$.
Use the two height functions determined by the spinors $a,a'$ of
Section~\ref{sec:7} and the variations in \eqref{eq:7.2}. Their
quadratic bound after minimization over normal directions is positive
except at $E=\operatorname{span}(a,a')$. The spin action moves this
last plane. The squared projection term $b\vartheta^2$ in the second
tensor detects that motion and gives a lower bound of order
$b^3\Delta^2$ on a whole neighbourhood of the common tori
(Proposition~\ref{thm:7.1}). Convert the resulting pair $V_1,V_2$
to the sphere perturbation $M_\Delta$ by \eqref{eq:1.2}. Each term contains at least two factors from $u$, $\langle q,dp\rangle$,
and $\langle p,dq\rangle$. They vanish on tangent directions to the
perpendicular flats, allowing the common-circle amplitude to be
chosen first.

For vertical pairs with $\widehat p=-\widehat q$, the speed interval of Step~2 supplies no estimate. Use the
mixed bracket tensor $R$ and the height tensor $H$ of
Proposition~\ref{thm:9.1}. With $\varepsilon_-=c\lambda$ the correction
is $\mathcal V_-=\varepsilon_-R+
\varepsilon_-^2(R^2/3+H/(24c^2))$, cut off in $\widehat p\cdot\widehat q<-1/2$.
The bracket term controls tilts of the two circle planes and the
angular second derivative of the height supplies the bound where that
control degenerates. Its support is disjoint from the equal-speed
family, where $\widehat p\cdot\widehat q=t^2$.

\paragraph{Step 4. Determine what a correction must achieve}
A nearby plane can move toward smaller curvature even when the
second variation on the fixed plane is positive. Before adding the
correction, expand the curvature numerator on normalized frames as
$K_0+\epsilon K_1+\epsilon^2K_2+o(\epsilon^2)$, with $K_1=0$ on the flat set.
Lemma~\ref{lem:motion} gives the effective coefficient
$q_{\rm eff}=K_2-\Lambda$, where $\Lambda$ is the loss due to motion.
The correction $\epsilon^2k$ contributes $Lk$ to the quadratic
coefficient of sectional curvature. For the numerator we multiply
by the squared area of the initial pair. On a developed flat with
parallel fields $X,Y$, \eqref{eq:area-numerator} gives the contribution
\[
 \mathcal D k=XY k_{12}-\tfrac12(Y^2 k_{11}+X^2 k_{22}).
\]
Its mean vanishes for any probability invariant under both angular
flows. Moreover, prescribing $k$ separately on each flat could give
incompatible values at an intersection. The criterion
\eqref{eq:dual-motion}, applied to the numerator as in
Section~\ref{sec:37.2}, gives one smooth correction once the loss is
finite and $\int q_{\rm eff}\,d\mu>0$ for every probability annihilating all
$\mathcal D k$. The next three steps produce the bounds required by
this test.

\paragraph{Step 5. Construct the horizontal perturbation}
At $t=0$ vary the spin projection. Form the trace-free matrix $T$ of
\eqref{eq:fixedT} by perturbing $\operatorname{diag}(0,0,0,1,2,3,4,5,6)$
with the symmetric matrix of inverse prime powers specified there
and subtracting the scalar part. Using the Clifford generators $C_i$
of Section~\ref{sec:spin-projection}, form the operator
$\mathcal A_T(B)=\sum_{ij}T_{ij}C_i B C_j$. Section~\ref{sec:11} turns this
operator into a polynomial tensor $h$ whose first curvature variation
vanishes along the horizontal flats. To reconstruct it, use
\eqref{eq:horizontalpolynomial} and the 78 nonzero polynomial rows
embedded at the end of the \TeX{} source. Appendix~\ref{app:horizontal}
gives the coefficient order and normalization. Construct $\kappa_h$
as in Section~\ref{sec:13}, extend as in Section~\ref{sec:14}, and use
the conversion $P_{w_H}$ in \eqref{eq:1.2} to realize the cometric
change $-w_H h-w_H^2\kappa_h$ through second order.

The lower bound \eqref{eq:10.2} for moving planes contains the term
$q_{\rm H}=(b/280)\operatorname{dist}(T,\mathcal K)^2$, where the linear
constraints \eqref{eq:15.1} define $\mathcal K$. On the exceptional
flags where $q_{\rm H}=0$,
form $j_*$ as the sum of the three products of angular harmonics
indexed by $(1,1),(1,2),(2,1)$ in Section~\ref{sec:16}. The three test vectors ensure that at least one
product has nonzero amplitude, and distinct frequencies prevent
cancellation. Take the mixed entry $C_*=-(18/13)XYj_*$.
This cancels the square subtracted in minimizing over a moving plane.
Remove the nonconstant part of the resulting quadratic
coefficient by inverting the angular Laplacian on each nonzero Fourier
mode. The mean is strictly positive. Proposition~\ref{thm:15.1} and
\eqref{eq:frameaverage} realize the needed entries by tensors on the base. To fix the integers
in these formulas, try $N_0\ge7$, $N\ge1$ in order of increasing sum,
breaking ties by $N_0$. Section~\ref{sec:16} gives the two positivity
tests, one on limiting flags and one on the exceptional set. This step
gives a positive bound at zero speed and on a short adjoining interval.

\paragraph{Step 6. Obtain a uniform bound at intermediate speeds}
Take $v=(1,\varrho,\ldots,\varrho^7,0)$, $D=\operatorname{diag}(1,\ldots,9)$
and the three-form $T^{[1]}=v\wedge Dv\wedge D^2v$. Its Clifford operator is
\[
 H=\sum_{i<j<k}T^{[1]}_{ijk}C_iC_jC_k.
\]
Writing $\ell(p,x)_i=\langle C_i p,x\rangle$, use the mixed entry
\[
 \begin{aligned}
 W_H(p,x)&=\ell(p,Hx)+\ell(x,Hp),\\
 C=L_H&=\langle\Omega_2\widehat p,W_H(p,x)\rangle
       +\langle\Omega_1\widehat q,W_H(q,y)\rangle .
 \end{aligned}
\]
The weighted three-form makes $C$ oscillate along the developed flat.
Its angular mean is zero, and its variance has a positive lower bound
on closed intervals in $0<t<1$ for sufficiently small $c>0$
(Proposition~\ref{thm:21.1}). To see why variance enters, write the
mixed entry of the radial term as $\tau S+aC$, with $a$ the amplitude
of the interior perturbation. Even when the limiting plane has $S=0$,
a nearby plane can have $\tau S/a\to s$, leaving the shift $C+s$ in
the quadratic coefficient. To control every $s$, first work at $c=0$
and approximate $C-\bar C$ on each torus in mean square by $X^2\psi_1+XY\psi_2+Y^2\psi_3$, with $\bar C$ the
torus mean and the $\psi_i$ polynomials in base coordinates. Recovering
the angular directions from the base coordinates has two uses here.
After symmetrization every measure in the test of Step~4 is invariant
(Proposition~\ref{thm:17.1}), and a single polynomial triple gives the
approximation on every torus (Theorem~\ref{thm:19.1}).

Section~\ref{sec:20} gives a coefficient-selection rule. Increase the
polynomial degree, form the Gram matrices of the monomial Hessians
and $C-\bar C$, and apply the convex projection test \eqref{eq:choice}
until the required accuracy holds. Convert the three polynomials
to the angular entries in the order $11,12,22$ by setting
\[
 \boldsymbol{j}=(j_{11},j_{12},j_{22})
       =\tfrac23(2\psi_3,-\psi_2,2\psi_1).
\]
Complete the square in $s$ and transfer the strict mean bound to
sufficiently small $c>0$. Hold $\boldsymbol{j}$ fixed and repeat the projection
test for the second tensor $k_c$. The resulting inequality
\eqref{eq:20.2} bounds the quadratic coefficient below by a positive
multiple of $1+s^2$. To join Step~5, include the two additional
three-forms of Section~\ref{sec:22} on a short overlap in $0<t<1/10$.
Keep the mixed entry fixed while interpolating the corrections with a
cutoff in $t^2=\widehat p\cdot\widehat q$. The angular flows preserve this cutoff.

\paragraph{Step 7. Resolve the limit of coincident Hopf images}
The preceding variance bound decays with $1-t^2=r^2/2$, so it gives no
positive bound at $r=0$. Retain the direction and size of approach.
Project the spinors into the fibre over $\widehat p$ and rescale the
separation of the Hopf images as in Section~\ref{sec:33.3}. To obtain
the transverse moment inputs, apply each of $\Omega_1,\Omega_2$ to
both $\widehat p$ and $\widehat q$, project the four vectors onto
$\widehat p^\perp$, and divide by $\lambda$. The limiting data of
Section~\ref{sec:24} record whether the two inputs lie in
opposite eigenspaces of $-JN$ or on one complex line in the negative
eigenspace. Here $J,N$ are the limiting spin moments. Keeping these
data distinguishes planes with the same limiting base point.

On this model construct the two mixed entries $U,W$ of
Section~\ref{sec:25} from projections and a two-form. They have different
angular frequencies. Combine them as $\mathcal U=U+MW$, where $M$
is a scalar weight in this model. The matching identities of Sections~\ref{sec:26}--\ref{sec:27} realize
their angular corrections using entries linear in each tangent slot.
The estimate to recover is \eqref{eq:31.1}. Even where its leading
square vanishes it retains a positive multiple of
$\varepsilon^2(1+\beta^2)$, with $\beta^2$ the sum of the squared
lengths of the two rescaled inputs. The fast angular equations restrict
a hypothetical limiting measure, and the two projection tests of
Section~\ref{sec:31.2} give incompatible bounds on its second moment.

Use two projection axes so that each normalized projection is taken
away from its poles. The height in \eqref{eq:34.1} controls the error
where the two local formulas are interpolated. Polarize the pure
quadratic entries as in Section~\ref{sec:33.3} to obtain tensors on
the product. Check \eqref{eq:34.3} for moving planes at $r\le2d$,
then join to the three-form on $2d\le r\le3d$ using the integrated
estimate \eqref{eq:35.2}. Here $d$ is the chosen transition radius.

\paragraph{Step 8. Assemble one metric and exhaust the plane bundle}
With the terms above, the sphere block in \eqref{eq:1.2} is
\[
 h_{\rm sph}=h_0+M_\Delta+P_{w_H}-\tau uU_S+\mathcal V+\mathcal V_- .
\]
Write $\bar g=G_{2,b}(h_0)$ for the quotient at times $2,b$ alone.
In round coordinates the conversion from cometric to metric
coefficients gives
\[
 \begin{aligned}
 M_\Delta&=h_0[\Delta V_1+\Delta^2\{V_2+V_1(h_0-\bar g)V_1\}]h_0,\\
 P_{w_H}&=h_0[w_Hh+w_H^2(\kappa_h+hh_0h)]h_0 .
 \end{aligned}
\]
These quadratic terms compensate for inversion of the sphere block.
The tensor $\mathcal V$ contains the interior and coincident-fibre terms.
On the interior interval its form is $-auU_C+\tau aB+a^2k_a$,
where $U_C$ has mixed entry $C$, $B$ realizes the signed angular
correction, and $a=\tau\varepsilon\lambda$. Insert cutoffs before
forming quadratic products of tensors. We make the choices in the
following order. Section~\ref{sec:37.3} gives the estimates behind
each choice.
\begin{enumerate}
\item Fix the row weights by choosing $\varrho$ small. Take
$b=4\nu=\sqrt 2\,2^{-n}$ with $n$ large enough that
$\nu<1/16$ and $2\nu\le\varrho^{120}$.
\item Fix the horizontal data and overlap of Steps~5--6, including
the radial multiplier $R_H$. Then choose $\Lambda_*$ large.
\item Reserve a fraction $q_0$ of the bracket bound in
\eqref{eq:31.1}. Choose $\zeta$ by \eqref{eq:32.1}, then $M$ large
and $\eta$ small in Proposition~\ref{thm:31.1}. Set
$\delta=\eta^{1/4}$, choose the outer comparison radius $R_{\rm out}$
by Section~\ref{sec:37.2}, and fix $\boldsymbol{j}$ on the remaining
compact interval.
\item Choose $c>0$ small. This fixes
\[
 \Delta=c^{1/3},\qquad w_H=\Lambda_*c^2,\qquad
 \tau=\Lambda_*c^{3/2},\qquad \varepsilon=\eta c^2.
\]
Choose the ordinary vertical tensors, then the transition radius $d$.
\item With $c,d$ fixed, apply the moving-plane bound
\eqref{eq:motion-cost} and the integral test of Step~4 to obtain one
second-order correction on the positive-speed interval. Its strict
margin permits the polynomial selection \eqref{eq:choice} described
in Section~\ref{sec:37.2}. Finally take $\lambda>0$ small, set
\[
 a=\tau\varepsilon\lambda,\qquad \varepsilon_-=c\lambda,
\]
and form $G(h_{\rm sph})$.
\end{enumerate}

To check coverage, first use compactness at $c=0$. Outside
neighbourhoods of the common and perpendicular flats, the initial
curvature has a positive minimum which survives a small $C^2$ change.
Next keep $c>0$ fixed and let $\lambda\downarrow0$. Any remaining
sequence of nonpositive planes must limit to a frame passing all the
bracket tests with $S=0$. Steps~3 and~5--7 cover the common tori,
the antipodal family, the full equal-speed interval and its coincident
end, including their neighbourhoods. The proof uses the horizontal incidence estimate
(Section~\ref{sec:15}), angular inversion
(Sections~\ref{sec:17}--\ref{sec:19}), limiting measures
(Sections~\ref{sec:29}--\ref{sec:31}), and uniform moving-plane
estimates (Sections~\ref{sec:34.3} and~\ref{sec:37.2}).

\medskip
\noindent\textbf{AI disclosure.}
The authors used OpenAI's ChatGPT as an assistive tool in the
development of the paper. The authors take full responsibility for
all mathematical arguments.

\section{Second variation on the Grassmann bundle}\label{sec:motion}

The criterion below applies to deformations of any compact
nonnegatively curved manifold. It allows a singular set of flat
planes and tests whether one second-order tensor raises the
curvature uniformly near that entire set. In the construction on
$S^{15}\times S^{15}$ we use its local formula on the common-circle
family and its integral condition to choose a correction on the
positive speed interval (Sections~\ref{sec:7} and~\ref{sec:37.2}).

\subsection{The least sectional curvature}\label{sec:main}
Let $(M,g)$ be a compact Riemannian manifold of dimension at least
two. Write $\mathcal G=\Gr_2(TM)$ for its bundle of unoriented
two-planes and $Z$ for the set of flat planes. For smooth symmetric
two-tensors $h,k$ set $g_s=g+sh+s^2k$ and write
\[
 \sec_{g_s}=K_0+sK_1+s^2(K_2+Lk)+O(s^3),\qquad
 Lk=\left.\frac{d}{ds}\right|_{s=0}\sec_{g+sk}.
\]
Thus $K_0=\sec_g$, $K_1=Lh$, and $K_2$ is the quadratic
coefficient for $k=0$. Put $u_-=\max\{-u,0\}$ for real $u$.

\begin{theorem}\label{thm:least-curvature}
Suppose $K_0\ge0$, $Z\ne\varnothing$ and $K_1=0$ on $Z$. For $z\in Z$
define
\[
 \Lambda(z)=\limsup_{\Pi\to z}
        \frac{K_1(\Pi)_-^2}{4K_0(\Pi)},\qquad
 q_{\rm eff}(z)=K_2(z)-\Lambda(z),
\]
where the quotient is zero on $Z$ and the neighbourhoods include $z$.
Thus $q_{\rm eff}$ is the effective quadratic coefficient of
$\sec_{g+sh}$ after allowing the plane to move. Then
\begin{equation}\label{eq:main}
 \liminf_{s\downarrow0}\frac{\min_{\mathcal G}\sec_{g_s}}{s^2}
             =\min_{z\in Z}\{q_{\rm eff}(z)+Lk(z)\}.
\end{equation}
There exist $k$ and $d>0$ such that $\sec_{g_s}\ge ds^2$ for all
sufficiently small $s>0$ if and only if $\Lambda$ is finite on $Z$
and $\int_Z q_{\rm eff}\,d\mu>0$ for every Borel probability measure $\mu$
on $Z$ satisfying $\int_Z L\ell\,d\mu=0$ for every smooth symmetric
two-tensor $\ell$.
\end{theorem}

For example, $F_s(x)=x^4-sx^2+bs^2$ has quadratic coefficient
$b$ at $x=0$. For $s>0$ its minimum is $(b-1/4)s^2$ at
$x=\pm\sqrt{s/2}$. Every differentiable path through $0$ misses
the loss of $1/4$.

Bourguignon, Deschamps and Sentenac observed that the interval
of positivity for a fixed flat plane may depend on the plane
\cite[Theorem 4.1 and \S\S5.5--5.7]{BDS73}. When $Z$ is smooth
and the normal Hessian of $K_0$ is positive definite, $q_{\rm eff}$ is the
transverse quadratic minimum used by Li and Petersen on
$S^n\times S^n$ for $2\le n\le7$ \cite[\S3.2, (3.2)]{LP26}.
Formula \eqref{eq:main} also applies at singular flats.

\subsection{Minimization near the zero set}
We work on a compact metric space so the argument applies both
to sectional curvature and to a numerator in a local frame.

\begin{lemma}[Loss under motion]\label{lem:motion}
Let $K$ be a compact metric space and suppose, uniformly on $K$,
\[
 F_\epsilon=F_0+\epsilon F_1+\epsilon^2 F_2+o(\epsilon^2),
 \qquad F_0\ge0,\quad F_1|_Z=0,\quad Z=F_0^{-1}(0)\ne\varnothing,
\]
with continuous coefficients. For $z\in Z$ define the loss
$\Lambda_F$ and the effective quadratic coefficient $q_{\rm eff}[F]$ by
\[
 \Lambda_F(z)=\limsup_{x\to z}\frac{F_1(x)_-^2}{4F_0(x)},\qquad
 q_{\rm eff}[F](z)=F_2(z)-\Lambda_F(z).
\]
Use shrinking neighbourhoods including $z$ and set $0/0=0$.
For fixed $F$ write $q_{\rm eff}=q_{\rm eff}[F]$. Then
\begin{equation}\label{eq:loss}
 q_{\rm eff}(z)=\liminf_{\substack{\epsilon\downarrow0\\x\to z}}
 \frac{F_\epsilon(x)}{\epsilon^2},\qquad
 \liminf_{\epsilon\downarrow0}\inf_{x\in K}
 \frac{F_\epsilon(x)}{\epsilon^2}=\min_{z\in Z}q_{\rm eff}(z).
\end{equation}
In particular $F_\epsilon\ge d\epsilon^2$ for some $d>0$ and all
small positive $\epsilon$ exactly when $q_{\rm eff}>0$ throughout $Z$.

If $K$ is a smooth domain, $Z$ a smooth submanifold near an interior
point $z$, the data smooth and $A=\frac12\nabla^2 F_0$ positive
on the normal quotient at $z$, then with $B=\frac12 dF_1$ there,
\begin{equation}\label{eq:schur}
 q_{\rm eff}(z)=\min_{v\in T_zK/T_zZ}\{A[v]+2B(v)+F_2(z)\}
      =F_2(z)-B(A^{-1}B).
\end{equation}
\end{lemma}
\begin{proof}
Put $t=1/\epsilon$. For each $x$,
\[
 \frac{F_\epsilon(x)}{\epsilon^2}
 =F_0(x)t^2+F_1(x)t+F_2(x)+o(1)
 \ge F_2(x)-\frac{F_1(x)_-^2}{4F_0(x)}+o(1).
\]
This proves the local lower bound. If $\Lambda_F(z)=0$ take $x=z$.
Otherwise choose $x\to z$ realizing the upper limit with $F_1(x)<0$.
At the minimizing $t=-F_1(x)/(2F_0(x))$ equality holds up to $o(1)$.
Indeed $t\to\infty$ since $-tF_1(x)/2$ stays positive and bounded
away from zero while $F_1(x)\to0$. This includes infinite loss.

The upper limit over shrinking neighbourhoods is upper
semicontinuous, so $q_{\rm eff}$ attains its minimum on $Z$. A sequence
approaching the global lower limit has a subsequence with $x\to z$
in $Z$ by compactness and local uniform divergence off $Z$.
The local identity now gives both inequalities in \eqref{eq:loss}.

In normal coordinates $(y,v)$ along a smooth $Z$, we have
$F_0=A_y[v]+o(|v|^2)$ and $F_1=2B_y(v)+o(|v|)$ locally uniformly.
Both forms descend to the normal quotient since $dF_0$ and $F_1$
vanish along $Z$. Maximizing the quotient over directions gives
$B(A^{-1}B)$, attained to leading order along $-A^{-1}B$ if
$B\ne0$. Completing the square proves \eqref{eq:schur}.
\end{proof}

By \eqref{eq:loss}, a change of variables depending on $\epsilon$
preserves the local minimum if the change and its inverse extend
continuously to $\epsilon=0$. In particular we may raise covectors
by the varying metric. A change of spanning pair scales the numerator by the squared
determinant, so it scales the effective coefficient by the
initial squared determinant.

\subsection{A simultaneous correction}
\begin{lemma}[Separation]\label{lem:separate}
Let $Z$ be a nonempty compact metric space and $k$ vary in a real
vector space. Suppose $P(k)$ is a bounded lower semicontinuous
function on $Z$ and is pointwise concave in $k$. Exactly one of
the following holds.
\begin{enumerate}
\item There is a $k$ such that $P(k)>0$ on $Z$.
\item There is a Borel probability measure $\mu$ on $Z$ such that
$\int_Z P(k)\,d\mu\le0$ for every $k$.
\end{enumerate}
\end{lemma}
\begin{proof}
The conclusions exclude each other. For any finite list
$k_1,\ldots,k_m$ form the closed convex set
\[
 E=\left\{u\in\R^m:\ u_i\ge\int P(k_i)\,d\mu
                   \text{ for some probability }\mu,\ 1\le i\le m\right\}.
\]
Closedness follows from weak compactness of probabilities and
lower semicontinuity of the integrals. If $0\notin E$, its nearest
point $w$ satisfies $w\cdot u\ge |w|^2$ on $E$. Since $E$ is
closed under addition of nonnegative vectors, $w_i\ge0$.
Testing point masses and using concavity gives
\[
 P\left(\frac{\sum w_i k_i}{\sum w_i}\right)\ge
                 \frac{|w|^2}{\sum w_i}>0 .
\]
Otherwise every finite list admits a common probability with
all integrals nonpositive. These weakly closed conditions have
the finite intersection property, giving the second conclusion.
\end{proof}

\paragraph{Choosing coefficients in an affine inequality}
For affine constraints
$b(z)+A(z)\cdot x$ with $x\in\R^m$, let $(v,h)$ be the point
nearest zero in
\begin{equation}\label{eq:choice}
 \overline{\operatorname{conv}}
 \big(\{(A(z),b(z)):z\in Z\}\cup\{(0,1)\}\big).
\end{equation}
A uniform positive lower bound is attainable exactly when this
point is nonzero. Indeed a strict uniform bound separates the
set from zero by $(x,1)$. Conversely the projection inequality
gives $h\ge |v|^2+h^2>0$ by the last point, and
$x=v/h$ gives the lower bound $(|v|^2+h^2)/h$. This rule also
works for an unbounded set of constraints.

\begin{proof}[Proof of Theorem~\ref{thm:least-curvature}]
Sectional curvature depends smoothly on the metric two-jet and
the plane. Compactness of $\mathcal G$ makes the expansion of
$F_s=\sec_{g_s}$ uniform. The correction $s^2k$ changes only the
quadratic coefficient among the first three terms. In particular
$\Lambda_F=\Lambda$, so Lemma~\ref{lem:motion} gives
\[
 q_{\rm eff}[F]=(K_2+Lk)-\Lambda=(K_2-\Lambda)+Lk=q_{\rm eff}+Lk,
\]
where $q_{\rm eff}$ on the right is the coefficient for $k=0$.
Taking the minimum gives \eqref{eq:main}.
Infinite loss anywhere rules out a quadratic lower bound.
Otherwise $\Lambda$ is bounded by upper semicontinuity and
compactness. Apply Lemma~\ref{lem:separate} to $P(k)=q_{\rm eff}+Lk$.
Testing all real multiples of $k$ shows that the second alternative
is equivalent to a probability annihilating every $Lk$ with
$\int q_{\rm eff}\,d\mu\le0$. Thus a uniform positive quadratic bound is
attainable precisely when
\begin{equation}\label{eq:dual-motion}
 \int_Z q_{\rm eff}\,d\mu>0\quad\text{for every probability annihilating all }Lk.
\end{equation}
The argument also allows a remainder $o(s^2)$ in the $C^2$ norm
of the metric.
\end{proof}

\paragraph{Loss of the full quadratic term}
On the round product $S^2\times S^1$ pull back the metric by
$\Phi_s(p,\theta)=(A_{s\sin\theta}p,\theta)$, where $A_t$ is a
rotation with Killing field $V$. At $(p,0)$ on the equator take
$|V_p|=1$ and a unit $X\in T_p S^2$ perpendicular to $V_p$.
For $\sigma_u=\operatorname{span}\{X,\partial_\theta+uV_p\}$,
$d\Phi_s$ replaces $u$ by $u+s$, so
\[
 \sec_{\Phi_s^*g}(\sigma_u)=\frac{(u+s)^2}{1+(u+s)^2}.
\]
The curvature is nonnegative for both signs of $s$, hence its
first variation vanishes on every flat. The quadratic coefficient
at $\sigma_0$ is one, but $\sigma_{-s}$ stays flat. Thus
$\Lambda(\sigma_0)=1$ by \eqref{eq:loss}.

\subsection{The numerator on a flat}\label{sec:rect}
We use $R(X,Y)Z=\nabla_X\nabla_Y Z-\nabla_Y\nabla_X Z-
\nabla_{[X,Y]}Z$ and $R_{1221}=\langle R(X,Y)Y,X\rangle$.
Let a coordinate rectangle vary with the metric and denote by
$X,Y$ its coordinate fields. Write $H$ for the induced metric
and $A_{ij}=\nabla_i\partial_j$ for the ambient accelerations.
The identities
\[
 XH_{12}-\frac12 YH_{11}=\langle A_{11},Y\rangle,\qquad
 \frac12 XH_{22}=\langle A_{12},Y\rangle
\]
give, upon differentiating by $Y$ and $X$ respectively and subtracting,
\[
 R_{1221}=\mathcal D H+|A_{12}|^2-\langle A_{11},A_{22}\rangle,
 \qquad \mathcal D H=XYH_{12}-\frac12(Y^2H_{11}+X^2H_{22}),
\]
where $\mathcal D$ uses the coordinates of the rectangle.
On a totally geodesic flat with parallel coordinates at $\epsilon=0$
we have $A_{ij}(0)=0$. Thus a metric variation $k$ contributes
$\mathcal D k$ to first order on a fixed rectangle. Moving the
rectangle gives the same first variation at a flat plane of a
nonnegatively curved metric since the numerator has a minimum
there. For
$H=H_0+\epsilon H_1+\epsilon^2H_2+\cdots$ the quadratic coefficient is
$\mathcal D H_2+|\dot A_{12}|^2-\langle\dot A_{11},\dot A_{22}\rangle$.
If $H_1$ is constant, $\dot A$ is normal by the Christoffel formula.

The sectional curvature of the plane spanned by $X,Y$ is its
numerator divided by the squared area of the pair. On a totally
geodesic flat the initial numerator is zero. Thus, for a parallel
pair with $a^2=(H_{11}H_{22}-H_{12}^2)|_{\epsilon=0}$, differentiation
of the quotient gives
\begin{equation}\label{eq:area-numerator}
 a^2Lk=\mathcal D k .
\end{equation}
On a flat torus, or on the compact
closure of the motion with an invariant probability measure,
the integral of $\mathcal D k$ vanishes by invariance under each
flow. These are examples of the measures in \eqref{eq:dual-motion}.

\subsection{Parameters of different orders}
In the application the size of the perturbation can depend on
the plane. We record the corresponding compactness argument.

\begin{corollary}[Varying scales]\label{cor:scales}
Let $w>0$ tend to zero, possibly depending on the plane. Suppose
along the sequences under consideration
\begin{equation}\label{eq:scales}
 F\ge Q(v,w)+d|r|^2-Lw^2+o(D^2),\qquad
 D^2=|v|^2+|r|^2+w^2,\qquad Q(v,0)\ge d|v|^2,
\end{equation}
where $d>0$ is fixed, $Q$ is a quadratic form with bounded coefficients
and $L$ is bounded. It suffices for $F\ge d'D^2$ with some $d'>0$
that $\min_v Q_\infty(v,1)>L_\infty$ at every coefficient limit
with $|v|+|r|=O(w)$. The defect $r$ need not have constant rank.
\end{corollary}
\begin{proof}
If the conclusion fails, take a sequence in \eqref{eq:scales}
with $\limsup F/D^2\le0$ and pass to
limits of the coefficients and normalized variables. If $w/D\to0$,
the lower bound divided by $D^2$ is at least $d$ in the limit.
Otherwise $w/D$ stays bounded below and division by $w^2$ gives
the contradiction.
\end{proof}

\section{The initial metric and its flat planes}\label{sec:1}

At $(p,q)\in S^{15}\times S^{15}$, the round product $h_0$ identifies
a covector $\alpha=(\alpha_1,\alpha_2)$ with a vector
$v=h_0^{-1}\alpha=(v_1,v_2)$. The covector stays fixed through all
the deformations. Its total moment $M=p\wedge v_1+q\wedge v_2$ lies
in $\mathfrak{so}(16)$ and enters the quotient formula \eqref{eq:1.1}.
For a split frame $(p,x,q,y)$, the two great circles start at $p,q$
with unit velocities $x,y$. Their spin moments $\Omega_1,\Omega_2$
lie in $\mathfrak{so}(9)$ (Section~\ref{sec:spin-projection}).

The points $p,q$ are unit vectors in $\R^{16}$ and their Hopf images
$\widehat p,\widehat q$ are unit vectors in $\R^9$. We use
\[
 u=p\cdot q,\qquad \sigma=\widehat p\cdot\widehat q,\qquad
 r=|\widehat p-\widehat q|,\qquad r^2=2(1-\sigma).
\]
Thus $u$ pairs the original points, $\sigma$ is the cosine of the angle
between their images, and $r$ is the corresponding chord length.

\subsection{The Hopf map and the spin projection}\label{sec:spin-projection}
On the real spin module $\R^{16}$ of $\Spin(9)$ let $C_i$
be the symmetric Clifford generators for an orthonormal basis
$e_1,\ldots,e_9$ of $\R^9$. Write $C_a=\sum a_iC_i$ and
$\ell(p,q)=(\langle C_i p,q\rangle)_{i=1}^9$. For each unit spinor
$z$ write $\widehat z=\ell(z,z)$. The Clifford relations are
\[
 C_a C_b+C_b C_a=2(a\cdot b)I.
\]
For $|d|=1$ put $V_d=\ker(C_d-I)$. Anticommutation gives
$\dim V_{\pm d}=8$. For a unit spinor $p=p_++p_-$ with
$p_\pm\in V_{\pm d}$, the map $a\mapsto C_a p_+$ from
$d^\perp$ to $V_{-d}$ scales lengths by $|p_+|$. Hence
\[
 |\widehat p|^2=(|p_+|^2-|p_-|^2)^2+4|p_+|^2|p_-|^2=1.
\]
Since $\widehat p\cdot d=|p_+|^2-|p_-|^2$, the Hopf map
$z\mapsto\widehat z$ from $S^{15}$ to $S^8$ has fibre $S(V_d)$
over $d$. In particular $C_{\widehat p}p=p$.

Identify $\bigwedge^2\R^n$ with $\mathfrak{so}(n)$ by
$p\wedge x=xp^t-px^t$, with $\langle A,B\rangle=-\tr(AB)/2$.
Extend $\rho_{\rm sp}(a\wedge b)=C_b C_a$ linearly from
orthonormal pairs. Commuting with $C_i$ shows this is twice
the differential of the spin representation. The 36 coordinate
images are orthogonal of squared norm eight, since conjugation by
a generator negates each nontrivial product in the cross traces.
For $x\in T_pS^{15}$ define $\mathcal J(p,x)\in\mathfrak{so}(9)$ by
\[
 \langle a,\mathcal J(p,x)b\rangle=\langle C_a C_b p,x\rangle.
\]
The spin projection of $p\wedge x$ is $\rho_{\rm sp}(\mathcal J(p,x))/8$.
For a pair of circles we write $\Omega_1=\mathcal J(p,x)$ and
$\Omega_2=\mathcal J(q,y)$. The identity $C_{\widehat p}p=p$ gives
$\Omega_1\widehat p=\ell(p,x)$.
Along a unit-speed great circle $p$ with velocity $x$, the moment
$\Omega_1$ is constant and the Hopf image satisfies
$(\widehat p)'=2\ell(p,x)=2\Omega_1\widehat p$.

\subsection{Successive quotients}
Consider the nested groups
\[
 \SO(16)\supset\Spin(9)\supset\Spin(8)\supset\cdots\supset\Spin(2).
\]
Let $\pi_i$ be the orthogonal Lie algebra projections, indexed
from zero. After $\Spin(9)$ each step fixes one more axis $e_j$
in the vector representation. Let $h_{\rm in}$ be the input metric
on the sphere block. For a covector $\alpha=(\alpha_1,\alpha_2)$
at $(p,q)$ put $v=(v_1,v_2)=h_0^{-1}\alpha$. We use the following
version of Cheeger's construction \cite{Che73}.
\begin{equation}\label{eq:1.1}
 \begin{gathered}
 G(h_{\rm in})^{-1}(\alpha,\alpha)=h_{\rm in}^{-1}(\alpha,\alpha)+
             \sum_{i=0}^8 t_i|\pi_i M|^2,\qquad M=p\wedge v_1+q\wedge v_2,\\
 (\pi_0,t_0)=(I,2),\quad(\pi_1,t_1)=(\pi,b),\qquad
 t_{j+1}=c\theta_j\quad(1\le j\le7).
 \end{gathered}
\end{equation}
Here $\pi$ projects onto $\mathfrak{spin}(9)$. Write $Q_j$ for
orthogonal projection onto $\langle e_1,\ldots,e_j\rangle^\perp$.
Take $\Omega_1=\mathcal J(p,v_1)$ and $\Omega_2=\mathcal J(q,v_2)$.
With $\Omega_a^{[j]}=Q_j\Omega_a Q_j$ for $a=1,2$, we have
$\pi_{j+1}M=\rho_{\rm sp}(\Omega_1^{[j]}+\Omega_2^{[j]})/8$. We take $\theta_j=2^{1-j}$
as in Section~\ref{sec:8}, fix a sufficiently small irrational
$0<b<1/4$, and then choose $c>0$ small.

To realize \eqref{eq:1.1} as a quotient, put $k=k_0\cdots k_8$
and map $(p,q;k_0,\ldots,k_8)$ to $k^{-1}(p,q)$. Use orthogonal
blocks with metrics $(k^{-1})^*h_{\rm in}$ on the spheres and the
bi-invariant metrics scaled by $1/t_i$ on the groups, omitting
zero times. Simultaneous left action on the spheres and first
group, together with $(k_{i-1},k_i)\mapsto(k_{i-1}a^{-1},ak_i)$
for $a$ in group $i$, acts isometrically and transitively on each
fibre. At the identities the pullback of $\alpha$ raises to
$(h_{\rm in}^{-1}\alpha,(-t_i\pi_iM)_i)$, proving \eqref{eq:1.1}.
O'Neill's formula \cite{ON66} bounds the quotient curvature
numerator below by that of the horizontal lifts.

\subsection{The two types of flat planes}
For $h_{\rm in}=h_0$ the total metric is a product. Flatness forces
both sphere contributions and all squared group brackets to
vanish. Each sphere projection of the covector plane thus has
rank at most one, hence exactly one by dimension. Write the
plane as $\langle(x,0),(0,y)\rangle$ with $x,y$ unit, retaining
both signs in its \emph{frame} $(p,x,q,y)$. Since the simple
skews $p\wedge x,q\wedge y$ commute, each preserves the other's
rotation plane. Either the planes coincide (the \emph{common}
case), making every other bracket vanish, or the frame is
orthonormal (the \emph{perpendicular} case). With
$\Omega_1=\mathcal J(p,x)$ and $\Omega_2=\mathcal J(q,y)$, the
remaining tests for $b,c>0$ are
\[
 [\Omega_1,\Omega_2]=0,\qquad [\Omega_1^{[j]},\Omega_2^{[j]}]=0\quad(1\le j\le7).
\]
We call the frame \emph{commuting} when the full pair
$\Omega_1,\Omega_2$ commutes. We say that \emph{all compressions
commute} when the full pair and every pair obtained by successive
deletions pass these tests.

\subsection{Development of a flat plane}
Conversely, follow the two great circles and exponentiate the
group components of their lifts. The sphere moments are constant
and each stage fixes both projected moments by commutation, so
the next stage sees their unchanged projections. The resulting
totally geodesic flat stays horizontal and projects to a totally
geodesic flat.

On perpendicular circles the orthogonal deformation triples
both angular speeds. In vector coordinates the spin stage has
generators $\nu \Omega_1,\nu \Omega_2$ with $\nu=b/4$. At parameters $s,z$
the remaining action is $R_7\cdots R_1$ with
$R_j=\exp(c\theta_j(s\Omega_1^{[j]}+z\Omega_2^{[j]})/4)$. Take spin lifts from the
identity. On restarting, stage $j$ sees its pair conjugated by
$R_7\cdots R_{j+1}$, which fixes the first $j$ rows. Moving these
conjugations past the exponentials adds parameters stage by
stage, also in the spin lifts. This proves the action law and
preserves the bracket tests. A torus mean is the mean on the
closure of this motion, since the flat need not be closed.
The linear variation averages to zero by Section~\ref{sec:rect}.

\paragraph{Compression by one axis}
Let $e$ be a unit vector. We call compression to $e^\perp$
deletion of the axis $e$. For $Q=I-ee^t$ direct multiplication gives
\[
 [Q\Omega_1 Q,Q\Omega_2 Q]=Q[\Omega_1,\Omega_2]Q-\Omega_1 e\wedge \Omega_2 e.
\]
For commuting $\Omega_1,\Omega_2$, group the simultaneous rotation planes
off the common kernel by projective speed ratio. The compression
commutes exactly when $\Omega_1 e,\Omega_2 e$ are dependent, equivalently when
$e$ meets at most one group. Distinct groups still have zero
product since the correction is the outer product of the deleted
columns. Each simple rotation scales by projected area, leaving
untouched planes unchanged.

\subsection{The metric on the product}\label{sec:1.1}
For projection onto $\langle p,q\rangle^\perp$ at $u=0$ use
\[
 D_{pq}=(1-u^2)I-pp^t-qq^t+u(pq^t+qp^t).
\]
It annihilates $p,q$, acts by $1-u^2$ on their common orthogonal
complement and vanishes at $p=\pm q$. Mixed entries count twice
in quadratic forms. We test curvature numerators on locally
normalized pairs since the denominators are positive.

Let $A_{2,b}$ be the contribution of the first two groups in
\eqref{eq:1.1}, at times $2,b$. Write $G_{2,b}$ for the quotient
using just these groups. Thus
\[
 \begin{aligned}
 G_{2,b}(h_{\rm in})&=(h_{\rm in}^{-1}+A_{2,b})^{-1},\\
 \bar g&=G_{2,b}(h_0),\qquad \bar g^{-1}=h_0^{-1}+A_{2,b}.
 \end{aligned}
\]
Both $h_0$ and $h_{\rm sph}$ are metrics on the sphere block
before quotienting. The desired metric $G(h_{\rm sph})$ uses
the full chain of groups.

In the following formulas each metric maps tangent vectors to
covectors. The coefficients $V_1,V_2$ and the horizontal cometric
coefficients $-h,-\kappa_h$ act on covectors. The outer factors of
$h_0$ turn these expressions into the metric corrections $M_\Delta$
and $P_{w_H}$ on the sphere block. We give the horizontal correction
for a variable amplitude $w_{\rm loc}$ and use its value at $w_H$.
\begin{equation}\label{eq:1.2}
 \begin{aligned}
 M_\Delta&=h_0\big[\Delta V_1+\Delta^2\{V_2+V_1(h_0-\bar g)V_1\}\big]h_0,\\
 P_{w_{\rm loc}}&=h_0\big[w_{\rm loc}h+w_{\rm loc}^2(\kappa_h+h h_0 h)\big]h_0,\\
 h_{\rm sph}&=h_0+M_\Delta+P_{w_H}-\tau uU_S+\mathcal V+\mathcal V_-,\\
 \Delta&=c^{1/3},\quad w_H=\Lambda_*c^2,\quad
 \tau=\Lambda_*c^{3/2},\quad \varepsilon=\eta c^2 .
 \end{aligned}
\end{equation}
Use $h_{\rm sph}$ in \eqref{eq:1.1}, inserting cutoffs before
forming products such as $h h_0 h$. One large $\Lambda_*$ sets
both horizontal and scalar scales. Fix $c$ before decreasing
$\lambda$ (Section~\ref{sec:37.3}).
\begin{itemize}
\item The common circle variation $M_\Delta$ converts a quotient
metric variation to a sphere variation. Its two vanishing factors
on perpendicular circles permit us to choose this amplitude first
(Sections~\ref{sec:6}, \ref{sec:7} and~\ref{sec:36}).
\item Near zero secondary speed, $-h,-\kappa_h$ are the horizontal
cometric coefficients of Sections~\ref{sec:horiz} and~\ref{sec:37.1}.
Indeed the inverse of the two-group quotient satisfies
\[
 G_{2,b}(h_0+P_{w_{\rm loc}})^{-1}
 =\bar g^{-1}-w_{\rm loc}h-w_{\rm loc}^2\kappa_h+O(w_{\rm loc}^3).
\]
\item On split covectors $U_S$ has mixed entry
$S=\langle \Omega_1 \widehat p,\Omega_2 \widehat p\rangle+\langle \Omega_1 \widehat q,\Omega_2 \widehat q\rangle$. The factor $u$
kills the first variation on perpendicular flats, leaving a gain
of order $\tau^2 S^2$ even for moving planes.
\item From $r=2d$ to the horizontal transition take
$\mathcal V=-auU_C+\tau aB+a^2k_a$, $a=\tau\varepsilon\lambda$
(Sections~\ref{sec:variance}--\ref{sec:extension}).
Here $d>0$ sets the transition radius near coincident Hopf
images, where Section~\ref{sec:34} specifies $-\tau uU_S+\mathcal V$.
\item For $\sigma<-1/2$ use $\mathcal V_-$ of Proposition~\ref{thm:9.1}
with $\varepsilon_-=c\lambda$.
\end{itemize}
At each $(p,q)$ one tensor must realize all three angular
entries for every frame and both choices of each sign.

\section{The commuting pairs in the spin representation}\label{sec:commute}
For perpendicular circles we estimate distance to the commuting
locus at regular points and smooth functions vanishing on it
at singular points, including zero speeds.

\subsection{The rotation speeds and the bracket estimate}\label{sec:2}

For $|d|=1$ and orthogonal $a,v\in V_d$
with $|a|=1$ put $J(a,v)=\mathcal J(a,v)|_{d^\perp}$. Then
\[
 C_{J(a,v)u}a=-C_u v\quad(u\perp d),\quad
 \rho_{\rm sp}(J(a,v))|_{V_d}=4a\wedge v.
\]
The first identity follows by pairing with $C_w a$, since $w\mapsto C_w a$
is an isometry of $d^\perp$ onto $V_{-d}$. In particular
$J(a,v)^2=-|v|^2 I$ on $d^\perp$. For the second, the 28 Clifford
products on $d^\perp$ restrict to an orthogonal basis of skews on
$V_d$ of squared norm four, by tracing with $(I+C_d)/2$.

Write $x=tx_{\rm v}+C_\xi p$ with $x_{\rm v}$ unit in
$V_{\widehat p}\cap p^\perp$, $t\ge0$, and $\xi\perp\widehat p$.
Then $\Omega_1=\widehat p\wedge\xi+tJ(p,x_{\rm v})$, extending the
last summand by zero on $\widehat p$. If $t<1$ put
\[
 i=\xi/|\xi|,\quad d=|\xi|\widehat p-tJ(p,x_{\rm v})i,\quad
 K=t\widehat p+|\xi|J(p,x_{\rm v})i.
\]
Then $\Omega_1 d=i$, $\Omega_1 i=-d$, $\Omega_1 K=0$ and $\Omega_1=tJ(p,x_{\rm v})$ on
$\langle d,i,K\rangle^\perp$. The \emph{primary plane}
$P=\langle d,i\rangle$ of speed one is separated by the gap
$1-t$ from the three rotations of \emph{secondary speed} $t$.
Thus $|\Omega_1 \widehat p|=\sqrt{1-t^2}$, and $t=0$ characterizes horizontal
circles. Since $x=C_iC_dp$, put $A=C_iC_d$ and write
\[
 p=\frac{a+Av}{\sqrt{1+|v|^2}},\quad
 a,v\in V_d,\quad |a|=1,\quad a\perp v,\quad |v|<1.
\]
Indeed $\widehat p\perp i$ and $\widehat p\cdot d>0$. Expansion shows that
$\Omega_1|_{P^\perp}$ is $-2/(1+|v|^2)$ times the compression of $J(a,v)$,
so $t=2|v|/(1+|v|^2)$. At $t=1$ we have $\Omega_1 \widehat p=0$, so the circle lies in a Hopf fibre.
We call it vertical. Its moment restricts to an orthogonal
complex structure on $\widehat p^\perp$.

\paragraph{The commuting locus}
For an orthonormal frame $(p,x,q,y)$ put $E_9=|[\Omega_1,\Omega_2]|$.

\begin{proposition}\label{thm:2.1}
On each strip $|\sigma|\le a_*<1$, a smooth function $G$ vanishing
on commuting frames in a neighbourhood of the strip satisfies
$|G|\le CE_9$, uniformly on bounded $C^2$ families. At perpendicular
primary planes with both secondary speeds below one, the commuting
locus is a smooth $38$-manifold and the distance to it is $O(E_9)$.
Either speed may vanish.
\end{proposition}
\begin{proof}
Cut off in $\sigma$ so $G$ vanishes on all commuting frames.
Changes of size $O(E_9)$ are harmless. At singular points we use
the mixed difference estimate
\[
 |G(u,v)-G(u,0)-G(0,v)+G(0,0)|\le \|D_uD_vG\|_\infty |u||v|,
\]
obtained by integrating twice in local parameters.

\emph{Two nonvertical circles.}
Let $Q$ be the other primary plane. The spectral gaps at one in
$-\Omega_1^2,-\Omega_2^2$ give
\[
       |[\Omega_1,\pi_Q]|+|[\Omega_2,\pi_P]|+|[\pi_P,\pi_Q]|\le CE_9.
\]
At a commuting frame the rotations force $P,Q$ to coincide
or be perpendicular. The projection commutator controls
$\sin\alpha\cos\alpha$ for each principal angle $\alpha$,
so a local $O(E_9)$ rotation of the second pair restores this
relation, allowing $O(E_9)$ errors in the cross pairings.

Suppose $P\perp Q$. Write $Q=\langle e,j\rangle$, $B=C_jC_e$,
$q=(b+Bz)/\sqrt{1+|z|^2}$ as above. The component of $J(a,v)Q$
outside $P+Q$ is $O(E_9)$. Choose a unit vector in $Q$ whose image
under $J(a,v)$ is perpendicular to $i$. Its image has length $|v|$
and projects to $Q$ with length $|\langle Ba,v\rangle|$.
Thus we may replace $v,z$ by $\lambda Ba,\mu Ab$ at cost $O(E_9)$.
The unnormalized spinors become $(I+\lambda H)a,(I+\mu H)b$
where $H=AB$. The factors commute with $A,B$ and are uniformly
invertible in $\langle I,H\rangle$. The four cross pairings therefore
say that $b$ is orthogonal to $a,Aa,Ba,Ha$ up to $O(E_9)$. Writing
$b=(b_0+C_e b_0)/\sqrt2$ with $b_0\in V_d$, project $b_0$ off $a$
and its three quaternionic translates by $B,C_e C_i,(C_e C_i)B$
and normalize.

To check commutation it suffices to treat one quaternionic
frame. Indeed $\Spin(5)$ on $(P+Q)^\perp$ acts as
$\operatorname{Sp}(2)$ on $V_d$ since its ten independent
generators commute with the three quaternionic units.
Take $P,Q$ as the first two Cartan planes. Label each oriented
real weight plane by the four signs of its Clifford quarter
turns. Reversing orientation reverses all signs. Each sign
pattern has complex multiplicity one since a Clifford generator
in any Cartan plane reverses just that sign.
Take $a=(I+C_d)a_0/\sqrt2$, $b=(I+C_e)b_1/\sqrt2$ from unit vectors
of weights $+{+}{+}{+}$, $-{+}{+}{-}$, respectively.
With orientations from $A,B$ the two pairs are
\[
  ({+}{+}{+}{+},{+}{-}{-}{-}),\quad
  ({-}{+}{+}{-},{+}{+}{-}{+}).
\]
The factors in $I,H$ preserve these disjoint supports.
The moments are toral. A generator reversing the primary sign
anticommutes with the corresponding quarter turn and contributes
zero by skew symmetry. Other nontoral generators change at most
two of the remaining signs, so cannot connect the two weights.

The isolated primary planes, projected Hopf directions and
spinor splittings recover the parameters smoothly. The planes,
directions, quaternionic frame and $\lambda,\mu$ contribute
$(14+10)+2+(7+3)+2=38$ dimensions, giving codimension $86-38=48$
in the Grassmann bundle. The $O(E_9)$ distance bound applied to
curves with $E_9=O(s^2)$ identifies the kernel of the bracket
differential with the tangent space.

\emph{Coincident primary planes.}
After reversal assume $x=Ap$, $y=Aq$ and restore orthogonality
by projecting $q$ off $p,Ap$ and normalizing.
Identify the spin space with $V_d\otimes\C$ by $a+\ii v\mapsto a+Av$.
Rotate each Hermitian orthonormal column to maximize its real
part in norm. Its parts are then orthogonal and the real part
has length at least $1/\sqrt2$. A common phase of magnitude at
most $\pi/4$ makes the bilinear product purely imaginary since
it rotates by twice the angle. Hermitian orthogonality now makes
the real parts perpendicular, each of length at least $1/2$.
Dividing by these lengths gives
\[
 a+\ii(\mu a+\lambda e+b),\quad e+\ii(\lambda a+\nu e+c),
 \quad \lambda(\mu+\nu)+\langle b,c\rangle=0,
\]
where $a,e$ are orthonormal and $b,c\in W=\langle a,e\rangle^\perp$
in $V_d$. All parameters are bounded.

For $v\perp a$ let $L(a\wedge v)=4a\wedge v-B_v$,
$B_v=C_{J(a,v)i}C_i$, with $J(a,v)=\mathcal J(a,v)|_{d^\perp}$.
This is the spin action on $V_d$ of the compression of $J(a,v)$
to $P^\perp$. Up to bounded nonzero factors the two tail moments
therefore act by $D=L(a\wedge(\lambda e+b))$ and
$L(e\wedge(\lambda a+c))$. The map $L$ is bounded below on skews
of rank at most four. Indeed $4\xi-L(\xi)$ belongs to the space
$\{C_w C_i:w\perp P\}$, whose nonzero members are invertible.
By equivariance the commutator thus gives
\begin{equation}\label{eq:2.1}
 (De)\wedge(\lambda a+c)+e\wedge D(\lambda a+c)=O(E_9).
\end{equation}
We have $B_v a=v$ by the identity for $C_{J(a,v)i}a$.
The operators $B_v$ satisfy $B_v^2=-|v|^2I$ by the Clifford
relations. Put $I=B_e$. Polarization gives $B_b e=-Ib$, so
$De=-3\lambda a+Ib$ and $Da=3\lambda e+3b$. The components of \eqref{eq:2.1} in
$a\wedge W$, $\bigwedge^2W$ and $\R(e\wedge a)$ bound
$\lambda(3c+Ib)$, $Ib\wedge c$ and $\langle b,c\rangle$ by $CE_9$.
Interchanging the circles and using the scalar relation yields
\[
 |\lambda|(|b|+|c|+|\mu+\nu|)+|Ib\wedge c|\le CE_9.
\]

Extend $G$ to the bounded parameter box by undoing the phases
and applying complex Gram--Schmidt with a cutoff away from
dependent columns. The columns are already Hermitian orthogonal
and the moments commute in two cases. For $b=c=0$, $\nu=-\mu$,
the tail bivectors are proportional. For $\lambda=0$,
$Ib\wedge c=0$, use $De=Ib$ and $D(Ib)=-|b|^2 e$.
The mixed difference estimate in $\lambda$ and $(b,c,\mu+\nu)$
at fixed $\mu$ thus allows us to set $\lambda=0$ at cost $O(E_9)$.
Now $\partial_cG=O(|b|)$ by vanishing at $b=0$, so projecting
$c$ onto $\R Ib$ costs at most $C|Ib\wedge c|$. This proves
the bound even at two zero speeds.

The two cases give the coincident and disjoint weight pairs
of Section~\ref{sec:11}, respectively, since $L(a\wedge v)/|v|$
has speeds three on $\langle a,v\rangle$ and one on its
orthogonal complement. At zero speed take limits in the same case.

\emph{One vertical circle.}
Suppose only the first speed tends to one. Use the unit kernel $K$
with $\widehat p\cdot K=t$ and let $J$ be the polar part of $\Omega_1$ on $K^\perp$.
Write
\[
 (p,x)=\mathcal P(h)=\frac{(p_0+C_h p_0,x_0-C_h x_0)}
                             {\sqrt{1+|h|^2}},\quad
 \Omega_1=tJ+\frac{2h\wedge Jh}{1+|h|^2}.
\]
Indeed $h=(\widehat p-tK)/(1+t)$ tends to zero. The images of $p,x$ are
$tK\pm(1+t)h$, so their positive eigenvector equations give the
displayed splitting, and expansion gives $J=\mathcal J(p_0,x_0)$ with
$p_0,x_0$ orthonormal in $V_K$.

Invertibility of $\Omega_1$ on $K^\perp$ and the spectral gaps give
$|\Omega_2 K|+|[J,\pi_Q]|\le CE_9$. Projecting one unit vector and adjoining
its $J$-image rotates $Q$ to a complex line in $K^\perp$ at cost
$O(E_9)$. Take $d$ along the projection of $\widehat q$ onto that line and
$B=C_{Jd}C_d$. Then $Bp_0=x_0$ and, after reversal, $y=Bq$.
Since $\Omega_2 K=O(E_9)$ and the speed off the primary plane and kernel
is $|w|$, we have $\widehat q=\sqrt{1-w^2}\,d+wK+O(E_9)$ for a signed
speed $w$. Projecting $q$ onto the corresponding positive
eigenspace and normalizing gives
\[
      q=cq_0+sC_d q_0,\quad q_0\in V_K,\quad
      c,s=\sqrt{(1\pm w)/2}
\]
with both coefficients bounded below.

Split $h=u+v$ along $Q$ and its complement in $K^\perp$.
Write $P_0=(p_0,Bp_0)$, $Q_0=(q_0,Bq_0)$ and
$R=\operatorname{diag}(1,-1)$. The matrix of cross pairings,
up to normalization, is
\[
             cP_0^t Q_0+sR(C_d C_h P_0)^t Q_0 R=O(E_9).
\]
Here $C_d C_u$ acts by a complex scalar of size $|u|$ and $C_d C_v$
anticommutes with $B$. Taking complex linear and antilinear parts
absorbs the small $u$ term and bounds both $P_0^tQ_0$ and
$(C_d C_v P_0)^t Q_0$ by $O(E_9)$. Project $q_0$ off $P_0$
and normalize. Then project $v$ off the complex line corresponding
to $Q_0$ under the complex isometry
\[
    K^\perp\ominus Q\longrightarrow V_K\ominus\langle p_0,x_0\rangle,
              \quad v\longmapsto C_d C_v p_0.
\]
This follows from $C_{Jv}p_0=-C_v x_0$.

Writing $q_0=C_d C_b p_0$ gives $Bq_0=-C_d C_b x_0$.
Conjugation reverses $d,b$, so $\mathcal J(q_0,Bq_0)$ equals $J$ on $Q$
and the removed complex line and $-J$ elsewhere. Thus $\Omega_2$ acts by
$J$ on $Q$ and $-wJ$ on the space left for $v$. The corresponding
off-diagonal block of $[\Omega_1,\Omega_2]$ has norm comparable to $|u||v|$
by the formula for $\Omega_1$ and the speed gap. Either $u=0$ or $v=0$
gives commuting moments. The mixed difference in $u,v$ therefore
proves the estimate. At $h=0$ one may approach along $u$ alone,
giving closure from common primary planes.

Two commuting vertical supports have the same kernel line, hence
$|\sigma|=1$. Compactness finishes the proof.
\end{proof}

\subsection{A pair of nearly vertical circles}\label{sec:3}

Near a commuting frame with both circles vertical let $K,K'$ be the kernel
vectors chosen with positive Hopf pairings, $E_9=|[\Omega_1,\Omega_2]|$. As
$\Omega_1\Omega_2 K=[\Omega_1,\Omega_2]K$ and $\Omega_2 K\perp K$, the speed gaps give $K'=\eta K+O(E_9)$
for $\eta=\pm1$. Align $K'$ with $\eta K$ by a shortest rotation
and its spin lift on the second pair. Write the pairs as
$\mathcal P(h)$ and
\[
 \mathcal Q(k)=\frac{(q_0+C_k q_0,y_0-C_k y_0)}{\sqrt{1+|k|^2}},
       \quad q_0,y_0\in V_{\eta K}.
\]
With $J=\mathcal J(p_0,x_0)$ and $N=\mathcal J(q_0,y_0)$ the moments on $K^\perp$ are
\[
 \Omega_{1,h}=tJ+\frac{2h\wedge Jh}{1+|h|^2},\quad
 \Omega_{2,k}=wN+\frac{2k\wedge Nk}{1+|k|^2},\quad
 t=\frac{1-|h|^2}{1+|h|^2},\quad
 w=\frac{1-|k|^2}{1+|k|^2}.
\]
Spectral calculus gives $[J,N],[J,\Omega_{2,k}],[\Omega_{1,h},N]=O(E_9)$.

We make $J,N$ commute by changing $q_0,y_0$ at cost $O(E_9)$.
For $\eta=1$ the two spin images on $V_K$ are $4p_0\wedge x_0$ and
$4q_0\wedge y_0$. Their bracket has the four cross pairings as
coefficients on uniformly independent wedges up to fixed factors.
Orthogonalize the second pair. For $\eta=-1$ identify $K^\perp$
with $V_{-K}$ by $u\mapsto C_u p_0$. Then
\[
        \rho_{\rm sp}(J)C_u p_0=2C_{Ju}p_0+4C_u x_0=-2C_{Ju}p_0 .
\]
The commutator with $4q_0\wedge y_0$ shows that this plane is
$J$-complex up to $O(E_9)$ by its off-diagonal block. After reversal
and adjustment take $q_0=C_u p_0$, $y_0=C_v p_0$, $v=Ju$. Since
$C_u x_0=-y_0$, conjugation gives $N=J$ on $U=\langle u,v\rangle$
and $N=-J$ on $W=K^\perp\ominus U$.

Denote the two spaces where $N=\pm J$ by $U_\pm$. The polar
commutator estimates still hold, hence
\begin{equation}\label{eq:3.1}
 |h_+||h_-|+|k_+||k_-|\le CE_9.
\end{equation}
Indeed $[h\wedge Jh,N]=O(E_9)$ and the off-diagonal block of
$hh^t+(Jh)(Jh)^t$ has operator norm $|h_+||h_-|$.
Use $[J,k\wedge Nk]$ for the other product.

When $\eta=1$ each sign space has complex dimension two, since
$J,N$ are orthogonal by the spin image formula. Polarization gives
$H=\mathcal J(p_0,q_0)$ anticommuting with both, hence preserving the two
spaces. Under the preceding identification the negative components
are $(h,Jh)$ and $(-Hk,-HNk)$ up to denominators. Their four cross
pairings are $O(E_9)$ by orthogonality of the corrected positive
pairs. Adding and subtracting gives
$\langle h_\pm,Hk_\pm\rangle,\langle Jh_\pm,Hk_\pm\rangle=O(E_9)$.
As $Hk_\pm$ lies on the complex line perpendicular to $k_\pm$,
\begin{equation}\label{eq:3.2}
 \sum_\pm |h_\pm\wedge_{\C}k_\pm|\le CE_9.
\end{equation}
When the left sides of \eqref{eq:3.1} and \eqref{eq:3.2} vanish, each vector lies in one sign and those
in a shared sign span at most one complex line. Thus the corrected
pairs are orthogonal with commuting moments.

\subsection{The vanishing of the mixed entry}\label{sec:4}

On commuting perpendicular frames the mixed entry $S$ of
Section~\ref{sec:1.1} vanishes for two vertical circles, where
$\sigma=\pm1$. If only the first is vertical, the other primary
plane is complex for $\Omega_1$, so $|S|=|\Omega_2 \widehat q|^2>0$. On a common
nonvertical primary plane orient the rotations alike. In both
cases the other moment kills any kernel component of a Hopf
image, since a commuting skew preserves a simple kernel and
at zero secondary speed that component vanishes. Hence in the
common case $S=|\Omega_1 \widehat p|^2+|\Omega_2 \widehat q|^2>0$.

\subsubsection{Signed speeds}\label{sec:4.1}
For perpendicular primary planes, orient the simultaneous rotation
planes to define signed secondary speeds $t,w$. Let
$\omega_{ai}$ be the signed speed of $\Omega_a$ on the $i$th such plane.
The weight pairs of Section~\ref{sec:2} give
\[
 (\omega_{1i})_{i=1}^4=(1,t,t,t),\qquad
 (\omega_{2i})_{i=1}^4=(-w,1,w,-w).
\]
Take the kernel orientation for which $+{+}{+}{+}$ lies over $K$.
The weights $+{+}{+}{+},-{+}{+}{-}$ have positive chirality and
their partners negative. Since $H=AB$ has signs $-,+$ on the first
pair and $+,-$ on the second, the differences of the squared
weight lengths are
\[
             t=-2\lambda/(1+\lambda^2),\quad w=2\mu/(1+\mu^2).
\]
Thus $\widehat p=tK+\sqrt{1-t^2}\,d$ and $\widehat q=wK+\sqrt{1-w^2}\,e$ give
\[
 \sigma=tw,\qquad S=-w(1-t^2)+t(1-w^2)=(t-w)(1+tw).
\]
Since $1+tw>0$, $S=0$ cuts out $t=w$ transversally even at zero.
Negative equal speeds become positive by reversing the second
angular column, reversing $K$ and the last three plane orientations,
and interchanging the last two planes.

These signed frames are parametrized by $\Spin(9)\times(-1,1)^2$.
Indeed the ordered axes $(d,i,e,j)$ are uniquely recovered. Their
stabilizer $\Spin(5)$ acts simply transitively on the quaternionic
bases of $V_d$ as shown above. The action is faithful since $C_e$
identifies the two halves and commutes with the stabilizer.
Both speed maps are diffeomorphisms of $(-1,1)$. The selected
family is thus $\Spin(9)\times(-1,1)$. At either endpoint the
weight formulas give exactly the orbit of vertical frames with
equal Hopf images, since $\Spin(8)$ acts on the positive spinors
by the full $\SO(8)$.

\section{Curvature near perpendicular circles}\label{sec:estimate}
To obtain a uniform curvature bound as the Hopf images coalesce,
we first estimate the compressed brackets, then the cost of
moving the plane.

\subsection{Compression near coincident Hopf images}\label{sec:5}

Write $E_9$ for the full bracket norm and $E_*$ for the maximum
over the full pair and its successive compressions. Taking
$\Omega_a^{[0]}=\Omega_a$, we have
\[
 E_9=|[\Omega_1,\Omega_2]|,\qquad
 E_*=\max_{0\le j\le7}|[\Omega_1^{[j]},\Omega_2^{[j]}]|.
\]
In the aligned frame of Section~\ref{sec:3} with $\eta=1$ put
\[
 A=\frac{2Jh}{1+|h|^2},\quad D=\frac{2Nk}{1+|k|^2},\quad
 \rho^2=|A|^2+|D|^2,\quad \mathcal S=-JN .
\]
Thus $A,D$ are the corrected $\Omega_1 \widehat p,\Omega_2 \widehat q$, with their lengths unchanged.
Write $U_\pm$ for the spaces where $N=\pm J$, and set
$t=\sqrt{1-|A|^2}$, $w=\sqrt{1-|D|^2}$ and
$L(B)=BB^t+(JB)(JB)^t$. The polar and orthogonality estimates give
\begin{align}
 d_0&=|A_+||A_-|+|D_+||D_-|+\sum_\pm|A_\pm\wedge_{\C}D_\pm|
          \le CE_9,\label{eq:5.1}\\
 \Omega_1&=J(tI+L(A)/(1+t))+O(E_9),\quad
 \Omega_2=N(wI+L(D)/(1+w))+O(E_9).\notag
\end{align}
Indeed replacing $ND$ by $JD$ in the second square of $L(D)$ only
changes the blocks between the two signs, at cost $O(|D_+||D_-|)$.

For $\rho>0$ put $(A^\circ,D^\circ)=(A,D)/\rho$, so
$|A^\circ|^2+|D^\circ|^2=1$. For each sign $s=\pm1$ put
$a_s=|A^\circ_s|$ and $d_s=|D^\circ_{-s}|$.
When $a_sd_s>0$ split $U_s$ into the complex line of $A^\circ_s$
and its orthogonal complement, and split $U_{-s}$ likewise using
$D^\circ_{-s}$. For this choice of sign let $P_1,\ldots,P_4$ be the
restrictions of $J$ to these four lines, extended by zero. Put
$\ell(e)^2=1-(K\cdot e)^2$ and
\begin{equation}\label{eq:5.2}
 \ell(e)^2D_2(e)=\sum_{s=\pm1}
       (a_s d_s)^2\big(|P_1e||P_2e|+|P_3e||P_4e|\big).
\end{equation}
Use zero terms at $a_sd_s=0$ by continuity and only the product when
$\ell(e)=0$. For $Z=(J,N,A^\circ,D^\circ)$ define the Lipschitz function
\[
 D_1(Z)=\inf_{z}\left\{|Z-Z(z)|+E_*(z)/\rho(z)^2\right\}
\]
over perpendicular frames near coincident Hopf images with
$0<\rho\le1/2$, including all allowed alignments. Reversals
preserve Euclidean distance in $Z$ and hence this infimum.
For a pair of length $\beta>0$ in the direction $(A^\circ,D^\circ)$
set $d_i=\beta^2D_i$ for $i=1,2$. At $\beta=0$ set $d_1=d_2=0$.
The quantity $d_0$ in \eqref{eq:5.1} is already homogeneous of degree two.

\begin{proposition}\label{thm:5.1}
Uniformly near coincident Hopf images,
\[
 \rho^2\big(D_1+\ell(e_1)^2D_2(e_1)\big)\le CE_*,
 \qquad \rho^2D_2(e_2)\le CE_*\quad (|K\cdot e_1|\ge3/4).
\]
For nonzero inputs in opposite signs, $D_1=0$ precisely when each
row meets at most one current rotation (the four-line rule).
Within either sign $D_2(e)=0$ restricts the projection to one line.
\end{proposition}
\begin{proof}
The bound for $D_1$ is immediate. For either sign, if a chosen
component is smaller than its partner, $(a_sd_s)^2\le CE_9/\rho^2$
by \eqref{eq:5.1}. Otherwise discard both smaller components,
changing the moments by $O(E_9)$ and leaving coefficients
\[
 M=(1,t,t,t),\quad N'=(w,w,-1,-w),\quad
 t^2=1-\rho^2a_s^2,\quad w^2=1-\rho^2d_s^2
\]
for $\Omega_1,s\Omega_2$. In row $j$ put $z_i=T_i e_j$ for $T_i$ the
compression of $P_i$ off preceding rows. Section~\ref{sec:1} gives
\[
 \sum_{i<l}g_{il}z_i\wedge z_l=O(E_*),\qquad
 g_{il}=M_iN'_l-M_lN'_i .
\]
Here $|g_{12}|\asymp\rho^2a_s^2$, $|g_{34}|\asymp\rho^2d_s^2$
and the four cross coefficients are $-2+O(\rho^2)$.
The first-row wedges are orthogonal. For row two on the cap,
undo projection off $e_1$ on $K^\perp$, with least singular
value $|K\cdot e_1|$. Since $\ell(e_2)\ge3/4$ this proves both
$D_2$ estimates.

At a zero of $D_1$ with $a_sd_s>0$ take a realizing sequence,
$E_*=o(\rho^2)$. For positive limiting $\rho$ the four slopes
remain distinct, so Section~\ref{sec:1} applies. If $\rho\to0$,
induct on the first six rows. Put $R=T_1+T_2$, $B=T_3+T_4$.
Assume the four images are mutually orthogonal in the limit
and $RB=o(\rho^2)$ along the sequence, both true initially.
Then $Re_j\wedge Be_j\to0$, so at most one sign is met in the limit.
Apply $R$ to both slots of the wedge estimate and divide by
$\rho^2$. The leading cross term disappears since $RBe_j=o(\rho^2)$,
and the remaining terms involving $z_3,z_4$ vanish in the limit
by disjointness. Hence $Rz_1\wedge Rz_2=0$ there. These vectors
are orthogonal with lengths at least $|z_i|^2$. Interchanging
signs proves the four-line rule in this row. All pairwise wedges
thus tend to zero, so the estimate improves to
$Re_j\wedge Be_j=o(\rho^2)$. The scalar product has the same
bound by $RB=o(\rho^2)$. The deleted outer product is therefore
$o(\rho^2)$, closing the induction by Section~\ref{sec:1}.
After six deletions only three dimensions remain, allowing at
most one nonzero rotation with disjoint image. Conversely the
reconstruction below gives exact frames of arbitrarily small
lengths under the four-line rule, hence $D_1=0$.
\end{proof}

\subsubsection{Comparison with the sphere variables}\label{sec:5.1}
For the original frame set $F=\widehat p-\widehat q$, so $|F|=r$. The corrected images
are $tK-JA,wK-ND$, so
\begin{align*}
 F&=(t-w)K-JA+ND+O(E_9),\quad r=O(\rho+E_9),\\
 S&=\langle A,\mathcal S A\rangle+\langle D,\mathcal S D\rangle
             +O(\rho^4+E_9(\rho+E_9)),\\
 |\partial_{\rm ang}^j S|&\le C\rho E_9\quad(j=1,2).
\end{align*}
In the aligned frame the $O(\rho^2)$ parts of the moments kill
$K$. For the last estimate the initial rotations give velocities
$6\Omega_1 \widehat p,6\Omega_2 \widehat q$ at full time two, and all later simultaneous rotations
cancel. Use $\langle \Omega_1^2\widehat p,\Omega_2 \widehat p\rangle=-\langle \Omega_1 \widehat p,[\Omega_1,\Omega_2]\widehat p\rangle$
and the analogous identity for $\widehat q$.

If $\rho=O(\lambda)$ and $E_*=O(\lambda^2)$ as $\lambda\to0$,
pass to limits of the aligned frames and $A/\lambda,D/\lambda$.
The limiting $(J\pm N)/2$ have disjoint images. Vanishing
compressed brackets force each row to meet at most one sign,
preserving disjointness at each deletion (Section~\ref{sec:1}).
Write $A,D$ for the limits of $A/\lambda,D/\lambda$ in this
calculation. Arrange the four inputs as in Section~\ref{sec:24},
with rows indexed by the moments and columns by the Hopf images.
Then, through two angular derivatives,
\[
 \begin{aligned}
 \frac1\lambda
 \begin{pmatrix}
  \Omega_1\widehat p & \Omega_1\widehat q\\
  \Omega_2\widehat p & \Omega_2\widehat q
 \end{pmatrix}
 &\longrightarrow
 \begin{pmatrix} A&C\\ B&D \end{pmatrix},
 & B&=\mathcal S A,\quad C=\mathcal S D,\\
 \frac{F}{\lambda}&\longrightarrow -J(A-C).
 \end{aligned}
\]
The diagonal entries use each moment on its own Hopf image.
Section~\ref{sec:33.3} uses the tangent representative of the
difference $F$ to extend the model to the sphere.

To see the angular convergence, the initial circles rotate the two small
slots at $6J,6N$ and the positive spinors turn at $3+2\nu$ before
the lower rotations, with $\nu=b/4$ for the fixed spin time $b$.
On vector arguments
the spin generators are $\nu J,\nu N$, followed by
$c\theta_jJ_j/4,c\theta_jN_j/4$ on successive tails. These assertions
follow by differentiating the finite product of rotations, with
initial alignment error $O(E_9)$.

Return to the unscaled vectors $A,D$. If $E_*+|S|=o(\rho^2)$,
the two nonzero normalized limits
have opposite signs and equal lengths, by \eqref{eq:5.1} and the scalar
expansion. Thus $r/\rho\to1$ and the four-line rule holds by
Proposition~\ref{thm:5.1}. This rule is independent of the two positive
lengths. In particular at large length $\beta$ the two squared
lengths can be changed to $(\beta^2\pm L\beta)/2$ for any fixed
$L$ without cost in the penalties. Conversely such directions
give commuting frames at every sufficiently small pair of lengths.
Use $h=-JA/(1+t)$, $k=-ND/(1+w)$ in the aligned frame. The
supports are orthogonal, and the compressed rotations stay
disjoint by the four-line rule.

Before passage to the limit project $A,D$ to the dominant signs
and restore their lengths. Both lengths are asymptotic to
$\rho/\sqrt2$, so \eqref{eq:5.1} gives errors $O(E_9/\rho)$
in the spinors and $O(E_9)$ in their moments, through two angular
derivatives by the rotation formula. For the commuting comparison,
orthogonal primary planes make $r^2=2(1-tw)$ constant along both
motions. Here $\rho^2=(1-t^2)+(1-w^2)$, so $r^2-\rho^2=(t-w)^2$
on this comparison frame. Since $F=O(\rho)$ through two derivatives, the product
rule bounds the first two angular derivatives of $|F|^2$ on the
original frame by $O(E_9)$. The same estimate compares the scalar
values.

Each exponential in Section~\ref{sec:1} changes its generators
by $O(E_*)$ through two angular derivatives by the commutator
bound. Compress and iterate. Later rotations fix the deleted rows,
so the bracket and wedge bounds persist, including after undoing
the first projection on the second cap.

\subsection{A lower bound for the curvature numerator}\label{sec:6}

To retain the bracket squares we estimate curvature upstairs.
At orthogonal time $s=2$ put $h_{\rm in}=h_0+P$ in \eqref{eq:1.1}, where
\[
       P=-u\mathcal U_{\rm mix}+\mathcal K+M_\Delta,\qquad u=p\cdot q .
\]
Here $M_\Delta$ is a sum of terms with smooth coefficients of order
$O(|\Delta|)$ through two derivatives, each containing at least two
factors from $u,\langle q,dp\rangle,\langle p,dq\rangle$.
We construct $M_\Delta$ in Sections~\ref{sec:7} and~\ref{sec:36}.

Retract locally in the covector Grassmann bundle onto the
perpendicular locus. Denote the reference frame by $(p,x,q,y)$
and the transverse coordinate by $v$. Near $\widehat p=\widehat q$ the retraction
can preserve both Hopf images. Indeed $z=(\Id+C_{\widehat q})p/2$ has squared
length $(1+\sigma)/2$. Project $q$ off $z$ and normalize to
obtain $q\perp p$ in $V_{\widehat q}$. In a local frame agreeing with the
split pair on the locus, project the main components off the new
$p,q$ and orthonormalize.

For the round product lifts $X,Y$ at the reference frame let
$J_{\rm ang}W$ denote the two-jet of $W$ contracted on $X,Y$ using
the product connection and symmetrized Hessian. Equivalently use
geodesics in these initial directions and parallel inputs. Thus
\[
              \mathcal D W=XY W_{12}-(Y^2 W_{11}+X^2 W_{22})/2
\]
uses the symmetrized mixed derivative. Let $\|W\|_1$ bound these
contractions, also with any one index free, and the transverse
derivative of the contracted jet. Use fixed unscaled frames on
two segments, first along the retraction with unperturbed lifts,
then from the unperturbed to the adjusted inputs. At the reference
frame let $U=(\mathcal U_{\rm mix})_{12}$. The prefix $j$ records
the value, the two angular derivatives and the mixed derivative,
\[
 jU=(U,XU,YU,XYU).
\]

\begin{proposition}\label{thm:6.1}
Suppose $\mathcal U_{\rm mix}$ has zero pure blocks. For $s=2$, if
\[
 |v|+|\Delta|+|-u\mathcal U_{\rm mix}+\mathcal K|+
 \|\mathcal U_{\rm mix}\|_1+\|\mathcal K\|_1
\]
is small, the upstairs numerator satisfies
\begin{equation}\label{eq:6.1}
 \begin{aligned}
 R_{\rm up}\ge{}&
 a_0\big(|v|^2+E_9^2+c^3E_*^2+|jU|^2\big)
 +\mathcal B(jU)+\mathcal D\mathcal K-C\|\mathcal K\|_1^2 ,
 \end{aligned}
\end{equation}
where the brackets are taken at the reference frame, $a_0,C>0$ are
independent of small $c$, and
\begin{equation}\label{eq:6.2}
 \mathcal B(jU)=\frac13U^2-\frac43\big((XU)^2+(YU)^2\big)-\frac34(XYU)^2 .
\end{equation}
The tensor norm without subscript is at the moving point.
\end{proposition}
\begin{proof}
Use round covariant derivatives in the direction $v$ at the reference frame.
For covectors $\alpha,\beta$ with full moments $M,N$ put
\[
 B_1=x\wedge(\dot\beta)_1,\quad B_2=(\dot\alpha)_2\wedge y,\quad
 J_0=[\dot M,N]+[M,\dot N],\quad d_i=(B_i)_{xy},
\]
where wedge subscripts denote components. Write $\mathcal G$
for the actual spin and lower bracket squares with weights
$t_i^3/4$. The unperturbed numerator is $B+\mathcal G+O(|v|^3)$,
where
\[
 B=|B_1|^2+|B_2|^2+2|J_0|^2\ge d|v|^2\qquad(d>0).
\]
Indeed $B_1=B_2=0$ forces splitting to first order modulo basis
change. Then $J_0$ tests the four cross pairings on independent
wedges. Since brackets change by $O(|v|)$, any fixed fraction
of $B$ together with $\mathcal G$ controls the first three
squares in \eqref{eq:6.1}.

The angular jets of $u$ vanish at the reference frame. At the
unperturbed lifts their linearizations $L_0Z_0$ in the variables
$Z_0=(B_1,B_2,\sqrt2 J_0)$ are, in the order paired with $jU$,
\begin{align*}
 (XYu)^{\boldsymbol\cdot}&=(J_0)_{pq},&
 (Yu)^{\boldsymbol\cdot}&=2(B_1)_{xq}-(J_0)_{xq},\\
 (Xu)^{\boldsymbol\cdot}&=2(B_2)_{py}-(J_0)_{py},&
 \dot u&=(J_0)_{xy}-d_1-d_2.
\end{align*}
Use $[L,a\wedge b]=La\wedge b+a\wedge Lb$ and
$\nabla^2u(Z,Z)=2\langle Z_1,Z_2\rangle-u(|Z_1|^2+|Z_2|^2)$.
Writing $k=\|\mathcal K\|_1$, $A=|v|+|jU|$ and $e$ for the small
sum in the statement, we claim
\begin{equation}\label{eq:6.3}
 R_{\rm up}=B+\mathcal G+\frac12 U^2+\mathcal D\mathcal K
 -\langle jU,L_0Z_0\rangle+O(e A^2+k A+k^2).
\end{equation}
Indeed put $2\Gamma_{ij}(Z)=(\nabla_iP)(j,Z)+(\nabla_jP)(i,Z)
-(\nabla_ZP)(i,j)$ for the product connection. Inserting the
connection difference and symmetrizing the second derivative
gives the exact change on fixed inputs
\[
 \mathcal D P+\frac12\big\{P(R_{\rm pr}(X,Y)Y,X)
             -P(R_{\rm pr}(X,Y)X,Y)\big\}
     +\|\Gamma_{XY}\|^2-\langle\Gamma_{XX},\Gamma_{YY}\rangle ,
\]
using the changed inverse in the last two terms.

On the totally geodesic product of perpendicular circles and
groups, both factors in each term of $M_\Delta$ vanish on tangents
with all angular derivatives. At distance $r'$ from these inputs,
$J_{\rm ang}M_\Delta=O(|\Delta|(r')^2)$, losing one power of $r'$ for
a free slot. The inverse identity fixes the group inputs and
changes the sphere inputs by $O(e|v|+k)$, so $r'=O(|v|+k)$.
This places the changes in sphere wedge squares and the algebraic
curvature term within the error of \eqref{eq:6.3}, since the
sphere curvature vector is $O(r')$ and $P$ has no group slots.

Integrating along the two segments gives contracted jet errors
$O(e r')$, $O(k r')$ for $\mathcal U_{\rm mix},\mathcal K$ and error
$O(e|v|+k)$ in the linearizations of $u$. The product rule for
$\mathcal D(-u\mathcal U_{\rm mix})$ gives $-\langle jU,L_0Z_0\rangle$,
since the pure entries and their angular derivatives vanish on
split inputs. Finally $\Gamma_{ij}=(\mathcal U_{\rm mix})_{ij}\,du/2+O(e r'+k)$
yields $U^2/2$ because $|du|^2=2(1-u^2)$ in the round product
and the inverse changes by $O(e)$. Uniformity follows from the
fixed product connection and bounded inverse group metrics.

Allow independent wedge coordinates in $Z_0$. The disjoint rows
give $L_0L_0^t=\operatorname{diag}(1,9,9,5)/2$. Completing the
square against $9B/10=9|Z_0|^2/10$ gives the lower bound
\begin{equation}\label{eq:radial}
 \begin{aligned}
 Q(jU)&=\frac12U^2-\frac5{18}|L_0^t jU|^2\\
      &=\frac{13}{36}U^2-\frac54\big((XU)^2+(YU)^2\big)-\frac{25}{36}(XYU)^2 .
 \end{aligned}
\end{equation}
Since $Q(jU)-\mathcal B(jU)\ge |jU|^2/36$, the surplus and
$B/10$ absorb $O(eA^2+kA)$ at cost $Ck^2$, retaining a fixed
multiple of $A^2$. The bracket control above gives \eqref{eq:6.1}.
\end{proof}

\paragraph{Variation on an intermediate quotient}
For Sections~\ref{sec:7}, \ref{sec:9} and~\ref{sec:37} first
quotient by an initial string of groups with cometric contribution
$A$. By equivariance of $A$, use $(h_{\rm in}^{-1}+A)^{-1}$ rotated by the
inverse remaining product, orthogonally to the remaining groups.
In round coordinates write $h_{\rm in}=I+T$ and $g=(I+A)^{-1}$.
Direct multiplication gives
\[
 ((I+T)^{-1}+A)^{-1}
 =g+gT\big(I+(I-g)T\big)^{-1}g .
\]
Along a flat rectangle of $g$ times the remaining groups suppose
$T$ kills a split tangent covector in either slot and has zero
differential on two, at every point. The identity preserves both
properties on dual tangent vectors. Thus the product stays
isometric and totally geodesic by the Koszul formula.

Subtract the pure remaining group curvature at the actual velocities
from the ambient numerator. The remainder is smooth down to zero
times on lifts since the connection is fixed and inverse metrics
and velocities carry the times. Its value and motion differential
vanish on this product. Indeed vary the immersion with the prescribed
first jet. Gauss leaves only the intrinsic Lie derivative by the
tangential motion. This differentiates just the subtracted curvature
since projection preserves the group component. A sphere increment
$k$ contributes exactly $\mathcal D k$ on the split covectors by
the inverse identity and Gauss, with symmetrized derivatives for
noncommuting fields. The intrinsic curvature has only group
components and the increment only sphere slots. The same argument
works directly on tangent vectors for increments after quotienting.

\section{Common circles and antipodal Hopf images}\label{sec:ends}
We use two heights on common circle tori, reusing the first
on circles in antipodal Hopf fibres.

\subsection{The common circle tori}\label{sec:7}

We specialize the height variation of Wulle \cite[\S5]{Wu26} to full orthogonal
time $s=2$, so $1+2s=5$.
Write $g_s$ for the metric after the orthogonal deformation and
$g_{s,b}$ for the metric after the subsequent spin deformation.
Thus $g_{2,b}=G_{2,b}(h_0)=\bar g$. For an oriented plane $E$
let $A=J_E$ be its unit rotation, extended by zero, and put
$T_E=S(E)\times S(E)$. The fields
\[
 X=(Ap,Aq),\quad Y=(-Ap,Aq)
\]
are parallel on $T_E$ for $g_s$, with dual covectors $X/5,Y$ in
round coordinates.

Let $h$ be the unit vector proportional to $(w_1,w_2,w_3,w_4,0,\ldots,0)$
using the weights of Section~\ref{sec:8}. For any unit spinor $a_9$
over the ninth axis put
\[
 a=(I+C_h)a_9/\sqrt2,\qquad a'=C_7(I+C_8)a/\sqrt2,\qquad A_*=a\wedge a'.
\]
Then $\widehat a=h$ by anticommutation. The two summands of $a'$ are perpendicular to $a$
and lie in opposite eigenspaces for $C_h$. Thus $a,a'$ are
orthonormal with secondary speed $1/\sqrt2$.

For a round covector $(v,w)$ use $D=D_{pq}$ of Section~\ref{sec:1} and set
\[
 \vartheta=\frac12(\langle A_*q,(I-D)w\rangle-
                        \langle A_*p,(I-D)v\rangle).
\]
Define $V(v,w),K(v,w)$ by evaluating $\widehat V,\widehat K$
of \eqref{eq:7.2} on $g_s^{-1}(v,w)$. Take
\[
 V_1=b\big(V(v,w)-V(Dv,Dw)\big),\qquad V_2=b^2K(v,w)+b\vartheta^2 .
\]
Both have the two factors required in Section~\ref{sec:6} since
$(I-D)v=u^2v+(q-up)(q\cdot v)$ and likewise for $w$, while
$V,K$ contain $u,u^2$ respectively. These are global formulas.

\begin{proposition}\label{thm:7.1}
For sufficiently small fixed $b>0$ the metric
$g_{s,b}+\Delta g_{s,b}V_1g_{s,b}+\Delta^2 g_{s,b}V_2g_{s,b}$
has curvature numerator at least $d_0 b^3\Delta^2$ on normalized
frames in a fixed tube about the common planes for all sufficiently
small $\Delta>0$ depending on $b$, with $d_0>0$ independent of $b$.
\end{proposition}

\subsubsection{The normal minimum}\label{sec:7.1}
The first line and $p$ recover $E$, so the common planes form
a smooth compact submanifold of the covector Grassmann bundle.
The normal Hessian of the unperturbed numerator is positive.
Indeed the sphere wedges force any null direction to split to
first order. At $B=A$ the bracket derivative $[A,\dot B-\dot A]$
then forces $\dot B=\dot A$ since their difference interchanges
$E$ and $E^\perp$. This also holds at $p=\pm q$ and persists for
$b>0$. Let $F_\Delta$ denote the curvature numerator for the
metric of Proposition~\ref{thm:7.1}, with $F_i$ its coefficient of
$\Delta^i$. Once $F_1$ vanishes on the common locus,
Lemma~\ref{lem:motion} reduces the claim to estimating the smooth
normal minimum
\begin{equation}\label{eq:7.1}
 q_{\rm eff}=F_2-\frac12(\operatorname{Hess}_{\perp}F_0)^{-1}(dF_1,dF_1).
\end{equation}
First use the unscaled pair $V-V\circ(D,D),K$ without the square.
At $b=0$ we may drop $V(Dv,Dw)$ since $D$ kills $E$, so this
term kills one tangent slot and has zero differential on two.
By Section~\ref{sec:6} the torus stays flat and totally geodesic,
the motion differential vanishes and the first variation in
any other tensor is unchanged. Thus even mixed terms in
\eqref{eq:7.1} are unaffected. Only angular entries of the
second tensor matter.

\subsubsection{One height}\label{sec:7.2}
Use $\widehat g=g_s/2$ and write $\Xi^\pm=(p\wedge v\pm q\wedge w)/2$
on vectors with $g_s$-dual $(v,w)$. For one height $e$ put
\begin{align*}
 A_e&=-\frac u2\langle(p+q)\wedge\Xi^+,e\wedge\Xi^+\rangle
      +\frac{3u}2\langle(q-p)\wedge\Xi^+,e\wedge\Xi^-\rangle,\\
 K_e&=-\frac{5u^2(1-u)^2}{16(3-2u)}|e\wedge\Xi^+|^2 .
\end{align*}
For $\Phi(p,q)=(p,-q)$ take
\begin{equation}\label{eq:7.2}
 \widehat V=2(A_a+\Phi^* A_{a'}),\qquad \widehat K=2(K_a+\Phi^* K_{a'}).
\end{equation}
On $X,Y$ the values of $\Xi^+$ are $A/5,0$ and those of $\Xi^-$
are $0,-A$. Thus $A_e$ vanishes on angular pairs and $K_e$
has only an $XX$ entry. In particular $F_1=0$ by Gauss.
For $e\in E$ reflection in $E$ shows that $A_e$ also kills one
angular argument and its normal derivative vanishes on two.
Hence only the projection $e^\perp$ off $E$ contributes.

For $p\ne\pm q$ reflect in $(p-q)^\perp$ by $R$. The isometry
$\iota(p',q')=(Rq',Rp')$ fixes the plane and, after projection
off $E$, preserves $A_a$ but negates $\Phi^*A_{a'}$, since
$\Phi\iota=-\iota\Phi$ and $A_e$ is odd under simultaneous
negation. Thus the cross term in \eqref{eq:7.1} vanishes.

For a single unit $e\perp E$, $E=\langle p,q\rangle$ locally
inverts the base projection, so we minimize over plane tilts at
a fixed point. Uniqueness makes the minimizer invariant under
reflection in $E\oplus\R e$. Its fixed $S^2\times S^2$ is
totally geodesic with the same formulas by restriction of moments.

\subsubsection{Tilting the two-plane}\label{sec:7.3}
Use the coordinates of Brendle and Hung \cite{BH26},
\[
 p=c_\theta q_1-s_\theta q_2,\quad q=c_\theta q_1+s_\theta q_2,\quad
 s_\theta=\sin\theta,\quad c_\theta=\cos\theta,\quad 0<\theta<\pi/2.
\]
Thus $u=p\cdot q=\cos(2\theta)$. Here $(q_1,q_2,q_3)\in\SO(3)$ with $q_3=e$ at the frame,
reversing the angular basis if necessary. Put
$X_i=(q_i\times p,q_i\times q)$. Their cyclic brackets are
$[X_1,X_2]=X_3$ and they commute with $Y=\partial_\theta$.
In the frame $X_1,X_2,X_3=X,Y$ one has
\[
 \widehat g=\operatorname{diag}(A_1,B_1,1/5,1),\qquad
 A_1=\frac{s_\theta^2}{1+4s_\theta^2},\quad B_1=\frac{c_\theta^2}{1+4c_\theta^2}.
\]
Indeed the round product coefficients are $2s_\theta^2,2c_\theta^2,2,2$.
The symmetry $\iota$ negates $X_1,X_3$ and fixes $X_2,Y$,
leaving only the tilts $X_3$ towards $X_1$ and $Y$ towards $X_2$.

Put $D_1=1/5-A_1$, $\zeta=-u s_\theta^2/(2c_\theta)$ and use dots for
$\theta$ derivatives. Identifying bivectors with rotation axes gives
\[
 A_e(X_3,X_1)=D_1\zeta,\quad A_e(Y,X_2)=-3u s_\theta B_1/2,\qquad
 K_e(X_3,X_3)=-D_1\zeta^2.
\]
Indeed simultaneous rotations about $p+q,q-p,e$ are $2c_\theta X_1,2s_\theta X_2,X_3$
and opposite rotation about $e$ is $-Y$. For affine $w(\theta)$
put $r=\zeta+w$. Rotate $X_3,X_1$ to $T,N$ by angle $\Delta r$,
with $T=\cos(\Delta r)X_3+\sin(\Delta r)X_1$. Then
$S=Y-\Delta\dot r X_2$ commutes with $T,N,X_2$ by the bracket
relations, and $T,S$ realize arbitrary first tilts.

For $\widehat g+\Delta A_e+\Delta^2K_e$ the induced metric in
$T,S$ has zero first variation throughout the chart, since both
tilts are normal. At $q_3=e$ the second $TT$ coefficient is
$-D_1(r-\zeta)^2=-D_1w^2$. The first mixed block against
$N,X_2$ is diagonal with entries
\[
 L_1=-D_1w,\qquad L_2=-s_\theta/(2(1+4c_\theta^2))-B_1\dot w,
\]
using $-3u s_\theta/2-\dot\zeta=-s_\theta/(2c_\theta^2)$. Rotation about $e$ preserves
the frame and the metric and agrees with the $X_3$ flow on this
torus. Thus only the second $\theta$ derivative of the $TT$ entry
contributes intrinsically. Koszul gives first shape vectors
\[
 I_{TT}=\frac{L_1}{B_1}X_2,\qquad
 I_{TS}=\frac{\dot L_1-L_2}{2A_1}X_1,\qquad
 I_{SS}=\frac{\dot L_2}{B_1}X_2,
\]
using $[T,X_2]=-N$ and $[N,T]=-X_2$.
The rectangle formula in Section~\ref{sec:rect} gives
\begin{equation}\label{eq:7.3}
 \frac12\partial_\theta^2(D_1 w^2)
 +(\dot L_1-L_2)^2/(4A_1)-L_1\dot L_2/B_1 .
\end{equation}

\paragraph{The minimum}
Put $x=\tan^2\theta$. Since $A_1=x/(1+5x)$, $B_1=1/(x+5)$
and $D_1=1/(5(1+5x))$, differentiating \eqref{eq:7.3} with
$\ddot w=0$ gives the critical point
\[
 w=-\frac{c_\theta(1+5x)(35x+43)}{320(x+2)},\qquad
 \dot w=-\frac{s_\theta(1+x)(35x+79)}{64(x+2)} .
\]
These are independent values at the given point. The Hessian is
positive by Section~\ref{sec:7.1}. Substitution gives $R_5(x)$
below. Equivalently take the ratio of the full and leading
two-by-two determinants in $(w,\dot w,1)$.
Restoring the factor two, replacing $x$ by $1/x$ under $\Phi$
and using continuity at the endpoints gives
\[
 q_0=2R_5(x)|a^\perp|^2+2R_5(1/x)|(a')^\perp|^2,\qquad
 R_5(x)=\frac{5x+4}{800(x+2)}\ge\frac1{400}.
\]

\subsubsection{The spin deformation}\label{sec:7.4}
On triples $(p,q,A)$ put $W=((\pi A)p,(\pi A)q,[\pi A,A])$.
For the same covectors $X/5,Y$ the developed fields are
$X+(2b/5)W,Y$, with $X,Y$ acting at fixed $A$. They commute
by equivariance and constancy of $\pi A$ along its own motion.
The first tensor still vanishes on angular pairs.

At fixed $b$ write $q_b$ for $q_{\rm eff}$ in \eqref{eq:7.1}
with the unscaled pair $V-V\circ(D,D),K$, keeping this frame fixed
as $\Delta$ varies. Only the $XX$ entry survives in
$\widehat K$, so the intrinsic term $-Y^2\widehat K(X,X)/2$ is
independent of $b$. The other terms are quadratic in the first variation
of the second fundamental form and $dF_1$ by Section~\ref{sec:rect} and
\eqref{eq:schur}. Both vanish by reflection at $b=0$ on
$q_0^{-1}(0)=\{A=\pm A_*\}$. Thus $\partial_b q_b|_{b=0}=0$
there.

Scaling the pair by $b,b^2$ multiplies \eqref{eq:7.1} by $b^2$.
The last square adds only a $YY$ entry $bf$ with
$f=\langle A_*,A\rangle^2$. Since $Xf=0$ and $[X,W]=0$, the
full minimum divided by $b^2$ is
$Q_b=q_b-(2b/25)W^2 f$. At $A=\pm A_*$, differentiating the
squared projection of the unit vector $A$ gives
\[
 \left.\partial_b Q_b\right|_{b=0}
 =\frac4{25}|[\pi A_*,A_*]|^2>0
\]
because the two nonzero spin weights have distinct velocities
$(1\pm3/\sqrt2)/8$ by Section~\ref{sec:2}. The derivative stays
uniformly positive near this compact zero set, and $Q_0$ has
a positive minimum off that neighbourhood. Thus $Q_b\ge d b$
for small $b$. Apply \eqref{eq:loss} at fixed $b$, allowing the
bounded change to normalized frames.\hfill$\square$

\subsection{Weights for successive rotations}\label{sec:8}
Use the same weights on the common tori and at both vertical
ends. Fix the relative times before choosing $\varrho>0$ small.
\[
 \begin{aligned}
 \theta_i&=2^{1-i}\ (1\le i\le7),&
 d_j&=\sum_{1\le i\le7,\ i<j}\theta_i,\\
 \mathbf w(s)&=(1,s,\ldots,s^7,0),&
 w_j&=(\mathbf w(\varrho))_j.
 \end{aligned}
\]
For $D=\operatorname{diag}(1,\ldots,9)$ set
\[
 \mathcal A_p(s)=\bigwedge_{j=0}^{p-1}D^j\mathbf w(s)\quad(1\le p\le3),
 \qquad T^{[m]}=\mathcal A_3(\varrho^m)\quad(m=1,2,3).
\]
Thus the minors are Vandermonde determinants times row weights.
The Clifford operator of each three-form is a scalar multiple of
a product of three orthonormal Clifford generators.

\subsubsection{A triangular identity}\label{sec:8.1}
Let $M$ be real skew of operator norm at most one, $MY=\ii rY$ for a complex
matrix $Y$, $Q_n$ projection off the first $n$ rows, $M_n=Q_nMQ_n$.
Write $B(s)=\exp(s\sigma_7 M_7)\cdots\exp(s\sigma_1 M_1)$ with
$\sigma_i=\theta_i$ or $\theta_i/2$ throughout and put
$\lambda_j=\sum_{n<j}\sigma_n$. Then for $j\le8$
\begin{equation}\label{eq:8.1}
 e^{-\ii r\lambda_j s}(B(s)Y)_j=Y_j+\sum_{l<j}a_{jl}(s)Y_l,
 \qquad |a_{jl}^{(k)}(0)|\le C\sigma_l^k\quad(k=1,2).
\end{equation}
Only stages $n<j$ enter. Telescope from the right, replacing
each rotation by its scalar phase. At stage $n$ integrate the
exponential difference using
$(M_n-\ii r)Y=-(Q_n M+\ii r)(1-Q_n)Y$.
This gives $|a_{jl}|\le C|s|\sigma_l$ and the derivative bounds
since only speeds $O(\sigma_n)$ remain after phase removal.

Conjugating by $\operatorname{diag}(w_1,\ldots,w_8)$ multiplies
each off-diagonal entry by $\varrho^{j-l}\le\varrho$. Since
$\sigma_l/\sigma_7\le64$, the result is $I+O(\varrho)$ on
$|s|\le A/\sigma_7$ for fixed $A$, with derivatives at zero of
size $O(\varrho\sigma_7^k)$. The same holds on initial segments
and their exterior powers. Thus for a wedge $W$ of $p\le3$
columns the weighted minors $\widehat W_I=W_I\prod_{j\in I}w_j$
evolve as $e^{\ii r\lambda_I s}\widehat W_I+O(\varrho|\widehat W|)$
with the same relative derivative bounds. At fixed cardinality
the sums $\lambda_I=\sum_{j\in I}\lambda_j$ are distinct by binary
expansion,
\begin{equation}\label{eq:rowloss}
 \lambda_I/\sigma_7=128|I|-\sum_{j\in I}2^{8-j}.
\end{equation}
For simultaneous generators on common eigenvectors apply this
argument on lines and polarize for mixed derivatives.

\paragraph{A single quadratic correction}
For complex vectors $u_i$ with distinct assigned frequencies $\gamma_i$,
write
\[
 \mathfrak C_\gamma(u)=\sum_{i\ne j}
 \frac{\operatorname{Re}\langle u_i,u_j\rangle}{(\gamma_i-\gamma_j)^2}
 \quad\text{(Hermitian pairing)}.
\]
Suppose the gaps are at least $\gamma_*>0$ and, on removing phases
$e^{\ii\gamma_i s}$, derivatives of orders $k=1,2$ at zero cost
$O(\varrho\gamma_*^k N)$, with $\sum_i|u_i|^2\le N^2$. Then
\begin{equation}\label{eq:diagcor}
 \left|\sum_i u_i\right|^2+\partial_s^2\mathfrak C_\gamma(u)
 =\sum_i|u_i|^2+O(\varrho N^2).
\end{equation}
Two derivatives on the phase difference cancel each off-diagonal
product. The gap bounds every other term. The same proof works
for $\partial_{s_1}\partial_{s_2}$ with phases
$e^{\ii\gamma_i(s_1+s_2)}$ and the corresponding derivative bounds.

For $\mathcal A_p(\varrho)(W)$ take
$u_I=\widehat W_I\prod_{i<j\in I}(j-i)$. The gaps are at least
$|r|\sigma_7$ and phase errors are uniform in $r$, so for $r\ne0$
the error in \eqref{eq:diagcor} is $O(\varrho/r^2)\sum_I|u_I|^2$.

\begin{lemma}\label{thm:8.1}
For $r\ne0$, $|\widehat W|^2\ge w_8^{2p}|W|^2/2$.
For $|r|=1$ and $p=3$ the mean square of $T^{[1]}((\Lambda^3 B(s))W)$
is at least $\delta(\varrho)|W|^2$ for some $\delta(\varrho)>0$, also for
a bounded number of parameters with commuting generators at each
stage if one line gives this motion up to rescaling and phase.
\end{lemma}
\begin{proof}
The column space is orthogonal to its conjugate, so the ninth
axis has squared projection at most $1/2$. Deleting this axis
retains at least half the squared volume by the rank-one
determinant formula. Over $[0,2\pi/\sigma_7]$ the leading phases
are orthogonal by \eqref{eq:rowloss}. Thus the root mean square
is at least $(\sum|u_I|^2)^{1/2}-O(\varrho|\widehat W|)\ge|\widehat W|/2$.
Diagonalizing at each stage gives a bounded number of characters,
so Cauchy--Schwarz bounds the supremum by a fixed multiple of
the full root mean square, also for several parameters.
\end{proof}

\subsubsection{The moving three-form}\label{sec:8.2}
The bound is uniform for $M=tJ+L$, $0<t\le1$,
$\|J\|\le1$, $JY=\ii Y$ and $J_nL_n=0$ at every stage including
$n=0$. In time $s/t$, for each column $y$,
\[
 |(e^{s\sigma_n(J_n+L_n/t)}-e^{\ii s\sigma_n})y|
 \le (2+|s|\sigma_n)|(J_n-\ii)y|
 \le 2(2+|s|\sigma_n)|(1-Q_n)y|.
\]
Indeed the extra rotation acts only on $\ker J_n$, where the
projection of $y$ has norm at most $|(J_n-\ii)y|$. Integrate
the other exponential difference as before. On the whole column
space the error factors through the deleted rows with the stated
norm bound. Telescoping gives the same weighted estimate for
values on the longer interval, since each row replacement gains
$\varrho$. Conjugation handles the opposite sign.

For $(1,t,t,t)$ and $(-w,1,w,-w)$ with $t,w>0$, the first
complementary volume of Section~\ref{sec:21} uses three columns
with the same secondary eigenvalue. For $t<1$ the primary slope
$-w$ differs from $1/t,w/t,-w/t$, so $J_nL_n=0$ for the primary
rotation $L$ by Section~\ref{sec:1}. At $t=1$ take $J=M,L=0$.
Use reciprocal slopes for the second volume. With
$\sigma_n=\theta_n$, removing $c/4$ gives a lower bound independent
of speeds and spin time. In Section~\ref{sec:35} the two sign
generators have disjoint images and unit nonzero speeds. Their
sum or difference gives the common eigenvalue on three columns
and, by linearity of compression, the required line.

\subsection{Antipodal Hopf images}\label{sec:9}
Let $\mathcal F_-$ consist of commuting perpendicular frames
over opposite images with both circles vertical. Start with
$h_0+M_\Delta-\tau(p\cdot q)U_S$ in \eqref{eq:1.2} and put
$L=3$, $\mu=L/4$, $\eta_o=\mu/18=1/24$.

\begin{proposition}\label{thm:9.1}
Fix $b>0$ small. For all sufficiently small $c,\tau>0$ and
common circle amplitudes, the variation $\mathcal V_-$ below,
supported in $\sigma<-1/2$, gives positive curvature in a fixed
neighbourhood of $\mathcal F_-$ for all sufficiently small
$\varepsilon_->0$ at these fixed parameters.
\end{proposition}
\begin{proof}
Write $\xi_{pq}=\ell(p,q)$, $\xi_{xq}=\ell(x,q)$ and
$\xi_{py}=\ell(p,y)$. By Section~\ref{sec:3}, on $\mathcal F_-$
we can orient $y$ so that $J=\Omega_1$ and $K=\Omega_2$ agree
on $U=\langle\xi_{pq},\xi_{xq}\rangle$ and are opposite on
$E=\widehat p^\perp\ominus U$. In this orientation
\[
 \begin{gathered}
 \xi_{xq}=J\xi_{pq}=\xi_{py},\qquad \ell(x,y)=-\xi_{pq},\\
 q=C_{\xi_{pq}}p,\qquad y=C_{\xi_{py}}p,\qquad x=C_{\xi_{xq}}q .
 \end{gathered}
\]
The isometries $N_1w=C_w q$, $N_2w=C_w p$ map $E$ onto
$V_{\widehat p}\ominus\langle p,x\rangle$, $V_{\widehat q}\ominus\langle q,y\rangle$,
where $\widehat q=-\widehat p$.
Anticommutation gives $C_w y=N_1Jw$, $C_w x=-N_2Jw$.
Take $z=a$ of Section~\ref{sec:7}, $g_i=N_i^tz$,
$G=g_1+g_2$, $P=\sum|g_i|^2$. Set
\[
 \begin{aligned}
  \mathcal V_-&=\varepsilon_-R+\varepsilon_-^2(R^2/3+\eta_o H/c^2),
       \qquad \varepsilon_-=c\lambda,\\
  R_{12}&=-\langle z,C_\xi(p+q)\rangle,\\
  \xi&=(\Id-\xi_{pq}\xi_{pq}^t)[\Omega_1,\Omega_2](\widehat p-\widehat q)/2 .
 \end{aligned}
\]
Here $R$ is mixed and its square uses round duality. Apply $D_{pq}$
to the arguments of $R,H$ and use a smooth cutoff in $\sigma$
with the stated support, equal to one near $-1$.

\paragraph{The first derivatives}
Write the components of a variation of $p,x,q,y$ in their opposite
eigenspaces as $C_h p,C_j p,C_l q,C_t q$, respectively.
Differentiating $\Omega_1 \widehat p=\ell(p,x)$ gives
$\dot{\Omega}_1 \widehat p=j-Jh$ and likewise $\dot{\Omega}_2 \widehat p=Kl-t$. Hence
\[
 ([\Omega_1,\Omega_2]\widehat p)^{\cdot}=JK(h+Jj+l+Kt),\quad
 \dot R_{12}=-G\cdot(h+Jj+l+Kt).
\]
Indeed $JK=\Id$ on $E$. Projection of the slots gives
\[
 h\cdot\xi_{xq}+t\cdot\xi_{pq}=j\cdot\xi_{pq}+l\cdot\xi_{xq}=0 .
\]
Thus the $\xi_{xq}$ component vanishes and the projection in
$\xi$ removes the $\xi_{pq}$ component.

Use angles $\alpha,\beta$ and $\mathcal D$ from Section~\ref{sec:6}.
On nearby perpendicular frames the full bracket norm
$E_9=|[\Omega_1,\Omega_2]|$ controls the first variation,
\begin{equation}\label{eq:9.1}
 \mathcal D R=o(E_9)\quad(c\to0,\ \text{frame}\to\mathcal F_-).
\end{equation}

To see this, undo the alignment of Section~\ref{sec:3}. For kernel
vectors $k,k'$ write $\delta=k+k'=O(E_9)$ and
\[
 M(z)=\begin{pmatrix}
 z\cdot\xi_{pq}&z\cdot\xi_{xq}\\
 z\cdot\xi_{xq}&-z\cdot\xi_{pq}
 \end{pmatrix},
 \qquad D=\operatorname{diag}(1,-1).
\]
Use the corrected $\xi_{pq},\xi_{xq}$ and the two small vectors $h,l$ of the
aligned splitting. Up to normalization the matrix of cross pairings is
\[
 0=DM(h)+M(l)D+\frac12 M(\delta)+o(E_9).
\]
Indeed the terms with zero or two small vectors vanish by opposite
chirality. Correcting the aligned second pair costs $O(E_9)(|h|+|l|)$
in the linear terms. The inverse spin lift adds
$C_\delta C_{-k}/2+O(E_9^2)$ acting on the second pair.
Taking the traceless symmetric part gives $\pr_U\delta=o(E_9)$.
Thus $[\Omega_1,\Omega_2]\widehat p=\Omega_1\Omega_2\delta+o(E_9)$ also has $U$ component $o(E_9)$ since
the limiting product preserves $U$.

Before spin rotation the moments are constant, the limiting Hopf
images are fixed and the limiting $\xi_{pq}$ stays in $U$. Hence
$\xi=w_0+o(E_9)$ through two angular derivatives, with
$w_0=\pr_E[\Omega_1,\Omega_2]\widehat p$ fixed. After spin rotation the two terms
paired with $z$ are, up to $o(E_9)$,
\[
 N_2 \exp(-(L+b/4)\alpha J)w_0,\quad
 N_1 \exp((L+b/4)\beta J)w_0.
\]
Indeed $\rho_{\rm sp}(J),\rho_{\rm sp}(K)$ act by $(-2J,0)$ on
$N_2$ and $(0,2J)$ on $N_1$ by Section~\ref{sec:2} and
$[\rho_{\rm sp}(J),C_w]=2C_{Jw}$. Each term depends on only
one angle and the lower rotations cost $O(cE_9)$, proving
\eqref{eq:9.1} even for higher order bracket vanishing.

\paragraph{The two tilts}
Take the orthogonal quotient at time $s=2$. At a frame of
$\mathcal F_-$ put $W=\langle p,x,q,y\rangle$,
$X=(Lx,0)$, $Y=(0,Ly)$. In $g_s$ every
$S(V)\times S(V^\perp)$ is totally geodesic, fixed by reflection
in $V$ on the first sphere and its negative on the second.
Its metric is $h_0/L$ by orthogonality of moments. Thus constant
vectors in $W^\perp$ in either sphere are parallel along the torus.

At zero background parameters omit $H$ and compute the quadratic
in $\varepsilon_-$ and the tilts. Section~\ref{sec:6} gives metric
coefficients $g_sRg_s$ and $g_s(Rg_sR-2R^2/L)g_s$.
Use slot $1$ for the external part of the second sphere and
slot $2$ for that of the first. Put $Z_1=N_1J$, $Z_2=-N_2J$.
By the formula for $\dot R_{12}$, the first coefficient vanishes
on angular pairs and has rows $-Z_iG/L$ on $X,Y$ in the respective
slots in round coordinates. The mixed normal differential in
slot $i$ is $-N_iG$ and the pure differentials vanish. Indeed
external directions vary in round subproducts. Within $W$ the
$\xi_{pq},\xi_{xq}$ components were removed and dual tangent changes pair to
zero with the external rows.

Along the two angles $N_1,N_2$ acquire right factors
$e^{L\beta J},e^{-L\alpha J}$ respectively. Thus in slot $i$
with the frame fixed replace $G$ by
$g_i+e^{(-1)^{i+1}L(\alpha+\beta)J}g_{3-i}$.
Symmetrizing the two row derivatives and subtracting half the
normal differential gives the first shape covectors
\[
 I_{XX}=N_1g_2,\qquad I_{YY}=N_2g_1,\qquad
 2I_{XY}=\sum_i N_i(g_i+2g_{3-i}).
\]
The second angular block is $-|G|^2 I_2/L$ since the external
metric is $1/L$. Its intrinsic contribution is $-2L g_1\cdot g_2$
since either angular second derivative of $g_1\cdot g_2$ is
$-L^2g_1\cdot g_2$.

Tilt $X$ in slot $1$ by $Lt_1$ and $Y$ in slot $2$ by $Lt_2$,
$t_i\in W^\perp$. The initial quadratic is $L^3\sum |t_i|^2$
by the round subproducts. There is no cross term by the reflection
fixing $\langle p,x\rangle\oplus W^\perp$ on the first sphere and
its negative on the second. Reflection in $W$ separates the
internal motions. Codazzi gives the linear terms in the tilts from
$X I_{YY}-Y I_{XY}$ and $Y I_{XX}-X I_{XY}$. Thus the extrinsic
and tilt terms in slot $i$, with $j=3-i$, sum to
\begin{align*}
 &L^3|t_i|^2-2\varepsilon_-L^2\langle t_i,Z_i g_j\rangle
 +\tfrac14\varepsilon_-^2L|g_i+2g_j|^2\\
 &\qquad =L^3|t_i-\varepsilon_-Z_i g_j/L|^2
 +\varepsilon_-^2 L(|g_i|^2/4+g_i\cdot g_j).
\end{align*}
The two cross terms cancel the intrinsic contribution, leaving
$\varepsilon_-^2\mu P$ and two squares.

Codazzi also gives zero coupling to internal tilts. For
displacements vary the circles within $S(W)\times S(W)$.
The induced first coefficient has zero displacement differential
through angular derivatives as just computed. The unperturbed
shape variation is internal by reflection, whereas $I$ is
external. Gauss therefore gives zero coupling here as well.

\paragraph{The last height}
Let $D=\pi_E$ and recall that $h=\widehat z$ for the fixed spinor $z=a$.
Then $|Dh|\le3\sqrt P$ by splitting
$z$ over $W\oplus W^\perp$, since $|\pi_{W^\perp}z|=\sqrt P$
and Clifford multiplication from $E$ takes $W$ into $W^\perp$.
Use the linear functional
\[
 a(D)=-8\sum_{1\le j\ne k\le4}\frac{h_jh_kD_{jk}}{(d_j-d_k)^2}.
\]
With $D_0=\Id-\widehat p\,\widehat p^{\,t}-\xi_{pq}\xi_{pq}^t$ set
\[
 \begin{aligned}
 H_{11}&=a\big(|x|^2D_0-\xi_{xq}\xi_{xq}^t\big),\\
 H_{12}&=a\big((\xi_{xq}\cdot\xi_{py})D_0
          -\tfrac12(\xi_{xq}\xi_{py}^t+\xi_{py}\xi_{xq}^t)\big),\\
 H_{22}&=a\big(|y|^2D_0-\xi_{py}\xi_{py}^t\big).
 \end{aligned}
\]
On $\mathcal F_-$ in the chosen orientation, $\xi_{xq}=\xi_{py}$
and all three entries equal $a(D)$.

On $\mathcal F_-$ with commuting compressions this equality
persists, so $\mathcal D H=-\frac12(\partial_\alpha-\partial_\beta)^2a(D)$.
Along $(\alpha,\beta)=(t,-t)$ only the lower groups move $D$,
by $\exp(ct\theta_i Q_i C Q_i/2)$ in succession, $C=(J-K)/2$.
For an orthonormal basis in pairs $w,Cw$ of $E$ take columns
$Y=w-\ii Cw$. Then $CY=\ii Y$ and $D=\operatorname{Re}(YY^*)$.
Apply \eqref{eq:diagcor} to $h_jY_j$, $j\le4$, in time $ct/2$
using \eqref{eq:8.1}. The factor $-8$ cancels $-\frac12(1/2)^2$.
Hence
\[
 c^{-2}\mathcal D H=N^2-|Dh|^2+O(\varrho N^2),\qquad
 N^2=\sum_{j=1}^4 h_j^2 D_{jj}\ge h_4^2 ,
\]
since $D^2=D$ and rank six gives $\sum_{j=1}^4 D_{jj}\ge1$.
For $\varrho$ small this yields
\[
 \mu P+\eta_o c^{-2}\mathcal D H\ge
 (\mu-9\eta_o)P+\frac12\eta_o h_4^2>0 .
\]

\paragraph{Uniformity}
Suppose positivity fails for arbitrarily small $c,\tau,\Delta$
at small fixed $b$ and then arbitrarily small $\varepsilon_-$.
Holding the first parameters fixed as $\varepsilon_-\downarrow0$,
Section~\ref{sec:36} and the scalar classification force limits in
this tube into $\mathcal F_-$ with commuting compressions. Thus
we can take a diagonal sequence with $\varepsilon_-$ and distance
to such a frame both $o(c^2)$.

Use the intermediate quotient at time two (Section~\ref{sec:6})
with sphere vectors as coordinates, lifting by their current duals.
Retract to a perpendicular frame $z_0$ with vectors $X,Y$.
Normal variables $(w,t)$ comprise internal motions and the two
external tilts. All other external motions are tangent to the
perpendicular locus. Write $F$ for the subtracted numerator and
$G_{\rm gr}$ for the remaining group squares. Treat the coefficient
$a$ of $H$ and the scalar coefficient $l$ independently.
On the flat rectangle times the remaining groups take a mixed
tensor $\Theta$ with unit split entry and write
\[
 \tau U_S=\tau(U_S-S\Theta)+l\Theta+T,\qquad
 l=\tau S(z_0),\quad T=\tau(S-S(z_0))\Theta .
\]
Extend the angular $S$ constantly in transverse coordinates
and $\Theta$ by dual frames on finitely many product charts.
By Section~\ref{sec:36} the two-jet of $T$ at the frame is
$O(\tau E_9)$. The same holds on the rectangle to any fixed order
by differentiating the moments before simultaneous rotation.

Expand $F$ in $(w,t,l,\varepsilon_-,a,T)$ at zero. The common tensor and
the first radial term meet the hypotheses of Section~\ref{sec:6}.
Hence the only linear terms are $\varepsilon_-\mathcal D R+a\mathcal D H$.
Put $U_*=|w|^2+|t|^2+l^2+\varepsilon_-^2$, $D_*^2=U_*+E_9^2$.
By \eqref{eq:9.1} the first term is $o_b(D_*^2)$. In the second
evaluate at the compressed frame with error $o(\varepsilon_-^2)$ by smoothness
and $a=\eta_o \varepsilon_-^2/c^2$. Quadratic terms containing $T$ or $a$
are $o_b(D_*^2)$ since $a=o(\varepsilon_-)$.

Evaluate the remaining quadratic at zero background parameters
and the compressed frame, at cost $O(b)U_*+o_b(D_*^2)$. The
$(w,l)$ block controls $|w|^2+l^2$ by Section~\ref{sec:6} with
constant unit radial entry and O'Neill. The change to sphere
vectors is invertible and fixes the locus since $p\cdot q=0$ there.
Choose $\Theta$ invariant by reflection in $W$ at the model
frame by averaging. Thus $l$ does not couple to the external
tilts. Nor does it couple to $\varepsilon_-$, since its mixed shape is
internal and every mixed inverse term contains $p\cdot q$. The rest
is the two-tilt calculation. The spin bracket
changes from the reference frame by $O(|w|+|t|+\varepsilon_-)$ since the radial tensor
vanishes there. Thus $G_{\rm gr}\ge d b^3E_9^2-Cb^3U_*$.

Apply Corollary~\ref{cor:scales} with amplitude $\varepsilon_-$, variables
$(w,l,t)$ and defect $b^{3/2}E_9$. Up to a subtraction $CbU_*$ the
quadratic lower bound is
\[
 \kappa(|w|^2+l^2)+L^3\sum_i|t_i-\varepsilon_-Z_i g_{3-i}/L|^2
       +\varepsilon_-^2(\mu P+\eta_o c^{-2}\mathcal D H).
\]
With the row weights fixed, the last coefficient has uniform
positive lower and upper bounds. Since $|g_i|\le1$, the form
controls $U_*$ even after subtraction for small $b$. At fixed $b$,
$D_*^2\asymp_b U_*+b^3E_9^2$ absorbs the remainder $o_b(D_*^2)$.
Compactness protects the rest of the cutoff region.
\end{proof}

\section{Horizontal circles}\label{sec:horiz}
On the perpendicular family $S=0$ we start at $t=w=0$. We first
minimize the curvature gain over normal displacements and tilts,
then correct it on the frames where it vanishes.

\subsection{The variation of the spin projection}\label{sec:10}
Take deformation times $2,b$ and set all compression times to zero.
We work to second order in the cometric, using the conversion in
Section~\ref{sec:1.1}. Write
$u=p\cdot q$ and $\sigma=\widehat p\cdot \widehat q$.
For a trace-free symmetric endomorphism $T$ of $\R^9$, let
$\mathcal A_T$ act on skew endomorphisms $B$ of $\R^{16}$.
In terms of the total moment $M$ of \eqref{eq:1.1}, put
\begin{equation}\label{eq:10.1}
 \mathcal A_T(B)=\sum_{i,j} T_{ij} C_i B C_j,\quad
 h_*=\langle\mathcal A_T(M),M\rangle,\quad
 \kappa_*=\frac{2}{b}|\mathcal A_T(M)|^2 .
\end{equation}
In particular
$\langle\mathcal A_T(p\wedge x),q\wedge y\rangle=
T(\ell(p,q),\ell(x,y))-T(\ell(p,y),\ell(x,q))$.
In round coordinates write $I=\bar g^{-1}$ through
Section~\ref{sec:13}, and denote the identity by $\Id$.
We prescribe $h=h_*$ on the tangent covectors of a horizontal flat
and construct the cometric
\[
 I-w_Hh-w_H^2\kappa_h .
\]
The forms $h,\kappa_h$ act on covectors and are linear and quadratic
in $T$, respectively. The corresponding sphere metric correction
$P_{w_H}$ in \eqref{eq:1.2} acts on tangent vectors.
The second variation depends on the extension of $h$ and
a correction to $\kappa_*$.

\subsubsection{The estimate}\label{sec:10.1}
Let $X,Y$ be the parallel fields dual to $(x,0),(0,y)$ under the
unperturbed cometric $I$ and write $(A,Z,B)=(h_{11},h_{12},h_{22})$
in these covectors. The identity
\[
  2\mathcal D h=Y(XZ-YA)+X(YZ-XB)
\]
gives two ways to make the first variation vanish. In case $\mathrm D$ the primary
planes are distinct, and we impose $YA=XZ$, $XB=YZ$. In cases $\mathrm E$ and $\mathrm C$
the circles have a common primary plane. Their weights are disjoint in
case $\mathrm E$ and complementary in case $\mathrm C$. Orient the primary rotations alike
in these two cases. Require $X+Y$ to annihilate all three entries
and $A+2Z+B=0$. Then $2\mathcal D h=-X^2(A+2Z+B)=0$.
Section~\ref{sec:11} gives one tensor for all three cases.

\begin{proposition}\label{thm:10.1}
Consider a horizontal frame in case $\mathrm D$ with both secondary speeds
zero. Allow an additional cometric term $w_H u W$, where $W$ is
mixed, and put $C=W_{12}$. If $0<b\le 1/2$, the first variation of
the curvature numerator vanishes. For every simultaneous variation
of the point and plane, the coefficient of $w_H^2$ is at least
\begin{equation}\label{eq:10.2}
 \frac b{280}\operatorname{dist}(T,\mathcal K)^2+
 Q(C,XC,YC,XYC).
\end{equation}
Here $Q$ is the quadratic form in \eqref{eq:radial} and the distance
to the subspace $\mathcal K$ of \eqref{eq:15.1} is taken in the
Frobenius norm.
\end{proposition}

The extra term vanishes at $u=0$, but its normal derivative enters
the calculation on normal graphs in Section~\ref{sec:12}.
Section~\ref{sec:13} specifies $\kappa_h$ and proves the estimate.

\subsubsection{A signed frame}\label{sec:10.2}
By Section~\ref{sec:4.1} one representative suffices.
Write $(P_0,P_1)=(p,x)$, $(Q_0,Q_1)=(q,y)$ and set
\[
 d_i=\ell(p,P_i),\qquad e_i=\ell(q,Q_i),\qquad
 f_{ij}=\sqrt2\,\ell(P_i,Q_j).
\]
In the standard spinor basis $a_0,\ldots,a_{15}$ take
\begin{equation}\label{eq:10.3}
 \sqrt2(p,x,q,y)=(a_6+a_{14},a_7-a_{15},a_2+a_8,-a_3-a_9).
\end{equation}
To fix the signs we use an orthonormal basis
$\epsilon_0,\ldots,\epsilon_8$ of $\R^9$ adapted to the octonion
coordinates. The Clifford matrices in this basis are
\[
 C_{\epsilon_i}=
 \begin{pmatrix}0&L_i\\ L_i^t&0\end{pmatrix}\quad (0\le i<8),
 \qquad C_{\epsilon_8}=C_{\epsilon_0}\cdots C_{\epsilon_7},
\]
where $L_0=\Id$. For $1\le i\le7$, $L_i$ is left multiplication
by the $i$th imaginary unit in the octonions. We use the oriented
triples
\[
        123,\quad145,\quad176,\quad246,\quad257,\quad347,\quad365.
\]
Direct multiplication gives $\zeta=\epsilon_8$ and
\begin{align*}
 (d_0,d_1,e_0,e_1)&=(\epsilon_0,-\epsilon_1,\epsilon_2,-\epsilon_3),\\
 \sqrt2(f_{00},f_{01},f_{10},f_{11})
   &=(\epsilon_4+\epsilon_6,\epsilon_5+\epsilon_7,
   -\epsilon_5+\epsilon_7,\epsilon_4-\epsilon_6).
\end{align*}
Primes on these frame vectors denote Clifford multiplication by
$C_\zeta$, so $P_i'=C_\zeta P_i$ and $Q_j'=C_\zeta Q_j$.
Then $P_i,Q_j,P_i',Q_j'$ together with
$C_{d_i}Q_j,C_{e_j}P_i$ form an orthonormal spinor basis.
Under changes of the circle bases, the pairs $(d_0,d_1),(e_0,e_1)$
transform by the two trace-free symmetric squares, the $f_{ij}$ by
the tensor product and $\zeta$ by the product of the determinants.
This follows from bilinearity of $\ell$, the identities
$\ell(x,x)=-d_0$, $\ell(y,y)=-e_0$ and the orientation.
For later use we record
$P'_1=2C_{\ell(p,q)}y+C_{e_1}p$ and
$-Q'_1=2C_{\ell(p,q)}x+C_{d_1}q$.

\subsection{A polynomial horizontal tensor}\label{sec:11}
To extend $h$ with zero first variation on all three families, put
\[
 \xi=\ell(p,q),\quad
 P=1+\sigma,\quad Q=1-\sigma,\quad D=PQ,\quad \delta=b/12=\nu/3.
\]
Here $W$ denotes the orthogonal projection onto
$\langle \widehat p,\widehat q,\xi\rangle^\perp$. With $\mathcal C_p a=C_a p$, set
\[
 M_W=\frac12 W(\mathcal C_q^t\mathcal C_p-\mathcal C_p^t\mathcal C_q)W,
 \quad \omega(a,b_0)=W\ell(p,C_a C_{b_0}q)\quad(a,b_0\in\operatorname{im}W).
\]
Let $\Omega_1,\Omega_2$ be as in Section~\ref{sec:1}. For covectors $x,y$
introduce the vector and scalar arguments
\begin{align*}
 (a,A,b_0,B)&=W(\Omega_1\widehat p,\Omega_1\widehat q,\Omega_2\widehat q,\Omega_2\widehat p),\\
 (u_1,v_1,k_1)&=(\widehat q\cdot\Omega_1\widehat p,\widehat p\cdot\ell(q,x),q\cdot x).
\end{align*}
Here $a,B$ use the first Hopf image $\widehat p$, and $A,b_0$ use the
second image $\widehat q$. The projection $W$ acts on each vector
entry. Interchanging $(p,x)$
and $(q,y)$ gives $(u_2,v_2,k_2)$.
This interchange changes the signs of $M_W$ and $\omega$.

Write $T_{ij}=T(i,j)$, $L=(\widehat p,\widehat q)$, $E=(T_{\widehat p,\widehat p},T_{\widehat p,\widehat q},T_{\widehat q,\widehat q},T_{\xi\xi})$,
$V_1=(a,A)$ and $V_2=(b_0,B)$. Each list in a product or argument
of $T$ yields one column per choice, e.g.\ $T_{L,\xi}$ gives
$T_{\widehat p,\xi},T_{\widehat q,\xi}$.
For the entry $h_{1i}$ take
\begin{equation}\label{eq:11.1}
 \begin{aligned}
 &E(u_1u_i,v_1v_i),\quad u_1v_i T_{L,\xi},\quad
 u_i(T_{L,s},T_{\xi,M_W s}),\quad v_i(T_{L,M_W s},T_{\xi,s}),\\
 &E\langle s,t\rangle,\quad T_{L,\xi}\langle s,M_W t\rangle,\quad
 T_{s,t},\quad T_{M_W s,M_W t},\quad T_{\xi,\omega(s,t)},\quad T_{L,M_W\omega(s,t)} .
\end{aligned}
\end{equation}
Here $s$ runs through $V_1$ and $t$ through $V_i$. When both occur,
the index of $s$ is at most that of $t$. We omit equal arguments of
$\omega$. For $i=1$ we add $u(T_{a,M_W a},|a|^2T_{L,\xi})$, and for
$i=2$ we add $u(T_{a,M_W b_0},T_{\widehat p,\omega(a,b_0)})$ and
$k_2(T_{\widehat q,M_W a},T_{\xi,a})$. We retain even the redundant columns and
assign independent coefficients to them. Interchanging the factors
gives $h_{22}$ from $h_{11}$. For $h_{12}$ we add the expression
obtained by interchange to the original one.

Denote these $52+59$ tensors by $H_i$ and set $\alpha=2+\delta$.
The same scalar polynomials $\mathsf{P}_i(\sigma,\alpha)$ give the
horizontal tensor in all three cases,
\begin{equation}\label{eq:horizontalpolynomial}
 h=\frac{\sum_i \mathsf{P}_i(\sigma,\alpha)H_i}{(1+\delta)\alpha^3},
 \qquad \mathsf{P}_i(\sigma,\alpha)=\sum_{\substack{0\le k\le5,\ 0\le l\le6\\k+l\ge3}}
          c_{ikl}\sigma^k\alpha^l .
\end{equation}
Only $37+41$ summands are nonzero (Appendix~\ref{app:horizontal}).
The equations below determine the coefficients by rational elimination
once and for all, since the denominator depends only on $b$.

\paragraph{Distinct primaries}
Write $\sigma=tw$, $l^2=1-t^2$, $m_0^2=1-w^2$ and
$c_\pm^2=(1\pm t)(1\mp w)/4$. In the four Cartan planes of
Section~\ref{sec:10.2} let $d_{\rm unit},e_{\rm unit},j_{\rm unit},k'_{\rm unit}$
be the even unit axes. On each plane let $R$ be the quarter turn
taking the even axis to the negative of the following odd axis. Put
\[
 d=l\,d_{\rm unit},\quad e=m_0\,e_{\rm unit},\quad
 j=c_+j_{\rm unit},\quad k'=c_-k'_{\rm unit}.
\]
In \eqref{eq:10.3} multiply the two summands of each of $p,x$ by
$\sqrt{1-t},\sqrt{1+t}$, respectively, and do the same for $q,y$
with $w$ in place of $t$. Clifford multiplication gives
\[
\begin{gathered}
 \widehat p=d+t\zeta,\qquad \widehat q=e+w\zeta,\qquad \xi=j+k',\\
 a=Rd,\qquad b_0=Re,\qquad (A,B)=(t b_0,-wa),\\
 M_W a=(1-t)Rj-(1+t)Rk',\qquad
 M_W b_0=(1+w)Rj+(1-w)Rk'.
\end{gathered}
\]
All scalar arguments vanish. Also $\omega(a,b_0)=-4c_-^2j+4c_+^2k'$
and $2M_W\omega(a,b_0)=l^2m_0^2\zeta-tm_0^2d-wl^2e$.
The vector angular speeds divided by three are
\[
 (2+\delta,\delta t,1+\delta t,-1+\delta t),\qquad
 (-\delta w,2+\delta,-1+\delta w,-1-\delta w).
\]
Indeed the round and full rotations have spin generators
$3(K_1+(K_3-K_4)/2)$ and $3(K_2-(K_3+K_4)/2)$ on the four
weights of Section~\ref{sec:4.1}, with $K_i$ the corresponding
Clifford products. Add $b\rho_{\rm sp}(\Omega_1)/8,b\rho_{\rm sp}(\Omega_2)/8$. The four weights
are independent so the Cartan torus covers every phase.

\paragraph{Common primaries}
Orient the common primary alike. Use $++++,+---$ for the first
weight pair and either the same pair ($\mathrm C$) or $+++-,+--+$ ($\mathrm E$)
after permutation. The generator along $X+Y$ is
$3K_1+b\rho_{\rm sp}(\Omega_1+\Omega_2)/8$. Put $H$ equal to the primary plane plus
$\mathbb R\zeta$ and $R$ its quarter turn, zero on $\zeta$.
The weight rule gives $\widehat p,\widehat q\in H$ and $\Omega_1=\Omega_2=R$ on $H$,
so $u_2=-u_1$. We have $k_1=k_2=0$,
$2\ell(p,x)\cdot\xi=-v_1$ and $2C_\xi q=(\Id-C_{\widehat q})p$ by differentiating
the Clifford identities, hence $\xi\perp \widehat p,\widehat q$ and $|\xi|^2=Q/2$.

In $\mathrm C$ only $H$ contributes to $\xi$, since a Clifford axis in a
weight plane flips just that sign. The complex lines are complementary,
so the $\zeta$ components of $\widehat p,\widehat q$ are opposite. Thus $R(\widehat p-\widehat q)$
is parallel to $\widehat p+\widehat q$, $v_2=v_1$ and all four projected vectors vanish.
In $\mathrm E$ both $\xi$ and $\ell(q,C_h p)$ for $h\in H$ lie in plane four
by the same sign rule, so $v_1=v_2=0$. For a unit $k'$ in $H$
normal to $\widehat p,\widehat q$ write $a=B=\alpha_E k'$, $A=b_0=\beta_E k'$.
Then $M_W k'=\ell(q,C_{k'}p)$ is orthogonal to $\xi$ by the formula
for $C_\xi q$, of squared norm $P/2$ since $\widehat{C_{k'}p}=-\widehat p$.
All $\omega$ terms vanish.

\paragraph{Equations for the numerator}
Differentiate the numerator of \eqref{eq:horizontalpolynomial}
under these rotations. In $\mathrm D$ set $\sigma=tw$ and impose
$Yh_{11}=Xh_{12}$ and $Xh_{22}=Yh_{12}$. In $\mathrm E$ and $\mathrm C$ impose
$h_{11}+2h_{12}+h_{22}=0$ and invariance of both diagonal
entries under $DR$, and in $\mathrm E$ also under fourth-plane rotation.
We use skew-symmetry on $H$ and the formulas
\begin{align*}
 DR\widehat p&=u_1(\widehat q-\sigma\widehat p)+Da-Pv_1\xi,\\
 DR\widehat q&=-u_1(\widehat p-\sigma\widehat q)+Db_0-Pv_1\xi.
\end{align*}
By skew-symmetry $DR\xi=Qv_1(\widehat p+\widehat q)/2$ in $\mathrm C$ and
$DRk'=(-\alpha_E+\sigma\beta_E)\widehat p+(-\beta_E+\sigma\alpha_E)\widehat q$ in $\mathrm E$.
In $\mathrm E$ the additional infinitesimal rotation acts by
$\xi\mapsto QM_W k'$ and $M_W k'\mapsto-P\xi$.
Finally we equate coefficients in $T$ and in the remaining powers
of $t,w$ in case $\mathrm D$, in $T,u_1,v_1$ in case $\mathrm C$ and in $T,u_1,\alpha_E,\beta_E$
in case $\mathrm E$. The resulting identities imply the required ones by the
formulas for the generators and extend to limiting weights by
continuity.

\subsection{Normal graphs}\label{sec:12}
We compute the second variation in Proposition~\ref{thm:10.1}.
Fix a horizontal frame over $o=(p,q)$. Write
$\operatorname{ev}(A)=(Ap,Aq)$ for evaluation of a Killing field
at $o$. With $\pi$ the spin projection put
\[
 P=2\Id+b\pi,\qquad I=\Id+\operatorname{ev}P\operatorname{ev}^t,\qquad \bar g=I^{-1}.
\]
For $w=(s_1,s_2)$ let $\partial=\partial_w$ denote angular
differentiation, $\alpha_w=(s_1x,s_2y)$ and $M(\alpha_w)=\operatorname{ev}^t\alpha_w$.
We use the moving frame given by the commuting rotations
$R_\vartheta$ of Section~\ref{sec:11}. Their infinitesimal generator
$Z$ in direction $w$ satisfies $Zo=I\alpha_w$. We project to the
tangent spaces of the spheres and use round parallel transport for
base derivatives. For $U=(U_1,U_2)$ put
\[
\begin{aligned}
 Y_w U&=U_1\wedge s_1x+U_2\wedge s_2y,&
 LU&=(Z-P M(\alpha_w))U-\operatorname{ev} P Y_w U,\\
 B(U,U)&=\sum s_i^2|U_i|^2+\langle PY_w U,Y_w U\rangle,&
 (\beta_h,d_h)&=\frac12(\partial_{\alpha_w} h,\partial_o h).
\end{aligned}
\]
Here $\partial_{\alpha_w} h$ is the fibre derivative of the quadratic
form $h$ at $\alpha_w$ and $\partial_o h$ is its base derivative at
fixed parallel covector. We also use $B$ for the bilinear form
obtained by polarization, so $BU=B(U,\cdot)$.
The radial term changes $d_h$ to $d=d_h-s_1s_2 C\,du$.

Consider the graph
\[
 \vartheta\longmapsto R_\vartheta
 \exp_o^{\rm round}\big(w_H U(\vartheta)\big),\qquad
 U(\vartheta)\in\mathcal N=(p,x)^\perp\oplus(q,y)^\perp.
\]
Duality with the split covectors identifies $\mathcal N$ as the
normal space. The first jet of $U$ gives $3\cdot28=84$ displacement
and tilt variables modulo translations along the flat. Since the
linear numerator vanishes along $\mathrm D$, \eqref{eq:schur} factors through
the $48$ normal directions of Proposition~\ref{thm:2.1}. We retain
all $84$ to avoid choosing a complement. After computing acceleration
we may take $U$ affine, as curvature depends only on the first jet.

On angular arguments the first coefficient of the induced metric
is $h=h_*$. It is constant along the flat, since the primary traces
and the mixed determinant are invariant under rotation. The second
coefficient in direction $w$ is
\[
 K=\kappa_h+2dU-B(U,U)+\bar g(R,R),\qquad
 R=\partial U+LU+\beta_h .
\]
Indeed the squared speed of the graph is
$\max_\eta\{2\eta(v)-g_{w_H}^{-1}(\eta,\eta)\}$.
The maximizer at zero is $\alpha_w$, so by stationarity we need only
$\eta=\alpha_w+w_H\eta_1$ in round parallel coordinates. The moment
of the fixed covector has derivative $Y_wU$. With $Z_0=Z-P M(\alpha_w)$ we have
$Z_0o=\alpha_w$, $Z_0\alpha_w=(-s_1^2p,-s_2^2q)$, giving the base
acceleration term $-\sum s_i^2|U_i|^2$. The transport derivative
of $\eta_1$ pairs with $Zo-I\alpha_w=0$. Maximizing
$2\eta_1(R)-I(\eta_1,\eta_1)$ gives the last term.

For a compactly supported variation $V$ in $\mathcal N$, the graph
varies by $w_H R_\vartheta V+O(w_H^2)$. The initial acceleration
vanishes, so the energy variation gives $\delta_V\int K=-2\int F(V)$,
where $F$ is the first variation of normal acceleration as a covector.
Integrating by parts gives
\[
 F=\big(\partial(\bar g R)-L^t\bar g R+BU-d\big)|_{\mathcal N}.
\]
Polarizing in $w$ and applying the rectangle formula of
Section~\ref{sec:rect}, we obtain the following coefficient of $w_H^2$
in the ambient curvature numerator
\begin{equation}\label{eq:12.1}
 \mathcal DK+|F_{12}|_G^2-\langle F_{11},F_{22}\rangle_G,\quad
 G=(\bar g|_{\mathcal N})^{-1},\quad
 \mathcal DK=\partial_1\partial_2K_{12}
   -\frac12(\partial_2^2K_{11}+\partial_1^2K_{22}).
\end{equation}

\subsection{Realizing the second tensor}\label{sec:13}
Use $W,M_W$ from Section~\ref{sec:11} and the operators of
Section~\ref{sec:12}. With stars referring to $h_*$, put
$\beta=\beta_h-\beta_*$, $\beta_+=\beta_h+\beta_*$ and $d_+=d_h+d_*$.
Let $R_0=6(1+\delta)$ and $F_1=WT\widehat p$, $F_2=WT\widehat q$.
Define a vector field $V=(V^{(1)},V^{(2)})$ by taking $R_0 V^{(1)}$
to be the tangential projection at $p$ of
\begin{align*}
 -C_{F_1+F_2}p+2C_{M_W F_2}q
 &+(4/3+\delta)(T_{\widehat q,\xi}-T_{\widehat p,\xi})q\\
 &+\big((1+\delta)T_{\widehat p,\xi}-T_{\widehat q,\xi}\big)C_{\widehat p} q-T_{\widehat p,\widehat q}C_{\widehat q} p .
\end{align*}
Take $V^{(2)}$ by interchange, including $M_W\mapsto-M_W$.
Put $t_p=2T_{\widehat p,\widehat p}$ and $t_q=2T_{\widehat q,\widehat q}$.
The second cometric coefficient is given by
\[
 \begin{aligned}
 \Xi&=\bar g\big(\beta-(\partial+L)V-(s_2t_qP'_1,-s_1t_pQ'_1)\big),\\
 \kappa_h&=\kappa_*+d_+V-\beta_+\cdot\Xi .
 \end{aligned}
\]
To see that $\kappa_h$ is a tensor on the base, extend $s_2P'_1$
and $-s_1Q'_1$ by substituting the second and first covectors for
$y,x$ in Section~\ref{sec:10.2}. Use round parallel transport in
$d_+$. After tangential projection the moving generator $Z$ cancels,
\[
 (\partial+L)V=\nabla^{\rm round}_{I\alpha_w}V
                -(P M(\alpha_w))V-\operatorname{ev} P Y_w V.
\]
Thus $\Xi$ is linear in the split covectors and independent of the
frame over the point, so $\kappa_h$ is quadratic.

\begin{proof}[Proof of Proposition~\ref{thm:10.1}]
In addition to the angular identities, impose at the horizontal
frame the equations
\[
 \begin{gathered}
 h=h_*\quad\text{on angular arguments},\\
 \bigl[d_h-d_*+BV-(\partial-L^t)\Xi\bigr]_{\mathcal N}
   =s_1s_2(t_qP'_0,-t_pQ'_0).
 \end{gathered}
\]
The latter is a sufficient condition on the normal derivatives.
Since $\sigma=0$ at the frame, only the constant and linear terms
in $\sigma$ of each $\mathsf{P}_i(\sigma,\alpha)$ enter.

We use \eqref{eq:10.3} and vary each of $p,x,q,y$ in its $14$ normal
directions. Polarization gives the angular covector derivatives, and
the angular base derivatives vanish by the value equation. For the
three directions $w=(1,0),(0,1),(1,1)$ the vector generator is
\[
 A_w=(6+3\delta)(s_1\Omega_1+s_2\Omega_2)
  +6s_1\sum_j\ell(p,Q_j)\wedge\ell(x,Q_j)
  +6s_2\sum_i\ell(P_i,q)\wedge\ell(P_i,y).
\]
Thus $Z=\rho_{\rm sp}(A_w)/2$ and differentiation in the moving frame
replaces $T$ by $TA_w-A_wT$. Scaling each $f_{ij}$ by $\sqrt2$ keeps the coordinates rational.
Clearing denominators and matching monomials for all $45$ symmetric
coordinates of $T$ gives a linear system over $\mathbb Q$ for
\eqref{eq:horizontalpolynomial}. Substituting the coefficients described in
Appendix~\ref{app:horizontal} verifies the angular identities in
$\mathrm D$, $\mathrm E$ and $\mathrm C$ and the value and normal equations in the three directions,
hence in every direction by polarization. In particular
$\beta_h-\beta_*$ has no angular components.

With $U$ affine, subtracting \eqref{eq:10.2} from \eqref{eq:12.1}
gives a quadratic form in
\[
 U,\quad \partial_1U,\quad \partial_2U,\quad T,\quad C,\quad XC,\quad YC,\quad XYC.
\]
We clear denominators by multiplying by the positive factor
$(2+\delta)(1+\delta)^2D_0^2$, where
\[
 D_0=(1+3\delta+\delta^2)(2+4\delta+\delta^2)
      (1+\delta)(10+30\delta+9\delta^2).
\]
The resulting symmetric polynomial matrix has degree $20$ and
order $3\cdot28+45+4=133$. To compute it directly, discard
$k\ge2$ in the first jet of \eqref{eq:horizontalpolynomial}.
Since $k+l\ge3$, the only terms with $l<3$ are $13$ multiples of
$\sigma\alpha^2$. Each corresponding $H_i$ contains $A,B,v_1$
or $v_2$, so $\sigma H_i$ has zero first jet at the horizontal
frame. Cancelling $\alpha^3$ leaves the first jet of $(1+\delta)h$
of degree at most three in $\delta$.
For the normal variables use the basis of Section~\ref{sec:10.2}
with the corresponding circle omitted. Order double and symmetric
indices lexicographically.

Join two indices whenever the corresponding entry is nonzero.
Each connected component has at most $18$ indices. In each resulting
block $B$ start with $d=1$. Choose a nonzero diagonal entry $p=B_{ii}$
of least order of vanishing at zero, breaking ties by index. On the
remaining indices $J$ make the successive replacements
\[
 B\longleftarrow (pB_{JJ}-B_{Ji}B_{iJ})/d,\qquad d\longleftarrow p.
\]
All divisions are exact. After $72$ pivots the remaining matrix
of order $61$ vanishes. For every pivot the polynomial
$(v+24)^{\deg p}p(1/(v+24))$ has nonnegative coefficients and
positive constant term. Taking $v=1/\delta-24\ge0$ proves $p>0$
for $0<\delta\le1/24$. Each replacement is therefore a positive
multiple of a Schur complement. This proves positive semidefiniteness
and hence \eqref{eq:10.2}.
\end{proof}

\subsection{A polynomial extension}\label{sec:14}
Let $A=(\widehat p,\widehat q,\xi)$ and $G=A^t A$. The identities
$\xi\cdot \widehat p=\xi\cdot \widehat q=u$ and $|\xi|^2=u^2+(1-\sigma)/2$ follow by
splitting $q$ into the two eigenspaces of $C_{\widehat p}$. Thus
\begin{align*}
 D_W&=2(1+\sigma)\det G
      =(1-\sigma^2)^2-2(1+\sigma)(1-\sigma)^2u^2,\\
 D_W W&=D_W\Id-2(1+\sigma)A\operatorname{adj}(G)A^t.
\end{align*}
In particular $D_W=1$ and $dD_W=0$ at $u=\sigma=0$.

In \eqref{eq:horizontalpolynomial} use $D_W^4 h$ in place of $h$.
This is polynomial in the base coordinates for fixed $b$. Indeed,
after $W^2=W$, each of $M_W s,M_W t$ uses two projections, and
$M_W\omega(s,t)$ uses at most four. These give the largest counts
in \eqref{eq:11.1}. Use this new $h$ in Section~\ref{sec:13}
and replace $W$ by $D_W W$ in the formula for $V$.
The first jet of $h$ and the values of $V$ are unchanged along
each horizontal torus. Thus so are their angular derivatives
and the second variation there.

Use one cutoff in $u,\sigma$ for this pair, equal to one near
$(0,0)$ and supported where $|\sigma|<1/3$ and $|u|$ is small.
On perpendicular flats $u=0$. In case $\mathrm D$ both $X$ and $Y$
annihilate $\sigma$, and in cases $\mathrm E$ and $\mathrm C$ their sum annihilates
$\sigma$. Hence both the scalar factor and the cutoff preserve
the identities of Section~\ref{sec:10.1}.

We may equally well insert the radial term in the metric by lowering
indices and changing its sign. The resulting difference at second
order vanishes along the flat because it contains a factor of $u$.
Only the restriction to angular arguments along the flat enters
\eqref{eq:12.1} at that order.

\subsection{The exceptional horizontal flags}\label{sec:15}
Let $\mathcal R$ be the horizontal frames passing the compression
tests where the first term of \eqref{eq:10.2} vanishes, i.e.\
$T\in\mathcal K$ as in \eqref{eq:15.1}. We identify frames under
either reversal except when differentiating. Here $X,Y$ precede
the lower deformations.

One integer specifies $T$ and three test vectors. For the first
$72$ primes $p_j$ take $\gamma_j=p_j^{-N_0}$ with $N_0$ a
sufficiently large positive integer. Use the first $45$ numbers as the upper
triangular entries of a symmetric matrix $B$ in the deletion basis
in lexicographic order. Use the last $27$ in order as three
vectors $r_{11},r_{12},r_{21}\in\R^9$. Put
\begin{equation}\label{eq:fixedT}
 D_*=\operatorname{diag}(0,0,0,1,2,3,4,5,6),\qquad
 T=D_*+B-\tfrac19\tr(D_*+B)\Id .
\end{equation}
For $N_0\ge7$ we have $\|B\|_{\rm op}\le9\cdot2^{-N_0}<1/10$.
These rational choices eventually avoid any fixed finite union
of lower-dimensional semialgebraic sets. Such a union lies in the
zero set of a nonzero polynomial. Unique factorization sends its
monomials to distinct powers $a^{-N_0}$ with $a$ a positive integer,
so the term with least $a$ dominates.

\begin{proposition}\label{thm:15.1}
The flags of $\mathcal R$ have dimension at most five. On
$\mathcal R$ the base point determines the frame up to the two
reversals. For any smooth function of the horizontal frames invariant
under both reversals, the rational functions \eqref{eq:frameaverage}
on the product converge to it on $\mathcal R$, uniformly with
their first two angular derivatives.
\end{proposition}

\begin{proof}
By Section~\ref{sec:10.2} the signed frames form a single
$\Spin(9)$ orbit with finite stabilizer. Forgetting the four phases
leaves $36-4=32$ parameters. At zero secondary speed only the
primary planes $D,E$ enter the compression tests. While both rotations
survive, the images of the deletion axis are dependent and mutually
perpendicular. Thus each axis misses at least one plane and the
projections remain perpendicular.

Count the deletion bases at a fixed flag. Each deletion before
the first loss costs at least two conditions. The first loss after
$j$ deletions requires the next axis to lie in a two-plane in
dimension $9-j$, for total codimension at least $2j+(7-j)=7+j$.
Thus the polar flags, with first axis $e$ in $D$ or $E$, have
dimension $25$, and all others have dimension at most $24$.

In the signed frame of Section~\ref{sec:10.2}, $d_0=\widehat p$ and $e_0=\widehat q$. Put $w=f_{00}$ and
\[
 R=(a,b_0,c)=(d_1,e_1,-\zeta),\qquad
 iR=(A,B_0,C)=(f_{10},-f_{01},-f_{11}),\qquad Z=(w,iR).
\]
The base $(p,q)$ determines $\widehat p,\widehat q,w$ and the complex structure
$\sqrt2 M_W$ on $\langle \widehat p,\widehat q,w\rangle^\perp$. It also fixes the complex
volume making $R$ a special unitary frame. Indeed, by \eqref{eq:10.3}
the form $\sqrt2\langle C_s C_t C_u q,p\rangle$ takes the values
$1,1,1,-1$ on $(A,b_0,c)$, $(a,B_0,c)$, $(a,b_0,C)$ and $(A,B_0,C)$,
respectively, and vanishes on the other adapted triples.
The lines of $a,b_0$ recover the frame up to reversal since
$x=C_a p$ and $y=C_{b_0}q$.
Write $r_p=T_{\widehat p,Z}$ and $r_q=T_{\widehat q,Z}$, identifying rows with vectors.
Then $T\in\mathcal K$ precisely when there are real coefficients
$\kappa_0,\kappa_1$ such that
\begin{equation}\label{eq:15.1}
 T_{ZZ}=\kappa_0\,\mathrm{Id}+\kappa_1(w\odot C-A\odot B_0),\qquad
 T_{RZ}=(L_a r_p,M_{b_0}r_q,0)^t,
\end{equation}
where $v_1\odot v_2=v_1\otimes v_2+v_2\otimes v_1$. We identify
$Z=\mathbb Rw\oplus iR$ and use the cross product in the oriented
space $R$ to define
\[
 L_r(t,iz)=(r\cdot z,i(-tr-r\times z)),\qquad
 M_r(t,iz)=(-r\cdot z,i(tr-r\times z)).
\]
The two blocks impose $(10-2)+12=20$ independent linear conditions,
invariant under the phases. Indeed the paired rows are antilinear
in the respective circle indices of $Z$, and the displayed symmetric
form is invariant under both factor rotations. Scalar shifts are
free, so we allow all $45$ entries of $D_*+B$. The semialgebraic
fibre dimension theorem gives the generic flag bound $25-20=5$.
All frame equations, compression tests and rank conditions below
are semialgebraic in the deletion basis, so \eqref{eq:fixedT}
avoids their lower-dimensional exceptional sets for large $N_0$.

It remains to exclude two frames over a point and vertical tangents,
i.e.\ infinitesimal motions fixing that point.

\paragraph{The choice of $T$}
Restore the scalar shift, writing $T=D_*+B$. If one of the first
three deletions kills a rotation, a unit vector of $D$ or $E$
lies in the span of the first three axes. Its image under $T$
projects to $Z$ with norm at most $1/10$, equal to $|r_p|$ or $|r_q|$
by the paired rows in \eqref{eq:15.1}. Were $\kappa_1=0$, min-max on
the four-plane $Z$ would give $\kappa_0\ge9/10$. Killing the other
two rows leaves a subspace of dimension at least two in $Z$
where $\|T-\kappa_0\,\mathrm{Id}\|\le1/10$. This forces two eigenvalues into
$[\kappa_0-1/10,\kappa_0+1/10]$, impossible by the gaps of $D_*$ and
$\|B\|_{\rm op}<1/10$. Thus $\kappa_1\ne0$ for these deletions.
In general, if $\kappa_1=0$ neither $r_p$ nor $r_q$ can vanish, since
$\kappa_0$ would then be repeated and \eqref{eq:fixedT} avoids the
discriminant.

\paragraph{Two frames}
For two frames over $(p,q)$ with relative rotation
$Q\in\mathrm{SU}(3)$ set
\[
 r=\operatorname{rank}\operatorname{Im}Q,\qquad
 s=\operatorname{rank}\operatorname{Im}(L^*QL),\qquad
 L=\operatorname{diag}(1,1,i).
\]
These are the codimensions of the intersections of $R,R'$ and
of $(a,b_0,C),(a',b'_0,C')$ in the respective real three-planes.
Each is $0,2$ or $3$ since two common axes determine the third.
Let $m$ count the parameters of $Q$ on each stratum and $d$ the
additional rank of the primed equations. For $r\ne0$ we claim
\begin{equation}\label{eq:15.2}
 d\ge m+7,\qquad d\ge m+9\quad\text{if } \kappa_1\kappa_1'\ne0.
\end{equation}
In counting the $25-d$ free entries allow one for $\kappa_0$ and
three on $\langle \widehat p,\widehat q\rangle$. The projection of $Tw$ to $\mathbb C^3$
lies in the second intersection, giving at most $3-s$ parameters
and fixing $\kappa_1,\kappa_1'$. The real rows against $Z,Z'$ determine
the corresponding $\widehat p,\widehat q$ rows by invertibility of $L_a,M_{b_0}$.

For $r=3$ the remaining nine entries $T_{iR,iR'}$ lose a row and a
column by $T_{c,iR}=T_{c',iR'}=0$. Thus $d\ge14+s$. For $s=3,2,0$
we have respectively $m\le8,7,3$, as required. Indeed $s=2$ forces
a nontrivial analytic determinant to vanish on $\mathrm{SU}(3)$.

For $r=2$ write a common unit vector $h$ in the two bases as
$(x,y,z),(x',y',z')$, and put $H=ih$, $V=R\ominus\mathbb Rh$,
$V'=R'\ominus\mathbb Rh$. Since $iV+iV'+\mathbb RH=h^\perp$
inside $\mathbb C^3$, there remain four cross entries $T_{iV,iV'}$
and eight entries pairing $h$ with $\mathbb C^3,\widehat p,\widehat q$.
Let $\delta=1$ if $z=z'=0$, zero otherwise.
The equations for $c,c'$ against $H$ determine $T_{h,H}$ unless
$\delta=1$. Those against $iV,iV'$ impose $4-\delta$ conditions.
A nonzero height fixes two entries involving $h$, zero height fixes
a row or column of the cross block. Hence $d\ge11+s-2\delta$.
Choosing the two triples and the special unitary change on the
complements gives $m\le7-2\delta$. For $s=2$ we also have $m\le6$
because the determinant defining $s$ is nontrivial on the connected
$\mathrm{SU}(2)$-bundle of triples $(h,h',Q)$ with $Qh'=h$ over
$S^2\times S^2$. Take $Q$ with columns
$e_3,e^{i\pi/4}e_2,-e^{-i\pi/4}e_1$.

For $\delta=0$ this proves the first bound. For $\delta=1$ we have
$s=2$ or $0$, so $m\le5$ or $3$. Matching $T_{\widehat p,w}=-T_{a,A}$ in the
two frames gives one more condition, since the coefficient of
the free $T_{h,H}$ is $x^2-x'^2$ up to sign. Equality of the squares
instead costs one angle by rotating $a,b_0$ with $r,s$ unchanged.

Suppose now $\kappa_1\kappa_1'\ne0$. Matching $T_{w,H}$ and $T_{H,H}$
gives
\[
            \kappa_1 z=\kappa_1'z',\qquad \kappa_1 xy=\kappa_1'x'y'.
\]
If $zz'\ne0$ then $s=2$ since $s=0$ would give a common line in
$\langle a,b_0\rangle,\langle a',b'_0\rangle$. Rotating $a,b_0$
with the other data fixed shows that the equation $xyz'=x'y'z$
reduces $m$ to at most five. If $x=y=0$ we have already lost two parameters.
One further condition comes from matching
\[
 \sum_{j=1}^3 T_{R_j,iR_j}=-T_{\widehat p,w}+T_{\widehat q,w}.
\]
Indeed vary the four cross entries while holding $\kappa_0$ and the
projection of $Tw$ to $\mathbb C^3$ fixed, enforcing the $c,c'$
equations just counted. In oriented bases write $V'=VP+iVB$ with
$B$ invertible. For the variation put $D=\dot T_{V,iV}$ and
$D'=\dot T_{V',iV'}$. Then
$\dot T_{iV',iV}=-B^tD=(D')^t B^t$, so $D$ is arbitrary and
$\tr D'=-\tr D$. This proves $d\ge14$.

If $z=z'=0$, then $s=0$ since the second intersection contains
both $h$ and the projection of $Tw$, which has nonzero $C$ entry.
Write $o=-ya+xb_0$ and similarly $o'$.
The oriented pairs $(o,C),(o',C')$ differ by a rotation of nonzero
sine since $r=2$. Hence $c'$ is a combination of $c,io$ with
nonzero $io$ coefficient. The equations against $H$ imply
$0=T_{io,H}=-\kappa_1(x^2-y^2)$ and likewise in the primed frame.
Thus $m\le1$, and $\kappa_1 xy=\kappa_1'x'y'$ adds a condition
since $C,C'$ are independent and the projection of $Tw$ was free
in their common three-space. This gives $d\ge10$. In particular
no pair with $\kappa_1\kappa_1'\ne0$ and $r\ne0$ fixes either primary
axis $a$ or $b_0$ up to sign.

\paragraph{Infinitesimal comparison}
Differentiate \eqref{eq:15.1} in a direction $N+iD\in\mathfrak{su}(3)$
up to scale, with $N$ real skew and $D$ real symmetric trace-free.
Put $r=\operatorname{rank}D$. To count rank, first vary only the free symmetric block on
$(\widehat p,\widehat q,R)$. The derivatives of the $\widehat p,\widehat q,R$ rows against $iR$ use the rows
against $R$ multiplied by $-D$, giving $12$ or $9$ dimensions for
$r=3,2$. In rank three at most two survive. Indeed the $c$ row
against $R$ must vanish, and the $\widehat p,\widehat q$ rows are determined by the
remaining symmetric $2$ by $2$ block on $a,b_0$. The $a,A$ and
$b_0,B_0$ derivatives must vanish, giving at least one condition
on this block since the compression of $D$ to the two-plane cannot
vanish. In rank two a nonzero row and its partner span
$i(\ker D)^\perp$. Invariance of the orthogonal complement under
$L_a$ or $M_{b_0}$ forces $\ker D$ to be the corresponding axis
by applying the map to $w$. Thus at most two dimensions survive
on an axis and none elsewhere.

Independently, varying $r_p,r_q$ in the $ZZ$ block gives
$(iDa)\odot Z+(iDb_0)\odot Z$ modulo the rank four generator in
\eqref{eq:15.1}. This adds at least six conditions for independent
$Da,Db_0$ and four otherwise. Thus $d\ge16,m\le7$ in rank three.
In rank two the kernel line, the trace-free form on its complement
and the skew part, modulo scale, give
\[
\begin{array}{c|ccc}
\ker D &\text{outside }\langle a,b_0\rangle
 &\text{in the plane off the axes}&\text{on an axis}\\ \hline
d\text{ at least}&15&13&11\\
m\text{ at most}&6&5&4
\end{array}
\]
If $\kappa_1\ne0$ the last two parameter counts drop to $4,1$.
Indeed for a unit kernel vector $h$ in the plane, the moving
coordinates $h-sNh$ keep $H=ih$ fixed to first order.
Differentiating $T_{w,H}$ gives $(Nh)_c=0$, and on an axis
differentiating $T_{H,H}$ gives $Nh=0$. For $h=a$ the remaining
rotation about $a$ must also vanish. The differentiated $ZZ$ block
would otherwise equate a multiple of $(iDb_0)\odot T_{b_0,Z}$ of
rank at most two with a nonzero combination of
$w\odot C-A\odot B_0$ and $w\odot B_0+A\odot C$, of rank four.
The other axis is identical.

In fact, when $\kappa_1\ne0$ we have $d\ge m+10$ in every
infinitesimal case. In rank three the two diagonal conditions
on the symmetric two by two block are independent for generic $D$
(take $D=\operatorname{diag}(1,1,-2)$). Otherwise we lose a
parameter of $D$. In rank two with $h$ outside the plane, the
seven-dimensional variation of the $ZZ$ block does not contain
$S_0=w\odot C-A\odot B_0$. It vanishes on $(w,ih)$ whereas
$S_0$ does not. Thus $d\ge16$. Finally let $h=xa+yb_0$
be off the axes. If $x^2=y^2$ we lose one parameter. Otherwise
rotation in the $a,b_0$ plane gives an independent constraint on
$N$ besides $(Nh)_c=0$. Indeed its contribution to the change of
$S_0$ is a nonzero multiple of $A\odot A-B_0\odot B_0$.
This cannot belong to $(iDa)\odot Z+\mathbb R S_0$. Adding a
nonzero multiple of $S_0$ gives rank four, and without this
addition evaluation on $(ih,ih)$ is nonzero. Hence $m\le3$
and $d\ge13$ in this case.

\paragraph{Real motions}
It remains to discuss $r=0$. If $\kappa_1\ne0$, the generator in the
$ZZ$ block fixes the $C$ line and both axes up to signs. Interchanging
the axes reverses the relative sign by orientation. Hence a distinct
frame or a nonzero tangent requires $\kappa_1=0$. As observed above,
neither $r_p$ nor $r_q$ then vanishes. View
$T_{RZ}$ as a map $J:R\to Z$. Its rank is at most two.
In rank one both $J-L_{(\cdot)}r_p$ and $J-M_{(\cdot)}r_q$ have
kernel dimension at most one by injectivity of the subtracted
maps. This fixes both axes, also infinitesimally.
In rank two $\ker J$ fixes the $c$ line. A nontrivial rotation
in the remaining plane, finite or infinitesimal, forces
$L_r r_p=M_r r_q$ for $r=a,b_0$. Indeed $J(a)=L_a r_p$ and $J(b_0)=M_{b_0}r_q$ must also
hold on the rotated axes. Writing $r_p=(t,iz)$, comparison gives
$r_q=(-t,iz)$ and $z\perp a,b_0$, costing seven conditions with $\kappa_1=0$
on the first frame alone.

\paragraph{Extension}
A stratum of first frames of dimension $n$ contributes at most
$n-20+m-d$ parameters for generic $T$, by applying the fibre
dimension theorem to the incidence with $T$. Here $n\le29$
including phases, $n\le28$ on the nonpolar closure and $n\le26$
when the first loss occurs at the fourth or a later deletion.
If either member of a pair belongs to this last set, take it first.
The bound $d\ge m+7$ or the seven real conditions excludes such
pairs and vertical tangents. Else $\kappa_1\ne0$ in each frame,
excluding real motions. Now $d\ge m+10$ excludes all vertical
tangents. For pairs the bound $d\ge m+9$ suffices on the nonpolar
closure and also on the polar locus $e=\pm \widehat p$ or $e=\pm \widehat q$, which
loses one parameter. Opposite polar partners require $e\perp \widehat p$
or $e\perp \widehat q$, again losing a parameter. On the remaining polar
locus $D=\langle e,\widehat p\rangle$ fixes the $a$ line, or similarly
$E$ fixes the $b_0$ line. We excluded such nonreal pairs above.

Let $\mathcal F$ be the compact manifold of horizontal frames in
case $\mathrm D$ modulo reversals, with invariant probability $d\xi$.
For a frame $\xi=(p,x,q,y)$, the projection $\pi(\xi)=(p,q)$
forgets the two directions. For $z$ on the product put
\[
 \begin{aligned}
 E_z(\xi)&=|\pi(\xi)-z|^2+\operatorname{dist}(T,\mathcal K_\xi)^2
             +\sum_{j=1}^7|[\Omega_1^{[j]},\Omega_2^{[j]}]|^2,\\
 L_z(\xi)&=1-E_z(\xi)/256 .
 \end{aligned}
\]
In bivector norm the compressed moments have length at most one,
so each bracket has length at most two. Since $|T|<10$ in Frobenius
norm, $E_z\le8+100+7\cdot4=136$ and $L_z\ge15/32$. Define
\begin{equation}\label{eq:frameaverage}
   A_N(z)=\frac{\int_{\mathcal F} A(\xi)L_z(\xi)^N\,d\xi}
               {\int_{\mathcal F} L_z(\xi)^N\,d\xi},
   \qquad N=1,2,\ldots .
\end{equation}
Both integrals are polynomials of degree at most $N$ on the
product since $|\pi(\xi)-z|^2=4-2\langle\pi(\xi),z\rangle$.

For $z\in\pi(\mathcal R)$ the unique zero of $E_z$ is nondegenerate.
Indeed the first two terms are squared norms of maps with no common
differential kernel. For the second map take the smooth projection
of $T$ onto $\mathcal K_\xi^\perp$, whose linearization at a zero
tests the twenty constant-rank conditions of \eqref{eq:15.1}.
Compactness and the implicit function theorem give a unique smooth
minimizer $\xi(z)$ near $\pi(\mathcal R)$.

Near it write $-\log L_z=m(z)+|v|^2$ by taking the positive square
root of the matrix in Taylor's integral remainder. Localize and set
$v=w/\sqrt N$. After removing $e^{-Nm(z)}N^{-\dim\mathcal F/2}$,
the omitted parts and their first two derivatives decay exponentially
by the strict gap. Differentiate at fixed $w$ under the Gaussian
majorant. The common positive density at zero cancels, giving local
$C^2$ convergence to $A(\xi(z))$. The minimizer recovers each frame
along its whole phase torus in $\mathcal R$, so a finite cover gives
the asserted uniform angular convergence.
\end{proof}

\subsection{Removing the horizontal planes}\label{sec:16}
Recall $u=p\cdot q$, $\nu=b/4$ and, for distinct primaries in
signed speeds, $\sigma=\widehat p\cdot \widehat q=tw$ and $S=(1+tw)(t-w)$. Let
$K_t$ consist of frames with $w=t\ge0$ passing the compression
tests. Denote the first summand in the lower bound \eqref{eq:10.2} by
\[
 q_{\rm H}=\frac b{280}\operatorname{dist}(T,\mathcal K)^2.
\]
Its zero set on $K_0$ is $\mathcal R$.

\paragraph{The radial term}
Use the fields $X,Y$ before the lower deformations. For the radial
perturbation $-w_HuC$ put
\[
 \begin{aligned}
 jC   &=(C,XC,YC,XYC),\\
 jC+s &=(C+s,XC,YC,XYC).
 \end{aligned}
\]
The prefix $j$ collects the value and three angular derivatives.
The shift $s$ is held fixed under these derivatives.
Equations \eqref{eq:radial} and \eqref{eq:10.2} give
the respective lower bounds
\begin{equation}\label{eq:16.1}
 \begin{aligned}
 Q(jC)&\quad\text{on commuting perpendicular flats},\\
 q_{\rm H}+Q(jC)&\quad\text{with the horizontal pair on }K_0 .
 \end{aligned}
\end{equation}
The term $-\tau uS$ replaces $jC$ by $jC+s$. For $w_H>0$
the prescribed shift is $s=\tau S/w_H$. In Section~\ref{sec:37.1}
we vary the coefficient $\varsigma=w_Hs$ independently of $w_H$.
Indeed the radial contribution to $K$ in Section~\ref{sec:12}
is $-2s_1s_2(C+s)\,du(U)$. Thus $\mathcal D K$ uses only $jC+s$,
and the acceleration variation uses only $C+s$. The normal Hessian
on the $48$-dimensional quotient is positive definite, so the
minimum \eqref{eq:schur} depends continuously on these four entries
near the horizontal frames in case $\mathrm D$. Angular entries
$w_H\tau S(j_{11},j_{12},j_{22})$ and a second tensor $w_H^2k$
contribute
\[
 sL+\mathcal D k,\qquad L=XYj_{12}-\tfrac12(Y^2 j_{11}+X^2 j_{22}).
\]

\paragraph{A correction on $\mathcal R$}
On $\mathcal R$ we take $j_{11}=j_{22}=0$ and seek $C$ and a
mixed coefficient $j_{12}$ for which minimizing over $s$ still
leaves a positive angular mean. Put
\[
 \begin{aligned}
 Z_1&=d_0-\ii d_1,&Z_2&=e_0-\ii e_1,\\
 Z_3&=f_{00}+f_{11}-\ii(f_{10}-f_{01}),&
 Z_4&=f_{00}-f_{11}+\ii(f_{10}+f_{01}).
 \end{aligned}
\]
These are multiples of $\epsilon_{2j-2}+i\epsilon_{2j-1}$ in the
frame of Section~\ref{sec:10.2}. The angular rotations multiply them
by phases with respective frequencies
\[
 (6+\nu,0),\quad(0,6+\nu),\quad(3,-3),\quad(-3,-3).
\]
Indeed the two circles rotate the primary axes at twice their speed
and act by the tensor product on the $f_{ij}$. The spin rotations
add $\nu$ on the corresponding primary planes. For the three
vectors of Section~\ref{sec:15} put $z_j(r)=Z_j\cdot r$ and
\[
 \begin{gathered}
 U(r)=z_1(r)\overline{z_3(r)}z_4(r),\qquad
 V(r)=z_2(r)z_3(r)z_4(r),\\
 j_*=\sum_{(m,n)\in\{(1,1),(1,2),(2,1)\}}
      \Re(U(r_{mn})^m)\,\Re(V(r_{mn})^n).
 \end{gathered}
\]
The two factors $U,V$ have angular frequencies $(\nu,0),(0,\nu)$.
Reversing the first circle conjugates $Z_1$ and interchanges $Z_3,Z_4$,
so it conjugates only $U$. Reversing the second conjugates $Z_2$
and sends $Z_3,Z_4$ to the conjugates in the reverse order,
conjugating only $V$. Thus $j_*$ is even under both reversals.
A summand vanishes identically on a flag precisely when $r_{mn}$
is orthogonal to one of the four rotation planes, a union of seven-dimensional
subspaces. The semialgebraic incidence for three vanishing summands
has dimension at most
\[
 \underbrace{25}_{\text{flags}}+\underbrace{(45-20)}_{B}
    +\underbrace{3\cdot7}_{r_{mn}}=71<72.
\]
The prime powers of Section~\ref{sec:15} avoid its projection for
large exponents. Since the summands have disjoint frequencies
$(\pm m\nu,\pm n\nu)$, at least one nonzero mode survives.

Put $a_Q=13/36$. Completing the square in \eqref{eq:radial} gives
\[
 \begin{aligned}
 \Phi_H(C,j_{12})&=\min_s\{Q(jC+s)+sXYj_{12}\}\\
                 &=Q(jC)-\frac{(2a_Q C+XYj_{12})^2}{4a_Q}.
 \end{aligned}
\]
For $j_{12}=j_*$ the subtracted square vanishes identically if
$C_*=-XYj_*/(2a_Q)=-(18/13)XYj_*$. This function is odd under
either reversal. Write brackets for phase means. Each character has
nonzero frequency in both variables, so $[C_*^2]>0$.
Orthogonality gives
\[
 [(XC_*)^2+(YC_*)^2]\le5\nu^2[C_*^2],\qquad
 [(XYC_*)^2]\le4\nu^4[C_*^2].
\]
Consequently
\[
 [\Phi_H(C_*,j_*)]\ge
 \left(a_Q-\tfrac{25}4\nu^2-\tfrac{25}9\nu^4\right)[C_*^2]>
 \tfrac13[C_*^2].
\]
Write $B=\Phi_H(C_*,j_*)=\sum_{\omega} B_\omega$ by grouping
the finitely many terms of the same angular frequency. Set
\[
             \psi_*=-2\sum_{\omega\ne0} B_\omega/|\omega|^2 .
\]
This is real and even under both reversals. All frequencies are integer multiples of the two independent
vectors $(\nu,0),(0,\nu)$, so the zero frequency is exactly the
constant term on the phase torus. The formula gives
$B-\tfrac12(X^2+Y^2)\psi_*=[B]$. Apply \eqref{eq:frameaverage}
componentwise to $C_* x\otimes y$, $j_*$ and $\psi_*$ to obtain
$C_H,j_H$ and the scalar multiplying $h_0$ in $k_H$. Near the
perpendicular locus apply $D_{pq}$ of Section~\ref{sec:1} to the tensor arguments.
On the phase tori this projection fixes $x,y$. For all sufficiently
large $N$ we have
\[
      \Phi_H(C_H,j_H)+\mathcal D k_H>\tfrac12[B]
      \quad\text{on }\mathcal R.
\]
This follows from Proposition~\ref{thm:15.1} and the strict
positivity of $[B]$ on this compact set.

\paragraph{Joining the estimates}
For $0<t<1$ the slopes $-t,1/t,1,-1$ are distinct. Each deletion
meets at most one surviving plane, rescaling both speeds by its
projected area and preserving perpendicularity. Thus the flag
test is independent of $t$. The first deletion costs seven conditions
if it kills a plane and six otherwise. Each loss with $k$ planes
remaining costs at least $2k-2$. Reaching one plane therefore
costs at least $\min(7+4+2,6+6+4+2)=13$ conditions. By the
two-weight formula these flags give the limits as $t\downarrow0$.
Their dimension is at most $32-13=19$, so the twenty equations
of \eqref{eq:15.1} exclude them for \eqref{eq:fixedT}. Compactness
bounds $q_{\rm H}$ away from zero on these limits.

Thus only two tests are needed to choose the integers in the
construction. Try $N_0\ge7$, $N\ge1$ in order of increasing sum,
breaking ties by $N_0$. Require $q_{\rm H}>0$ on the limiting flags and
$\Phi_H(C_H,j_H)+\mathcal D k_H>0$ on $\mathcal R$.
The preceding proof guarantees termination. For algebraic $b$
both tests are semialgebraic in the Clifford model of
Section~\ref{sec:10.2}. Indeed the limiting flags are obtained
by closure, and the integrands in \eqref{eq:frameaverage} are
polynomials in the moving frame. For the distance term use the
fixed twenty linear conditions in that frame. Each monomial can
be averaged by projecting a tensor power onto its fixed vectors,
the common kernel of the infinitesimal $\Spin(9)$ generators.
Thus the two tests involve only algebraic coefficients.

Now restrict \eqref{eq:schur} to the unit sphere in the horizontal
amplitude and the four radial entries. At the limiting flags the
difference from $\mathcal B$ is strictly positive by $q_{\rm H}>0$ and
\eqref{eq:radial}. By continuity and homogeneity, at unit horizontal
amplitude on $K_t$ for $0<t\le t_0$ with $t_0$ small, the lower
bound is
\begin{equation}\label{eq:16.2}
 m+\eta |jC|^2+\mathcal B(jC),\qquad
 Q(jC)-\mathcal B(jC)\ge |jC|^2/36.
\end{equation}
Here $m,\eta>0$. On a compact interval in $(0,\min(t_0,1/10))$,
Section~\ref{sec:22} supplies $C,L,k_I$ satisfying
\[
 \mathcal B(jC+s)+sL+\mathcal D k_I>0
 \qquad\text{for every }s.
\]
Increase $\lambda_H$ smoothly from zero to a large $R_H$ as a
function of $\sigma$. Keep the amplitude $w_H$ fixed and scale
$C,L$ by $\lambda_H$ and $k_I$ by $\lambda_H^2$.
Angular derivatives annihilate the cutoff and its
transverse derivative in the radial term multiplies $u$. The
homogenized inequality is positive on the unit circle in
$(s,\lambda_H)$, including $\lambda_H=0$ where it gives $s^2/3$.
Thus \eqref{eq:16.2} yields $m+\gamma(s^2+\lambda_H^2)$ with
$\gamma>0$.

At $\lambda_H=R_H$ cut off the horizontal pair by fixed functions
of $\sigma$. By polarization its contribution to \eqref{eq:schur}
is $O(1+|s|+R_H)$, dominated uniformly in $s$ by the remaining
$\gamma(s^2+R_H^2)$ from \eqref{eq:16.1} for large $R_H$.
Once the horizontal pair vanishes, we absorb $R_H$ into the
amplitude, which then decreases from $w_H R_H$ to $a$ as in
Section~\ref{sec:37.1}.

Finally add $\zeta_0 C_H,\zeta_0 j_H,\zeta_0^2 k_H$ with the
horizontal cutoffs. For small fixed $\zeta_0>0$ the preceding bounds
persist uniformly as $t\downarrow0$. On $K_0$ minimization gives
the lower bound
\[
 q_{\rm H}+\zeta_0^2\big(\Phi_H(C_H,j_H)+\mathcal D k_H\big).
\]
The expression in parentheses is positive on the zero set of $q_{\rm H}$.
Compactness therefore gives positivity on all of $K_0$ for small
$\zeta_0$. If $\mathcal R$ is empty, no such addition is needed.

\section{Hessians in the angular variables}\label{sec:transport}
At $0<t=w<1$ different frames over $(p,q)$ may induce different
angular derivatives. One tensor on the product must serve them all.
We study the measures annihilating these variations.

\subsection{Two linear tests for angular transport}\label{sec:17}
Take perpendicular points $p,q$ and split unit covectors $x,y$
with commuting tail compressions. For $t$ in a compact subinterval
of $(0,1)$ the signed speeds of $\Omega_1,\Omega_2$ and their
ratios are
\[
 \begin{gathered}
 (\omega_{1i})_{i=1}^4=(1,t,t,t),\qquad
 (\omega_{2i})_{i=1}^4=(-t,1,t,-t),\\
 (\lambda_i)_{i=1}^4=(\omega_{2i}/\omega_{1i})_{i=1}^4
   =(-t,1/t,1,-1).
 \end{gathered}
\]
In Section~\ref{sec:15} we identified horizontal frames under
reversal of either circle. Here we call a function or measure
\emph{even} if it is invariant under simultaneous reversal of $x,y$.
This reversal changes the signs of both developed fields $X,Y$.

\begin{proposition}\label{thm:17.1}
For sufficiently small $c\ge0$, let $\mu$ be a finite even positive
measure such that
\[
 \int\mathcal D k\,d\mu=0,\qquad
 \mathcal D k=XYk_{12}-\frac12(Y^2k_{11}+X^2k_{22}),
\]
for every smooth sphere tensor $k$ evaluated on the split covectors.
Then $\mu$ is invariant under both $X$ and $Y$.
\end{proposition}

We recover frames locally from the base up to simultaneous reversal.
A quadratic entry provides two linear factors to separate competing
lifts. Section~\ref{sec:17.3} then extends the Hessian equations
across boundaries of the local inverses.

Label the oriented moment planes $D_1,\ldots,D_4$, the first two
primary and the last two secondary. A projected plane is active
while it has rank two. By Section~\ref{sec:1} the distinct slopes
allow each deletion row to meet at most one active plane. Pairing
a remaining row with the projected axes equals pairing it with the
original axes. Call the first row meeting $D_i$ its pivot.
The conjugation rule preserves its index and label. Only earlier
stages act at a pivot in row $u$, all at the original speeds.
Thus the two coordinates rotate with fixed positive amplitude and
frequency vectors $\omega_i$ at the respective pivots, in label order,
\[
 (6+\nu_u,-t\nu_u),\quad (-t\nu_u,-6-\nu_u),\quad
 (3+t\nu_u,-3+t\nu_u),\quad (3-t\nu_u,3+t\nu_u),
\]
where $\nu_u=(b+c\sum_{1\le j\le7,\ j<u}\theta_j)/4<1$.
The four slopes belong respectively to $(-1/6,0)$, $(6,\infty)$,
$(-1,-1/2)$ and $(1,2)$. A pivot is regular when both
coordinates are nonzero. Failures lie
on countably many parallel lines per label in a flow rectangle.
Distinct slopes make simultaneous failures at most countable.

\subsubsection{The frame}\label{sec:17.1}
Recall $a\cdot\ell(U,V)=\ip{C_aU}{V}$. Let $A,B,C,D$ be unit vectors
in the weight planes $++++,+---,-++-,++-+$, respectively, and
$x_A,x_B,y_C,y_D$ their positive quarter turns. Then
\[
\begin{aligned}
 (p,x)&=\alpha(A,x_A)+\beta(B,x_B),&
 (q,y)&=\alpha(C,y_C)+\beta(D,y_D),\\
 \alpha&=\sqrt{(1+t)/2},&
 \beta&=\sqrt{(1-t)/2}.
\end{aligned}
\]
The Clifford products $I_i$ act by signed quarter turns, so
$x=I_1p$, $y=I_2q$. Inverting the weight matrix sends the velocities
$(3,3,0,0)$ and $(0,0,3,3)$ to $(3,0,3/2,-3/2)$ and
$(0,3,-3/2,-3/2)$, respectively.
Doubling and applying signs $(+,-,+,-)$ gives the frequencies
above before the spin deformations.

Choose the common unit kernel vector $K$ so that $C_K$ has signs
$(+,-,+,-)$ on the four weights, given by the products of their
signs. The map $a\mapsto C_a A$ takes $K^\perp$ isometrically onto
the negative eigenspace, and multiplication by an axis in $D_i$
changes only sign $i$ up to overall negation. Thus
\[
 (r_1,r_2,r_3,r_4)=(\ell(A,B),\ell(C,D),\ell(A,D),\ell(C,B))
\]
are real unit axes of the corresponding planes. Choose their
imaginary axes $v_i$ by $C_{r_i}C_{v_i}=(-1)^{i+1}I_i$.
With $\rho_t=2\alpha\beta=\sqrt{1-t^2}$ we have
\[
 \widehat p=tK+\rho_t r_1,\quad \widehat q=tK+\rho_t r_2,\quad 2\ell(p,q)=\rho_t(r_3+r_4).
\]
Commuting Clifford factors gives
\begin{align*}
 C_{v_1}A=C_{v_4}C&=-x_B,& C_{v_3}A=C_{v_2}C&=y_D,\\
 C_{v_1}B=C_{v_3}D&=-x_A,& C_{v_4}B=-C_{v_2}D&=-y_C .
\end{align*}
In particular $\ell(p,x)=-\rho_t v_1$, $\ell(q,y)=\rho_t v_2$.
On $V_0=\operatorname{span}(v_i)$ the skew pairings
$\ip{C_a A}{C_b C},\ip{C_a B}{C_b D}$ give quaternionic operators on $b$,
\[
 J_1(v_4,v_2)=(v_1,v_3),\qquad J_2(v_3,v_2)=(v_1,-v_4).
\]
Given $K$, the eigenprojections of $C_K$ recover $A,B,C,D$ and
hence both operators. One labeled imaginary line then determines
the frame up to reversal. A nonzero vector in the span
of two specified imaginary lines and its image under the operator
interchanging them determine their plane.

Set $q_0=\sqrt{1+t^2}$, $h=\rho_t/q_0$, $\kappa=t/q_0$ and
$k=\sqrt2\kappa$. From the base obtain $t=\sqrt{\widehat p\cdot \widehat q}$ and
\[
 \begin{gathered}
 d=(\widehat p-\widehat q)/(\sqrt2\rho_t),\qquad
 l=(\widehat p+\widehat q)/(\sqrt2 q_0),\\
 z=\sqrt2\ell(p,q)/\rho_t,\qquad H=(d,l,z)^\perp.
 \end{gathered}
\]
On $H$ define $J$ by $\ip a{Jb}=\sqrt2\ip{C_a q}{C_b p}/q_0$.
In a unitary frame $(a_1,a_2,w)$ of fixed complex volume we have
\begin{align*}
 K&=kl+hw,& r_i&=(\delta_i d+hl)/\sqrt2-\kappa w,
   &v_i&=a_i \quad(i=1,2),\\
 &&r_j&=(z+\epsilon_j Jw)/\sqrt2,&v_j&=Ja'_j \quad(j=3,4),
\end{align*}
\[
 a'_j=\sum_{i=1,2}L_{ij}a_i,\qquad
 L=\frac1{\sqrt2 q_0}\begin{pmatrix}1-t&1+t\\-1-t&1-t\end{pmatrix},
 \qquad \delta_1=\epsilon_3=1,\quad\delta_2=\epsilon_4=-1.
\]
Indeed the equations for $\widehat p,\widehat q$ give $w,r_1,r_2$. In the unscaled
pairing the second argument $K$ gives $\alpha\beta(r_3-r_4)$,
whereas $l$ gives zero on $H$ by skew-symmetry and $C_{\widehat p}p=p,C_{\widehat q}q=q$.
Thus $Jw=(r_3-r_4)/\sqrt2$. On $V_0$ the unscaled operator is
$-\alpha^2J_1-\beta^2J_2$, which gives $J^2=-I$ and the displayed
matrix $L$.

For the complex volume use Section~\ref{sec:15}. Put $u=a_1$,
$v=a_2$ and extend Clifford products and pairings complex bilinearly.
Then
\[
 \ip p{C_{u+\ii Ju}C_{v+\ii Jv}C_{w+\ii Jw}q}=2\sqrt2\,\ii\rho_t .
\]
Indeed denote the spinor basis in Section~\ref{sec:10.2} by $s_j$
and take $(A,B,C,D)=(s_{14},s_6,s_8,s_2)$ by Section~\ref{sec:4.1}.
Then $K=\epsilon_8,\ r_i=\epsilon_{2i-2},\
v_i=(-1)^{i+1}\epsilon_{2i-1}$. With
$w=(\rho_t K-t(r_1+r_2))/q_0$, direct multiplication in $\ip p{C_uC_vC_w q}$
after applying $J$ to any zero, one, two or three arguments gives
respectively $0,\rho_t/\sqrt2,0,-\rho_t/\sqrt2$.
By isotropy the product is alternating in the complexified axes.
It therefore transforms by the conjugate determinant, fixing the
complex volume.

Two independent vectors in $H_{\R}=\operatorname{span}_{\R}(a_1,a_2,w)$
determine this real form by unitary completion with the fixed volume,
hence the splitting
\[
 P=\langle d,l\rangle\oplus H_{\R},\qquad Q=\R z\oplus JH_{\R}.
\]
Likewise two vectors with known, complex linearly independent
coordinate columns determine the frame.

\subsubsection{Recovery of the angular directions}\label{sec:17.2}
The endomorphisms $\rho_{\rm sp}(\Omega_a)=\sum_i\omega_{ai} I_i$
are eight times the spin projections of $p\wedge x$ and $q\wedge y$
for $a=1,2$, respectively. In $(x_A,x_B)$ the weights give
\[
 \rho_{\rm sp}(\Omega_2)p=\binom{(1-t)\alpha}{-(1+t)\beta},\qquad
 C_{\widehat p}=\begin{pmatrix}t&-\rho_t\\-\rho_t&-t\end{pmatrix}.
\]
In $(y_C,y_D)$ the coordinates of $\rho_{\rm sp}(\Omega_1)q$ are
opposite and the matrix of $C_{\widehat q}$ is the same.
Multiplication gives
\[
 \begin{aligned}
 (C_{\widehat p}-(1-2t^2)\Id)\rho_{\rm sp}(\Omega_2)p&=2t(1-t^2)x,\\
 (C_{\widehat q}-(1-2t^2)\Id)\rho_{\rm sp}(\Omega_1)q&=-2t(1-t^2)y.
 \end{aligned}
\]
Since $0<t<1$, either covector is linear in the other with smooth
base coefficients. Thus any homogeneous quadratic in $x,y$ can be
prescribed in any one tensor slot, testing $X^2,XY,Y^2$ separately.

Write $e$ for the first row and $d_e=d\cdot e$, etc. Two kinds of
linear factors suffice.
\begin{itemize}
\item $e\cdot v_i$ vanishes on all first labels except $i$.
Each $v_i$ is linear by the formulas for $\ell(p,x),\ell(q,y),J,L$.
\item When labels $i,i'$ compete at $u$, use a nonzero component
of $(\Omega_2^{[j]}-\lambda_{i'}\Omega_1^{[j]})u$, where $j$
is the number of rows deleted before $u$.
It vanishes for $i'$. This works near a real first pivot since
$d_e$ or $z_e$ then identifies the block.
\end{itemize}

On a smooth inverse modulo reversal divide a test by the product
of two separating factors, squaring a single factor if needed.
Extend to the base and multiply back. Compactness excludes further
lifts locally. For a constrained inverse adjoin the constraint
functions to the projection. An injective differential gives a
local left inverse, evaluated at zero constraint values.

\paragraph{Null levels}
Every first-angle level has zero mass. To isolate a first label
use the invariant quadratic $\beta_i^2=|\pr_{D_i}e|^2$. Indeed
\begin{align*}
 \rho_t^2\beta_1^2
 &=(\widehat p\cdot e-tK_e)\big((\widehat p-\widehat q)\cdot e\big)
   +(e\cdot\ell(p,x))^2,\\
 K&=(\widehat p+\widehat x)/(2t),
\end{align*}
since $e$ meets at most one plane. Interchange the circles for
$\beta_2^2$. The sum and difference of $\beta_3^2,\beta_4^2$
follow from $|\Omega_1 e|^2$ and $\ip{\Omega_1 e}{\Omega_2 e}$. Constant terms are
homogenized by $|x|^2=1$. Thus $\beta_i^2\mu$ annihilates
angular Hessians of base functions. On this label the invariant
$\chi_e=K\cdot e$ equals $(\widehat q\cdot e)/t$ for label one, $(\widehat p\cdot e)/t$ for label
two and their common value otherwise. Condition on $t,\chi_e$
by smooth approximation, as for any invariant base data.
The real coordinate divided by $\sqrt{1-\chi_e^2}$ is $\cos\theta$.
Applying $X^2+Y^2$ to its Chebyshev polynomials gives
$-n^2|\omega_i|^2\cos(n\theta)$ for pivot frequency $\omega_i$.
Thus all nonconstant cosine moments vanish. By polynomial density
the cosine has the arcsine law, hence no atoms. Since $\beta_i^2$
is positive on this label, the same levels are null for $\mu$.

More generally a smooth base level $F=0$ has no mass where its
angular gradient is nonzero. Test the trace on a localized
$\eps^2\varphi(F/\eps)$ with $\varphi$ smooth of compact support
and $\varphi''(0)>0$. Bounded convergence leaves only
$\varphi''(0)|\nabla F|^2$ on the level, times the cutoff.
At a cosine extremum use $F=1-\cos^2\theta$ and
$\eps\varphi(F/\eps)$ with $\varphi'(0)>0$.
Here $|\nabla F|^2=O(F)$ controls the second derivative term
and the angular Laplacian of $F$ is positive on the level.

\subsubsection{Propagation of the Hessian equations}\label{sec:17.3}
Flow successively from a transversal by smooth extensions of $X,Y$.
Independence gives coordinates and reversing the flows gives product
charts also on invariant subsets. By commutation $X,Y$ act as the
rectangle derivatives. Disintegrate over transverse coordinates,
using total variation for a signed measure. Once all three entries
can be tested on frames, countably many dense tests give zero
distributional Hessian on almost every rectangle, hence an affine
density $a$. This passes to invariant restrictions. A relatively
closed null set meeting almost every rectangle countably is removable
by connectedness of its complement in each such rectangle.
Globally the integrals of translates are bounded affine functions
of time, hence constant. We may then subtract the invariant
restriction in all tests.

We next explain the passage across a smooth level of measure zero.
Let $n$ be the unit normal in the flow rectangle and let brackets
denote the difference of the traces from the two sides. Integrating
twice by parts gives the following boundary terms, integrated against
arclength and the transverse measure,
\begin{equation}\label{eq:17.1}
 -nn^t[a]\,\partial_n\psi\quad(\psi=0\text{ on level}),\qquad
 nn^t[\partial_n a]\psi\quad([a]=0).
\end{equation}
On fixed disks on either side the bulk $L^1$ norm of an affine
function bounds its traces and those of its derivatives locally.
Suppose the level is defined by a common regular base function $F$.
In \eqref{eq:17.1} use first $FL\psi$ and then $L\psi$, where $L$ is the product of
the separating factors and $\psi$ is an arbitrary smooth base
function. The pushforwards of the two boundary terms vanish in turn.
If the separated lift is essentially unique, its Borel inverse
therefore gives $[a]=[\partial_n a]=0$.

Up to three distinct normal lines can be separated, since their
matrices $nn^t$ are independent by the Vandermonde determinant.
Take densities of the projected measures relative to the sum of
their total variations and invert on the injective Borel pieces.
For one contracted equation a single noncharacteristic line suffices.
At a crossing take the defining equation of the other chart as $F$
if regular on the first. This kills the other contribution and gives
continuity of $a$. Two affine functions agreeing on a curved arc
coincide. For straight arcs with distinct normals use the second
boundary term as well.

\subsubsection{Two contacts}\label{sec:17.4}
Suppose the first pivot is primary or purely secondary. Let $u,v$
be the first primary and secondary pivots, with labels $i,j$,
respectively. Using the splitting of Section~\ref{sec:17.1}, write
\[
 u_P=\chi K+Ur_i+Va_i,\qquad v_Q=Rr_j+Tv_j,\qquad
 A=h\chi-\kappa U.
\]
The earlier row lies entirely in its indicated block. Taking
components and pairing the projections onto $H$ gives
\begin{equation}\label{eq:17.2}
 \begin{gathered}
 \sqrt2 d_u=\delta_iU,\quad l_u=k\chi+hU/\sqrt2,\quad \sqrt2 z_v=R,\\
 B(u,v)=\ip{u_H}{-Jv_H}=\epsilon_j AR/\sqrt2+L_{ij}VT .
 \end{gathered}
\end{equation}
Fix the first label. When the first imaginary coordinate is nonzero,
choose it positive by reversal and recover it by unit length. For
primary first the first nonzero pair $(R,B)$ detects $v$ and gives
$T$ for each $j$. For pure secondary first use
\[
 \left(d_u,B-\frac{\epsilon_j Rhl_u}{\sqrt2 k}\right).
\]
The subtraction cancels a pure kernel component, for which
$l_u=k\chi$, $A=h\chi$. Equation \eqref{eq:17.2} now gives
$\chi,U,V$ for each $i$. A second linear factor separates the
two possible labels.

The real directions $Aw+Va_i$ and $\epsilon_j Rw/\sqrt2+Ta'_j$
are independent since every entry of $L$ is nonzero, except at
$A=V=0$ with secondary first. If the splitting is known these
directions give the frame. Otherwise we recover the remaining
coordinates of the later row. The full columns are complex
independent since the first is real or purely imaginary.

\begin{itemize}
\item If $u$ precedes $v$, two independent earlier $H$ projections
give the splitting. Otherwise the other primary remains active,
being disjoint from $\langle d,l,u_H\rangle$ for $V\ne0$.
Thus $v_P\in\R K+D_i$ follows from $d,l$ and orthogonality to $u$.
This holds locally at constant rank. At rank loss the erased
vector of the other primary uses only rows meeting it while active.
These contacts persist, so the splitting is still known locally.
The detected secondary contact persists with both secondaries
active even if smaller earlier contacts appear.
\item If $v$ precedes $u$, treat primary indices in order, subtracting
each invariant restriction. Absence of earlier primary projections
is then closed and detection fixes the index locally. Read preceding
kernel coefficients from $l/k$. First treat the open set with one
nonzero coefficient, then its complement, invariant since preceding
generators kill $K$. In the earlier span eliminate the kernel component
using the nonzero coefficient if needed. Two independent remaining
$H$ projections give the splitting. Otherwise the other secondary
stays active, being disjoint from $\langle z,v_H\rangle$ for $T\ne0$.
Thus $z$ and orthogonality determine $u_Q\in D_j\cap v^\perp$.
\end{itemize}

\paragraph{Real first pivot}
We may discard simultaneous failures of regularity, which are null
and removable by Sections~\ref{sec:17.2} and~\ref{sec:17.3}. The
first $H$ projection determines $w,K$ except at a primary pole
$e=\pm\widehat p$ or $e=\pm\widehat q$. In this paragraph let $i$
denote the first label in either block and $j$ the first different label.
Earlier imaginary projections lie on $\R v_i$. Both coordinates of the $j$ pivot are
nonzero, so its $V_0$ projection and the quaternionic image of this
projection determine $\langle v_i,v_j\rangle$.

To check uniqueness, suppose another frame loses a plane of label
$m$ earlier. Intersection with the erased span forces $v'_m=\pm v_i$.
For $m=j$ this gives the same two-plane. Otherwise the same quaternionic
operator interchanges the complementary pair and the real and imaginary
$j$ components would lie in two active planes. The first complementary
pivot now determines its labeled imaginary line and hence the frame.
For an infinitesimal variation fixing the base, \eqref{eq:17.2}
fixes the first imaginary coordinate to first order since the opposite
one is nonzero. Thus $w$ is stationary, and the same projections
apply to first order by openness of the rank and nonvanishing
conditions. Only one separating factor is needed.

\paragraph{Primary first pole}
For a primary label $i\in\{1,2\}$ write $p_1=p$, $p_2=q$.
Take $e=\widehat{p_i}$ up to sign. The other choice would give
$|\chi_e|=1/t>1$, so both linear factors remain available. For the
boundary test of Section~\ref{sec:17.3} use a component of $e-\widehat{p_i}$
with nonzero angular derivative along the imaginary axis. The
untouched pivots are regular almost everywhere on this line.
In $e^\perp$ there is no kernel. Writing $i'=3-i$, the normalized
primary axes in order $i,i'$ are
\[
 \frac{-tD-w}{q_0},\qquad \frac{D-tw}{q_0},\qquad
 D=\frac{\widehat{p_{i'}}-t^2e}{\rho_t q_0}.
\]
The first nonzero $z$ component detects the first secondary pivot.
If it is the second row, use $D$ and its skew pairing with that row
to find the first projected primary. Otherwise the second row is
primary. We use one linear factor at each contact. The coefficients
of $D,w$ in both primary axes are nonzero and the earlier row is
pure. Hence we can again recover the two columns. Length determines
the first imaginary coordinate, the skew pairing determines the
other, and the splitting or orthogonality gives the remaining
coordinates. A real earlier row has label $i$ and determines $w$,
reducing to the real case with erased span $\langle K,r_i\rangle$.
This gives the uniqueness needed for the boundary tests.

\paragraph{Later primary pole}
Suppose $T\ne0$ and $A=V=0$. Then $u_P=\pm\gamma \widehat{p_i}$, where
$\gamma=|u_P|>0$ is given by the splitting or by
$\gamma^2=1-2z_u^2/T^2$. The other choice is excluded by
$|\chi'|=\gamma/t>\gamma$. If a preceding kernel coefficient is nonzero,
either the splitting gives $K$ or orthogonality gives $u_Q\ne0$.
In the latter case $u_H,v_H$ are complex linearly independent.
These are the ordinary local inverses already constructed.

Otherwise $\chi$ is invariant since the preceding generators kill
$K$. The pole is a straight level of measure zero, locally closed
since its norm is known. For the boundary test use $B$, whose
transverse derivative is $L_{ij}T\,\partial V\ne0$. Take the first
later row with primary block independent of $\widehat{p_i}$. If the splitting
is known, so is this index, and a block entirely in the kernel
determines $K$. Without the splitting we have $u_Q=0$ unless the
ordinary inverse already applies. Thus the next nonzero primary
block is detected as before, and orthogonality excludes a block
entirely in the kernel. An earlier loss of the other secondary would
give the splitting from the additional erased pure secondary rows.
Both primaries remain active since the erased primary line has a
nonzero kernel component. The two columns therefore determine the
frame for either label, since proportionality to $\widehat{p_{i'}}$ would
give another nonregular pivot. Use one linear factor at the first
pivot and one at this later contact. Before subtracting each index
we extend across $T=0$ by the real inverse.

\subsubsection{A mixed secondary plane or a kernel direction at the first step}\label{sec:17.5}
Suppose $e=\chi_e K+R_e r_j+T_e v_j$ with $0<|\chi_e|<1$.
Separate the first label and localize in $\chi_e$. Deletion leaves
no kernel, so the second row $b_2$ lies in an untouched plane or
in $(\R K+D_j)\cap e^\perp$.

If $b_2$ is purely primary, the Hopf coordinates identify its label
unless it is imaginary. In that case the absolute pairing
$|T_eL_{ij}|$ distinguishes the labels when $T_e\ne0$ and excludes
secondary choices with vanishing kernel and real coordinates and
zero pairing. If $b_2$ is secondary, we know its kernel and real
coefficients. A nonzero kernel coefficient forces the same label.
Otherwise
\[
 B(e,b_2)=h\chi_e\epsilon_m R_{b_2}/\sqrt2
\]
determines the label $m$ unless $R_{b_2}=0$, in which case $m=j$
requires $T_e=0$. Thus the untouched branches are isolated away
from simultaneous exceptions. These are removable by the first
angle test or its localized version at an extremum. For reconstruction
we may delete the untouched row first, since it misses $K,D_j$ and
preserves compression. Apply the corresponding inverse with the
remaining linear factor. A pure primary cannot be a pole here,
and the kernel component of $e$ excludes the exceptional later
pole. We use the actual row order for the frequencies and subtract
these invariant branches.

For equal labels, orthogonality gives the product of the imaginary
coordinates. Unless both vanish, this determines them smoothly up
to simultaneous sign. Their complex columns in $w,a'_j$ are
independent, since proportionality would be real and give proportional
rows. If both vanish, the erased span is $\langle K,r_j\rangle$ with
known axes. An infinitesimal variation fixing the base satisfies
\[
 (h\chi_b+\ii\epsilon_j R_b/\sqrt2)\dot w
       +\ii\dot T_b a'_j=0,\qquad b=e,b_2.
\]
Real independence of the coefficients gives
$\dot w=\dot T_e=\dot T_{b_2}=0$. The argument for a real first
pivot now applies with the same removable exceptions.

Finally subtract the restrictions for which $e$ is outside the
kernel. At $e=\pm K$ all real axes are known. If the pure second
row is nonreal, the factor $b_2\cdot v_i$ selects its label and
the row gives its imaginary line. For a real row the label is
known and we use the real case. The first angle test applied to
$b_2$ removes simultaneous exceptions. This proves
Proposition~\ref{thm:17.1}.\qed

\subsection{Scalar tests on angular tori}\label{sec:18}
For Section~\ref{sec:19} we need Hessian tests on base functions
alone, without the linear factors. Set $c=0$ and $\nu=b/4$.
Represent the pivot frequencies by complex numbers. With
$z_P=6+\nu-\ii t\nu$ and $z_S=3+\ii t\nu$, they are
\[
 (\omega_i)_{i=1}^4=(z_P,-\ii z_P,(1-\ii)z_S,(1+\ii)z_S).
\]
A nonzero integer relation would give $z_S/z_P\in\mathbb Q(\ii)$,
hence $z_S/(z_P+z_S)\in\mathbb Q(\ii)$. Its real part
$3/(9+\nu)$ is irrational. Thus the flow is dense on each phase torus and
every even invariant probability $\mu$ disintegrates into Haar
measures there, allowing a finite cover.

Let $a\in L^2(\mu)$ be even and suppose that $a\mu$ annihilates
the three Hessian entries of every smooth base function. By smooth
approximation and a countable family of local tests we may condition
on $t$, auxiliary parameters and invariant base observations.
At a unique smooth inverse the argument of Section~\ref{sec:17.3}
applies without separating factors. Closed exceptional sets imposing
two independent angular conditions are removable. Indeed, on each
torus such semialgebraic sets have dimension at most two. Applying
Sard's theorem on smooth strata to the projection onto the two
transverse coordinates leaves at most countably many points on
almost every flow rectangle.

\paragraph{Crossings}
Compare two inverses from Section~\ref{sec:17.4}, writing
\[
 (U,V)=\beta(\cos\theta,\sin\theta),\quad
 (R,T)=\zeta(\cos\varphi,\sin\varphi),\quad \gamma^2=\chi^2+\beta^2.
\]
Here $\beta,\zeta,\chi$ are constant on each torus. Assume
$Ul_uVT\ne0$, equal pivot indices and nonzero competing imaginary
coordinates. The norms $\gamma,\zeta$ must have smooth formulas
common to the two local tori or agreeing at their crossings.
If the primary label $i$ changes, the
equations for $d_u,l_u$ and the norm give
\[
 \begin{gathered}
 U'=-U,\quad\chi'=\chi+\rho_t U/t,\quad A'-A=q_0 U/t,\\
 A'+A=\sqrt2\rho_t l_u/t,\qquad (V')^2=\beta^2-2\chi\rho_t U/t-U^2/t^2.
 \end{gathered}
\]
Denote the last right hand side by $P(\theta)$. It is negative
near the endpoint $U=\pm\beta$ with $\chi U\ge0$.
An equation $aV'=b$ with real analytic coefficients on the circle
and $a\not\equiv0$ can therefore hold at only finitely many angles.
Indeed its square gives $a^2P=b^2$, which cannot be an identity
by the sign of $P$.

By \eqref{eq:17.2} each candidate predicts $B/\zeta$ as the
scalar product of $(\cos\varphi,\sin\varphi)$ with
$(\epsilon_j A/\sqrt2,\pm L_{ij}V)$ or its primed analogue.
Only one sign is possible per label pair. Three equal predictions
force collinearity. Two share a primary label and must have
distinct first coordinates, since the second coordinates have
different magnitudes and $T\ne0$. Expanding the determinant gives
a linear relation in $V,V'$ with analytic coefficients and nonzero
coefficient of the unpaired root. By the sign argument this leaves
finitely many $\theta$. Each difference is a nontrivial sinusoid
in $\varphi$ with simple zeros, hence only finitely many pairs.

At a double point use $B$ minus the smooth prediction as the chart
equation. If the primary changes, a straight segment
$\varphi=r\theta+r_0$ would contradict the same sign argument on
$\R$, since the coefficient of $V'$ is proportional to the nonzero
$\sin\varphi$. Otherwise take $V$ alike on the branches and put
$T'=sT$, $s=\pm1$, in passing from label three to four.
Set $b_0=\sqrt2 h\chi/\beta$ and $D=L_{i3}-sL_{i4}\ne k$,
where $k=\sqrt2\kappa$ as in Section~\ref{sec:17.1}.
Equality and its slope are
\[
 \begin{gathered}
 (b_0-k\cos\theta)\cos\varphi+D\sin\theta\sin\varphi=0,\\
 \frac{d\varphi}{d\theta}=
 \frac{D(b_0\cos\theta-k)}{(b_0-k\cos\theta)^2+D^2\sin^2\theta}.
 \end{gathered}
\]
A constant slope $r$ is nonzero. Comparing coefficients of
$\cos^2\theta$ gives $D^2=k^2$, hence $D=-k$ and $s=\delta_i$.
If $b_0=0$ then $r=1$, and otherwise the linear term gives $r=1/2$.
The two normals $\omega_3-r\omega_i$ and $s\omega_4-r\omega_i$
have determinant, up to sign,
\[
 18+2(t\nu)^2-6r(6+\nu)+2r(t\nu)^2<0.
\]
Indeed the expression is decreasing in $r$ and at $r=1/2$ equals
$3\big((t\nu)^2-\nu\big)<0$. The normals are distinct, so the boundary
argument of Section~\ref{sec:17.3} applies also at these crossings.

\subsection{Approximation by angular Hessians}\label{sec:19}
\begin{theorem}\label{thm:19.1}
Let $C$ be a continuous even function on the compact family of
Section~\ref{sec:18}. Suppose each nonzero frequency of $C$ is
transverse to both primary frequency vectors. For every $\eps>0$
there exist polynomials $\psi_1,\psi_2,\psi_3$ in the base coordinates
and auxiliary parameters such that on every torus
\[
 \overline{|C-\bar C-J|^2}<\eps,\qquad
 J=X^2\psi_1+XY\psi_2+Y^2\psi_3 .
\]
The bar denotes the torus mean.
\end{theorem}
\begin{proof}
If the conclusion fails, apply Lemma~\ref{lem:separate} to
$\eps-\overline{|C-\bar C-J|^2}$, concave in the polynomial triple.
The frame formulas give continuity of the averages. Averaging
the resulting measure over tori and reversal gives an even
invariant probability $\mu$ with $\inf_J\|C-\bar C-J\|_2^2\ge\eps$.

Let $a$ be the residual after orthogonal projection of $C-\bar C$
onto the closed span of the $J$ in even $L^2(\mu)$. Smooth extension
and $C^2$ polynomial approximation on a box show that $a\mu$
annihilates all three smooth base tests of Section~\ref{sec:18}.
With $T_i=\omega_i^\perp\cdot(X,Y)$ it suffices to prove
$T_1T_2a=0$ distributionally on almost every torus. Then $a$ has
only frequencies parallel to a primary vector, so transversality
gives $\|a\|_2^2=\ip a{C-\bar C}=0$, a contradiction.

On any torus the frame equations off finitely many levels of
primary angle $i$ suffice. Cut off near these levels by functions
of that angle. Since $T_i$ kills the cutoffs, bounded convergence
gives $T_i^2a=0$ globally, hence $T_i a=0$ by Fourier expansion.

\paragraph{Primary first}
First suppose the primary pivot comes first. Exclude the levels
$d_el_e=0$ and the zeros of either candidate for $V^2$. These are
finitely many first angles since
$V^2=1-2d_e^2-(l_e-h\delta_i d_e)^2/k^2$
is nonconstant in the first cosine for either label. On the remaining open set treat opposite
contacts in increasing order, subtracting each restriction after
proving its equations. Detection by $(R,B)$ fixes the index locally
on the closed family still under consideration. Here $\gamma=1$.
Two independent earlier $H$ projections give the splitting and
$\zeta$. Otherwise Section~\ref{sec:17.4} gives $v_P$ for each
fixed $i$. If $i$ changes and $v$ is the second row, at least one
candidate for the first kernel coefficient is nonzero, forcing $v$
to be purely secondary on that branch. Then $d_v=l_v=0$ and
orthogonality imply purity on both tori.

If rows intervene, collinearity already imposes one primary angle
condition. Indeed row two either meets the other primary at a real
coordinate or satisfies
\[
 h(\chi V_2-\chi_2V)=\kappa(UV_2-U_2V).
\]
This equates a sinusoid to a constant and is an identity only if
all minors vanish. Changing $i$ now imposes another angular
condition, since
\[
 ((\epsilon_j A-\epsilon_{j'} A')R/\sqrt2+L_{ij}VT)^2
 =L_{i'j'}^2(V')^2((\zeta')^2-R^2).
\]
Here the alternative norm depends only on primary angles and the
$RT$ coefficient is nonzero. With a common norm, $T=0$ implies
$T'=0$, so competition requires $A=\pm A'$ or $A=0$, again imposing
another condition. The remaining crossings are covered by
Section~\ref{sec:18} and the inverse obtained from the two columns.

\paragraph{Secondary first}
We may now subtract the primary restrictions from the $T_1T_2$
equation and condition on $\chi_e=l_e/k$. Off $z_e=0$ all three
equations remain available, since a primary first row has $z_e=0$.
We seek the equations on the frames away from $V=0$. At $c=0$
reordering the initial rows or changing their basis preserves the
later compressions and the fields.

If $\chi_e=0$ take $v=e$. If $0<|\chi_e|<1$ denote the second row
by $b$. When $d_b\ne0$ interchange the rows and use the primary case.
Here $l_b=h\delta_i d_b$ fixes $i$ and $A=-\kappa U\ne0$,
so no alternative primary root need be excluded. At $V=0$ we have
$R\ne0$ off a second angle condition. Then $B$ fixes $j$ and
the real-row inverse applies. If $b$ is primary with $d_b=0$, then
$|B(b,e)|=|L_{ij}T_e|\ne0$ off a second angular condition. This
fixes $j$ and the relative sign for each $i$, and excludes secondary
competitors with $l_b=z_b=0$ and zero pairing. The boundary test
with $d_b$ separates the two primary normals.

Use a cutoff supported in $|d_b|<1/2$ and equal to one near zero.
It misses $V=0$ for primary $b$ and thus isolates the secondary
rows $b$ in all three equations. Condition on $\chi_b=l_b/k$
and replace $(e,b)$ by the normalized orthogonal rows
$\chi_e b-\chi_b e,\ \chi_e e+\chi_b b$. The first, $v$, is pure
secondary since $\chi_b\ne0$ forces a common label. The complementary
row misses both primaries and all later compressions are unchanged.

\paragraph{Pure secondary pivot}
Consider the primary indices $u$ successively, conditioning on the
preceding kernel coefficients $l/k$, which are constant in the
absence of primary contacts. Work first off $z_e z_v V=0$.
A later competing index requires
\[
 U=0,\qquad L_{ij}VT=(\epsilon_{j'}-\epsilon_j)h\chi R/\sqrt2.
\]
This imposes two angular conditions. Elsewhere compactness fixes the
index locally. If $T\ne0$, the norm $\gamma$ follows from the
splitting or from $\gamma^2=1-2z_u^2/T^2$.

At $U=0$ with $l_u\ne0$ we have $A'=A\ne0$ and $|V'|=|V|$.
Changing $i$ alone is impossible, while changing $j$ imposes
another angular condition. A competitor with $V'=0$ also costs
two angles by the quadratic equation for $(V')^2$ and the
nontrivial linear equation in $R,T$. At $l_u=0$ we have $A'=-A$
and $|V'|=|V|$. Changing $j$ alone costs another angle. Apply
the boundary test with $l_u$ and the two primary normals. The level
is regular since $V\ne0$, and the norm locally excludes $V'=0$.
Finally, at $T=0$ we may take $UV\ne0$ away from a second angular
condition. Competition requires $A=0$ or $A=\pm A'$, also a second
condition. Here we use the inverse for a real pivot. At all other
crossings Section~\ref{sec:18} applies.

At $z_v=0$ we may assume $d_uV\ne0$ away from a second condition,
which excludes later indices. In this case
\[
 B^2=L_{ij}^2\left(\gamma^2-2d_u^2-
                   \frac{(l_u-h\delta_i d_u)^2}{k^2}\right).
\]
If the magnitudes of $L_{ij}$ differ, evaluation at $U=0$ gives
different functions of the primary angle since the parentheses
then have the same positive value for either $i$. Equal magnitudes with
changed labels require $l_ud_u=0$. Thus the lift is essentially
unique. Use the boundary test with $z_v$ where $z_e\ne0$.

To pass to later indices take a smooth cutoff in $|d_u|<\eps$
equal to one near zero. It preserves the later tori and misses
$V=0$ on current tori with $\beta>\sqrt2\eps$, so these contribute
zero. On the other current tori the bound on $\beta$ keeps the
first two angular derivatives of the cutoff uniformly bounded.
Their contributions tend to zero by integrability.

\paragraph{The level $z_e=0$}
We now compare the endpoint traces. Discarding null sets on each
side, we may take the other angles generic. By reversal write
$e=\chi_eK+\beta_e v_j$ with $\beta_e=\sqrt{1-\chi_e^2}$.
The first nonzero $d_u$ fixes the primary index. For $\chi_e=0$
the preceding argument at $z_v=0$ applies. Otherwise a primary
second row $b$ is recognized by $d_b\ne0$. The Hopf coordinates
fix $i$ and $B(b,e)=L_{ij}V\beta_e$ fixes $j$ and the relative sign.

For a secondary $b$ with distinct label we have $\chi_b=0$ and
generically $0<|\sqrt2z_b|<1$. A common label with $\chi_b=0$
would force $|\sqrt2z_b|=1$. In the distinct case the angle of $b$
and the primary angles remain independent, so the sinusoid comparison
with $v=b$ gives uniqueness. For a common label orthogonality gives
$T_b=-\chi_e\chi_b/\beta_e$. If $R_b\ne0$, the equation
$B(e,b)=h\chi_e\epsilon_jR_b/\sqrt2$ fixes $j$ and the columns
are independent. Otherwise we again apply the argument at $z_v=0$.

For primary label $i$ put $i'=3-i$. Along almost every $T_i$ line
the primary cuts are stationary, so $a$ is affine between consecutive
endpoints. The intervals have length $\pi/|\det(\omega_i,\omega_j)|$.
The bulk $L^2$ norm therefore controls $a,T_i a$ and their traces
uniformly. Test the $T_iT_{i'}$ equation with
$z_e\eta(z_e/\eps)\psi$, where $\eta$ is a bump function equal to one
near zero and $\psi$ is an arbitrary smooth base function.
Integrating once in $T_i$, the first derivatives in the bulk are
bounded and tend to zero almost everywhere. The remaining boundary
term is $[a](T_{i'}z_e)\psi$ up to a nonzero speed factor. Essential
uniqueness gives $[a]=0$.

Next test with $\eta(z_e/\eps)\psi$. The term containing
$T_{i'}\psi$ tends to zero. For the other term use
\[
 T_{i'}\eta=
 \frac{\det(\omega_{i'},\omega_j)}{\det(\omega_i,\omega_j)}T_i\eta
\]
and integrate in $T_i$ once more to obtain $[T_i a]=0$. Reversal
changes the signs of $[a]$ and $T_{i'}z_e$ together and preserves
$[T_i a]$. Hence $T_i^2a=0$ globally on these tori and $T_i a=0$.

\paragraph{Kernel first}
Contract the original Hessian equations with symmetric matrices
perpendicular to $\omega_2\omega_2^t$. This eliminates first label
two by $T_2a=0$. Localize smoothly in $(\widehat q\cdot e)/t$ near $\{\pm1\}$.
On the remaining rows this is the invariant $\chi_e$, so the limit
isolates $e=\pm K$. Interchanging the primary labels gives the
other hyperplane of contractions. The two hyperplanes span all
symmetric matrices. Thus we have all three equations on the kernel
restriction. Interchange the first two rows and apply the pure cases since
the new first row lies in a single plane and $c=0$.
This proves the claim and the theorem.
\end{proof}

In Section~\ref{sec:20} we convert the coefficients
$(\psi_1,\psi_2,\psi_3)$ of the derivatives $X^2,XY,Y^2$ into the
three entries of an angular correction in the order $11,12,22$.

\section{The curvature estimate at positive speeds}\label{sec:variance}
The mixed entry need only recover part of its torus variance to
control the free scalar shift $s$.

\subsection{One sixth of the variance}\label{sec:20}
On the compact family of Section~\ref{sec:17}, allow a compact
auxiliary parameter. Write $X_c,Y_c$ for the angular fields at
compression time $c$, so $X_0,Y_0$ are the fields of
Theorem~\ref{thm:19.1}. For an ordered triple of base functions
$\boldsymbol{j}=(j_{11},j_{12},j_{22})$ put
\[
 L_c\boldsymbol{j}=-\tfrac12 X_c^2 j_{22}+X_cY_c j_{12}-\tfrac12 Y_c^2 j_{11}.
\]
We write $\mathcal D_c k$ for this expression applied to the entries
of a sphere tensor $k$ evaluated on the split frame. The conversion
to the fields $P=X+Y$ and $V=X-Y$ is given in
\eqref{eq:angular-conversion}.
To realize $sL_c\boldsymbol{j}$ at nearby independent positive speeds,
multiply $j_{11},j_{12},j_{22}$ respectively by
\[
 \frac{1+\sigma}{\sqrt\sigma}\big((1-\sigma)|x|^2-|\Omega_1 \widehat p|^2\big),\quad S,\quad
 \frac{1+\sigma}{\sqrt\sigma}\big(|\Omega_2 \widehat q|^2-(1-\sigma)|y|^2\big).
\]
On unit covectors $\sigma=tw$, $|\Omega_1\widehat p|^2=1-t^2$
and $|\Omega_2\widehat q|^2=1-w^2$. Thus the three entries of the
signed tensor $B$ are
\[
 S\big(tj_{11}/\sqrt{\sigma},\, j_{12},\, wj_{22}/\sqrt{\sigma}\big).
\]
The weights are constant under all angular rotations, including the
lower ones. At $t=w>0$ the triple in parentheses is $\boldsymbol{j}$.
At zero speed Section~\ref{sec:16} supplies the mixed entry separately.

Evaluate $jC$ using $X_c,Y_c$, holding the shift $s$ fixed under
angular differentiation. The quadratic form in \eqref{eq:6.2} gives
\[
 \begin{aligned}
 G_c(C+s)&=\mathcal B(jC+s)=\tfrac13(C+s)^2-\mathcal E_c(C),\\
 \mathcal E_c(C)&=\tfrac43\big((X_cC)^2+(Y_cC)^2\big)+\frac34(X_cY_cC)^2 .
 \end{aligned}
\]
\begin{proposition}\label{thm:20.1}
Let $C$ be smooth and even. At $c=0$ suppose that every nonzero
frequency $(\lambda,\eta)$ of $C$ is transverse to both primaries
and satisfies $\lambda^2+\eta^2\le10\nu^2$. Suppose also that
$V_\mu=\|C-\bar C\|_{L^2(\mu)}^2$ has a uniform positive lower
bound on weak limits of even invariant probabilities as $c\downarrow0$.
Then there are a polynomial triple $\boldsymbol{j}$, a constant $d>0$ and smooth
sphere tensors $k_c$ such that, with $J_c=-\tfrac32 L_c\boldsymbol{j}$,
\begin{align}
 \int(2CJ_0-J_0^2)\,d\mu&>V_\mu/6 &&\text{on every such limit},\label{eq:20.1}\\
 G_c(C+s)+sL_c\boldsymbol{j}+\mathcal D_c k_c&>d(1+s^2) &&(s\in\R,\ c>0\text{ small}).\label{eq:20.2}
\end{align}
If the variance is bounded below by a positive constant on every
torus at $c=0$, we may include $c=0$ in \eqref{eq:20.2}.
\end{proposition}
\begin{proof}
Complete the square in the free shift,
\[
 \begin{aligned}
 G_c(C+s)+sL_c\boldsymbol{j}&=\tfrac13(s+C-J_c)^2+H_c,\\
 H_c&=\tfrac13(2CJ_c-J_c^2)-\mathcal E_c(C).
 \end{aligned}
\]
It suffices to make the integral of $H_0$ uniformly positive on
the limiting probabilities, invariant by convergence of the flows
on bounded time intervals. Since $\lambda^2\eta^2\le25\nu^4$,
Parseval's identity and $\nu<1/16$ give
\[
 \int\mathcal E_0(C)\,d\mu
 \le\tfrac43(10\nu^2+25\nu^4)V_\mu<V_\mu/18 .
\]
Apply Theorem~\ref{thm:19.1} with tolerance below half the variance
lower bound. Convert its three polynomials to tensor entries by
\[
 \begin{aligned}
 \boldsymbol{j}&=\tfrac23(2\psi_3,-\psi_2,2\psi_1),\\
 J_0=-\tfrac32 L_0\boldsymbol{j}&=X_0^2\psi_1+X_0Y_0\psi_2+Y_0^2\psi_3 .
 \end{aligned}
\]
Thus $J_0$ is the approximant $J$ of Theorem~\ref{thm:19.1}.
Its torus mean is zero, giving
\[
 \int(2CJ_0-J_0^2)\,d\mu
 =V_\mu-\|C-\bar C-J_0\|_2^2>V_\mu/2 .
\]
This proves \eqref{eq:20.1} and gives $\int H_0\,d\mu>V_\mu/9$.

By compactness $\int H_c\,d\mu_c\ge m>0$ for all even invariant
probabilities at sufficiently small $c$. If the variance bound
holds on every torus, the same argument includes $c=0$.
Proposition~\ref{thm:17.1} makes any probability annihilating tensor
variations invariant after symmetrization. Since $H_c$ is even,
Lemma~\ref{lem:separate} gives $k_c$ with $H_c+\mathcal D_ck_c>m/2$.
Uniform boundedness of $C-J_c$ and
$s^2\le2(s+C-J_c)^2+2(C-J_c)^2$ now give \eqref{eq:20.2}.
\end{proof}

\paragraph{Choosing both polynomials}
Two applications of \eqref{eq:choice} give the coefficients.
First list the Hessians $J_1,\ldots,J_N$ of the scalar monomial
triples up to a fixed degree. On each torus take the Gram matrix
$G$ of $C-\bar C,J_1,\ldots,J_N$ in the mean square norm.
For the coefficients $x$ of the approximant impose
\[
 \sqrt{\eps}-v^t G^{1/2}\binom{1}{-x}>0,\qquad v\in S^N .
\]
Maximizing the second term over $v$ gives exactly the norm of
the residual in Theorem~\ref{thm:19.1}. These affine inequalities
work also when $G$ is singular. Increase the degree until the
projection is nonzero, and recover $\boldsymbol{j}$ by the rescaling above.

For fixed $\boldsymbol{j}$ the square completion reduces the second choice to
the affine inequalities $H_c+\mathcal D_c k_c>m/2$ without a shift
variable. The strict margin permits $C^2$ polynomial approximation in
ambient coordinates. Increase the degree until the projection in
\eqref{eq:choice} is nonzero.

\subsection{The three-form at positive speeds}\label{sec:21}
For the three-form $T^{[1]}$ of Section~\ref{sec:8} use the Clifford
operator
\[
 H=\sum_{i<j<k}T^{[1]}_{ijk}C_iC_jC_k.
\]
Set
\[
 \begin{aligned}
 W_H(p,x)&=\ell(p,Hx)+\ell(x,Hp),\\
 L_H&=\ip{\Omega_2 \widehat p}{W_H(p,x)}+\ip{\Omega_1 \widehat q}{W_H(q,y)} .
 \end{aligned}
\]
This mixed entry is smooth through the vertical end.
\begin{proposition}\label{thm:21.1}
Suppose the compressions of $(1,t,t,t)$ and $(-w,1,w,-w)$
commute, where $t,w\in[a_*,1]$ and $a_*>0$. Then $L_H$ has mean
zero for all sufficiently small $c\ge0$. Moreover, for all sufficiently
small $c>0$ and all $s\in\R$,
\[
 \av G_c(L_H+s)\ge s^2/3+d_{a_*}(1-tw),
\]
where $d_{a_*}>0$ is independent of $c$.
\end{proposition}
\begin{proof}
Use Section~\ref{sec:17.1} with speed $t$ on the first pair and
$w$ on the second. The individual lengths are
$\rho_t=\sqrt{1-t^2}=2\alpha\beta$ and $\rho_w=\sqrt{1-w^2}$.
On the commuting comparison with distinct primary planes,
\[
 r^2=2(1-tw),\qquad r^2-(\rho_t^2+\rho_w^2)=(t-w)^2 .
\]
In particular $r=\sqrt2\,\rho_t$ when $t=w$.
Projection to the negative eigenspace of $C_{\widehat p}$ gives
$C_{\Omega_1 \widehat p}p=(x-C_{\widehat p}x)/2$. Thus
\[
 C_{\Omega_1 \widehat p}p=\rho_t(\alpha x_B+\beta x_A),\qquad
 C_{\Omega_1 \widehat p}x=\rho_t(\alpha B+\beta A).
\]
By skew-symmetry, denoting terms involving both weights by a subscript,
\[
 \ip{\Omega_1 \widehat p}{W_H}=t\rho_t(\ip{x_B}{Hx_A}+\ip B{HA}),\qquad
 \ip{Hp}x_{\rm cross}=\alpha\beta(\ip{HA}{x_B}+\ip{HB}{x_A}).
\]
A Clifford triple joining these weights flips either plane one
alone or its three complementary planes. In the first case the
triple anticommutes with $I_1$ and the two terms in each sum cancel.
In the second it commutes with $I_1$ and the terms agree. The same
argument applies to the other pair using $I_2$. A product of
complementary unit axes is an isometry of the corresponding weight
spaces. Replacing $r_i$ by $v_i$ multiplies the complex coefficient
by $\ii$ times the weight sign and $(-1)^{i+1}$. We therefore set
$z_i=(r_i+\ii v_i)/\sqrt2$ and consider
\[
 U=\overline z_1\wedge z_3\wedge z_4,\qquad V=\overline z_2\wedge z_3\wedge\overline z_4 .
\]
Since $\Omega_2 \widehat p=-w\Omega_1 \widehat p$ and $\Omega_1 \widehat q=t\Omega_2 \widehat q$, the two summands in $L_H$ are real
parts of $T^{[1]}(V),T^{[1]}(U)$ with phase factors and respective amplitudes
$2^{5/2}tw\rho_t,2^{5/2}tw\rho_w$. The factor $2^{5/2}$ comes
from the two equal terms and the three factors of $\sqrt2$. The
cross terms in the second identity use the same evaluations with
a phase shift of $\pi/2$. The diagonal terms are constant at $c=0$.

The full circle rotations cancel in the weight differences.
Subtracting the weight signs and multiplying the moment columns by
$b/8$ gives the frequencies
\[
 \phi=\nu(3t,1),\qquad \theta=\nu(-1,3w).
\]
Lower rotations add finitely many frequencies displaced in either
coordinate by at most $3c\sum_j\theta_j/4$. For
$c\sum_j\theta_j\le\nu/100$ the four bands about
$\pm\phi,\pm\theta$ are disjoint and avoid zero, giving zero mean.
In suitable order the absolute coordinates are at most
$3.008\nu,1.008\nu$, so the multiplier in $G_c$ is at least
\[
 \frac{1-4(\lambda^2+\mu^2+\lambda^2\mu^2)}3>\frac14
 \qquad(\nu<1/16).
\]
By Section~\ref{sec:8.2} the moving wedge evaluations have uniformly
positive mean square. Taking real parts halves it since conjugate
bands are disjoint. Orthogonality, $tw\ge a_*^2$ and
$\rho_t^2+\rho_w^2\ge1-tw$ give the bound.
\end{proof}

For $w=t\in[a_*,1)$ both frequencies have squared length
$(1+9t^2)\nu^2$. Their direction modulo $\pi/2$ is
$-\arctan(3t)$, distinct from the primary direction
$-\arctan(t\nu/(6+\nu))$. Averaging Proposition~\ref{thm:21.1}
with $s=0$ against invariant probabilities and passing to weak limits
gives
\[
 \int L_H^2\,d\mu\ge3d_{a_*}\int(1-t^2)\,d\mu,\qquad
 \bar L_H=0.
\]

\subsection{Joining the horizontal interval}\label{sec:22}
To ensure positive variance on every torus at $c=0$, add two
three-forms on a closed interval of positive length in $0<t<1/10$
overlapping Section~\ref{sec:16}. Let $H_m$ be the Clifford operator
of $T^{[m]}$, so $H_1=H$. The correction to $L_H$ on this overlap is
given by
\[
 \begin{gathered}
 B_m=\ip{H_mp}x,\qquad D_m=\ip{H_mq}y,\\
 C=L_H+\vartheta t^2(1-t^2)(B_2^2+D_2^2+B_3D_3).
 \end{gathered}
\]
Since $t^2=\sigma$ is a base function, Section~\ref{sec:17.2}
allows us to replace one covector in each square to obtain a smooth
mixed entry nearby. By Section~\ref{sec:21} the coefficients at
$\theta,\phi$ in $L_{H_m}$ vanish precisely when the determinants
$T^{[m]}(U),T^{[m]}(V)$ vanish, respectively. The same is true of
the oscillating terms in $D_m,B_m$.

\paragraph{Counting rows}
For small $\varrho$ the two determinants cannot both vanish for
$m=1,2$ and at least one vanish for $m=3$. Otherwise take such flags
as $\varrho\downarrow0$. Using the row weights of Section~\ref{sec:8},
normalize $\operatorname{diag}(w_j^m)z_i$ and pass to limits with
supports $S_{im}$. Every support is nonempty, as $z_i$ comes from
an orthonormal pair and only the ninth weight vanishes.

Distinct labels have disjoint supports even across different powers.
Indeed, if two planes meet a row, one has already lost rank and
contains a unit vector supported on earlier rows. The complex axis
of that plane has norm at least $1/\sqrt2$ on the earlier rows.
Its normalized weighted entry in the given row is thus bounded by
$\sqrt2\max_{j<8}(w_{j+1}/w_j)$ at every power. Passing to a
subsequence fixes these choices. Moreover,
$\max S_{i,m+1}\le\min S_{im}$, since the ratios of later weights
to earlier ones tend to zero. It follows that
\[
 \sum_{i,m}(|S_{im}|-1)\le\sum_i(|\textstyle\bigcup_m S_{im}|-1)\le8-4=4.
\]
Each zero determinant persists for the limiting columns mapped
by the matrix with columns $(1,j,j^2)^t$, $1\le j\le8$, by the
formula for $T^{[m]}$. Any three columns are independent, so one
zero requires an extra coordinate. Two zeros at the same power
require two extras. A single extra would lie on a common factor
whose image must belong to both planes spanned by the remaining
singleton columns, hence to the line of the other common column.
Disjoint supports and independence of any three columns preclude
this, even with conjugation since the planes are real. The assumed
zeros require $2+2+1=5$ extras, contradicting the bound.

\paragraph{The overlap}
Suppose now that $C$ is constant on some torus for arbitrarily
small $\vartheta>0$. Pass to a limiting flag. Dividing the coefficients
at $2\theta,2\phi,\theta+\phi$ by $\vartheta$ forces both determinants
to vanish for $m=2$ and one for $m=3$. The coefficients at
$\theta,\phi$ force both to vanish for $m=1$, contrary to the claim.
The nonzero frequencies up to sign are among
$\theta,\phi,2\theta,2\phi,\theta\pm\phi$. Their directions modulo
$\pi/2$ are $-\arctan(3t)$ and $\pi/4-\arctan(3t)$, both transverse
to the primary directions on this interval, and their squared lengths
are at most $4(1+9t^2)\nu^2<10\nu^2$. Compactness gives uniformly
positive variance for fixed small $\vartheta>0$. We may therefore
apply \eqref{eq:20.2} at $c=0$.

Keep $\vartheta$ fixed throughout and slightly beyond the decrease
of the horizontal amplitude, then cut it off smoothly in
$t=\sqrt\sigma$ before $1/10$. Since
$|C-L_H|\le C_0\vartheta(1-t^2)$, projection off torus means
and Section~\ref{sec:21} give
\[
 \sqrt{V_\mu(C)}\ge
 (\sqrt{3d_{a_*}}-C_0\vartheta)\left(\int(1-t^2)\,d\mu\right)^{1/2}
\]
where $a_*$ is the lower endpoint. Choose $\vartheta$ small
enough for a positive coefficient. Proposition~\ref{thm:20.1}
then applies on every remaining compact subinterval below $1$.
On the constant stretch the $c=0$ corrections persist for small
$c>0$ by continuity. Since $C$ is fixed, \eqref{eq:20.2} is affine
in the corrections.
A smooth convex combination therefore joins the two choices.

\section{Two variations on a Hopf fibre}\label{sec:fibre}
As $t\to1$ the Hopf images coalesce at $K$ and the estimate of
Section~\ref{sec:22} need no longer be uniform. We retain their
directions of approach and use two mixed entries with distinct
angular frequencies. Proposition~\ref{thm:31.1} gives the resulting
estimate.

\subsection{An identity on the fibre}\label{sec:23}
We first separate the two three-forms whose coefficients we
will prescribe independently in Section~\ref{sec:26}.

Let $p,x,q,y$ be orthonormal spinors over $K$. On $K^\perp$ put
\[
 J=\mathcal J(p,x),\qquad N=\mathcal J(q,y),\qquad H=\mathcal J(p,q).
\]
Here $H$ acts on $K^\perp$. The Clifford operator denoted by $H$
in Section~\ref{sec:21} acts on the spinors in $\R^{16}$.
The three maps $J,N,H$ are orthogonal complex structures. The first
two commute, and $H$ anticommutes with both. Indeed, if $z$ lies over
$K$ and is perpendicular to $p$, pairing with $C_up$, $u\perp K$,
gives $C_{\mathcal J(p,z)v}p=-C_vz$. Polarization gives the Clifford
relations and $\mathcal J(z,w)=\mathcal J(p,z)\mathcal J(p,w)$ for orthonormal $z,w$
perpendicular to $p$ in this fibre. It follows that
\[
 K^\perp=U_+\oplus U_-,\qquad U_\pm=\ker(N\mp J).
\]
Each summand has dimension four, since a further Clifford
generator interchanges the eigenspaces of $-JN$.

In this fibre model, $F$ denotes the limit of
$(\widehat p-\widehat q)/\lambda$ along the frames of Section~\ref{sec:5.1}.
To evaluate the model on the spheres, Section~\ref{sec:33.3}
uses $F'/\lambda$, where $F'$ is the tangent representative
of the unscaled difference. Write $F=F_++F_-$ with $F_\pm\in U_\pm$.
Orient the second pair for now so that the two small vectors of
that section are $JF_+,JF_-$. Let the
unit projected deletion axis $a$ lie in the summand $A$ where
$N=\delta J$, $\delta=\pm1$, and denote the other summand by $B$.
In this exterior algebra calculation the subscripts $A,B$ denote
restrictions or projections onto these summands. We write $JH$ for
the composition of the two operators. Identify each skew operator
$D$ with the two-form $\langle D\,\cdot,\cdot\rangle$.

For orthonormal $v_i$ put
$\Phi_p(v_1,\ldots,v_4)=\langle p,C_{v_1}\cdots C_{v_4}p\rangle$.
Extending by alternation, we obtain
\[
 \Phi_p=\tfrac12\big((JH)\wedge(JH)-J\wedge J-H\wedge H\big).
\]
To see this, expand
$-\langle C_{v_1}C_{v_2}p,C_{v_3}C_{v_4}p\rangle$ in a spinor
basis containing $x,q,y$. For two arguments in each summand only
these three components enter, the last giving the opposite signs
of $NH$ on the two summands. With three arguments in one summand and one in the
other both sides vanish. On an orthonormal frame $v,Jv,Hv,JHv$
in either summand both sides are $-1$. Differentiating
in the first unit angle sends $H$ to $JH$, so
$\dot\Phi_p=-2H\wedge(JH)$. Likewise $\dot\Phi_q=-2H\wedge(NH)$.
Consequently the three-form
$\mathcal L=\iota_{JF_+}\dot\Phi_p-\iota_{JF_-}\dot\Phi_q$ satisfies
\begin{equation}\label{eq:23.1}
 \begin{aligned}
 -\mathcal L/2&=\mathcal L_A+\mathcal L_B,\\
 \mathcal L_A&=H_AF_A\wedge H_B-\delta (JH)_AF_A\wedge (JH)_B,\\
 \mathcal L_B&=H_A\wedge H_BF_B+\delta (JH)_A\wedge (JH)_BF_B .
 \end{aligned}
\end{equation}
Indeed $HJ=-JH$, $(JH)J=H$ and
$H_A\wedge(JH)_A=H_B\wedge(JH)_B=0$.

For the fields $X,Y$ before the lower rotations, use the following
signed fields and angular frequencies.
\[
 P=X+\delta Y,\quad V'=\delta X-Y,\quad
 d=6,\quad e=2\nu,\quad g=d+2e,\quad p_*=d+e.
\]
Each spinor pair rotates at speed $g/2$ in its respective field.
By Section~\ref{sec:5.1} the $J$-velocities of $F_+,F_-$ under
$(X,Y)$ are $(6+\nu,\nu),(\nu,-6-\nu)$. Thus under $(P,V')$
the velocities of $F_A,F_B$ are $(p_*,d),\delta(-d,p_*)$,
and $H_A,H_B$ rotate towards $(JH)_A,(JH)_B$ at $(g,0),(0,\delta g)$.

\subsubsection{Seven three-forms}\label{sec:23.1}
Set $b=Ja$, $h=Ha$, $k=Hb$, $u=F\cdot a$, $o=F\cdot h$,
$F^\perp=F-ua-oh$, $B_0=a\wedge h$, $D_0=H-B_0$ and
$O=-\Phi_p-\tfrac12 H\wedge H
   =J_A\wedge J_B-(JH)_A\wedge(JH)_B$ by the identity above.
In the following list and its proof juxtaposition of forms
denotes exterior product.
\[
 \begin{aligned}
 \mathcal M(F)=\big(&uhD_0,\ \delta u\iota_a O,\ oaD_0,\
 \delta o\iota_h O,\ B_0\wedge HF^\perp,\\
 &D_0\wedge HF^\perp+\delta h\wedge\iota_{F^\perp}\iota_h O,\
 \delta a\wedge\iota_{F^\perp}\iota_a O\big).
 \end{aligned}
\]
For fixed $\delta$ these depend only on $p,q,F,K,a$.

\begin{proposition}\label{thm:23.1}
For sufficiently small $e/d>0$ and arbitrary $r,s\in\mathbb R$
there are seven homogeneous binary quadratics $Q_i$, independent
of $\delta$, with $\sum_i Q_i(P,V')\mathcal M_i=-r\mathcal L_A-s\mathcal L_B$.
In particular at $r=s=1$,
\begin{equation}\label{eq:23.2}
 2\sum_i Q_i(P,V')\mathcal M_i=\mathcal L .
\end{equation}
\end{proposition}
\begin{proof}
Index $Q_1,\ldots,Q_7$ in the order of the seven entries of
$\mathcal M$. The frequency vectors used to evaluate them are
\begin{align*}
 \phi&=(p_*,d),\quad \theta=(e,-d),\quad Y_0=(g,0),\quad Z=(0,g),\\
 T&=(-d,p_*),\quad R=(d,e),\quad \omega_\pm=\theta\pm Z,\\
 W&=\theta+Y_0,\quad L_\pm=R\pm Y_0,\quad V_\pm=2\phi+\omega_\pm.
\end{align*}
Since two derivatives act by the negative symbol, the target for
evaluation is $r\mathcal L_A+s\mathcal L_B$. Each row below gives
the values of the indicated quadratics at the frequency on its left.
\[
\begin{array}{c|l}
 \phi&Q_1=Q_2=Q_3=Q_5=Q_7=Q_4-Q_6=0\\
 W&Q_3+Q_5=Q_4+Q_6=0\\
 T&Q_6=Q_7=0\\
 L_-&Q_5+Q_7=2s,\quad Q_6=s\\
 L_+&Q_5-Q_7=0\\
 \omega_-&Q_1-Q_2+2Q_6=Q_3-Q_7=Q_6-Q_4=0\\
 \omega_+&Q_1+Q_2=4r,\quad Q_3+Q_7=-2r,\quad Q_6+Q_4=2r\\
 V_-&Q_1-Q_2-2Q_6=0\\
 V_+&Q_1+Q_2=0 .
\end{array}
\]

\paragraph{Derivation}
Write $v=F\cdot b$, $w=F\cdot k$, $t=F_B$. Use
$J_A=ab-hk$, $H_A=ah+bk$, $(JH)_A=-ak+bh$ and
$HF^\perp=vk-wb+Ht$.
The functions $u+\ii v,o+\ii w$ have frequencies $\phi,\theta$,
and the frames $h,k$ and $H_B,\delta (JH)_B$ rotate at $-Y_0,Z$.
The Hodge star on $\Lambda^3 A$ in the order $a,b,h,k$ gives
$Q_1ua-Q_3oh+Q_5(vb+wk)$. The rotating coefficient $-Q_3o+\ii Q_5w$
gives $(Q_3-Q_5)(\phi)=(Q_3+Q_5)(W)=0$ and the fixed directions give
$Q_1(\phi)=Q_5(\phi)=0$. With $J_B$ the expression up to $\delta$
is $Q_2ub-Q_4ok+Q_7va-Q_6wh$, giving the other conditions at $\phi,W$.

The $\Lambda^3 B$ and $Jt$ terms have frequency $T$ up to sign.
The pair $Ht,\delta JHt$ rotates at $R$ in the complex convention
$\delta J$. The terms $Q_5ahHt-Q_7ak(\delta JHt)$ have target
$s(ahHt-ak(\delta JHt))$, giving the sum at $L_-$ and the
difference at $L_+$. The $b$ terms give the same equations with
$Q_5,Q_7$ both replaced by $Q_6$.

In the $H_B,\delta (JH)_B$ plane the $a,b$ coefficients are
$Q_3o+\ii Q_7w,-Q_6w+\ii Q_4o$ against
$r(-o-\ii w),r(-w+\ii o)$. These give the last two
conditions at each $\omega_\pm$. For the product with the $h,k$ plane
remove the phases $-Y_0+Z,-Y_0-Z$. The coefficients are
$(Q_1-Q_2)u+2\ii Q_6v,(Q_1+Q_2)u$ against $0,2r(u+\ii v)$.
This gives the remaining conditions.

\paragraph{Interpolation}
Write $[a,z]=\det(a,z)$. Test the square systems for
$(Q_3,Q_5,Q_7)$ and $(Q_4,Q_6)$ with homogeneous right sides. Rescale
the directions before letting $e/d\to0$, obtaining
\[
 \begin{gathered}
 \phi=(1,1),\quad W=-T=(1,-1),\quad \omega_-=(0,-1),\\
 \omega_+=(1,2),\quad L_-=(-2,1),\quad L_+=(1,0).
 \end{gathered}
\]
Since $Q_6(T)=(Q_4+Q_6)(W)=0$, $Q_4-Q_6$ vanishes at $T,\phi,\omega_-$.
Hence $Q_4=Q_6$, and $Q_6$ vanishes at $T,L_-,\omega_+$.
Divide $Q_3,Q_5,Q_7$ by their common factor $[\phi,z]$. Writing
$Q_7/[\phi,z]=\lambda[T,z]$, the $\omega_\pm,L_\pm$ rows give
$Q_3/[\phi,z]=\lambda(5z_1-z_2)$ and
$Q_5/[\phi,z]=-\lambda(z_1+3z_2)$. The $W$ row yields $8\lambda=0$.
Thus both systems remain invertible for small $e/d>0$.
Finally interpolate $Q_1\pm Q_2$ at the original directions
$\phi,\omega_\pm,2\phi+\omega_\pm$, distinct for each sign since
$[\phi,\omega_-]=-(e+2d)g$ and $[\phi,\omega_+]=eg$.
\end{proof}

Pair \eqref{eq:23.2} with a fixed three-form and denote the
right side by $L$. Negating the three coefficients in $X,Y$
gives smooth base functions linear in $F$ with
$X^2 f_1+XY f_2+Y^2 f_3=-L$. Lower rotations cost $O(c|F|)$
on any fixed band where the projected axis stays away from zero.
We still have to realize the assignment in the tensor entries.

\subsection{The limiting problem for a fixed axis}\label{sec:24}

Call the unit projection $a$ of the deletion axis on $K^\perp$
the pivot. Orient the second pair so that $b=Ja=Na$. The four
limiting vectors of Section~\ref{sec:5.1} are arranged by spin
moment and Hopf image in the following array.
\[
 \begin{array}{c|cc}
    &\widehat p&\widehat q\\ \hline
   \Omega_1&A&C\\
   \Omega_2&B&D
 \end{array}
\]
Each entry is the limit of the row moment applied to the column
image and divided by $\lambda$ along the approaching frames.
With $\mathcal S=-JN$ we have
\[
 B=\mathcal S A,\qquad C=\mathcal S D,\qquad F=-J(A-C).
\]
For $\rho=O(\lambda)$ and $E_*=O(\lambda^2)$ as in
Section~\ref{sec:5.1}, using the same orientation on the spheres
and in the model gives
\[
 \frac{S}{\lambda^2}\longrightarrow S_{\rm mod}
    =\langle A,B\rangle+\langle C,D\rangle .
\]
Within the model we write $S$ for $S_{\rm mod}$ and set
$z=|F|^2$, $\beta^2=|A|^2+|D|^2$, $R=1+S$.

\paragraph{The two families}
In $\mathcal O$ the inputs $A,D$ lie in opposite summands,
with assignment $\alpha=1$ for $(A,D)\in U_+\times U_-$ and
$\alpha=-1$ for $(A,D)\in U_-\times U_+$. In $\mathcal N$ they
lie on one complex line of $U_-$. Both families allow zero
inputs. Data with both inputs nonzero are \emph{proper}.

Put $h=Ha$, $k=Hb$. Since $H$ anticommutes with $J$, the two
complex lines
\[
 \Pi_0=\operatorname{span}\{a,b\},\qquad
 \Pi_1=\operatorname{span}\{h,k\}
\]
are orthogonal and span $U_+$. Write
\[
 F_+=ua+vb+oh+wk,\qquad r_0^2=u^2+v^2,\qquad r_1^2=o^2+w^2 .
\]
For $F_+\ne0$, label $j$ means $F_+\in\Pi_j$. We also allow
mixtures, where $r_0r_1\ne0$.

\paragraph{Tensor entries}
Base coefficients may depend on $p,q,F,K,a$. The linear arguments
are $x,A,C$ in the first slot and $y,B,D$ in the second. As in
Section~\ref{sec:5.1} we call $x,y$ ordinary and $A,B,C,D$ small.
An \emph{admissible} entry uses one argument from each slot
if mixed and two from its own slot if pure. The vector $b$ is
linear in either slot, as are $x=C_bC_a p$ and $y=C_bC_a q$.
The factor $|b|^2=1$ realizes a base scalar in any entry.
The assignment $\alpha$ need not be a base scalar.

\paragraph{The angular operators}
Here $\nu$ is one quarter of the fixed spin time of
Section~\ref{sec:1}. In the present frame $b=Ja$ denotes the second
vector of the pivot plane. Put
\[
 P=X+Y=P_0+cP_1,\quad V=X-Y=V_0+cV_1,\quad
 J_\pm=(J\pm N)/2 .
\]
The fast fields $P_0,V_0$ come from rotations of the two spinor
pairs at speed $3+2\nu$ under $X,Y$ respectively. Indeed the
round and full factors contribute $1+2=3$, while
$\rho_{\rm sp}(J)$ rotates $p,x$ at speed four and kills $q,y$,
and conversely for $\rho_{\rm sp}(N)$ (Section~\ref{sec:2}).
The spin factor therefore adds $2\nu$. On $A,D$ the respective
pairs of generators are $((6+\nu)J,\nu N)$ and
$(\nu J,(6+\nu)N)$ by Section~\ref{sec:5.1}. Since
$\mathcal J(x,q)=JH$ and $\mathcal J(p,y)=NH$, we get $P_0H=gJ_+H$, $V_0H=gJ_-H$.

The slow fields $P_1,V_1$ use simultaneous rotations and spin lifts
with generators $\sum_i\theta_i(J_i\pm N_i)/4$. Subscripts denote
compression off the first $i$ coordinate vectors, and the rotations
follow the order of deletion. The fast flows fix $J,N$ and commute
with the slow fields by equivariance. The two-sign rule gives the
action law of Section~\ref{sec:1}, which preserves that rule and,
on proper opposite data, the four-line rule.

In particular $S$ is invariant throughout. On $\mathcal O$ we have
$z=\beta^2$, $S=2|F_+|^2-z$ and both motions preserve $z$.
On $\mathcal N$ we have $S=-\beta^2$ and $V_0,V_1$ preserve $z$.
At compression time $c$ write $X=X_c$ and $Y=Y_c$.
For the sum and difference fields $(P,V)$ write the coefficients
as a triple $f=(f_0,f_1,f_2)$ in the order $PP,PV,VV$.
The corresponding entries of a symmetric tensor $k$ in the original
fields $(X,Y)$ are
\begin{equation}\label{eq:angular-conversion}
 (k_{11},k_{12},k_{22})
   =2(-f_0+2f_1-f_2,\,f_0-f_2,\,-f_0-2f_1-f_2).
\end{equation}
Indeed, using the symmetrized mixed derivative in $X,Y$, we obtain
\[
 \begin{aligned}
 \mathcal D_c k&=XYk_{12}-\tfrac12(Y^2k_{11}+X^2k_{22})\\
               &=P^2 f_0+(PV+VP)f_1+V^2 f_2 .
 \end{aligned}
\]
We write $\mathcal D_c f$ for this expression. On commuting fields
the middle term is $2PVf_1$. A triple is admissible when the tensor
entries in \eqref{eq:angular-conversion} are admissible.
For mixed radial entries \eqref{eq:6.2} becomes
\[
 G_c(U)=\frac13 U^2-\frac23\big((PU)^2+(VU)^2\big)
             -\frac3{64}\big((P^2-V^2)U\big)^2 .
\]

\subsection{Two mixed entries from projections and a two-form}\label{sec:25}
To reduce the derivative penalties in $G_c$, we combine rotations
whose speeds differ by $O(e)$, where $d=6$, $e=2\nu$, $g=d+2e$.
Use the vectors $\xi=\mathbf w(\varrho^{15})$, $\psi=\mathbf w(\varrho)$ of Section~\ref{sec:8}
and the two-form $\Theta$ of Section~\ref{sec:28}. Write
$h=Ha$, $k=Hb$, $s=\xi\cdot h$, $s'=\xi\cdot k$ and
\[
 \begin{aligned}
 T&=HF_-,& T'&=HG_-,&
 F_-&=(I+JN)F/2,&G_-&=(A+C-B-D)/2,\\
 H_-&=H(I+JN)/2,& o&=F\cdot h,&
 w&=F\cdot k,& j&=(A+D)\cdot h .
 \end{aligned}
\]
For a large positive scalar weight $M$ take the mixed entry
$\mathcal U=U+MW$, where
\[
 U=s\,\psi\cdot T-s'\,\psi\cdot T',\qquad
 W=o\,\Theta(H_-)+j\,\Theta(J_-H).
\]
These entries are admissible. In $JN$ we use one ordinary
argument from each slot. When a small argument occurs, we use
the opposite slot for $k$ or $J_-$. On $\mathcal N$ we have
$o=j=0$, hence $W=0$. On $\mathcal O$ we have $T'=\alpha JT$,
$j=\alpha w$, so $W$ vanishes for label zero. For label one
the term $MW$ will control the error in the construction of an
angular correction for $U$.

\begin{proposition}\label{thm:25.1}
Let $\omega$ satisfy the separate fast equations and invariance of
Sections~\ref{sec:29}--\ref{sec:30}. Write $\Pi=\Pi_1$,
$L=\operatorname{span}\{T,JT\}$ and set $|T|^2\pi_L=0$ at $T=0$.
Then, for all sufficiently small $e>0$,
\[
\begin{aligned}
 \int |T|^2|\pi_\Pi\xi|^2|\pi_L\psi|^2\,d\omega
 &\le4\int U^2\,d\omega,\\
 \int G_0(\mathcal U)\,d\omega
 &\ge \frac13\int U^2\,d\omega-Ce^2\int\beta^2\,d\omega
       +\frac{M^2}{10}\int r_1^2|\Theta(H_-+\ii J_-H)|^2\,d\omega .
\end{aligned}
\]
\end{proposition}
\begin{proof}
Section~\ref{sec:24} gives $P_0(h,k)=g(-k,h)$, $V_0(h,k)=0$,
$P_0(T,T')=d(T',-T)$ and $V_0(T,T')=e(JT,JT')$.
Thus $Z=s'\,\psi\cdot T+s\,\psi\cdot T'$ satisfies
$P_0(U,Z)=2e(-Z,U)$ and $V_0^2 U=-e^2U$.
In particular $G_0(U)\ge U^2/3-Ce^2\beta^2$, since
$P_0^2U=-4e^2U$ and $|P_0U|+|V_0U|\le Ce\beta$.

On proper opposite roots $T'=\alpha JT$, so averaging $U^2$
under $V_0$ gives
\[
 |T|^2|\pi_\Pi\xi|^2|\pi_L\psi|^2/2 .
\]
On $\mathcal N$ use $T=HF$, $G_-=A+C=-B-D$ to test $Z^2$.
Its only term with two small arguments is $s^2(\psi\cdot T')^2$,
tested globally as in Section~\ref{sec:30}. Since
$P_0^2(Z^2)=8e^2(U^2-Z^2)$, we obtain on this family
\[
 2\int U^2\,d\omega=\int(U^2+Z^2)\,d\omega
 \ge\int (s^2+(s')^2)(\psi\cdot T)^2\,d\omega .
\]
The $V_0^2$ equation on the last integrand replaces $(\psi\cdot T)^2$
by $|T|^2|\pi_L\psi|^2/2$, proving the first bound.

For the second bound $W=0$ on $\mathcal N$. On $\mathcal O$ put
$L'=\Theta(H_-)$, $Y'=\Theta(J_-H)$. Differentiating gives
\[
 W=oL'+\alpha wY',\qquad W^\perp=\alpha oY'-wL',\qquad
 P_0W=eW^\perp,\qquad V_0W=2\alpha eW^\perp .
\]
Thus the absolute $V_0$ frequencies of $U,W$ are $e,2e$.
All cross terms integrate to zero by $V_0$-invariance.
The $V_0$ mean of $G_0(W)$ is
\[
 \left(\frac13-\frac{10}3 e^2-\frac{27}{64}e^4\right)
 \frac{r_1^2}2\big((L')^2+(Y')^2\big),
\]
and the parenthesis exceeds $1/5$ for small $e$.
\end{proof}

\subsection{Matching the two mixed entries}\label{sec:26}

Since $R=1+S$ is invariant, the cross term of
$G_c(R+\varepsilon\mathcal U)$ is $2\varepsilon R\mathcal U/3$.
To cancel it we need an angular correction for $R\mathcal U$.
Multiplying a solution for $\mathcal U$ by $S$ can introduce
two extra arguments. We first handle $\mathcal O$ away from $F=0$,
then both families at bounded lengths in Section~\ref{sec:27}.

\subsubsection{The two slots}\label{sec:26.1}
Set $p_+=|F_+|^2$ and interpret $\alpha F_+=\alpha p_+=0$
on $\mathcal N$. Put
\[
 (L_1,T_1)=(A-C,A+C),\quad (L_2,T_2)=(B-D,B+D).
\]
On $\mathcal N\cup\mathcal O$, for either $i$,
\begin{equation}\label{eq:M1}
 \begin{aligned}
 F_+&=-J_+L_i,& \alpha F_+&=-J_+T_i,\\
 p_+&=\langle L_i,J_+F\rangle,&
 \alpha p_+&=\langle T_i,J_+F\rangle .
 \end{aligned}
\end{equation}
Indeed $L_1=JF$, $L_2=NF$. On $\mathcal O$ we have
$T_1=\alpha NF$, $T_2=\alpha JF$, and on $\mathcal N$ both $T_i$
belong to $U_-$. Each expression in \eqref{eq:M1} is available in all
three quadratic entries, using the indicated small argument and
realizing $J_+$ linearly in the other argument via $b=Ja=Na$.
A pure realization of $S$ in slot $i$ is
\[
                    2p_+-\frac12(z+|T_i|^2).
\]
Indeed $|T_i|^2=z$ and $S=2p_+-z$ on $\mathcal O$, whereas
$z+|T_i|^2=2\beta^2$ and $S=-\beta^2$ on $\mathcal N$.
The mixed entry uses $S$ itself.

\subsubsection{The common linear term}\label{sec:26.2}
With $F^\perp=F-ua-oh$ as in Section~\ref{sec:23}, set
\[
 \ell_{\rm b}(F)=\frac{s\,(\psi\cdot HF^\perp)}{2gd}
               \big(1,0,-(g+d)^2/e^2\big).
\]
If we replace $HF^\perp$ by $T$ the contraction $\mathcal D_0$
gives precisely $U$. Indeed,
\[
 \begin{aligned}
 P_0^2(h\otimes T)&=-(g^2+d^2)h\otimes T-2gd\,k\otimes T',\\
 V_0^2(h\otimes T)&=-e^2 h\otimes T .
 \end{aligned}
\]
The advantage of $\ell_{\rm b}$ is that it uses only base data.
The difference $HF^\perp-T=vk-wb$ vanishes on $\mathcal N$.

Decompose the pairing with $\xi\otimes\psi$ into its symmetric
part and the two-form $\Omega=\xi\wedge\psi/2$ acting on wedges.
In the symmetric part we cancel the contribution of $vk$ by
adding a constant triple times $u h\otimes h$, paired as above.
On $\mathcal O$ use the signed fast fields $P=P_0$, $V=\alpha V_0$.
Returning to $(P_0,V_0)$ sends $(f_0,f_1,f_2)$ to
$(f_0,\alpha f_1,f_2)$, since $\alpha^2=1$.
The derivatives $V^2,PV,P^2$ of $u h\otimes h$ form a triangular
system in the ordered list
\[
 u h\otimes h,\qquad v(h\otimes k+k\otimes h),\qquad u k\otimes k .
\]
The diagonal is $-d^2,dg,2g^2$, as follows from $Pu=-(d+e)v$,
$Vu=-dv$ and $Ph=-gk$. Thus we can prescribe all three coefficients.
The correction and its product by $S$ are admissible by
\eqref{eq:M1} and vanish on $\mathcal N$ by the factor $u$.
The remaining symmetric error comes from $-wb$ and is bounded
by $C_e r_1$, since the pair $(o,w)$ rotates at constant angular velocities.

\subsubsection{The outer formula}\label{sec:26.3}
On $\mathcal O$ there are linear base triples
$f_\alpha(F)=f^{(0)}(F)+\alpha f^{(1)}(F)$ such that
\begin{equation}\label{eq:M2}
 \mathcal D_0f_\alpha=\mathcal U+E_1,\qquad
 |E_1|\le C_e r_1,\quad C_e\ \text{independent of }M .
\end{equation}
Keep the symmetric correction above. In Proposition~\ref{thm:23.1}
take $A=U_+$, $B=U_-$ in the orientation of Section~\ref{sec:24}
and $\delta=\alpha$. Reverse the second direction when
$\alpha=-1$, so $(P,V')=(P_0,\alpha V_0)$.
Contract with the fixed pivot $a$ before differentiating.
Only the terms with $Q_3,Q_5,Q_7$ survive. The corresponding
entries of $\mathcal M(F)$ give, in order,
\[
 o(H-a\wedge h),\qquad h\wedge HF^\perp,\qquad
 \alpha\iota_{F^\perp}\iota_a O .
\]
Since $H_A=a\wedge h+b\wedge k$ and $(JH)_A=-a\wedge k+b\wedge h$,
\eqref{eq:23.1} gives
\[
 \iota_a\mathcal L_A=-oH_- -\alpha wJ_-H,\qquad
 \iota_a\mathcal L_B=h\wedge T-k\wedge T'.
\]
Pair the solution for $(r,s)=(M,0)$ with $\Theta$ and the one
for $(0,-1)$ with $\Omega$. This gives $MW$ and the alternating
part of $U$, even for mixtures. Multiply the middle entry by
$\alpha$ to return to $(P_0,V_0)$, then take the half sum and
half difference over the assignments to get $f^{(0)},f^{(1)}$.

To realize $S f_\alpha$ on $\mathcal O$ write
\[
 S=2p_+-z,\quad \alpha S=2\alpha p_+-\alpha z,\quad
 \alpha z=\langle T_1,NF\rangle=\langle T_2,JF\rangle .
\]
By \eqref{eq:M1} this uses at most one small argument per entry. For
$F\ne0$ the last formula divided by $z$ gives $\alpha$ for the
linear part. The corresponding expressions on the sphere will
be given in Section~\ref{sec:33}.

\subsection{Exact matching at bounded lengths}\label{sec:27}

\subsubsection{The matching identities}\label{sec:27.1}
On $\mathcal N$ the common cubic $S\ell_{\rm b}$ suffices.
On $\mathcal O$ we allow $j-S\ell$ to have divergence-free rows,
preserving the terms of orders zero and one in $\mathcal D_c j$.

\begin{proposition}\label{thm:27.1}
For sufficiently small $e/d>0$ there are smooth admissible triples $\ell,j$ such that on
$\mathcal N$ and on the part of $\mathcal O$ with $|F|\ge3/4$,
including mixtures,
\[
 \mathcal D_0\ell=\mathcal U+E_1,\quad
 \mathcal D_c(\ell+j)=(1+S)\mathcal D_c\ell+c^2 E_2 .
\]
The error $E_1$ may differ from the one in \eqref{eq:M2},
but $|E_1|\le C_e r_1$ independently of $M$, with $E_1=0$ on
$\mathcal N$. On the indicated part of $\mathcal O$ the triples
$\ell,j$ are homogeneous of
degrees one and three. The discrepancy $\Delta=j-S\ell$ vanishes
on $\mathcal N$ and satisfies
\[
 P_0\Delta_0+V_0\Delta_1=P_0\Delta_1+V_0\Delta_2=0,\quad
 \operatorname{av}_{V_0}\Delta=0
\]
on this cone. Here $E_2=P_1^2\Delta_0+2P_1V_1\Delta_1+V_1^2\Delta_2$
vanishes on $\mathcal N$ and has zero fast $V_0$ mean on the cone.
\end{proposition}

\begin{proof}
Start with $(\ell_{\rm b},S\ell_{\rm b})$, using the pure
representatives of Section~\ref{sec:26.1}. Add the symmetric
correction and its product by $S$. All additions vanish on
$\mathcal N$. On each assignment of $\mathcal O$ take
$P=P_0,V=\alpha V_0$. Since $P,V$ commute, the Airy stress
$\mathcal A f=(V^2f,-PVf,P^2f)$ has divergence-free rows.
Only the resulting tensor entries need be admissible.

\paragraph{Simultaneous linear and cubic equations}
Pair the following two-forms with $\Omega$ or $\Theta$.
With $T=HF_-$ and $T'=\alpha JT$ put
\[
 \begin{aligned}
 A'&=h\wedge k,& B'&=b\wedge k,& C'&=b\wedge h,&
 H'&=H_-,& I'&=\alpha J_-H,\\
 T''&=h\wedge T,& L&=k\wedge T',& Q&=h\wedge T',&
 D'&=k\wedge T .
 \end{aligned}
\]
The alternating error in $\ell_{\rm b}$ comes from $vA'+wC'$.
The term $wC'$ is $O_e(r_1)$ through two fast derivatives.
Since $A'$ is fixed and $v$ has frequency $(d+e,d)$, the other
term contracts to a constant multiple of $vA'$. To cancel it
and produce $MW$ we solve
\[
 \mathcal D_0 l=Y,\qquad p_+l+\mathcal A f=\mathcal C,\qquad
 Y\in\{vA',\,oH'+wI'\},
\]
where $p_+=u^2+v^2+o^2+w^2$ and $\mathcal C$ must be an admissible cubic
triple. Then $j'=2\mathcal C-zl$ satisfies $j'-Sl=2\mathcal A f$.
We add $(l,j')$ multiplied by the negative of the unwanted
coefficient for the first system and by $M$ for the second.

\paragraph{Three frequencies}
Write $[a,b]=\det(a,b)$ and $D(a)=(a_2^2,-a_1a_2,a_1^2)$.
Use $\phi=(d+e,d)$, $\theta=(e,-d)$, $Y_0=(g,0)$,
$Z_0=(0,g)$ and put
\[
 \begin{array}{c|cc}
 i&N_i&\lambda_i\\ \hline
 0&vA'&\phi+2\theta\\
 \pm&3oH'\pm wI'&3\theta\pm Z_0 .
 \end{array}
\]
Take $l_i=N_iD(\lambda_i)$. On a mode of frequency $r$ the
contraction with $D(\lambda_i)$ has symbol $-[r,\lambda_i]^2$.
Since $u+\ii v,o+\ii w,H'-\ii I'$ have frequencies
$\phi,\theta,Z_0$, respectively, we get
\[
 \mathcal D_0l_0=-4d^2g^2N_0,\qquad
 \mathcal D_0 l_\pm=-8e^2g^2N_\mp .
\]
Indeed $N_\pm=2(oH'\pm wI')+(oH'\mp wI')$.
Thus $-l_0/(4d^2g^2)$ and $(l_+-2l_-)/(24e^2g^2)$ give the two
targets in order. We use the same linear combinations for the cubics.

\paragraph{The cubic correction}
Write $\equiv$ for equality modulo admissible cubics vanishing
on $\mathcal N$. Count $u,o$ as base coefficients,
$v,w,A',C',I',Q$ once and $B',H',T'',L$ twice. Indeed
$F_-=(F+JNF)/2$ uses two slots and $JT=-HJ_-F$ uses one.
We also use
\[
 B'+H'=H-a\wedge h,\quad
 T''+vA'+wC'=h\wedge HF^\perp,\quad
 D'+wB'=k\wedge HF^\perp ,
\]
which cost zero, zero and one argument, respectively.
Recall $r_0^2=u^2+v^2$ and $r_1^2=o^2+w^2$. Put $R_*=uvwB'$.
First treat $r_1^2N_i$. The forms
\[
 B_0^*=\Im\big((u+\ii v)(o+\ii w)^2 A'\big),\qquad
 B_\pm^*=\Re\big((o+\ii w)^3(H'\mp\ii I')\big)
\]
have frequencies $\lambda_i$ up to sign. Expansion gives
$r_1^2N_i\equiv-B_i^*$, so $r_1^2l_i\equiv\mathcal A B_i^*$.

For $r_0^2$, use the five pairs $E+\ii G$ of frequency $r$ below,
taking $j=1,-1$ in order. In each row $u^2E\equiv0$ and
$uvG\equiv mR_*$.
\[
 \begin{array}{c|c|c|r}
 E&G&r&m\\ \hline
 T''+jL&jD'-Q&(d+jg,e)&-j\\
 oB'+wC'&wB'-oC'&\theta+Y_0&1\\
 oH'+jwI'&wH'-joI'&\theta+j Z_0&-1
 \end{array}
\]
Here $\nabla=(P,V)^t$ satisfies $\nabla E=-rG$, $\nabla G=rE$.
The first row follows from the rotations of $(h,k)$ and $(T,T')$
at rates $(g,0)$ and $(-d,-e)$, the others from $B'-\ii C'$ and
$H'-\ii I'$. In table order take
\[
 c_0=(-1/2,-1/2,-1,-1/2,-1/2),\qquad
 c_\pm=(0,0,0,(3\pm1)/2,(3\mp1)/2).
\]
For fixed $i$ write $c_r$ for these coefficients. The substitutions
above give $r_0^2\sum c_rE\equiv r_0^2N_i$, while $\sum c_r m r$
is zero for $i=0$ and $-\lambda_i$ otherwise.

Write $D(a,b)$ for the symmetric polarization of $D$.
The product rule gives
\begin{align*}
 \mathcal A(u^2E)&\equiv 2r_0^2E D(\phi)+4uvG D(\phi,r),\\
 \mathcal A(uvG)&\equiv-uvG(4D(\phi)+D(r))-2r_0^2E D(\phi,r).
\end{align*}
For the extra pair $E+\ii G=(o+\ii w)(B'+\ii C')$ we have
$r=-\phi$ and $uvG\equiv R_*$. Subtraction shows that
$Z_*=u^2E-uvG$ for this pair satisfies
$\mathcal A Z_*\equiv R_*D(\phi)$.

For each table row write $\lambda_i=x\phi+y r$. This is possible
with $y\ne0$ for $0<e<d$ by taking determinants with $\phi$.
Put
\[
 F_r=\tfrac12 x^2 u^2 E-xyuvG-y^2r_0^2 E+
             (x^3/y-4xy)m Z_* .
\]
Using $\mathcal A(r_0^2E)=-r_0^2E D(r)$ in the two product identities
gives
\[
 \mathcal A F_r\equiv (r_0^2 E+(x/y)m R_*)D(\lambda_i).
\]
Since $x/y=[\lambda_i,r]/[\phi,\lambda_i]$, the unwanted terms
cancel in the sum with coefficients $c_r$. Thus
\[
           f_i=-B_i^*-\sum c_rF_r,\qquad
           \mathcal C_i=p_+l_i+\mathcal A f_i
\]
give the required admissible cubics. Their potentials have
$V$ frequencies among $\pm d,\pm3d$ possibly shifted by
$\pm g$, or $\pm e$ shifted by $0,\pm2d$. All are nonzero
for $0<e<d$, so the Airy terms have zero $V$ mean.

\subsubsection{The tensor entries and their slow derivatives}\label{sec:27.5}
Return to $V_0$ by multiplying the middle entry by $\alpha$.
For $b'\perp K,a,h$ put $J_{b'}=\mathcal J(p,C_{b'}C_a p)$ and define
$N_{b'}$ similarly using $q$. By polarization of the complex
structure identity both linear maps $b'\mapsto J_{b'}F,N_{b'}F$
scale lengths by $|F|$. On $\mathcal O$ apply the transpose
of the second to $T_1=\alpha NF$ or of the first to
$T_2=\alpha JF$, then divide by $z$. This realizes $\alpha b$
linearly in either slot.

To restrict a term to the assignment $\alpha=\pm1$, replace
one ordinary factor $b$ by $(b\pm\alpha b)/2$, first multiplying
a base term by $|b|^2$ if necessary. For the linear corrections
make this replacement in $A',H',I'$. In the admissible cubics
leave one factor $u,o,v$ or $w$ unchanged. In particular make
the replacement in $I'$ for $wI'$ and leave one $v$ unchanged
in $v^2(h\wedge HF^\perp)$. Thus every addition vanishes on
$\mathcal N$ and uses at most one small argument. Cut off the
additions smoothly between $|F|=1/2$ and $3/4$.

On the cone the discrepancy is a sum of triples $2\mathcal A f$
in the indicated coordinates. Write
$\mathfrak d_i=P_0\Delta_i+V_0\Delta_{i+1}$ for $i=0,1$. Since the fast
and slow derivatives commute,
\[
 \mathcal D_c\Delta=P_0\mathfrak d_0+V_0\mathfrak d_1+2c(P_1\mathfrak d_0+V_1\mathfrak d_1)+c^2 E_2=c^2 E_2 .
\]
Commutation also preserves the zero $V_0$ mean under slow
differentiation. On $\mathcal N$ only the common terms remain.
\end{proof}

\paragraph{An auxiliary interpolation}
For the angular inequality alone, take a smooth $\chi(z)$ equal
to one for $|F|\le3$ and zero for $|F|\ge6$. On $\mathcal O$ put
\[
 k_*=\chi(z)(\ell+j)+(1-\chi(z))(1+S)f_\alpha(F).
\]
Use Section~\ref{sec:26.3} outside. To retain $S\ell_{\rm b}$
at all lengths, subtract the uncorrected quadratic representative
times $\ell_{\rm b}$ from the outer cubic (Section~\ref{sec:33.2}).
Each switched term then uses at most one small argument.
On $\mathcal O$ the cutoff is invariant, preserving the error bound.
Near the roots on $\mathcal N$, where $|F|\le\sqrt2$, only the
inner formula occurs. Section~\ref{sec:33.2} removes the cutoff.

\section{The limiting measures at coincident Hopf images}\label{sec:measures}
We test the two variations of Section~\ref{sec:fibre} against
measures annihilating the second-order corrections. Fast angular
equations give invariance on part of the support. A two-form
estimate and two projection equations then rule out these measures.

Recall the two families of Section~\ref{sec:24}. In $\mathcal O$ the
vectors $A,D$ lie in opposite summands of $U_+\oplus U_-$, and in
$\mathcal N$ they lie on one complex line of $U_-$. Call an input
a \emph{root} if $R=d_0=d_1=d_2=0$ at finite length,
or $S=d_0=d_1=d_2=0$ on unit inputs at infinity. By \eqref{eq:5.1},
$d_0=0$ puts each nonzero input in one summand and forces inputs
in the same summand to be complex dependent. Thus $R=d_0=0$
already places finite inputs in $\mathcal N$ with $\beta=1$,
$|F|\le\sqrt2$, or in $\mathcal O$ with $|F|=\beta\ge1$.
Roots at infinity have opposite signs and equal lengths
$1/\sqrt2$. On proper opposite roots $d_1=d_2=0$ gives the
four-line rule and a label $j$ by Proposition~\ref{thm:5.1}.
Denote these roots of label $j$ by $\mathcal O_j$.

\subsection{The fast angular equations}\label{sec:29}
We recover local frame coordinates from quadratic tests away
from certain crossings of angular levels. Put $P=P_0$, $V=V_0$,
$d=6$, $e=2\nu$, $g=d+2e$. Assume $d,e>0$ and $d^2>de+e^2$.
Use the two-sign rule and, on proper opposite roots, the
four-line rule. At a pole allow a limiting pivot $a$ even
if the actual deletions begin with the next row.

\begin{proposition}\label{thm:29.1}
Let $\mu$ be a finite positive measure on these roots,
invariant under simultaneous reversal. Suppose
$\int\mathcal D_0 f\,d\mu=0$ for every admissible triple with
smooth base coefficients, homogeneous of total degree two at
infinity. For entries with two small arguments require the
coefficient to be independent of $F$. Then the restriction of
$\mu$ to each assignment and label of the proper opposite roots
is $V$-invariant.
\end{proposition}

\begin{proof}
Write $\Pi=\Pi_1$. On a proper opposite root of label $j$,
write $u,\varpi$ for the components of $F_+$ in the orthonormal
basis $H^ja,H^jb$ of its labelled plane. Thus
\[
 F=H^j(ua+\varpi b)+F_-,\quad
 u^2+\varpi^2=r^2>0,\quad |F_-|=m>0,\quad j=0,1 .
\]
Here $(r^2,m^2)=((z-1)/2,(z+1)/2)$ for $z=|F|^2>1$,
and $(1/2,1/2)$ at infinity. Write $u_i=\langle F,H^ia\rangle$,
$\varpi_i=\langle F,H^ib\rangle$. Only $(u_j,\varpi_j)=(u,\varpi)$
is nonzero. On $\mathcal N$ both pairs vanish.

\paragraph{Available tests}
The base $(p,q,F,K,a)$, $b$ and $\alpha$ determine the data.
Section~\ref{sec:27.5} realizes an even quadratic in $b$, including
$1=|b|^2$, on a prescribed assignment. Where $u_j\ne0$ the base
selects the label. Near $u_j=0$ use $\varpi_j^2/(r^2-u_j^2)$
for one, leaving one $\varpi_j$ unselected to kill the other
label and $\mathcal N$. At infinity multiply by the power of $|F|$
restoring total degree two. This uses at most one small argument.

\paragraph{A local criterion}
For a smooth vector-valued base function $G$, test $P^2+V^2$
on $\delta^2 f(G/\delta)$, with $f$ smooth of compact support and
positive definite Hessian at zero. First derivative terms tend
uniformly to zero. The bounded Hessian terms vanish off $G=0$
in the limit, so $PG=VG=0$ almost everywhere on $G=0$.

Call a zero a crossing when $PG,VG$ are independent. Near it,
$1/|G|$ is locally integrable against $\mu$. Indeed test
$P^2+V^2$ on $r_\delta=(\delta^2+|G|^2)^{1/2}$ times a
nonnegative smooth cutoff. Terms with at most one derivative of
the norm stay bounded. The Hessian terms sum to at least the
smaller squared singular value of $(PG,VG)$ divided by $r_\delta$,
since the Hessian on $G^\perp$ is $I/r_\delta$. Apply Fatou's
lemma. Near $\varpi=0$ one component may be $\varpi$, since
$\varpi^2=r^2-u_j^2$ is then a base function. Extend the
regularized norm smoothly in this squared argument.

Apply these estimates before restricting the measure. For $V^2$
alone, multiply tests by smooth functions of $V$-invariant base
variables such as $z,K,a,h$. Disintegration with a countable
$C^2$-dense family of local tests permits Borel restrictions.

It suffices to realize arbitrary local $V^2$ tests off the
crossings. On bounded intervals pull back $dt\,d\mu$ by
$(t,w)\mapsto(t,\exp(tV)w)$ and disintegrate over $w$.
Off the crossings the conditionals have zero distributional
second derivative, hence affine densities on each component.
Indeed $\partial_t^2$ corresponds to $(\partial_t+V)^2$ and
time derivatives integrate out. A countable cover by coordinate
boxes suffices. At each crossing $t_0$ the limiting density
vanishes by reciprocal integrability, since $|G|=O(|t-t_0|)$
along the orbit. Crossings have zero mass. Extending by zero
there gives convex densities, since affine pieces between
crossings vanish and the outer pieces are nonnegative.

Test convexity against $\chi(t)f(\exp(tV)w)$ with $f,\chi$
smooth and nonnegative, $\chi$ compactly supported of integral
one. Integrating out time derivatives gives $\int V^2 f\,d\mu\ge0$.
This functional kills constants and hence vanishes. Applying it
to translates makes $\int f(\exp(tV)w)\,d\mu(w)$ affine and
bounded in $t$, hence constant.

By reversal symmetry we need only even tests. For a scalar with
known square, one and the scalar suffice by even and odd
decomposition. Near zero a multiple whose multiplier has
nonzero even part also suffices. Away from zero interpolate
on the two sheets. For two circle coordinates with known
squares, one and their product generate all even tests by
$C^2$ polynomial approximation and reduction of even powers.

\paragraph{The first row}
Let $i$ be first with $h_i\ne0$. Earlier $k_n$ vanish almost
everywhere by the zero-set test on $h_n$, since $Ph=-gk$.
Let $l$ be the first coordinate vector projecting nontrivially
off $\langle K,a\rangle$, projected and normalized.
Earlier deletions leave $\Pi$ and both negative lines untouched.
Let $t$ be the first nonzero coordinate projection onto $U_-$,
normalized. For some $j'=0,1$ we have
$F_-=H^{j'}(vt+\varpi' Jt)$. Under $(P,V)$ the angles of
$u+\mathrm i\varpi$ and $v+\mathrm i\varpi'$ have respective
velocity lists
\[
 (d+e,\alpha d),\ (e,-\alpha d)
             \quad\text{and}\quad (-\alpha d,d+e),\ (\alpha d,e).
\]
Indeed $F_-$ rotates by $-\alpha dJ,(d+e)J$ and $H$ rotates
by $gJ$ on the positive sign under $P$ and on the negative
sign under $V$. By $d^2>de+e^2$ each vector in the first
list is independent of every vector in the second and of $(g,0)$.
For a crossing with $\varpi=0$ it suffices to know the second
function on this level, since we need only its derivative tangent
to the level.

Suppose $\langle h,l\rangle\ne0$. The row cannot meet either
negative line. Thus $s=l-\langle h,l\rangle h$ belongs to
$\langle b,k\rangle$. Its zero is $V$-invariant and null by the
$P^2$ test. Otherwise
$\operatorname{span}\{s,Hs\}=\operatorname{span}\{b,k\}$, and
projection of $H^{-j}F$ there gives $\varpi b$. This recovers
the line of $b$ when $\varpi\ne0$. At $\varpi=0$ use the first
row meeting the now known space $U_-$, conditioning on its
projector, which is constant under $V$. If $v\varpi'\ne0$,
projections onto $t,Ht$ determine $j'$ and
$H^{-j'}F_--vt$ determines the line of $Jt$. This recovers
$b$ up to sign by the spinor formula with $t$ in place of $a$.
The excluded points are crossings of $\varpi$ with $v$ or
$H^{-j'}F_--vt$.

\paragraph{Other rows}
It remains to consider $l\perp h$. Then $l\perp k$ almost
surely, by the choice of $i$. On $\Gamma=\langle K,a,h\rangle^\perp$
put $E=H^{-j}F_-$ and use the base observations
\[
 G=H^{-j}F-ua=E+\varpi b,\quad
 f(w)=\operatorname{pr}_\Gamma J_wG=-\operatorname{pr}_\Gamma J_Gw,
 \qquad J_w=\mathcal J(p,C_wC_a p).
\]
The identity follows by polarizing $J_ww=-|w|^2a$. Thus
$f$ vanishes on $G,HG$ and is
$|G|$ times a complex structure anticommuting with $H$ on their
orthogonal complement. In particular
$f(b)=JE$, $f(E)=-\varpi JE$, $f(JE)=-m^2b+\varpi E$.

By the four-line rule $l\in D=\langle b,H^\tau E,H^\tau JE\rangle$,
$\tau=0,1$. We call $\tau$ the type of the row and assign
$l=\pm b$ to type zero. We first prove invariance on type one
and then subtract this invariant measure. Write
\[
 x=l\cdot G,\quad y=l\cdot HG,\quad \sigma=l\cdot Hf(b),\quad
 Z=\operatorname{pr}_{\Gamma\cap\langle G,HG\rangle^\perp}l.
\]
Type zero has $y=\sigma=0$. Type one has
$x=\varpi(l\cdot b)$, $y^2+\sigma^2=m^2(1-(l\cdot b)^2)>0$.
Both types are preserved by $V$.

\paragraph{A common plane construction}
Off $Z=0$ the contact condition gives $b\in\mathcal B$, where
\[
 \mathcal B=\Gamma\cap(HG)^\perp\cap(Hl)^\perp
                    \cap(f^*H^{1-\tau}l)^\perp .
\]
This space has dimension three by orthogonality of $Z,HZ,fZ,HfZ$.
It suffices to find a known plane $L\subset\mathcal B$ containing
$b$ with $\operatorname{pr}_L G\ne0$. In an orthonormal basis
$d_1,d_2$ starting along this projection,
\[
 b\cdot d_1=\varpi/|\operatorname{pr}_L G|,\qquad
 (b\cdot d_1)(b\cdot d_2)=\varpi(b\cdot d_2)/|\operatorname{pr}_L G|.
\]
Both coordinate squares are known, so one and the product suffice.

For type one with $\varpi\ne0$ take
$L=\mathcal B\cap(\varpi^2l-xG)^\perp$.
Indeed $Z\in\mathcal B$, $l\cdot Z=|Z|^2$ and
$b\cdot G=\varpi\ne0$. Take $d_2$ along $f^*Hl$,
so $b\cdot f^*Hl=-\sigma$. At $y\ne0$ use
$\varpi_j^2,\varpi_j\sigma$. At $y=0$ use
$\sigma^2=m^2(1-x^2/\varpi^2)-y^2$ and $\varpi_j\sigma$,
excluding $u=0$ there. These tests vanish on type zero.

\paragraph{Completion of the inverse}
For type zero $D=\mathcal B$ by the identities for $f$.
For type one at $\varpi=0$ they give
$D=(\mathcal B\cap G^\perp)\oplus\langle HG\rangle$.
Use this formula to extend $D$ when testing a crossing.
Here $y\ne0$ off a crossing, so the base selects type one.
In the coordinate product leave $\varpi_j$ unselected when
needed to isolate the label.

Put $R_n=\operatorname{pr}_D(-He_n)$. If some $R_n\ne0$ for $n<i$,
take $L=\mathcal B\cap(He_n)^\perp$. Indeed $R_n\perp b$ and this
works except at $\varpi=0$ with $R_n$ parallel to $H^\tau E$.
Otherwise the line $H^{\tau+1}\langle E,JE\rangle$ is untouched.
Row $i$ meets $\Pi$ and therefore misses that line. Thus $R_i=k_i b$.
When $R_i\ne0$ this determines the line of $b$ uniquely.
By compactness, at nearby frames the untouched line still projects
injectively into the preceding tail and row $i$ still misses it.
Use $L=\{w\in\mathcal B:\langle H^{\tau+1}f(w),e_i\rangle=0\}$.
Its functional on $H^\tau JE\in\mathcal B\cap G^\perp$ equals
$-m^2 k_i$, giving transversality also through $\varpi=0$.

\paragraph{Excluded sets}
On type one omit $(u,y)=(0,0)$ and $(\varpi,y)=(0,0)$.
Here $y$ is, up to a nonzero constant, the real coordinate
of the projection on the first negative line met. Thus each
omitted set is a crossing by the velocity lists.

For $Z=0$ one has $G\in\operatorname{span}\{l,Hl\}$ by
$H$-invariance. On type one this forces $\varpi=0$ and the
variation of $HG$ transverse to $l$ along this level detects
the negative angle. On type zero
$G$ is then parallel to $l$, and varying $G$ in the directions
$u b$ and $JE$ gives two independent transverse derivatives
unless $u=0$, when one uses $(u,Z)$.

For $R_n\parallel H^\tau E$
use $(\varpi,R_n\wedge H^\tau G)$ at $\varpi=0$.
Indeed the angle of $R_n$ in the corresponding negative
line has rates $(0,g)$ since its image by $H$ is fixed.
Subtracting the rates of the contact angle gives the other
negative angle. In each case the two velocity lists above give
independence.

Finally suppose $R_i=0$ with no earlier contact.
On type zero use the base observation $R_i$ itself. Since
$R_i\cdot b=k_i$ and $P_0b=0$, we have
$(P_0 R_i)\cdot b=(d+2e)h_i\ne0$. The zero set is null and
$V_0$-invariant. On type one use $(\varpi,R_i)$ with the
extension of $D$ above. The derivative tangent to $\varpi=0$
has nonzero $P_0$ component by the velocity lists, so the same
pairing, using $V_0k_i=0$, proves independence.
All of these uses of $\varpi$ require only its square in the
regularized norm. Thus the local criterion proves
$V_0$-invariance on the proper opposite roots.
\end{proof}

\subsection{Separation and the limiting measure}\label{sec:30}
To compactify the inputs retain the frame and normalized pivot.
Set $B_*=\sqrt{1+\beta^2}$ and take the closure in the coordinates
\[
 (\bar A,\bar D,\bar F)=(A,D,F)/B_*,
 \qquad B_*^{-2}+|\bar A|^2+|\bar D|^2=1 .
\]
The boundary at infinity is given by $B_*^{-1}=0$.
After taking angular derivatives we divide by $D_n$, where
\[
 y_*=\min\{1,2(B_*^{-2}+|\bar F|^2)\},\qquad D_n^{-1}=B_*^{-2}y_*.
\]
Thus $B_*^2\le D_n\le B_*^4$. On all roots $y_*=1$, since
$z=\beta^2$ on $\mathcal O$, $\beta=1$ on finite roots of
$\mathcal N$ and $|\bar F|=1$ at infinite roots.
At large length call $|S|\le\beta^2/2$, $d_0\le\beta^2/16$
the opposite cone.
In each sign one input component has length at least
$\beta/(2\sqrt2)$ by the first inequality. By the second they
come from different inputs. Dropping the remaining components
costs at most $2\sqrt2d_0/\beta$ by \eqref{eq:5.1}, so
$|F|\ge\beta/2$. Outside this cone $R^2+d_0^2\gtrsim\beta^4$.

An \emph{ordinary test} is the contraction $\mathcal D_c f$ of
a smooth admissible triple with the following coefficients.
With $j=0,1$ small arguments use
\begin{equation}\label{eq:ordinary}
 s_F^{2-j}P_j(p,q,K,a,F/s_F,1/s_F),\qquad s_F=\sqrt{1+|F|^2},
\end{equation}
where $P_j$ is smooth up to the closed hemisphere of the last
two variables. For $j=2$ use a smooth base coefficient independent
of $F$. Smooth entries which outside a ball are sums of homogeneous
terms of integer total degrees $l\le2$ have the required form for
$j\le1$. Indeed after division by $s_F^{2-j}$ each summand has
a factor $(1/s_F)^{2-l}$ times a smooth function near the equator.

Every divided ordinary test extends continuously, also as $c\to0$.
For $j\le1$ the product rule bounds the entry through two angular
derivatives by
\[
 C\sum_{i=0}^2 B_*^{j+i}s_F^{2-j-i}
 \le C' B_*^3/s_F ,
\]
since $|F|\le\sqrt2\beta$. For $j=2$ the bound is $CB_*^2$.
On the boundary $B_*^{-1}=0$ with $\bar F\ne0$, only the homogeneous
quadratic part on normalized inputs remains, multiplied by $y_*$.
At boundary points with $\bar F=0$ the divided bound is
$O(s_F/B_*)$ and vanishes.
These estimates also give uniform convergence of the divided
tests under $C^2$ approximation of their coefficients $P_j$.

For $\mathcal P=c^{-3}d_0^2+d_1^2+\delta^2d_2^2$ use the
continuous lower bound
\[
 \begin{aligned}
 \frac{R^2+\mathcal P}{D_n}
 &\ge W_c:=B_*^{-4}(R^2+\mathcal P)\\
 &=(B_*^{-2}+S(\bar A,\bar D))^2+\mathcal P(\bar A,\bar D)
 \end{aligned}
\]
by homogeneity. At fixed $\delta>0$, if $c\downarrow0$ and
$\int W_c\,d\mu_c\to0$ for probabilities on the compact space,
every weak limit is supported on the roots. This follows by
replacing $c^{-3}$ by one on the right.

\paragraph{Restriction of the equations}
If the probabilities also annihilate the divided ordinary tests,
write $\mu_\infty$ for a weak limit and define
\[
 d\omega=(1+\beta^2)^{-1}d\mu_\infty\quad\text{at finite length},
 \qquad d\omega=d\mu_\infty\quad\text{at infinity}.
\]
The finite part has finite second moment. Evaluate integrands at
infinity by their homogeneous quadratic part on unit inputs.
Thus $\int\mathcal D_0 f\,d\omega=0$ for all ordinary triples.
For entries with at most one small argument, isolate infinity
by cutting off below $|F|=T$ and retaining the homogeneous
quadratic above $2T$. First take limits at fixed $T>3$.
On roots of $\mathcal N$ the cutoff vanishes. On $\mathcal O$,
$|F|=\beta$ is invariant, so the finite contribution tends
to zero by dominated convergence as $T\to\infty$.

The proof of Proposition~\ref{thm:29.1} uses only tests with
at most one small argument. Hence $\omega$ is $V_0$-invariant
on each proper opposite assignment and label. To restrict the
other fast equations to the same subset, use a cutoff vanishing
near $u_j=0$ and exhaust finite lengths $z>1$ by compact intervals.
Any admissible quadratic there can be written in $b$ with base
coefficients and selected as in that proof. Put $P=P_0,V=V_0$.
For the $P^2$ equation replace $P$ by $P-(\omega_P/\omega_V)V$,
where $(\omega_P,\omega_V)$ is the angular velocity of
$(u,\varpi)$ in Section~\ref{sec:29}. The denominator
$\omega_V=\pm\alpha d$ is nonzero. By commutation and
$V$-invariance the replacement leaves the integral unchanged,
and the new field annihilates the cutoff. The missing level has
zero measure by $V$-invariance. Removing the cutoff gives the
separate fast equations, also at infinity.

Subtracting gives the equations on $\mathcal N$. In particular,
for $s^2(\psi\cdot T')^2$ in Section~\ref{sec:25} use
$G_-=A+C=-B-D$ there. The coefficient of the two small arguments
is independent of $F$. Apply each realization globally, subtracting
all opposite contributions including infinity before restricting
lengths.

\subsection{A quadratic test on the second complex line}\label{sec:28}
To choose a single finite $M$ for each $e$ in
Proposition~\ref{thm:25.1}, we now find a two-form $\Theta$
satisfying \eqref{eq:28.1}. Assume the ordinary test equations
of Section~\ref{sec:30} and the concentration estimate
\eqref{eq:31.3}. At fixed $e,M$ take weak limits first in $c$
and then in $\eta$, writing $\omega$ for the resulting measure.
It is $V_0$-invariant on each assignment of $\mathcal O_j$ by
Proposition~\ref{thm:29.1}.
Fix a nonnegative $\phi\in C_c^\infty(0,1)$, extended by zero, and put
\[
 \Phi(a)=\frac1{2\pi}\int_0^{2\pi}\phi(a\cos s)\,ds,\qquad
 W_\phi=z\Phi(r_1/\sqrt z)\quad(z>0).
\]
Set $W_\phi=0$ at $z=0$. For later use put
$H_{\rm wt}(z)=1+(z-1)\chi_0(z)$, where $\chi_0$ is smooth, nondecreasing,
zero for $z\le3$ and one for $z\ge4$. We claim that on each
assignment of $\mathcal O_1$ and for every real two-form $\Theta$,
\[
 \int W_\phi(P_1+\kappa V_1)^2 C\,d\omega=0,\qquad
 C=|\Theta(H_-+\mathrm iJ_-H)|^2,\quad \kappa=e/(\alpha d).
\]

\subsubsection{A product formula for the Airy potential}\label{sec:28.1}
Temporarily put
\[
 (A,B,L,Y)=\big(\Theta(b\wedge h),\Theta(b\wedge k),
              \Theta(H_-),\Theta(J_-H)\big).
\]
Here $C=L^2+Y^2$ and $X=B+L=\Theta(H-a\wedge h)$ is a base
function. Cut $\rho=z\phi(o/\sqrt z)$ off to zero for $z\le1/2$,
leaving it unchanged for $z\ge3/4$. Write
$x=(\alpha d/g)(w\partial_o-o\partial_w)$ acting on $\rho$ alone.
On $\mathcal O$, including mixtures, the normalized fast fields
$P_0/g,V_0/g$ act on products with $\rho$ as
$p=P-\kappa x$, $v=V+x$, where $P(A,B)=(-B,A)$, $V(L,Y)=(Y,-L)$
and all other actions vanish. For a scalar $a_0$ and a quadratic
form $q$ in $A,B,L,Y$, both polynomial in $x$, consider
\[
 \big[a_0(x)C(1,\kappa,\kappa^2)+(v^2,-pv,p^2)q(x)\big]\rho .
\]
Both fast divergences vanish since $(p+\kappa v)(C\rho)=0$
and the second term is an Airy stress. Require $a_0(0)=1$
to preserve the mean. Since $A,Y$ use one copy of $b$, $B$ two
and $X$ none, admissibility after substituting $L=X-B$ requires
eliminating $B^2,AB,BY$. Their coefficients are detected by the
value and first derivatives at the origin on
\[
 (A,B,L,Y)=(-\sin t,\cos t,-\cos s,\sin s).
\]
Indeed $B=1$ there, $X$ vanishes through first order and
$A,Y$ have independent differentials. On these circles
$P=\partial_t$, $V=\partial_s$ and $C=1$.
Put $z_\pm=t\pm s$, $r_\pm=x(\kappa\mp1)/2$. Then
$p=D_++D_-$ and $v=D_+-D_-$ with
$D_\pm=\partial_{z_\pm}-r_\pm$.
For each sign, omitting the subscript, write $U=\sin z$,
$W=1-\cos z$ and
\[
 R=1+3r^2+2r^3U+(r^4-r^2)W,\qquad S=U+2rW .
\]
At zero $D^2R=D^3R=S=D^2S=0$, $DR=-r(1+r^2)$ and $DS=1$.
Set
\[
 a_0=\prod_\pm(1+3r_\pm^2),\quad
 q=\frac{R_+R_- -S_+S_-\prod_\pm \big(r_\pm(1+r_\pm^2)\big)-a_0}{x^2}.
\]
By the product rule, every shifted derivative of order two
or three of $x^2q+a_0$ vanishes at zero. The $S_+S_-$ term
cancels the mixed derivative $D_+D_-$ and every other term
has a vanishing factor. Since
$(v^2,-pv,p^2)a_0=x^2a_0(1,\kappa,\kappa^2)$, the triple
vanishes through first order. To preserve these derivatives
it suffices to match $q$ through degree three. Expand and use
\[
 \begin{aligned}
 U_\pm&\mapsto AL\pm BY,& W_\pm&\mapsto LX+Y^2\mp AY,\\
 U_\pm W_\mp&\mapsto X(A\pm Y),&
 U_+U_-&\mapsto2LX,\qquad W_+W_-\mapsto0.
 \end{aligned}
\]
These substitutions agree through degree three on the circles,
where $U_+U_-+W_+W_-=2LX$. The numerator is divisible by $x^2$.
Its degree-eight term disappears with $W_+W_-$, and its
degree-seven terms cancel. Thus $\deg_x q\le4$, with $q$
unchanged by simultaneous reversal of $x,A,Y$.

We now return to the model variables $S$ and $z=|F|^2$, keeping
$A,B,L,Y$ for the four pairings with $\Theta$.
On $\mathcal O_1$ at finite length $S=2|F_+|^2-z=-1$.
Replace each $w^2$ by $(z-1)/2-o^2$. By parity any unpaired $w$
multiplies only $XA$ or $XY$, so the terms are admissible.
Select a sign $\alpha_0$ by replacing one $b$ with
$(b+\alpha_0(\alpha b))/2$ as in Section~\ref{sec:27.5}, inserting
$|b|^2$ first for base terms. The cutoff keeps $z$ away from
zero. Each test uses at most one small argument and is a finite
sum of homogeneous terms of degrees at most two outside a ball.

\subsubsection{Errors before taking the limit}\label{sec:28.2}
Throughout the support of the weight and its derivatives
$o\gtrsim_\phi\sqrt z$. Thus in the compactification of
Section~\ref{sec:30} the only roots in this support belong
to $\mathcal O_1$. Nearby, both opposite components have size
comparable with $B_*=\sqrt{1+\beta^2}$. By \eqref{eq:5.1}
discarding the smaller components changes the inputs by
$O_\phi(d_0/B_*)$, hence the Hessian by $O_\phi(d_0)$ by
homogeneity. On the projected data the error in the substitution is
\[
 (z-1)/2-o^2-w^2=r_0^2-R/2,
\]
which is invariant under fast motion. Here
$d_2\gtrsim_\phi r_0r_1$, since the projected pivot has lengths
$r_i/|F_+|$ on the two lines determined by $F_+$ and its complex
orthogonal complement. This lower bound uses the selected
components alone in \eqref{eq:5.2}, with the original denominator.
Projection changes $R$ by $O(d_0)$.

A slow derivative of $r_0^2$ is $O(r_0 B_*)$. The coefficient
of the substitution error and its first two derivatives are
bounded for fixed $e,\phi$ by rescaling. Vanishing fast divergences
therefore bound the terms of orders zero and one together by
\[
 C_{e,\phi}(d_0+|R|+d_2^2/B_*^2+c d_2).
\]
Using $D_n\ge B_*^2$ and the notation of \eqref{eq:31.2},
the mean of the expression in parentheses after division by $D_n$
is at most
$(1+c^{3/2}+c/\delta)\sqrt{I'_c}+\delta^{-2}I'_c$
by Cauchy--Schwarz. Away from the root neighbourhoods the divided
tests are bounded and the mass is $O_\eta(c^4)$. After division
by $c^2$, \eqref{eq:31.3} gives total error
$O_{e,M,\phi}(\sqrt\eta+\eta c^2/\delta^2+\sqrt\eta\,c/\delta)+o_\eta(1)$.

\paragraph{The coefficient of $c^2$}
Use the pivot comparison of Section~\ref{sec:31.2} on the second
cap. The limiting slow motions preserve $\mathcal O_1$, so the
substitution is exact through two slow derivatives. At infinity
keep only degree two on unit inputs. Average first under $V_0$,
which commutes with both slow fields. The nonzero frequencies of
the weight are multiples of $d$, distinct from the frame
frequencies $g,2g$ for $1<g/d<3/2$. Thus every positive power
of $x$ contributes zero. The product gives
$q(0)=-\kappa AY-\kappa^2(BL+C)+(\kappa^2-1)Y^2/2$.
Its $V_0$ mean is a multiple of $C$, invariant under both fast
fields, so its Airy stress averages to zero. Only the weight
$W_\phi$ remains, also invariant under slow motion. This proves
the claim.

\subsubsection{The two-form}\label{sec:28.3}
For any unit negative vector $v$,
\[
 Z=H_-+\mathrm i J_-H
  =(v+\mathrm i Jv)\wedge(Hv+\mathrm i JHv).
\]
The two complex vectors on the right have eigenvalue
$-\mathrm i\kappa$ for $J_++\kappa J_-$. Hence the ordered
rotations for this generator transport the bivector $Z$. Put $p=(e/d)^3$ and
$\Theta_*=\mathcal A_2(p)/p$ as in Section~\ref{sec:8}.
For $I=(i,j)$ with $i<j\le8$, put $u_I=(j-i)p^{i+j-3}Z_I$,
$\gamma_I=-\kappa(d_i+d_j)/2$ with the partial sums of Section~\ref{sec:8}. Then
\[
 |\Theta_*(Z)|^2+(P_1+\kappa V_1)^2\mathfrak C_\gamma(u)
 \ge\frac12\sum_I |u_I|^2\ge p^{24}=:b_e.
\]
Indeed the relative error in \eqref{eq:diagcor} is
$O(p/\kappa^2)=O(e/d)$, uniformly for both signs and smaller
still at unit speed. Deleting row nine leaves at least half
of $|Z|^2=4$ and $i+j-3\le12$.
By real polarization the correction is a linear combination of
$|\Theta(Z)|^2$ with $\Theta$ real. The claim therefore gives
\[
 b_e\int_{\mathcal O_1}W_\phi\,d\omega
 \le\int_{\mathcal O_1}W_\phi|\Theta_*(Z)|^2\,d\omega .
\]
Only now let $\phi(t)=t^2\chi_n(t)$ with $0\le\chi_n\le1$
smooth, compactly supported in $(0,1)$ and tending to one there.
Since $0<r_1/\sqrt z\le1/\sqrt2$ on $\mathcal O_1$, including at
infinity, the mean of $(\cos s)_+^2$ gives
$0\le W_\phi\le r_1^2/4$ and $W_\phi\to r_1^2/4$.
The finite part has finite second moment and $r_1=0$ on the
other roots. Dominated convergence proves
\begin{equation}\label{eq:28.1}
       b_e\int r_1^2\,d\omega\le
       \int r_1^2|\Theta_*(Z)|^2\,d\omega .
\end{equation}

Use $\Theta=\Theta_*$ in Section~\ref{sec:25}.

\subsection{The angular inequality}\label{sec:31}
Put $\tau=\Lambda_*c^{3/2}$, $\varepsilon=\eta c^2$ and
$\delta=\eta^{1/4}$, with $\Lambda_*>0$ fixed. We work on the
limiting frames of Section~\ref{sec:5.1}, with the two-sign rule
for the compressed rotations and arbitrary inputs $A,D$ of
Section~\ref{sec:24}. We use the first pivot when
$1-|K\cdot e_1|\ge\delta/3$ and the second when
$1-|K\cdot e_1|\le\delta$. Recall that
\[
 R=1+S,\quad \beta^2=|A|^2+|D|^2,\quad
 \mathcal P=c^{-3}d_0^2+d_1^2+\delta^2d_2(e_i)^2 ,
\]
where $i$ denotes the chosen pivot. Proposition~\ref{thm:5.1} provides
a fixed positive multiple of $\mathcal P$ in units of $\tau^2$.
Indeed $1-(K\cdot e_1)^2\ge\delta/3$ on the first band, and
the second row estimate is uniform on the cap.

\begin{proposition}\label{thm:31.1}
Take $\mathcal U=U+MW$ of Section~\ref{sec:25} with $\varrho$
sufficiently small, $0<e=2\nu\le\varrho^{120}$ and
$\Theta$ as in Section~\ref{sec:28}. Given $0<\zeta<1/3$ and $q_0>0$,
choose $M$ sufficiently large and then $\eta>0$ sufficiently small.
On either band there is $\gamma>0$
such that for every sufficiently small $c>0$ there is an
admissible correction $k$ with
\begin{equation}\label{eq:31.1}
 G_c(R+\varepsilon\mathcal U)+\mathcal D_c k+q_0\mathcal P
 \ge (1/3-\zeta)R^2+\gamma\varepsilon^2D_n .
\end{equation}
In particular the last term dominates
$\gamma\varepsilon^2(1+\beta^2)$.
\end{proposition}

\subsubsection{Concentration at the roots}\label{sec:31.1}
\emph{Proof of Proposition~\ref{thm:31.1}.}
Fix $\varrho,e$ as above. If the assertion fails, there are
$\zeta,q_0$ for which arbitrarily large $M$ fail. Choose such
an $M$ satisfying the lower bound below and pass to failures
along $\eta\downarrow0$ on one band. Write
$k=-2\varepsilon k_*/3+k_{\rm ord}$, using the interpolation of
Section~\ref{sec:27.5} and representatives of
Sections~\ref{sec:26.1} and~\ref{sec:33.2}. We can vary
the ordinary triple $k_{\rm ord}$ freely.

\paragraph{Comparison before separation}
Since $R$ is invariant,
$G_c(R+\varepsilon\mathcal U)=R^2/3+2\varepsilon R\mathcal U/3
+\varepsilon^2G_c(\mathcal U)$.
Near the compact set $\{\beta\le B,\ R=d_0=0\}$ for large $B$,
and on the opposite cone, \eqref{eq:M2} and
Proposition~\ref{thm:27.1} give, without restrictions on $d_1,d_2$,
\[
 \mathcal D_c k_*-R\mathcal U=RE_1+c^2 E_2+
 O_{e,\varrho,M}\big((1+\beta)(c|R|+d_0)\big).
\]
Here $E_1$ interpolates the errors, with $|E_1|\le C_e r_1$
independently of $M$. The term $E_2$ includes $\chi(z)$,
vanishes on $\mathcal N$ and has zero $V_0$ mean on proper
opposite roots. Extend it by a compact cutoff equal to one near
the bounded zeros of $R=d_0=0$ in its support.

Let $\ell$ interpolate the linear triples and extend $E_1$ by
its formula with a factor $o$ or $w$. On both families
$\mathcal D_c k_*-R\mathcal D_c\ell-c^2 E_2$ and
$\mathcal D_0\ell-\mathcal U-E_1$ vanish by matching.
Near a bounded zero with both inputs nonzero, \eqref{eq:5.1}
allows projection to the corresponding family at cost $O(d_0)$
by dropping the smaller signs and, on $\mathcal N$, projecting
one input onto the complex line of the other.
At an intersection of the families assume $|D_-|$ bounded below,
interchanging inputs if necessary. Discard $D_+$ and project
$A_-$ onto the complex line of $D_-$ at cost $O(d_0)$.
Both remainders now vanish on $A_-=0$ and on $A_+=0$.
Integrating a mixed second derivative bounds each by
$C_{e,\varrho,M}|A_+||A_-|=O_{e,\varrho,M}(d_0)$.
On the cone, projection costs $O(d_0/\beta)$ in the inputs,
hence $O_{e,\varrho,M}(\beta d_0)$ in a cubic. In both regions
$R(\mathcal D_c-\mathcal D_0)\ell=O_{e,\varrho,M}(c B_*|R|)$.

Elsewhere $R^2+d_0^2$ is bounded below on bounded sets and
grows at least as $\beta^4$ at infinity, controlling the
$O_{e,\varrho,M}(B_*^3)$ error given by the product rule.

\paragraph{The limit in $c$}
Absorb this last error and apply Young's inequality to $RE_1$
and to the errors involving $c|R|+d_0$. Since $d_0^2\le c^3\mathcal P$,
for some $a=a(\zeta,q_0)>0$ we obtain
\begin{align*}
 &\zeta R^2+q_0\mathcal P+\varepsilon^2 G_c(\mathcal U)
 -\frac{2\varepsilon}3(\mathcal D_c k_*-R\mathcal U)\\
 &\hspace{12mm}\ge a(R^2+\mathcal P)+\varepsilon^2 H_c
                   -\frac23\varepsilon c^2 E_2,\qquad
 H_c=G_c(\mathcal U)-C_{e,\zeta}r_1^2-C'c^2B_*^2 .
\end{align*}
Here $C_{e,\zeta}$ is independent of $M$ and $C'$ may depend
on the fixed data. Choose the failing $M$ above so that
$M^2 b_e/10\ge1+C_{e,\zeta}$, using the larger constant for
the two bands.

Divide by $D_n$ and replace $(R^2+\mathcal P)/D_n$ by $W_c$.
The resulting lower bound is continuous on the closed hemisphere.
Indeed $H_c$ has continuous normalized coefficients and $E_2$ has
compact support. For fixed $\eta$, take failures of \eqref{eq:31.1}
with $c,\gamma\downarrow0$. Apply Lemma~\ref{lem:separate}
to the lower bound plus the divided ordinary tests minus
$\gamma\varepsilon^2$. This yields probabilities $\mu_c$
annihilating those tests. Averaging under simultaneous reversal
and writing $\langle f\rangle_c=\int(f/D_n)\,d\mu_c$, we have
\begin{equation}\label{eq:31.2}
 aI'_c+\varepsilon^2\langle H_c\rangle_c
 \le \frac23\varepsilon c^2\langle E_2\rangle_c+o_\eta(\varepsilon^2),
 \qquad I'_c=\int W_c\,d\mu_c .
\end{equation}
Here $o_\eta$ refers to $c\to0$ with $\eta$ fixed. Since
$H_c=O_{e,\varrho,M,\zeta,q_0}(B_*^2)$ and $E_2$ is bounded,
suppressing $\zeta,q_0$ in the constants gives
\begin{equation}\label{eq:31.3}
 I'_c\le C_{e,\varrho,M}(\varepsilon^2+\varepsilon c^2)+o_\eta(\varepsilon^2)
 \le C'_{e,\varrho,M}\eta c^4+o_\eta(c^4).
\end{equation}
We can now use the root measure $\omega$ of Section~\ref{sec:30}.
For the second pivot one may interchange the first two deletions
in the fast argument. Indeed the first compression is injective
on $K^\perp$ on the cap, so each row already projects to a single
original line or the kernel. Either order preserves the other
condition, and the later tails agree.

Divide \eqref{eq:31.2} by $\varepsilon^2$. The separate fast
equations give $\langle E_2\rangle_c\to0$ while
$c^2/\varepsilon=1/\eta$ is fixed. Dropping $aI'_c$ yields
\begin{equation}\label{eq:31.4}
 \int G_0(\mathcal U)\,d\omega\le C_{e,\zeta}\int r_1^2\,d\omega
\end{equation}
with a constant independent of $M$.

\paragraph{Bounding the second line}
Take a weak limit as $\eta\to0$ in the compact variables of
Section~\ref{sec:30}, retaining the unit pivot and family
labels. Use $d\mu=H_{\rm wt}\,d\omega$, where $H_{\rm wt}$ is from
Section~\ref{sec:28}. Its density $H_{\rm wt}/(1+\beta^2)$
relative to the compactified probability is between $1/5$ and
one, with limit one at infinity. Integrands against $\omega$
use their quadratic part there.
Proposition~\ref{thm:25.1} and \eqref{eq:28.1} now give
\[
 \frac13\int U^2\,d\omega+
 \left(\frac{M^2b_e}{10}-C_{e,\zeta}\right)
 \int r_1^2\,d\omega\le Ce^2 ,
\]
since $\int\beta^2\,d\omega\le1$. The coefficient in parentheses
is at least one. Thus by the first part of
Proposition~\ref{thm:25.1},
\begin{equation}\label{eq:31.5}
 \int\big(r_1^2+s^2|T|^2|\pi_L\psi|^2\big)\,d\omega\le Ce^2 .
\end{equation}
The constant is independent of $\varrho,e$. Write $[v]=vv^t$,
so that $|T|^2\pi_L=[T]+[JT]$ also at $T=0$.

\subsubsection{Two projection equations}\label{sec:31.2}
We now use tests whose terms of orders zero and one in $c$
vanish on the families. In the first and last entries of an
ordinary triple take, componentwise,
\[
 H_{\rm wt}\pi_\Pi,\qquad s^2\{f(z)Z^\dagger+q(z)[k]\},
\]
where
\[
 Z^\dagger=[T]+[JT]-r_0^2[k]-r_1^2[b]+
  (vw-uo)(kb^t+bk^t).
\]
Take smooth $f,q$, eventually constant and affine respectively.
To check that each entry uses at most two arguments, put
$T_0=HF-uh+oa$, $D=wb-vk$. Since $T=T_0+D$ and $JT=-HJ_-F$,
\[
 Z^\dagger=[T_0]+T_0D^t+DT_0^t+[HJ_-F]-[uk+ob].
\]
Here $T_0$ is a base vector, $D$ is quadratic in $b$, and the
last two vectors inside brackets are linear in $b$. This verifies
admissibility. Near the roots on both families the first entry
is $P_0$-invariant, since $H_{\rm wt}=1$ near the roots of $\mathcal N$
and $P_0$ rotates $h,k$ in $\Pi$. The last entry is $V_0$-invariant.
Indeed $T$ rotates in $L$, the pairs $(u,v)$ and $(o,w)$ rotate
in opposite directions so that $vw-uo$ is fixed, and $V_0$
fixes $h,k,b$. This argument also applies to mixtures.

The fast and slow motions commute. Thus the terms of orders zero
and one vanish on the families, and elsewhere near roots the
projection and mixed difference of Section~\ref{sec:31.1}
give an error $O(d_0)$. Its mean is $O_\eta(c^{7/2})$, since
$\langle d_0\rangle_c\le(\int B_*^{-4}d_0^2\,d\mu_c)^{1/2}
\le c^{3/2}\sqrt{I'_c}$ by \eqref{eq:31.3}.
Off those neighbourhoods the divided tests are bounded and
the mass is $O_\eta(c^4)$. Divide by $c^2$ and pass to the limits.

The first pivot is transported exactly. For the second, only
the inverse first stage moves $e_2$ in the moving frame.
Its uncompressed generator $B$ satisfies $BK=0$, so on the cap
$\|Q_1 B Q_1-B\|\le C\sqrt\delta\|B\|$.
Since the projection of $e_2$ off $K$ stays bounded below, replacing
this stage by the full rotation costs $O(\sqrt\delta)$ through
two slow derivatives. This comparison applies only to the
surviving slow coefficients. The fast and mixed cancellations
use the actual commuting fields. The full rotation preserves
both positive lines, acting on $a$ within $\langle a,b\rangle$.
Thus as $\eta\to0$ we obtain
\begin{equation}\label{eq:31.6}
 \int P_1^2\pi_\Pi\,d\mu=0,\qquad
 \int V_1^2\big(s^2(f Z^\dagger+q[k])\big)\,d\omega=0 .
\end{equation}
The full first stage acts on $h+\ii k$ up to phase for $P_1$
and fixes the pivot for $V_1$. Thus in the latter equation
$h,k,L$ follow the ordered rotations of $J_-$, with $h,k$
in its kernel.

\paragraph{Fast moments}
Put $I=\int s^2\,d\mu$. We claim
\[
 \int|\pi_\Pi\xi|^2\,d\mu=2I,\qquad
 \int_{\mathcal N}(z-1)s^2\,d\mu=0 .
\]
The first follows by applying the $P_0^2$ equation to $H_{\rm wt}s^2$,
since $P_0^2s^2=2g^2((s')^2-s^2)$. On $\mathcal N$ put
$P=P_0$, $Z=z-1$, $Y=s^2-(s')^2$. Here $PF=dG_-$,
$PG_-=-dF$ and $z+|G_-|^2=2$, so $P^2Z=-4d^2Z$ and
$P^2Y=-4g^2Y$. The separate $P^2$ equation gives zero mean for
$Z(s^2+(s')^2)$. On the span of $ZY,(PZ)(PY)$ the product
rule gives determinant $16(d^2-g^2)^2\ne0$ for the coefficient
matrix of $P^2$. Both tests are admissible, since
$(PZ)(PY)=-8dg\langle F,G_-\rangle ss'$ uses only one small
argument. Hence $ZY$ also has zero mean. Adding proves the
second identity, which passes to the limit since $Z=0$ on the
common boundary.

On $\mathcal N$ the projection onto $L$ comes with a factor
$|T|^2=z$. We can retain this factor even at $z=0$, since
\begin{equation}\label{eq:retainz}
 \int_{\mathcal N}(1-z)_+s^2\,d\mu
 \le C\int_{\mathcal N}z(1-z)_+s^2\,d\mu .
\end{equation}
Take $w(z)=(1+6z)(1-z)_+^4$. The test $w(z)s^2$ uses only
ordinary arguments and vanishes through order two at $z=1$,
so smooth approximation is allowed. On $z<1$ complete the
square in $Ps$ to get
\[
 P^2(ws^2)\ge
 \left[4d^2(1-z)w'-2g^2w+
 \left(w''-2(w')^2/w\right)(Pz)^2\right]s^2 .
\]
By Cauchy--Schwarz $(Pz)^2\le4d^2z(2-z)$. The bracket is
$8d^2-2g^2>0$ at zero and uniformly positive near zero for
$1<g/d<3/2$. Elsewhere it is bounded below by $-C(1-z)^2$.
On that remaining interval $(1-z)^2\le C' z(1-z)$.
Integrating the separate $P^2$ equation, with $H_{\rm wt}=1$ on
$\mathcal N$, gives \eqref{eq:retainz}.

\paragraph{One weight for both families}
For $w=\mathbf w(p)$ of Section~\ref{sec:8} and an orthogonal projector $A$ put
\[
 N_p(A)^2=\sum_i w_i^2 A_{ii},\qquad
 R_p(A)=\sum_{\substack{1\le i,j\le8\\i\ne j}}
       \frac{w_i w_j A_{ij}}{(\lambda_i-\lambda_j)^2},
 \qquad \lambda_j=\sum_{i<j}\theta_i/2 .
\]
For a complex line transported at unit speed by its ordered motion
$D$, \eqref{eq:diagcor} applied to the weighted coordinates of
an orthonormal complex pair gives
\[
 |\pi w|^2+D^2R_p(\pi)=(1+O(p))N_p(\pi)^2,\qquad
 |D^j R_p(\pi)|\le C N_p(\pi)^2\quad(0\le j\le2).
\]
Indeed the real Gram matrix of the coordinates of $l+\ii Jl$
is $\pi$, and the fixed gaps and \eqref{eq:8.1} bound each
differentiated coordinate after weighting. Set
$N_x=N_{\varrho^{15}}(\pi_\Pi)$, $N_y=N_\varrho(\pi_L)$ and $E=\int N_x^2\,d\mu$.
An orthonormal pair loses at most one unit of squared norm on
deleting row nine, so $E\ge\varrho^{210}/5$ and
$N_y^2\ge\varrho^{14}$ where $T\ne0$.
Apply the first equation of \eqref{eq:31.6} to $R_{\varrho^{15}}$.
The first fast moment gives $I\ge E/4$.

Since $J_-h=0$, \eqref{eq:8.1} gives
$|V_1^j s|\le C\varrho^{15}N_x$ for $j=1,2$.
On $T\ne0$, the product rule and Young's inequality now give
\begin{align*}
 V_1^2(s^2R_\varrho(\pi_L))
 &\ge \tfrac12\varrho^{14}s^2-s^2|\pi_L\psi|^2
                         -C\varrho^{30}N_x^2,\\
 |V_1^2(s^2R_\varrho([k]))|&\le C(s^2+\varrho^{30}N_x^2).
\end{align*}
Indeed the first cross term is
$O(\varrho^{15}|s|N_xN_y^2)$, absorbed by a fraction of
$s^2N_y^2$. The second bound uses only the bounded derivatives
of $k$ and holds also for $[b]$ and at $T=0$.

Apply $R_\varrho$ to the second equation in \eqref{eq:31.6} with
\[
 f(z)=1+B\varrho^{-14}(1-z)_+,\qquad q(z)=(z-1)_+/2 .
\]
Smooth approximation is legitimate since $V_1z=0$. Relative to
$\mu$, the matrix after removing $s^2$ is
\[
 \begin{cases}
 \big(|T|^2\pi_L+r_1^2([k]-[b])\big)/H_{\rm wt},&\mathcal O,\\
 z f(z)\pi_L+q(z)[k],&\mathcal N .
 \end{cases}
\]
On $\mathcal O$ we used $r_0r_1=0$ and
$r_0^2+r_1^2=(z-1)/2$. These identities hold through two
$V_1$ derivatives. There $|T|^2/H_{\rm wt}\ge1/2$, including at infinity.
By \eqref{eq:31.5} the errors from $r_1^2$ and the projection
$|\pi_L\psi|^2$ together cost at most $C_B\varrho^{-14}e^2$,
since $f\le1+B\varrho^{-14}$.

On $\mathcal N$ choose $B$ large and independent of $\varrho,e$.
The extra term $Bz(1-z)_+s^2/2$ then covers both the deficit
$\varrho^{14}(1-z)_+s^2/2$ and the error $C(z-1)_+s^2$ from
$[k]$ after integration. Indeed \eqref{eq:retainz} controls the
first integral and the second fast moment equates the integrals
of $(1-z)_+s^2$ and $(z-1)_+s^2$. Since $zf(z)\le2+B\varrho^{-14}$
on $\mathcal N$, we conclude
\[
 0\ge\tfrac14\varrho^{14} I
       -C_B\big(\varrho^{16} E+\varrho^{-14}e^2\big).
\]
This contradicts $I\ge E/4$ for small $\varrho$, since
$e\le\varrho^{120}$ and $E\ge\varrho^{210}/5$. This proves
Proposition~\ref{thm:31.1}. \qed

\section{Extension of the tensors to the product}\label{sec:extension}
The angular estimates use a choice of projection axis, or pivot.
We realize the entries by tensors at $(p,q)$ for all tangent
directions at once. Near $K=\pm e_1$ we switch from the first
pivot to the second. Interpolating two mixed entries reduces
their square, so we first construct a height to cover this loss.

\subsection{A height on the overlap}\label{sec:32}
Put $\chi=K\cdot e_1$. For $3/4<|\chi|<1$ let
\[
 \ell=\sqrt{1-\chi^2},\quad a=(e_1-\chi K)/\ell,\quad
 b=Ja=Na,\quad z=(K-\chi e_1)/\ell=\ell K-\chi a.
\]
We orient the frame using the first pivot. With $w_j,d_j,\theta_j$
as in Section~\ref{sec:8}, put
\[
 Z=z+\ii b,\quad \widehat w_j=w_j/w_2,\quad \omega=c\chi/4,\quad
 \varphi=\sum_{j=2}^8 \widehat w_j z_j,\quad N_Z^2=\sum_{j=2}^8\widehat w_j^2|Z_j|^2 .
\]
We omit the ninth coordinate since $d_9=d_8$. Orthonormality of
$z,b$ in $e_1^\perp$ gives $|Z_9|^2\le1$, whence
$N_Z^2\ge(w_8/w_2)^2$. For $R,h$ constant along both motions define
$\mathcal H(R,h)=\mathfrak C_\gamma(u)/3$, using the following pairs
for $2\le j\le8$,
\[
 (u_i,\gamma_i)=(R,0),\quad
 (h\widehat w_j Z_j/2,\omega d_j),\quad(h\widehat w_j\overline Z_j/2,-\omega d_j).
\]
The conjugate pairs make $\mathcal H$ real. It is affine in $R$,
since the diagonal terms are omitted in $\mathfrak C_\gamma$.
We claim that, for sufficiently small $\varrho$,
\begin{equation}\label{eq:32.1}
 \frac13(R+h\varphi)^2+XY\mathcal H(R,h)
 \ge\frac1{12}(R^2+h^2N_Z^2).
\end{equation}
Both fast fields fix $Z$. Compressing $J,N$ off $e_1$ sends
$z,b$ to $-\chi b,\chi z$, so $Z$ has eigenvalue $\ii\chi$
for both compressions. Apply \eqref{eq:8.1} with first row zero.
For $1\le k=u+v\le2$ this gives
\[
 \widehat w_j X^uY^v Z_j
  =(\ii\omega d_j)^k\widehat w_j Z_j
     +O\big(\varrho(c\theta_7)^kN_Z\big).
\]
Indeed each earlier row costs a factor at most $\varrho$, and
$\theta_1/\theta_7=64$. The gaps are at least $|\omega|\theta_7$
by \eqref{eq:rowloss}. Hence \eqref{eq:diagcor} reduces the
left side of \eqref{eq:32.1} to
\[
 \tfrac13(R^2+h^2N_Z^2/2)+O\big(\varrho(R^2+h^2N_Z^2)\big).
\]
The estimate is uniform as $|\chi|\to1$ with $z$ retained. The
same calculation bounds derivatives of $\varphi$ of orders one
and two by $O(cN_Z)$ and $O(c^2N_Z)$.

\subsection{The two choices of the projection axis}\label{sec:33}

The sign of a primary plane depends on the tangent directions.
To use it in a metric we must represent the signed expressions
by bilinear forms.

Return to an orthonormal frame $p,x,q,y$ on the spheres with spin
moments $\Omega_1,\Omega_2$. Here $F$ denotes the unscaled difference,
and $e$ is the chosen row. Thus
\[
 F=\widehat p-\widehat q,\quad r=|F|,\quad
 r^2/2=1-\sigma,\quad B=1-(e\cdot\widehat p)^2,
\]
where $\sigma=\widehat p\cdot\widehat q$. Orient the frame by $\langle \Omega_1 e,\Omega_2 e\rangle>0$.
For $\iota=1-|K\cdot e_1|$ use $e_1$ on $\iota>\delta/3$ and
$e_2$ on $\iota<\delta$. Interpolate smoothly on
$\delta/2<\iota<3\delta/4$. Fixing $\delta$ before decreasing
$c$ keeps $B,\sigma$ bounded away from zero on the respective
domains near the coincident end. In the sphere cutoffs replace
$K$ by $\widehat p$ as in Section~\ref{sec:33.3}.

\subsubsection{Quadratic representatives of the two signs}\label{sec:33.1}
Let $\alpha$ denote the sign of the first primary plane on the
commuting comparison frame of Section~\ref{sec:5.1}. This is the
assignment $\alpha=\pm1$ of Section~\ref{sec:24}. We seek
representatives of both $S=\langle \Omega_1 \widehat p,\Omega_2 \widehat p\rangle+\langle \Omega_1 \widehat q,\Omega_2 \widehat q\rangle$
and $\alpha S$ in each of the three entries of a symmetric tensor.
Set
\begin{align*}
 L&=\mathcal J(p,C_{\Omega_2 e}C_ep),\quad
 L'=2\big(\ell(p,q)-(p\cdot q)\widehat p\big),\\
 Q_e(M)&=\frac2B\langle e\wedge Me,\,
                 F\wedge MF+L'\wedge ML'-\tfrac12r^2 M\rangle .
\end{align*}
In the order $11,12,22$ define
\begin{align*}
 Q&=\big(Q_e(\Omega_1),\,\langle \Omega_1 \widehat p,\Omega_2 F\rangle-\langle \Omega_1 F,\Omega_2 \widehat q\rangle,\,Q_e(\Omega_2)\big),\\
 Q'&=\big(2\langle \Omega_1 \widehat p,\Omega_1 F\rangle-r^2,\,Q'_{12},\,r^2+2\langle \Omega_2 \widehat q,\Omega_2 F\rangle\big),\\
 Q'_{12}&=\frac2B\left[\langle \Omega_1 \widehat p,LF\rangle+
 \frac{r^2}{2}\left(\frac{e\cdot \widehat p}{\sigma}\langle \Omega_1 \widehat q,\Omega_2 e\rangle-\langle \Omega_1 e,\Omega_2 e\rangle\right)\right].
\end{align*}
We extend the constant terms in the pure entries homogeneously,
multiplying by $|x|^2$ or $|y|^2$, respectively. Each summand
uses at most one of the small tangent arguments.

\begin{proposition}\label{thm:33.1}
Suppose $E_*+|S|=o(\rho^2)$ as in Section~\ref{sec:5.1}. Then,
for $ij=11,12,22$ and through two angular derivatives,
\begin{equation}\label{eq:33.1}
 Q_{ij}=S+O(\mathcal E),\quad Q'_{ij}=\alpha S+O(\mathcal E),\quad
 \mathcal E=E_9+\rho|S|+\rho^2 E_* .
\end{equation}
On a commuting equal-speed frame all six expressions vanish
if the projection of the pivot to $K^\perp$ lies in the summand
on which $J=N$.
\end{proposition}

\begin{proof}
On the commuting comparison frame the four complex multipliers
relative to $J=\mathcal J(p_0,x_0)$ are
\[
 (\omega_{1i})=(1,t,t,t),\quad (\omega_{2i})=\alpha(w,-1,-w,w),\quad
 \widehat p=tK+a,\quad \widehat q=wK+d,
\]
with $a,d$ on lines one and two and
$|a|^2=1-t^2$, $|d|^2=1-w^2$. Relative to the convention in
Section~\ref{sec:4.1}, the pivot orientation multiplies the second
speed row by $-\alpha$ and hence multiplies the mixed entry $S$
by the same factor. Substituting $\Omega_1\widehat p=Ja$,
$\Omega_2\widehat q=Nd$, $\Omega_1\widehat q=tJd$ and
$\Omega_2\widehat p=wNa$ gives
\[
 \sigma=tw,\quad S=\alpha(w-t)(1+tw),\quad
 Q_{12}=S,\quad (Q'_{11},Q'_{22})=2(w-t)(t,w).
\]
Since $t,w=1+O(\rho^2)$, these three entries satisfy \eqref{eq:33.1}.

For $Q'_{12}$ first take $e=\chi K+u$ with $u\in U_+$ and
$c'=\Omega_2 e\in U_+$. Here $N=\pm J$ on $U_\pm$. The positive
summand consists of lines one and four for $\alpha=1$, two
and three for $\alpha=-1$.
The vector involution $\exp(\pi(J-N)/2)$ is $-I$ on $U_-$ and $I$ elsewhere.
Its spin lift preserves the line of $P=p_0$, since on
$\langle P,X\rangle$, $X=x_0$, the generators $\rho_{\rm sp}(J),\rho_{\rm sp}(N)$ act by
a rotation of speed four and by zero. Every Clifford expectation
at $P$ with an odd number of arguments in $U_-$ therefore vanishes.

Write $b=\sqrt{(1+t)/2}$, $p=bP+C_aP/(2b)$. Then
$C_{Ja}C_ap=|a|^2x$, where $x=bX-C_aX/(2b)$. This gives
$\langle Ja,La\rangle=|a|^2\langle \Omega_1 e,c'\rangle$. In
$\langle C_{Ja}C_dp,C_{c'}C_ep\rangle$
the $u$ term vanishes by the involution, since $K$-parity retains
zero or two copies of $a$, and $Ja,d$ lie in opposite signs.
The remaining term is
\[
 \frac{\chi}{2}
 \langle(C_{Ja}C_dC_a+C_aC_{Ja}C_d)P,C_{c'}P\rangle
 =-\chi |a|^2\langle C_dX,C_{c'}P\rangle
 =\chi |a|^2\langle Jd,c'\rangle .
\]
Here $C_{Ja}C_aP=|a|^2X$ and $C_dX=-C_{Jd}P$.
If $\langle Jd,c'\rangle\ne0$, then $e\cdot \widehat p=t\chi$ and
$\Omega_1 \widehat q=tJd$. The last term of $Q'_{12}$ therefore replaces $|a|^2$
in this error by $|a|^2-r^2t/(2w)=O(|S|)$. The kernel component of $F$
costs $O(\rho|S|)$ as well. Since
$|a|^2-r^2/2=t(w-t)$ and $\langle \Omega_1 e,\Omega_2 e\rangle/B=1+O(\rho)$, we obtain
$Q'_{12}=\alpha S+O(\rho|S|)$.

For the pure entries, let $b'=\sqrt{(1+w)/2}$ and $H=\mathcal J(p_0,q_0)$.
Pairing the two spinor splittings gives
$L'=(b'/b)Ha-(b/b')Hd$. Here $Ha$ lies on the fourth line
and $Hd$ on the third, complementary to the respective primary lines
in their sign summands. In order, the sums of the squared components of $F$ and
$L'$ on the four lines satisfy
\[
 \left(|a|^2,|d|^2,\frac{1+t}{1+w}|d|^2,\frac{1+w}{1+t}|a|^2\right)
 -\frac{r^2}{2}(1,1,1,1)=(w-t)(t,-w,-1,1).
\]
In $Q_e(M)$ the wedge pairing weights these differences by
the squared components of the pivot and the squared speeds of
$M$. The kernel component contributes $O(\rho|S|)$ as above.
Only the two lines of $U_+$ occur. On either of them the
corresponding difference is $(w-t)(\alpha+O(\rho^2))$ and
the squared speed is $1+O(\rho^2)$. Since $|u|^2/B=1+O(\rho)$,
this gives $Q_e(M)=S+O(\rho|S|)$ for both $M=\Omega_1,\Omega_2$.
At $t=w$ all six expressions vanish.

By Section~\ref{sec:5.1} the comparison costs $O(E_9)$ since
the two $O(\rho)$ factors change by $O(E_9/\rho)$. On the
comparison frame $\Omega_1 e\wedge \Omega_2 e=O(E_*)$ by the consecutive bracket
test, undoing the first projection on the second cap. Project
the wedge onto pairs of lines of opposite signs. Their slopes
differ by an amount bounded away from zero, and the $U_+$
projection has length bounded below. Contracting against this
projection gives an $O(E_*)$ bound on the $U_-$ component of $e$.
Omitting it costs $O(\rho^2 E_*)$. The ordered rotations give
the same bounds through two angular derivatives.
\end{proof}

\subsubsection{A cubic valid for all lengths}\label{sec:33.2}
We need the exact mixed entry $S$ at finite lengths.
As $Q_{12}=S-2\langle \Omega_1 \widehat p,\Omega_2 \widehat q\rangle$, add the triple
\[
 E=2\big(-\langle \Omega_1 \widehat p,\Omega_1 \widehat q\rangle,\ \langle \Omega_1 \widehat p,\Omega_2 \widehat q\rangle,\
          -\langle \Omega_2 \widehat p,\Omega_2 \widehat q\rangle\big).
\]
On the commuting comparison the primary planes are orthogonal
and $E=0$. Thus $E=O(E_9)$ through two angular derivatives in
Proposition~\ref{thm:33.1}. Products of triples below are componentwise.

For bounded scaled lengths we pass from the sphere difference
$\widehat p-\widehat q$ to the scaled difference $F$ of
Section~\ref{sec:24}. For the scaled inputs $A,D$ put $a'=-JA$
and $d'=-ND$. Since $\mathcal S=-JN$ and $J^2=-\Id$ on $K^\perp$,
\[
 F=a'-d'=-JA+ND=-J(A-\mathcal S D),\qquad z=|F|^2 .
\]
With $H=\mathcal J(p_0,q_0)$, the spinor decompositions above give
$HF$ as the first-order term of $L'$. The compression of $L$ to
$K^\perp$ tends to $(1-(e\cdot K)^2)J$ since $Ne=Je$.
It follows that $Q,Q'$ represent $S,\alpha S$ on $\mathcal O$,
including mixtures and zero lengths. In particular $Q_e(M)$ gives
$2|F_+|^2-z$ since the projected pivot and its $J,H,HJ$ images
span the positive sign. The pure entries of $Q+E$ give
$2|F_+|^2-|a'|^2-|d'|^2=2|F_+|^2-(z+|T_i|^2)/2$, which is
the required value on $\mathcal N$ by Section~\ref{sec:26.1}.

After conversion to tensor entries write
$f_\alpha=f^{(0)}+\alpha f^{(1)}$ as in Section~\ref{sec:26.3}.
Our single signed cubic is
\begin{equation}\label{eq:cubicglobal}
             k_\infty=E\ell_{\rm b}+Qf^{(0)}+Q'f^{(1)} .
\end{equation}
Here and below we use the leading quadratic representatives
just computed when working in the model. We claim that in
\eqref{eq:31.1} we may take
\[
                 k=-2\varepsilon k_\infty/3+k_{\rm pol},
\]
where $k_{\rm pol}$ has polynomial coefficients $P_j$ in
\eqref{eq:ordinary} and polynomial base coefficients for $j=2$.

Indeed the cubic part of the auxiliary $k_*$ is
\[
 E\ell_{\rm b}+\chi(Q\ell_{\rm b}+j_{\rm add})
       +(1-\chi)(Qf^{(0)}+Q'f^{(1)}),
\]
where $j_{\rm add}$ denotes the additions to the common cubic
in Section~\ref{sec:27}. In the symmetric addition use $2p_+-z$
from \eqref{eq:M1}, since its factor $u$ vanishes on $\mathcal N$.
The only term with two small arguments, $E\ell_{\rm b}$, cancels
in $k_*-k_\infty$. The other cubic differences have bounded
support in $F$ and the linear part is ordinary by
Section~\ref{sec:26.3}. Thus $k_*-k_\infty$ can be included in
the ordinary correction.

For fixed $c$ extend the smooth coefficients to a box and
approximate in $C^2$ by polynomials. By Section~\ref{sec:30}
the divided contractions differ uniformly by less than
$\gamma\varepsilon^2/2$ for sufficiently accurate approximation.
To choose the coefficients directly apply \eqref{eq:choice} to
\[
 \frac{G_c(R+\varepsilon\mathcal U)+\mathcal D_c k+q_0\mathcal P
     -(1/3-\zeta)R^2}{D_n}-\frac12\gamma\varepsilon^2
\]
on all inputs in the band, with $R=1+S$ in model coordinates as in
Section~\ref{sec:24}. Some finite degree succeeds, and
the choice retains \eqref{eq:31.1} with $\gamma/2$ uniformly
for small $c$.

\subsubsection{Extension to the sphere}\label{sec:33.3}
Put $u=p\cdot q$. Project spinors onto $V_{\widehat p}$ by
$\Pi=(I+C_{\widehat p})/2$ and vectors onto $\widehat p^\perp$ by
$\pi=I-\widehat p\,\widehat p^{\,t}$. Use $D_s=D_{pq}$ as in
Section~\ref{sec:1.1}. This operator fixes the tested arguments
along perpendicular motions. With fixed coordinate cutoffs take
\[
 K'=\widehat p,\qquad p'=p,\qquad
 q'=\frac{\Pi q-up}{\sqrt{(1+\sigma)/2-u^2}},\qquad
 a_i=\frac{\pi e_i}{|\pi e_i|}.
\]
Then $p',q'$ are orthonormal in $V_{\widehat p}$. In passing from the
spheres to the model of Section~\ref{sec:24}, use the three differences
\[
 \begin{aligned}
 F&=\widehat p-\widehat q &&\text{on the spheres},\\
 F'&=\frac{\sigma\widehat p-\widehat q}{\sqrt{(1+\sigma)/2}}
     &&\text{in }\widehat p^\perp,\\
 F_{\rm scaled}&=F'/\lambda &&\text{as the model input}.
 \end{aligned}
\]
The projection and normalization preserve length, $|F'|=|F|=r$,
and $F'-F=O(r^2)$. For sphere arguments $v_1,v_2$ take
$\Omega_1=\mathcal J(p,D_s v_1)$ and $\Omega_2=\mathcal J(q,D_s v_2)$.
Use the ordinary arguments $(x',y')$ and the four small arguments
$A,B,C,D$ given by
\[
 \begin{aligned}
 (x',y')&=(\Pi-p'p'^t-q'q'^t)D_s(v_1,v_2),\\
 \begin{pmatrix} A&C\\ B&D\end{pmatrix}
 &=\frac1\lambda\begin{pmatrix}
   \pi\Omega_1\widehat p&\pi\Omega_1\widehat q\\
   \pi\Omega_2\widehat p&\pi\Omega_2\widehat q
  \end{pmatrix}.
 \end{aligned}
\]
The projections in the first line act componentwise. We leave
$x',y'$ unscaled. Each row in the second line uses one sphere's
tangent argument, and all four entries are divided by $\lambda$.
In $Q,Q',E$ we retain the original base points, project the tangent
arguments by $D_s$ and divide the resulting entries by $\lambda^2$.
We polarize the pure quadratic forms. To convert $(f_0,f_1,f_2)$
in $P=X+Y$, $V=X-Y$ to tensor entries in $X,Y$, use
\eqref{eq:angular-conversion} with the symmetrized mixed derivative.

In the ordinary factors either $\mathcal J(p',x')a_i$ or $\mathcal J(q',y')a_i$
represents $b$, and $C_bC_{a_i}$ gives both partners.
To make a scalar in the mixed entry bilinear, we multiply it by
$R_i^\circ=\langle \Omega_1 e_i,\Omega_2 e_i\rangle/|\pi e_i|^2$.
In the formulas of Section~\ref{sec:25} we construct $F_-,H_-$
using $JN$ and put $k$ or $J_-H=(J-N)H/2$ in the argument
opposite a small argument.

Multiply radial entries by $\lambda^2$ and potentials by
$\lambda^4$. In particular, before the height terms the potential
at pivot $i$ has the following formula at every length. Put
$s_\lambda=\sqrt{\lambda^2+r^2}$. In the next display evaluate
all tensor arguments without the division by $\lambda$.
\begin{equation}\label{eq:poltensor}
 \begin{aligned}
 K_i={}&-\frac{2\varepsilon\lambda}{3}
  \big(E\ell_{\rm b}(F')+Q f^{(0)}(F')+Q'f^{(1)}(F')\big)\\
 &+\lambda^2\sum_{j=0}^2 s_\lambda^{2-j}
       P_j(p',q',\widehat p,a_i,F'/s_\lambda,\lambda/s_\lambda).
 \end{aligned}
\end{equation}
Each $P_j$ takes $j$ unscaled small arguments and $2-j$
ordinary ones. The coefficient of $P_2$ ignores the last two
base variables. Indeed $s_{F'/\lambda}=s_\lambda/\lambda$.
The first line uses the unscaled $E,Q,Q'$.
Thus \eqref{eq:poltensor} needs no cutoff in the scaled length.

For bounded scaled data the substitutions converge through
two angular derivatives by Section~\ref{sec:5.1}. When
$E_*+|S|=o(\rho^2)$ and $\lambda=o(\rho)$, we have
$s_\lambda\sim r\sim\rho$. Dividing inputs by $\rho$ leaves
the equator of \eqref{eq:ordinary} for the ordinary potential
in units of $\lambda^2\rho^2$, and the linear radial terms in
units of $\lambda\rho$. In the signed cubic, replacing the
quadratic factor by its multiple of $S$ costs
$O(\varepsilon\lambda\rho\mathcal E)$ through two angular
derivatives by \eqref{eq:33.1}.

\subsubsection{Transport and signs}\label{sec:33.4}
Modulo $K$, each pivot lies in one sign summand and, on proper
opposite data satisfying the four-line rule, in one complex line.
At the second pivot first undo projection off $e_1$.

The fast fields preserve the indicated spaces. The lower rotations fix $e_1$ and all but
the first fix $e_2$. In the moving frame of the first rotation,
if the two rows meet the same summand, that summand plus the kernel
is preserved. Otherwise $K\cdot e_2=0$ by orthogonality and
$K\cdot e_1\ne0$, so the second summand is preserved. The case
$K=\pm e_1$ is immediate. Thus the labels and relative signs are
invariant. Under $V_1$ the second pivot is transported in its own
orientation since $J_-e_2=0$ and $e_2\perp e_1$. Under $P_1$
its normalized projection can rotate within its complex line
on four-line data, leaving $\Pi$ unchanged in the moving frame.
For the two-form estimate this leaves $H_-+\ii J_-H$ transported
by the ordered rotations, independently of the phase of the pivot.

Where the height occurs we use the orientation of the first
pivot. Let $\delta_i$ denote the sign of the orientation at pivot
$i$ relative to this choice. Thus $\delta_i$ compares orientations,
whereas $\delta=\eta^{1/4}$ is the cap width. In the model the map
$T_i x'=C_{\mathcal J(p',x')a_i}C_{a_i}q'$ gives $\delta_i y'$.
Interchanging $p'$ and $q'$ defines $T'_i$. Thus $T'_iT_1$ and
$T_iT'_1$ multiply the respective arguments by $\delta_i$.
This realizes the sign by a linear operator on an ordinary
argument.

Use $R_1^\circ$ for the radial height and for scalars quadratic
in the height, taking both copies in $b_jb_k$ from the first
pivot. The shift in \eqref{eq:32.1} is the exact mixed entry
$S+\lambda^2R_i^\circ$. For constant normalized height $h_*$ add
the mixed potential
\[
 \frac{2\varepsilon h_*}{9\nu^2}\varphi\delta_i(U_i-MW_i),
\]
with $U_i,W_i$ in the first orientation. Each term has an ordinary
argument to carry $\delta_i$. In the pivot's orientation the
absolute fast frequencies of $U_i,W_i$ in $(P_0,V_0)$ are
$(4\nu,2\nu)$ and $(2\nu,4\nu)$ by Section~\ref{sec:25}.
These squared-frequency identities extend by linearity from inputs
in one slot and one sign in $\mathcal O$ to all inputs.
In the first orientation $X_0Y_0=\delta_i(P_0^2-V_0^2)/4$
in terms of the pivot fields. Its eigenvalues on the entries
are therefore $-3\delta_i\nu^2,3\delta_i\nu^2$.
Since the fast fields fix $\varphi$, the added potential contributes
$-2\varepsilon h_*\varphi(U_i+MW_i)/3$, cancelling the cross term.
For the signed term on either opposite label use $f_\alpha$ of
Section~\ref{sec:26.3} in the pivot's own orientation, retaining
the error $E_1$ of \eqref{eq:M2}.

For the three-form evaluate the base functions $f_j^\alpha$ of
Section~\ref{sec:23} at the unscaled $F'$. The local sign $\delta$
in that section is the assignment $\alpha$ here.
Interpolate between the two pivot choices of
\[
 T_H=-\frac23\sum_{\alpha=\pm1}
   (2\alpha P_{11}^\alpha f_3^\alpha,-P_{12}^\alpha f_2^\alpha,
                   2\alpha P_{22}^\alpha f_1^\alpha),\quad
 P_{ij}^\alpha=(Q_{ij}+\alpha Q'_{ij})/2 .
\]
To verify the coefficient, observe that \eqref{eq:33.1} makes
$P^\alpha$ equal to $S$ to leading order on the corresponding
sign and zero to leading order on the other sign.
In the orientation of Section~\ref{sec:23} the second field and signal
are $Y'=\alpha Y_i$ and $\alpha L_i$ in terms of those of
pivot $i$. In this orientation $\Omega_2 \widehat p=JF_++O(r^2)$ and
$\Omega_1 \widehat q=-JF_-+O(r^2)$ at approaching equal-speed frames.
For the Clifford operator $H_T$ of the three-form,
$\langle z,W_{H_T}(p,x)\rangle$ is its pairing with
$\iota_z\dot\Phi_p$ by expansion, terms with repeated indices
cancelling by skewness. The first-order signal is therefore
$\mathcal L$ of Section~\ref{sec:23}, paired with $T$. The formal coefficient
of $S$ in $\mathcal D_c T_H$ at zero lower time is to leading order
\[
 \frac23\alpha\big(X^2 f_1^\alpha+XY'f_2^\alpha+(Y')^2 f_3^\alpha\big)
      =-\frac23 L_i
\]
by \eqref{eq:23.2}. As the identities hold along the motions,
the same comparison applies through two angular derivatives.

\subsection{The estimate near coincident Hopf images}\label{sec:34}

Fix $\varepsilon=\eta c^2$ and $\tau=\Lambda_*c^{3/2}$.
Here $d$ denotes the transition radius. Choose it small, then take
$\lambda$ small depending on $d$. Let $v_0$ be a smooth cutoff in $(\widehat p\cdot e_1)^2$
supported on the overlap and equal to one wherever the pivots
are interpolated. Take $m=m(r)$ with a fixed smooth profile
in $r/d$, one on $r\le2d$ and zero on $r\ge3d$, constant near
both endpoints. The height is
\begin{equation}\label{eq:34.1}
 T=\lambda d\,m(r)v_0.
\end{equation}
In Section~\ref{sec:33.3} we use the normalized height
$T/\lambda^2$. For $r\le2d$ write the corresponding change
of the sphere metric as $-\tau(p\cdot q)U_{\rm rad}+\tau^2 K$.
Before interpolation, the mixed entry of $U_{\rm rad}$ at pivot
$i$ is
\[
 (U_{\rm rad})_{12}=S+\lambda^2 R_i^\circ+T\varphi R_1^\circ
                  +\varepsilon\lambda^2 \mathcal U_i ,
\]
where $\mathcal U_i$ uses the scaled substitutions of Section~\ref{sec:33.3}.
Extend the height term by zero outside its support. On the
interpolation region $T/\lambda^2=d/\lambda$ for $r\le2d$,
whereas $T/(\lambda r)$ stays bounded on $2d\le r\le3d$.

\subsubsection{Constant heights and arbitrary shifts}\label{sec:34.1}
We first consider the enlarged model. We use the first
orientation wherever the height is present. At pivot $i$ let
$R_i=S_{\rm mod}+\delta_i$, where $S_{\rm mod}$ of Section~\ref{sec:24} is the signed
sum of the squared lengths. For a constant normalized height $h$
the radial entry is $R_i+h\varphi+\varepsilon\mathcal U_i$.
At each pivot separately, the angular expression, including
the potentials and a fixed fraction of the bracket bounds, is
bounded below by
\begin{equation}\label{eq:34.2}
 b_0\big(R_i^2+h^2+\varepsilon^2(1+\beta^2)\big),
                \quad b_0>0 .
\end{equation}
Indeed, before adding the height, \eqref{eq:31.1} leaves
$(1/3-\zeta)R_i^2$. We choose $\zeta$ smaller than the margin
in \eqref{eq:32.1}. After the correction of Section~\ref{sec:33.4}
the remaining error is $O(c^2h^2+c\varepsilon |h|\beta)$.
The inequality $2\varepsilon |h|\beta\le h^2+\varepsilon^2\beta^2$
shows that this error is absorbed for small $c$, with the
two-form and the domains of the pivots fixed.

To allow an arbitrary shift, take a four-line flag with
$|A|^2=|D|^2=1/2$ and opposite signs $\sigma_A=-\sigma_D$.
For $\xi\in\R$, $\beta>|\xi|$, set
\[
 A_\beta=\sqrt{\beta^2+\sigma_A\beta\xi}\,A,\qquad
 D_\beta=\sqrt{\beta^2+\sigma_D\beta\xi}\,D .
\]
All penalties vanish by Section~\ref{sec:5.1}, and the signed
sum is $\beta\xi$. Take $h=\beta h_\infty$, divide
\eqref{eq:34.2} by $\beta^2$ and let $\beta\to\infty$. The
limiting radial entry in units of $\beta$ and the lower bound
for the angular expression are, respectively,
\begin{equation}\label{eq:compactheight}
 \xi+h_\infty\varphi+\varepsilon\mathcal U_i(A,D),
 \qquad b_0\big(\xi^2+h_\infty^2+\varepsilon^2\big).
\end{equation}
The constant $\delta_i$ disappears and ordinary potentials retain
their homogeneous quadratic parts. In the pivot's orientation
the signed contribution to the potential becomes
$-2\varepsilon\delta_i\xi f_\alpha(F)/3$ for the unit inputs.
These limits hold through two angular derivatives because the
lengths are invariant.

Interpolating the pivots can lower only the positive mixed
square. Since the heights agree, the loss before division is at
most $C_M(1+\varepsilon^2\beta^2)$. Thus \eqref{eq:compactheight}
persists with a smaller constant if $h_\infty\ge1/3$ and $c$ is
sufficiently small.

\subsubsection{Estimates on the sphere}\label{sec:34.2}
Use the perpendicular reference frame, the displacement $v$
fixing $\widehat p,\widehat q$ and the norm with one index free from
Proposition~\ref{thm:6.1}. For $r\le2d$ put
\[
 l=\rho+\lambda+E_*+|v|,\quad R_*=\lambda+r,\quad
 b_*=|v|+E_*+|S|+\lambda(\lambda+\rho)+T .
\]
At the reference frame $r=O(\rho+E_9)$, so $\lambda\le R_*\le C l$ and
$\lambda l\le C b_*$. At fixed times, as $l\to0$, we claim that
$(U_{\rm rad})_{12}=O(b_*)$ through two angular derivatives. Along the
short segments of Proposition~\ref{thm:6.1} we also have
$\|U_{\rm rad}\|_1=o(1)$ and $\|K\|_1=o(b_*)$.

The small arguments and $F$ are $O(l)$ through two angular
derivatives. For $L'$ use the projection of $q$ to the negative
eigenspace of $C_{\widehat p}$. Its restriction to $V_{\widehat q}$ has norm $r/2$,
so the estimate persists under transverse differentiation at
fixed images.

In the ordinary part of \eqref{eq:poltensor} let $j$ count
small arguments and $i$ the order of differentiation in $F'$.
Then $k=i+j\le3$ since $j=2$ forces $i=0$. As
$s_\lambda\asymp R_*$ the differentiated coefficient is
$O(\lambda^2R_*^{2-k})$. Freeing one index costs at most one
small factor, and transverse differentiation fixes the images.
Hence the bound with one index free is
\[
 C\lambda^2R_*^{2-k}l^{k-1}\le C'\lambda l^2=O(l b_*).
\]
Use $R_*\le Cl$ for $k\le2$ and $R_*\ge\lambda$ for $k=3$.
The cubic part satisfies the same bound by its three $O(l)$
factors and prefactor $\lambda$. With all indices contracted
the bound is $O(\lambda l^3)$. For fixed radii the unrestricted
$C^2$ norms are $O(\lambda)$ since $\lambda^2R_*^{2-k}=O(\lambda)$.

The constant entry and the two mixed entries are $O(\lambda l)$
through two angular derivatives and $O(\lambda)$ with an index
free or in the unrestricted $C^2$ norm. The scalar $S$ is $O(l)$
with one free index and its angular derivatives at the reference frame are
$O(\rho E_9)$. The first two angular derivatives of the inclination
are $O(l)$, since the limiting motions preserve it and the lower
rotations fix $e_1$. Consequently on $r\le2d$ the $C^2$ norm of
$T$ is $O(\lambda d)$ and its angular derivatives are
$O(\lambda d l)=O(d b_*)$. In particular this estimate requires
no division by $v_0$. The bounds extend along the short segments
by integration. Each height potential is a product of two
factors of angular size $O(b_*)$, each of size $o(1)$ with one
free index. The product rule proves the claim.

\subsubsection{The lower bound}\label{sec:34.3}
Fix $c>0$ sufficiently small. If positivity fails for arbitrarily
small $d$ and then arbitrarily small $\lambda$, choose a failing
sequence with $d\downarrow0$ and $\lambda/d\to0$. By unrestricted
convergence at fixed $d$ and the scalar bound of Section~\ref{sec:36}
we may choose $\lambda$ so every limiting reference frame in the
perpendicular tube is coincident and vertical. Thus $l\to0$.

The inverse identity and Section~\ref{sec:34.2} give an input
change $O(b_*)$, so the bounds there hold along the adjustment
segment. Apply \eqref{eq:6.1} with $\mathcal U_{\rm mix}=\tau U_{\rm rad}$
and $\mathcal K=\tau^2K$, using symmetrized angular derivatives.
The numerator is bounded below by
\begin{equation}\label{eq:34.3}
 a_0(|v|^2+E_9^2+c^3E_*^2)
  +\tau^2\big(G_c\big((U_{\rm rad})_{12}\big)+\mathcal D_c K\big)+o(b_*^2).
\end{equation}
Compare $\lambda^2$ and $l^2$ with $b_*$. After passing to a
subsequence there are three cases.

\paragraph{Bounded scaled inputs}
If $\lambda^2/b_*$ has positive limit, then $\rho=O(\lambda)$,
$|v|+E_*=O(\lambda^2)$ and $T/\lambda^2$ stays bounded.
Thus $v_0\to0$ and only one pivot occurs. Dividing by $\lambda^4$
gives the model of Section~\ref{sec:5.1} with constant limiting
height. Proposition~\ref{thm:5.1} supplies the penalties from a
fraction of the bracket squares. The $\varepsilon^2$ term in
\eqref{eq:34.2} gives a strictly positive lower bound.

\paragraph{Dominant scalar, height or normal terms}
If $\lambda^2=o(b_*)$ and $l^2=O(b_*)$, then
$\lambda l=o(b_*)$ and $\lambda l^3=o(b_*^2)$. By
Section~\ref{sec:34.2} gives
$(U_{\rm rad})_{12}=S+T\varphi R_1^\circ+o(b_*)$, and the ordinary
and signed potentials contribute $o(b_*^2)$. The angular derivatives of
$S,T$ are $o(b_*)$, so freeze them and apply \eqref{eq:32.1}
with $R=S/b_*$ and $h=T/b_*$ wherever the height occurs.
The two pivots agree on these terms. The height derivative cost
$O(c^2h^2)$ is absorbed for small $c$. The remaining terms of
$b_*$ are controlled by the squares in \eqref{eq:34.3}.

\paragraph{Opposite signs at large scaled lengths}
If $b_*=o(l^2)$, then $l\sim\rho$, $\lambda=o(\rho)$ and
$E_*+|S|=o(\rho^2)$. Section~\ref{sec:5.1} gives $r\sim\rho$
and, after division by $\rho$, equal lengths and opposite signs
on a four-line flag. Pass to limits of
\[
 s=S/b_*,\qquad h=T/b_*,\qquad L=\lambda\rho/b_* .
\]
By Section~\ref{sec:33.3} the ordinary potential in units of
$b_*^2$ has its homogeneous limit with factor $L^2$. For the
signed cubic, \eqref{eq:33.1} gives a normalized error
$O_{\eta,M}(\varepsilon L E_9/b_*)+o(1)$, since
$\rho|S|+\rho^2E_*=o(b_*)$. The height uses the exact $S$.

If $L>0$, apply \eqref{eq:compactheight} with $\xi=s/L$ and
$h_\infty=h/L$, multiplying the bound by $L^2$. Where the pivots
are interpolated, $T/(\lambda\rho)=d/\rho\ge1/3$ eventually
because $r\le2d$ and $r\sim\rho$. If $L=0$, only the scalar
and height remain and \eqref{eq:32.1} applies directly.
Thus, up to the displayed error, the angular bound controls
$s^2+h^2+\varepsilon^2L^2$. In angular units a fraction of the
$c^{-3}(E_9/b_*)^2$ term absorbs this error at cost
$O_{\eta,M}(c^3\varepsilon^2L^2)$, admissible for small $c$.

In each case the lower bound controls a positive multiple of
$b_*^2$ at fixed $c$, contradicting the choice of sequence.

\subsection{Interpolation with the three-form}\label{sec:35}
From $r=2d$ to the horizontal overlap take $a=\tau\varepsilon\lambda$.
In \eqref{eq:37.1} let $C$ be the mixed entry of $U_C$, $B$ the
signed tensor and $\ell_B$ the formal coefficient of $S$ in
$\mathcal D_c B$. In $L_H$ we return to the Clifford operator $H$
defined by $T^{[1]}$ in Section~\ref{sec:21}.

On $2d\le r\le3d$ put $n=1-m$, $d_*=dv_0$ and
$h_*=md_*/\varepsilon$, using \eqref{eq:34.1}. With unscaled
arguments as in \eqref{eq:poltensor}, at pivot $i$ take
\[
 C=m\mathcal U_i+nL_H+h_*\varphi R_1^\circ,\quad
 B=-\tfrac23m k_\infty+nT_H+
          \mathcal H(S,h_*)-\mathcal H(0,h_*).
\]
We interpolate between pivots in the first orientation on the
support of the height. At each pivot write $\mathcal U_i=U_i+MW_i$
with the same unscaled arguments. On selected frames, through two
angular derivatives as $d\downarrow0$ at fixed $c$, we have
\begin{equation}\label{eq:35.1}
 \frac Cr=m\frac{\mathcal U_i}{r}+n\frac{L_H}{r}
             +h\varphi+o_c(1),\qquad h=\frac{h_*}{r}.
\end{equation}

We claim that for every invariant probability measure $\mu$,
\begin{equation}\label{eq:35.2}
 \int\min_{s\in\R}\{G_c(C+s)+s\ell_B-\kappa s^2\}\,d\mu
 \ge\gamma\int r^2(1+h^2)\,d\mu ,
\end{equation}
where $s$ is held fixed under differentiation and $\kappa,\gamma$
are positive constants independent of small $c$ and then small $d$.

Condition on speed, divide by $r^2$ and put $\xi=s/r$. For fixed
$c$ let $d\to0$ with $d/r\in[1/3,1/2]$ and $m$ converging.
The motions converge on bounded time intervals, so limiting
measures on the unit four-line flags are invariant. The minimum
passes to the limit since $1/3-\kappa>0$. Condition further on
the invariant weights, labels, signs and inclination of
Section~\ref{sec:33.4}. On these limiting flags $U,W$ denote the
entries of Section~\ref{sec:25} on unit inputs, obtained as the
limits of $U_i/r,W_i/r$ at the chosen pivot.

\paragraph{Separation of the frequencies}
Fix one pivot orientation. By Section~\ref{sec:21}, the two
centers $\nu(3,1)$ and $\nu(-1,3)$, allowing a reversal of the
second field, give absolute fast frequencies $(2e,e)$ and
$(e,2e)$ in $(P_0,V_0)$, where $e=2\nu$. Denote the corresponding
components of the limit of $L_H/r$ by $L_2,L_4$, in that order.
We first show that for all invariant probability
measures and sufficiently small $c$ there is a uniform $b_1>0$
such that
\begin{equation}\label{eq:35.3}
 \|U\|_2\ge b_1\ \text{on label zero},\quad
 \|W\|_2\ge b_1\ \text{on label one},\quad
 \|L_2\|_2,\|L_4\|_2\ge b_1\ \text{on both}.
\end{equation}
On label zero we integrate the homogeneous bound obtained from
\eqref{eq:compactheight} at $\xi=h_\infty=0$.
There $W=0$, signed terms vanish and ordinary Hessians
integrate to zero, so $\|U\|_2^2/3\ge b_0$. On label one
$W=\operatorname{Re}((o-\ii\alpha w)\Theta(H_-+\ii J_-H))$
in unit variables, $|o-\ii\alpha w|^2=1/2$. Under $V_0+cV_1$
the product has frequencies near $-2e$, disjoint from their negatives.
Thus its real square averages to half the absolute square. The
first factor has constant length and the bivector has the unit-speed
motion of Section~\ref{sec:28}, so integration of the
quadratic correction there gives the required bound.

For the last two bounds we approximate each flag by
equal-speed frames as in Section~\ref{sec:5.1}. Dividing by
$r=\sqrt{2(1-t^2)}$ leaves nonzero limiting amplitudes. The unit
complex volumes and phases converge subsequentially, giving the
same expressions at $t=1$ on bounded time intervals. The three
columns retain a common unit imaginary eigenvalue on the relevant
parameter line, so Section~\ref{sec:8.2} applies there. Disjoint
signed bands halve the mean square upon taking real parts.
Integrating finite time averages against the invariant measure
and applying bounded convergence proves \eqref{eq:35.3}.

\paragraph{The integrated lower bound}
In the pivot orientation put $Z_2=mU+nL_2$, $Z_4=mMW+nL_4$,
$Z=Z_2+Z_4$. The absolute $V_0$ frequencies of
$\varphi,Z_2,Z_4$ are $0,e,2e$ respectively. Their cross terms
are $O_M(c)$ in the invariant integral. Indeed, for
$V_0^2 f=-a^2 f$ and $V_0^2 g=-b^2 g$ with $a^2\ne b^2$,
symmetry of $V_c^2$ gives
\[
 (a^2-b^2)\int fg\,d\mu
 =\int\big(g(V_c^2-V_0^2)f-f(V_c^2-V_0^2)g\big)\,d\mu=O_M(c).
\]
The bounds are uniform on the fixed lifted bands. The same
argument applies to fast derivatives since $P_0,V_0$ commute.
The absolute $P_0$ frequencies of $Z_2,Z_4$ are $2e,e$.
Integrating by parts and replacing the fields by their fast
parts therefore gives
\[
 \int G_c(Z)\,d\mu=
 (1/3-10e^2/3-27e^4/64)(\|Z_2\|_2^2+\|Z_4\|_2^2)+O_M(c).
\]

Return to the first orientation for the height.
We add $X_cY_c\mathcal H(0,h)$, whose integral vanishes.
Together with the limiting height term from $\xi\ell_B/r$ this gives
$X_cY_c\mathcal H(\xi,h)$ with $\xi$ held fixed. By
\eqref{eq:32.1} we retain a positive multiple of $\xi^2+h^2$
after subtracting $\kappa\xi^2$ for small $\kappa$. The height
derivatives contribute $O(c^2h^2)$ and the integrated cross term
is $O_M(c|h|)$. By \eqref{eq:M2} and Section~\ref{sec:33.4}, on
label $j$ the remaining coefficient of $\xi$ is bounded by
$C_e m\,\mathbf1_{\{j=1\}}+O_M(c)$. Completing the square in
$\xi$ pointwise, and using $e$ small, we are left to bound
\[
 \frac15(\|Z_2\|_2^2+\|Z_4\|_2^2)-C'_e m^2\mathbf1_{\{j=1\}}
\]
away from zero.

On label zero, $W=0$, so $\|Z_4\|_2$ controls $n$ and then
$\|Z_2\|_2+n$ controls $m$. On label one take $b_1$ from the bounds on $W,L_2$ alone,
independently of $M,\eta$, and choose a large $R_0$.
If $n\ge R_0m$, then $\|Z_2\|_2\ge b_1n-m\|U\|_2\ge b_1n/2$,
which absorbs the subtraction for large enough $R_0$. Otherwise
$\|Z_4\|_2\ge (Mb_1-R_0\|L_4\|_2)m$. Choose $M$ large after
$R_0$, using the uniform upper bounds on $U,L_4$. Since $m+n=1$,
both cases leave a uniform positive margin for small $c$.

It remains to interpolate between the two pivot orientations.
The minimum is concave as a function of the integrand.
As in Section~\ref{sec:34.1} the only decrease comes from the
positive square and is at most $C_1m^2$. Here $v_0=1$ and
$r\le3d$, so $m^2\le9\varepsilon^2 h^2$. Decreasing $\gamma$
if necessary proves \eqref{eq:35.2}.

\section{The choice of parameters and the curvature of moving planes}\label{sec:choice}
We first show that the common circle variation, the largest
term in \eqref{eq:1.2}, preserves the estimates on perpendicular
circles. We then minimize over moving planes before fixing the
last amplitude.

\subsection{The common circle perturbation}\label{sec:36}

At times $2,b$ we apply $G_{2,b}$ to $h_0+M_\Delta$.
Using $\bar g=G_{2,b}(h_0)$, the two inversions in
\eqref{eq:1.2} give
\begin{align*}
 (h_0+M_\Delta)^{-1}+A_{2,b}
   &=\bar g^{-1}-\Delta V_1-\Delta^2(V_2-V_1\bar g V_1)+O(\Delta^3),\\
 G_{2,b}(h_0+M_\Delta)
   &=\bar g+\bar g(\Delta V_1+\Delta^2 V_2)\bar g+O(\Delta^3).
\end{align*}
The remainders are uniform in $C^2$. Proposition~\ref{thm:7.1}
gives a lower bound $d_0 b^3\Delta^2$ on the common tube for
the quadratic metric. At fixed $b$ the remainder, lower times,
horizontal and scalar changes cost $O(c)=o(\Delta^2)$ since
$\Delta=c^{1/3}$. The other changes tend to zero in $C^2$ as
$\lambda\to0$ at fixed parameters by Section~\ref{sec:34.2}
and smoothness.

On the perpendicular tube we use the exact sum in \eqref{eq:1.2}.
Both $V_i$ have the two vanishing factors of Section~\ref{sec:6},
and $V_1(h_0-\bar g)V_1$ contains $u^2$.
Thus on a perpendicular product with all groups, $M_\Delta$
vanishes on one tangent argument and its differential vanishes
on two. Differentiating the inverse on the unchanged dual tangents
gives the same assertion on the uncompressed commuting flats.

\paragraph{The scalar estimate}
We apply \eqref{eq:6.1} before the final bracket comparison,
retaining $\mathcal G$ and setting $\mathcal U_{\rm mix}=\tau U_S$ and
$\mathcal K=0$. On perpendicular frames the simultaneous rotations
preserve $S$. Before these rotations the moments are constant
and the circles have speed three. Hence
\[
 XS=-6\langle \Omega_1 \widehat p,[\Omega_1,\Omega_2]\widehat p\rangle,\quad
 YS=6\langle \Omega_2 \widehat q,[\Omega_1,\Omega_2]\widehat q\rangle,\quad XYS=0.
\]
In particular $XS,YS=O(E_9)$. With $v$ the transverse displacement
of Section~\ref{sec:6}, set
\[
 E_{\rm mov}^2=|v|^2+E_9^2+c^3E_*^2 .
\]
Substitution into \eqref{eq:6.2} gives, for small $\tau$ on a
fixed perpendicular tube,
\[
 \begin{aligned}
 R_{\rm up}-\mathcal G&\ge d(|v|^2+\tau^2 S^2)-C\tau^2 E_9^2,\\
 R_{\rm up}&\ge d'(E_{\rm mov}^2+\tau^2 S^2).
 \end{aligned}
\]
For the second estimate we restore the bracket squares. Their
$E_9^2$ term absorbs $C\tau^2 E_9^2$ for small $\tau$.
Here $d'>0$ depends on $b$.

\subsection{Estimates on the Grassmann bundle}\label{sec:37}

\subsubsection{The horizontal interval}\label{sec:37.1}
At a fixed lower group coordinate, quotient first at times
$2,b$. The sphere tensors are rotated by the inverse remaining
product and both cometric additions are equivariant. The lower
blocks stay orthogonal, so O'Neill's formula preserves the scalar
bound of Section~\ref{sec:36} even for noninvariant sphere tensors.
We need uniformity as the amplitude decreases from a fixed
multiple of $w_H$ to $a=\tau\varepsilon\lambda$.

\paragraph{Two independent parameters}
Let $z$ be a commuting frame with distinct primary planes. Consider
the flat rectangle for the first two times together with the
remaining group factors. On this product $S=S(z)$. Write the split
entries of the signed tensor $B$ as $S(z)J$. Before applying the
cutoffs, Section~\ref{sec:20} gives, at positive comparison speeds,
\[
 J=\big(tj_{11}/\sqrt{\sigma},\,j_{12},\,wj_{22}/\sqrt{\sigma}\big).
\]
Thus $J=\boldsymbol{j}$ at $t=w>0$. At zero speed only the mixed
entry $Sj_H$ from Section~\ref{sec:16} occurs. We include the
corresponding weights and cutoffs in $J$ below.

Let $\varsigma$ vary independently of the local amplitude
$w_{\rm loc}$. Its prescribed value is $\varsigma_0=\tau S(z)$.
As in Section~\ref{sec:9}, make the substitution
\[
 (\tau U_S,\tau B)\longmapsto
 (\tau U_S,\tau B)+(\varsigma-\varsigma_0)(\Theta,\widehat J).
\]
Using local dual frames in a finite collection of charts, choose
extensions $\Theta,\widehat J$ with entries $(0,1,0)$ and $J$ on
the product, with $\Theta$ mixed. At $\varsigma=\varsigma_0$ we
recover the original tensors together with all their derivatives.

Give the two orders of the perturbation weights $w_{\rm loc}$ and
$w_{\rm loc}^2$. Initially keep $w_{\rm loc}=w_H$ and include the
factor $\lambda_H$ of Section~\ref{sec:16} in the radial coefficients.
Once the horizontal tensors vanish, factor $R_H$ out of those
coefficients. The resulting amplitude decreases from $w_H R_H$ to
$a$. For a fixed cutoff $\psi(\sigma)$ replace $w_{\rm loc}$ locally by
\[
 w'_{\rm loc}=w_{\rm loc}+(w_H R_H-a)
                 \big(\psi(\sigma)-\psi(\sigma(z))\big).
\]
On the product $w'_{\rm loc}=w_{\rm loc}$. Taking
$w_{\rm loc}=a+(w_H R_H-a)\psi(\sigma(z))$ recovers the prescribed
function and its derivatives uniformly in $a/w_H$.

For $w_{\rm loc}>0$ the shift in $jC+s$ is
$s=\varsigma/w_{\rm loc}$. In particular, at $\varsigma=\varsigma_0$,
\[
 s=\frac{\tau S(z)}{w_H}\quad\text{in the horizontal estimate},
 \qquad s=\frac{\tau S(z)}{a}\quad\text{on the interior interval}.
\]
We use $\varsigma$ itself for the expansion at $w_{\rm loc}=0$.

\paragraph{Expansion at the flat}
Let $F(\xi,\varsigma,w_{\rm loc})$ be the subtracted numerator of
Section~\ref{sec:6}, with $\xi$ normal to the commuting family
in the bundle of covector planes. At $(\xi,\varsigma,w_{\rm loc})=(0,0,0)$
the metric changes vanish on one tangent argument and have zero
differential on two. For the common term this was proved in
Section~\ref{sec:36}. The coefficient of $-u$ has zero angular
entries. On the interval where the amplitude decreases, both
$w'_{\rm loc}$ and the signed angular coefficient vanish on the
product, and the ordinary correction vanishes to second order.
Since the induced $\varsigma$-variation vanishes,
Section~\ref{sec:6} gives $F=F_\xi=\partial_{\varsigma}F=0$ there.

Only the three entries of the horizontal cometric variation contribute
to $\partial_{w_{\rm loc}}F$. Write $(A,Z,B_0)=(h_{11},h_{12},h_{22})$
in the split frame of Section~\ref{sec:10.1}. The subscript
distinguishes the pure entry $B_0$ from the signed tensor $B$.
In particular no term of size $\Delta w_{\rm loc}$ is lost.
Indeed, let $H$ be the background sphere metric at
$\varsigma=w_{\rm loc}=0$ and form the quotient
$G_{2,b}(H)=(H^{-1}+A_{2,b})^{-1}$. On the rotated rectangle, for
split tangent covectors $\alpha,\beta$ we have
$H^{-1}\alpha=h_0^{-1}\alpha$ and $G_{2,b}(H)\bar g^{-1}\alpha=\alpha$.
Differentiation gives, along the whole rectangle,
\[
 (dG_{2,b})_H[\dot H](\bar g^{-1}\alpha,\bar g^{-1}\beta)
   =\dot H(h_0^{-1}\alpha,h_0^{-1}\beta).
\]
Thus $\partial_{w_{\rm loc}}P_{w_{\rm loc}}\big|_{w_{\rm loc}=0}=h_0 h h_0$ gives the required angular entries
and their derivatives. The radial terms vanish there since $u=0$.
For the limiting quadratic form set $\Delta=0$ by smoothness
and use the inverse expansion of Section~\ref{sec:1.1}.
We apply $\mathcal D$ with $\widetilde X=X+cV_X$,
$\widetilde Y=Y+cV_Y$. The invariant group extensions have
zero symmetric covariant derivative. The identities of
Section~\ref{sec:11} on rotated data kill the constant term and
$V_X(YZ-XB_0)+V_Y(XZ-YA)$, the linear coefficient in $c$.
Consequently, uniformly down to $c=0$,
\[
 F=\mathcal Q_z(\xi,\varsigma,w_{\rm loc})+O(w_{\rm loc}c^2)
     +o(|\xi|^2+\varsigma^2+w_{\rm loc}^2),
\]
and the linear term vanishes throughout the interval where the
amplitude decreases. The limiting quadratic form is the one
computed in Section~\ref{sec:16}. Indeed $\Theta$ gives unit radial
entry, the signed term contributes $\varsigma w_{\rm loc}\,\mathcal D J$, and all
products in the inverse involving a first radial tensor contain
$u$ and hence have zero intrinsic variation.

We now restore the lower bracket squares. The brackets change
by $O(|\xi|)$, with an error bounded by $O(c^3|\xi|^2)$ after
retaining a fixed fraction of their squares. We apply
Corollary~\ref{cor:scales} with $v=(\xi,\varsigma)$ and defect
$c^{3/2}E_*$. At $w_{\rm loc}=0$, the unit radial estimate of
Section~\ref{sec:6} and Proposition~\ref{thm:2.1} give
$\mathcal Q_z(\xi,\varsigma,0)\ge d(|\xi|^2+\varsigma^2)$. It
therefore suffices to consider sequences with
\[
 |\xi|+|\varsigma|+c^{3/2}E_*=O(w_{\rm loc}).
\]
Since $\varsigma=\tau S(z)$, $w_{\rm loc}=o(\tau)$ and
$w_{\rm loc}=o(c^{3/2})$, every such limit satisfies $S=E_*=0$.
On this set Sections~\ref{sec:16} and~\ref{sec:22} give a uniform
positive lower bound for $\min_{\xi,\varsigma}\mathcal Q_z(\xi,\varsigma,1)$.
Before the decrease, $w_{\rm loc}c^2=w_{\rm loc}^2/\Lambda_*$.
During the decrease the linear term vanishes. Thus one sufficiently
large $\Lambda_*$ works for all small $a>0$.

\paragraph{The rest of the strip}
On the remainder of the compact strip, $|v|+E_9+|S|$ is bounded
below. Hence half the scalar lower bound is at least $d\tau^2$.
When $c=\tau=0$, the linear coefficient vanishes on commuting
reference frames even with the common change. For distinct primary planes
this follows from the preceding identities. For a common primary
plane we use $P=X+Y$, $P\sigma=P(A,Z,B_0)=0$ and $A+2Z+B_0=0$.
By Proposition~\ref{thm:2.1} and smoothness the coefficient is
bounded by $C(|v|+E_9+c+\tau)$ throughout the decrease.
Young's inequality absorbs the terms in $|v|$ and $E_9$ into
the other half of the scalar estimate. Dividing the remaining
error by $\tau^2$ gives
\[
 O\left(\frac{w_H^2+w_H(c+\tau)}{\tau^2}\right)
      =O(c+\Lambda_*^{-1}+\sqrt c).
\]
We choose $\Lambda_*$ large and then $c$ small. The subsequent
changes tend to zero in $C^2$ on fixed intervals at fixed $c$.

\subsubsection{One correction on the positive speed interval}\label{sec:37.2}
Fix $c,d$. Let $I$ be the closed interval of radii from $2d$ to
the constant-amplitude region next to the horizontal transition.
We seek one second-order correction on $I$ for the sphere metric
\begin{equation}\label{eq:37.1}
 h_0+M_\Delta-u(\tau U_S+aU_C)+\tau aB+a^2 k_a,\qquad
 a=\tau\varepsilon\lambda,\quad k_a\longrightarrow k_0
\end{equation}
where convergence is smooth as $\lambda\downarrow0$.
Let $R_{\rm out}$ be the outer comparison radius chosen below.
On the annulus $2d\le r\le3d$, take the mixed entry $C$, the signed
tensor $B$ and the formal coefficient $\ell_B$ of $S$ in $\mathcal D_c B$
from Section~\ref{sec:35}.
On $3d\le r\le2R_{\rm out}$ use $L_H,T_H$ and their formal coefficient.
The data of Sections~\ref{sec:20}--\ref{sec:22} cover the remaining
compact interval and overlap this construction on
$[R_{\rm out},2R_{\rm out}]$.
We choose $B$ first and then apply \eqref{eq:dual-motion} to
find the ordinary correction.

\paragraph{The effective second variation}
On the closed perpendicular tube with $r=|\widehat p-\widehat q|\in I$,
\eqref{eq:37.1} gives a uniform expansion of the upstairs
numerator in $a$. By Section~\ref{sec:36} a zero of its constant
term must satisfy $E_{\rm mov}=S=0$. Call these frames selected. Conversely,
on the lifted rectangle through any selected frame, $u=S=0$ and all brackets vanish.
The initial change of metric vanishes on one tangent argument
and its differential vanishes on two. By the Koszul formula
the rectangle remains flat and totally geodesic. Thus its
tangent pair defines a curvature endomorphism annihilating
both tangents, by the Gauss and Codazzi equations. In particular
a change of lift makes no contribution to the first variation.
This variation vanishes since $u$ and the angular entries of
$B$ vanish along the rectangle. By \eqref{eq:area-numerator},
multiplication by the squared area of the initial frame converts
the first variation of sectional curvature into that of its numerator.
Thus the second-order tensor $a^2k_a$ adds $\mathcal D_c k_0$ to the
quadratic coefficient of the numerator. After minimization over moving
planes, Lemma~\ref{lem:motion} gives $q_{\rm eff}+\mathcal D_c k_0$.
Here $q_{\rm eff}$ is the effective coefficient of $a^2$ for the
upstairs numerator with $k_a=0$.

For a sequence of reference frames approaching such a frame, put
$s=\tau S/a$. Evaluate $jC+s$ using $X_c,Y_c$, with $s$ held fixed
under differentiation. Take $k_B$ to be an upper bound for the
limiting $\|B\|_1$ and extend $\ell_B$ continuously. With $k_a=0$,
\eqref{eq:6.1} gives
\begin{equation}\label{eq:37.2}
 \begin{aligned}
 R_{\rm up}\ge{}&d'E_{\rm mov}^2+
      a^2\big(\mathcal B(jC+s)+s\ell_B-C_0\tau^2 k_B^2\big)\\
      &-\tau a|\mathcal D_c B-S\ell_B|+o_{c,I}(a^2).
 \end{aligned}
\end{equation}
Indeed the segments shrink to the limiting frame. By
Section~\ref{sec:36}, omitting the derivatives of $\tau S$
gives an error $O(\tau E_9|jU|+\tau^2 E_9^2)$, absorbed by the
squares in \eqref{eq:6.1}. Thus $d',C_0>0$ may be chosen
independently of $c,I$.

Suppose near the selected set
\[
 |\mathcal D_c B-S\ell_B|\le A_9 E_9+A_*E_*+A_S|S|
\]
with limiting upper bounds for the nonnegative coefficients.
Divide \eqref{eq:37.2} by $a^2$ and minimize separately in
$E_9/a$, $c^{3/2}E_*/a$ and $s$. For the last variable use
\[
 \min_s\{s^2/3+(2C/3+\ell_B)s-A_S|s|\}
    =-\tfrac34\big(|2C/3+\ell_B|+A_S\big)^2.
\]
The local lower limit in \eqref{eq:loss} gives
\begin{equation}\label{eq:motion-cost}
 \begin{aligned}
 q_{\rm eff}\ge{}&G_c(C)-\tfrac34\big(|2C/3+\ell_B|+A_S\big)^2\\
 &-\tau^2\left(C_0k_B^2+\frac{A_9^2+c^{-3}A_*^2}{4d'}\right).
 \end{aligned}
\end{equation}

This lower bound is finite at fixed $c,d$. By
\eqref{eq:dual-motion} it suffices to show $\int q_{\rm eff}\,d\mu>0$
for every invariant probability measure. Indeed, if a measure
annihilates every $\mathcal D_c k$, averaging it with its simultaneous
reversal preserves this property and $\int q_{\rm eff}\,d\mu$. The
averaged measure is invariant by Proposition~\ref{thm:17.1}.

\paragraph{The three ranges}
We disintegrate the invariant measure over the speed.

\emph{The compact interval.} We take $B$ from $\boldsymbol{j}$ using the
multipliers of Section~\ref{sec:20}. On the commuting comparison
of Proposition~\ref{thm:2.1} these multipliers are
$St/\sqrt{\sigma},S,Sw/\sqrt{\sigma}$. The ratios are constant
even under the lower rotations and tend to one on approaching
the selected set. Including them in $\ell_B$ gives $\ell_B=L_c\boldsymbol{j}$
on this set. Thus $k_B,A_9=O_{R_{\rm out}}(1)$ and $A_*=A_S=0$.
The first two terms of \eqref{eq:motion-cost} are exactly
$\min_s\{G_c(C+s)+s\ell_B\}$. Their integral has a uniform
positive lower bound by \eqref{eq:20.2}, since the ordinary
angular Hessian integrates to zero. With $\boldsymbol{j}$ fixed, the last
term tends to zero as $c\to0$.

\emph{The three-form interval.} For $3d\le r\le2R_{\rm out}$ the signed
tensor $T_H$ satisfies
\begin{align}
 |\ell_B+2L_H/3|&\le C(r+c)r,\qquad |J_{\rm ang}L_H|\le Cr,
   \label{eq:37.3}\\
 \mathcal D_c B-S\ell_B&=O(rE_9+r^2|S|+r^3 E_*)+o_{c,d}(|S|).
   \label{eq:37.4}
\end{align}
Indeed the two-weight lift and $L_H/r$ are smooth up to
$r=0$ on the lifted flags. Hence \eqref{eq:37.3} follows from
Section~\ref{sec:33.4} with an $O(c)$ change from the lower
rotations before restoring the factor $r$. Since we first
let $a\to0$, in the subsequent limit $r\to0$ we have
$E_*+|S|=o(r^2)$ and $r\sim\rho$. We multiply
\eqref{eq:33.1} by coefficients of order $O(r)$ through two
angular derivatives, using the separated assignments and
$\partial S=O(rE_9)$. This gives \eqref{eq:37.4}.
Freeing one index in a quadratic expression leaves a factor
$O(r)$, so $k_B=O(r^2)$. The errors in \eqref{eq:motion-cost},
divided by $r^2$, are therefore
\[
 O\big((r+c)^2+\tau^2+\Lambda_*^2r^4\big).
\]
Since $1-t^2=r^2/2$, Proposition~\ref{thm:21.1} gives a
positive multiple of $r^2$ after integration. We can thus
choose $R_{\rm out}$ before $c$, independently of $d$.

On $[R_{\rm out},2R_{\rm out}]$ both constructions have mixed entry $L_H$.
We interpolate $B,\ell_B$ and the four bounds $k_B,A_9,A_*,A_S$
with the same speed weights. The right hand side of
\eqref{eq:motion-cost} is concave in $\ell_B$ and these nonnegative
bounds. Angular derivatives of the cutoffs vanish on the selected
orbits and multiply signed terms and their derivatives of size
$O_{R_{\rm out}}(E_9+|S|+E_*)$. They therefore add coefficients tending to
zero. A free cutoff derivative also multiplies vanishing angular
entries.

\emph{The annulus.} For $2d\le r\le3d$, as $d\to0$ after the
amplitude limit, we have
\[
 k_B=O_c(r^2),\quad A_9\le C_\eta r+O_c(r^2),\quad
 A_S=O_c(r^2),\quad A_*=O_c(r^3).
\]
For both outer triples we use \eqref{eq:37.4}. For the common
cubic, $E$ in Section~\ref{sec:33.2} is $O(E_9)$ through two
angular derivatives and its coefficient is $O_\eta(r)$.
The height potential uses the exact $S$ with coefficient
$O_c(r)$, so differentiating $S$ contributes $O_c(r^2E_9)$.
Each derivative of the radial cutoff contributes $O(1/r)$
paired with an angular derivative of $F$ of size $O(r)$.
On the selected orbits the angular derivatives of the radial
cutoff vanish and those of the inclination cutoff tend to zero.
The transverse segments fix $F$ and freeing an index loses
at most one factor of $r$.

To apply \eqref{eq:35.2}, we modify the minimization leading
to \eqref{eq:motion-cost} by using
$A_S|s|\le\kappa s^2+A_S^2/(4\kappa)$, with $\kappa$ as in
\eqref{eq:35.2}. The errors beyond the resulting minimum,
divided by $r^2$, are $O_\eta(\tau^2)+o_c(1)$, since the leading
bound for $A_9$ is independent of $c$. Thus \eqref{eq:35.2}
gives a positive integral on the annulus, including $r=3d$
where the signed formulas agree.

\paragraph{Matching the ends}
By \eqref{eq:dual-motion} a single $k_0$ gives
$q_{\rm eff}+\mathcal D_c k_0>0$ on the full interval. Its positive minimum
on the compact selected set permits $C^2$ approximation by ambient
polynomials. Equivalently, apply \eqref{eq:choice} to the monomial
coefficients, increasing the degree until the projection is nonzero.

To keep the prescribed tensors near the endpoints, check this
inequality for their limiting corrections. Use $d_*=dv_0$ as in
Section~\ref{sec:35}. We now use the unscaled entries $U_i,W_i$
from the formula for $C$ preceding \eqref{eq:35.1}.
Write $O_{i,\lambda}$ for the sum on the second line of
\eqref{eq:poltensor}, without its factor $\lambda^2$.
Where $m=1$ the remaining prescribed correction is exactly
\[
 \varepsilon^2 k_{a,i}=
 O_{i,\lambda}+\mathcal H(\lambda R_i^\circ,d_*)
 +\frac{2\varepsilon d_*}{9\nu^2}\varphi\delta_i(U_i-MW_i)
 -\frac{u}{\tau}R_i^\circ.
\]
Indeed $\mathcal H(R,h)$ is a sum of terms in $Rh$ and $h^2$.
The formula has a smooth limit near $r=2d$ at fixed $c,d$ by
$s_\lambda\to r>0$. The last term has zero angular Hessian on
the selected motions since $u$ vanishes identically there.

At $r=2d$ multiply
$G_c(C+s)+s\ell_B+\mathcal D_c k_0$ by
$\varepsilon^2/r^2$. On the limiting unit flags this gives the
angular expression of \eqref{eq:compactheight}
at $\xi=\varepsilon s/r$ and $h_\infty=\varepsilon h$. The
ordinary term restricts to the equator, the signed term supplies
the part linear in $\xi$, and the two height terms give
$\mathcal H(\xi,h_\infty)$ and the mixed correction.
The two quadratics in $\xi$ have the same leading coefficient
$1/3$. Convergence at $\xi=0,1$ therefore bounds the difference
by $o_c(1)(1+|\xi|)$ uniformly in $\xi$. On the pivot
interpolation region $h_\infty=1/2$.
Undoing the scaling gives a positive multiple of
$s^2+r^2(1+h^2)$ for sufficiently small $d$ at fixed $c$.
This absorbs
the preceding errors. At the horizontal end the prescribed
ordinary tensor satisfies the same positivity condition by
\eqref{eq:20.2} and \eqref{eq:motion-cost}.

Lower semicontinuity and compactness give relative neighbourhoods
of the endpoints on which these strict inequalities persist.
We keep the radial and signed terms fixed and interpolate
the full $k_a$ with the correction from \eqref{eq:dual-motion}
using cutoffs in the speed. The angular derivatives of the
weights vanish on the selected motions, so the limiting second
variation is a convex combination of positive quantities there.

\subsubsection{The order of choices}\label{sec:37.3}
We first fix the data on the horizontal and vertical families, then
choose $c$, the transition radius $d$, and finally $\lambda$.
All estimates are on unoriented covector planes, since raising covectors
and normalizing preserve the sign of the numerator.
\begin{enumerate}
\item \emph{Weights and spin time.} Choose $\varrho>0$ small for
Sections~\ref{sec:8}, \ref{sec:9}, \ref{sec:22}, \ref{sec:28},
\ref{sec:31} and~\ref{sec:32}. This fixes the row vectors, heights
and three-forms. The ratios of the lower times are those of
Section~\ref{sec:8}. We take $b=4\nu=\sqrt2\,2^{-n}$ for an
integer $n$ large enough for Sections~\ref{sec:7},
\ref{sec:9}, \ref{sec:10}, \ref{sec:28} and~\ref{sec:31},
with $\nu<1/16$. This determines $\Theta$ by Section~\ref{sec:28}.
In particular $e=2\nu\le\varrho^{120}$ in Section~\ref{sec:31}.
\item \emph{Horizontal interval.} Select $N_0,N$ by the two tests in Section~\ref{sec:16}.
We use $T$ of \eqref{eq:fixedT} in the horizontal
tensor \eqref{eq:horizontalpolynomial} with the extension of
Section~\ref{sec:14} and choose
a short overlap in $0<t<1/10$. We fix $\vartheta$ and
the zero-time corrections of Section~\ref{sec:22}, then
the large multiplier $R_H$ and the small amplitude $\zeta_0$
on the horizontal null set. With this strip fixed, we choose
$\Lambda_*$ large as in Section~\ref{sec:37.1}.
\item \emph{Vertical estimates.} Take $q_0$ to be a small fraction of the available
bracket bound in \eqref{eq:31.1}. We choose $\zeta$ by
\eqref{eq:32.1}, $M$ large for Sections~\ref{sec:31}
and~\ref{sec:35}, then $\eta$ by Proposition~\ref{thm:31.1}
and $\delta=\eta^{1/4}$. Choose $R_{\rm out}$ by the three-form estimate in Section~\ref{sec:37.2}.
Sections~\ref{sec:20}--\ref{sec:22} now give $\boldsymbol{j}$ on the
remaining compact speed interval. We interpolate at fixed $C$
on the constant interval of Section~\ref{sec:22}. As the weights
depend only on speed, the integrated lower bound is preserved.
\item \emph{Compression time and transition radius.} With
$\Lambda_*$ and $\eta$ fixed, choose the compression parameter
$c>0$ small. The four amplitudes in \eqref{eq:1.2} are now given by
\[
 \Delta=c^{1/3},\qquad w_H=\Lambda_*c^2,\qquad
 \tau=\Lambda_*c^{3/2},\qquad \varepsilon=\eta c^2.
\]
Choose the ordinary vertical tensors, then the transition radius $d$
by Sections~\ref{sec:34}, \ref{sec:35} and~\ref{sec:37.2}.
The condition $\nu_u<1$ of Section~\ref{sec:17} is independent of $d$.
\item \emph{Final perturbation.} At fixed $c,d$ the separation
argument of Section~\ref{sec:37.2} gives the positive-speed correction.
Finally take $\lambda>0$ sufficiently small, with interior amplitude
$a=\tau\varepsilon\lambda$ and antipodal amplitude
$\varepsilon_-=c\lambda$. The remaining changes tend to zero in $C^2$
with $c,d$ fixed, so the sphere block remains positive definite.
\end{enumerate}

\paragraph{Exhaustion of the plane bundle}
Compactness enters twice. At $c=0$ the initial flat planes have
common or perpendicular circle planes. Their fixed open tubes
leave a compact complement with a positive minimum, preserved
by small $C^2$ changes. Section~\ref{sec:36} treats the common
tube and Section~\ref{sec:37.1} the horizontal interval, including
the decrease of the amplitude.

Next hold $c>0$ fixed and let $\lambda\downarrow0$.
By Section~\ref{sec:36}, a remaining sequence of nonpositive
planes would approach, after passage to a subsequence, a frame
with $E_{\rm mov}=S=0$. Thus all compressions commute. Section~\ref{sec:4}
leaves three cases. Section~\ref{sec:37.2} treats $0<t<1$
down to the transition annulus and Section~\ref{sec:34} covers
the coincident end. On $\sigma<-1/2$ only $\mathcal V_-$ varies
with $\lambda$. Proposition~\ref{thm:9.1} treats the antipodal
family with $\varepsilon_-=c\lambda$, and compactness preserves
positivity off its neighbourhood.

These cases exhaust the possible limits of planes of nonpositive
curvature. The metric $G(h_{\rm sph})$ in \eqref{eq:1.1}--\eqref{eq:1.2}
therefore has positive sectional curvature on $S^{15}\times S^{15}$.
This completes the proof of Theorem~\ref{thm:positive-product}.

\appendix
\section{Coefficients of the horizontal tensor}\label{app:calculation}\label{app:horizontal}

The table at the end of the \TeX{} source specifies the $78$ nonzero
polynomials $\mathsf{P}_i$ in \eqref{eq:horizontalpolynomial}.
There are $37$ rows for $h_{11}$ and $41$ for $h_{12}$. The remaining
coefficients vanish. Interchange the two factors to obtain $h_{22}$
from $h_{11}$, and add the interchanged expression to the original
one for $h_{12}$, as in Section~\ref{sec:11}.

\paragraph{Reading a row}
The first four fields identify the tensor $H_i$. The first field is
$0$ for a pure entry and $1$ for a mixed entry. The second lists
the scalar factors, separated by commas, with a dash for the empty
product. The next two give the arguments of $T$. We use the following key.
\[
 \begin{array}{@{}l|*{12}{c}@{}}
  \text{Symbol}
   &\texttt{f}&\texttt{g}&\texttt{r}&\texttt{c}&\texttt{j}&\texttt{o}&\texttt{b}
   &\texttt{u}&\texttt{v}&\texttt{U}&\texttt{V}&\texttt{K}\\
  \hline
  \text{Meaning}
   &\widehat p&\widehat q&u&\xi&M_W&\omega&b_0
   &u_1&v_1&u_2&v_2&k_2
 \end{array}
\]
A dot denotes an inner product. For example, \texttt{joaB} denotes
$M_W\omega(a,B)$.

The remaining fields give $18\mathsf{P}_i(\sigma,\alpha)$ in
increasing powers of $\sigma$, starting with the constant term.
Within each field the comma-separated integers are the coefficients
in increasing powers of $\alpha=2+\delta$, where $\delta=b/12=\nu/3$.
There are $733$ nonzero integers. The first row begins with
\texttt{0 - A A} and gives $18\mathsf{P}_1(0,\alpha)=18\alpha^3(1-\alpha)$.
Thus the coefficient of $T_{AA}$ in $h_{11}$ at $\sigma=0$ before
extension is $(1-\alpha)/(1+\delta)=-1$.

\paragraph{Verification}
Substitute the rows into \eqref{eq:horizontalpolynomial} and clear
denominators in the angular identities of Section~\ref{sec:11}.
For the normal equations in Section~\ref{sec:13}, only the constant
and linear terms in $\sigma$ enter. Subtracting the bound
\eqref{eq:10.2} from the quadratic coefficient in \eqref{eq:12.1}
gives the $133\times133$ matrix of Section~\ref{sec:13} after
clearing denominators. For $0<b\le1/2$, block elimination yields
$72$ positive pivots and a zero block of order $61$.


\begin{thebibliography}{CGLPS}
\bibitem[Be]{Bet14} R. G. Bettiol,
\emph{Positive biorthogonal curvature on $S^2\times S^2$},
\href{https://doi.org/10.1090/S0002-9939-2014-12173-3}
{Proc. Amer. Math. Soc. \textbf{142} (2014), 4341--4353}.

\bibitem[BDS]{BDS73} J.-P. Bourguignon, A. Deschamps and P. Sentenac,
\href{https://www.numdam.org/item/10.24033/asens.1240.pdf}
{\emph{Quelques variations particuli\`eres d'un produit de m\'etriques}},
Ann. Sci. \'Ecole Norm. Sup. (4) \textbf{6} (1973), 1--16.

\bibitem[BH]{BH26} S. Brendle and P.-K. Hung,
\emph{A metric on $S^2\times S^2$ with positive sectional curvature},
\href{https://arxiv.org/abs/2608.19068}{arXiv:2608.19068} (2026).

\bibitem[CGLPS]{CGLPS26} L. F. Cavenaghi, B. Georgiev, X. Li,
P. Petersen and L. D. Speran\c{c}a,
\emph{Positive sectional curvature on $S^6\times S^7$ with a Riemannian
submersion onto the round $S^6$},
\href{https://arxiv.org/abs/2612.27702}{arXiv:2612.27702} (2026).

\bibitem[Ch]{Che73} J. Cheeger,
\emph{Some examples of manifolds of nonnegative curvature},
J. Differential Geom. \textbf{8} (1973), 623--628.

\bibitem[DHL]{DHL26} S. Deng, Z. Hu and J. Li,
\emph{Positive sectional curvature on $S^3\times S^3$ by second variation},
\href{https://arxiv.org/abs/2612.18545}{arXiv:2612.18545} (2026).

\bibitem[FW]{FW26} F. Fang and Y. Wu,
\emph{Positively curved metrics on $S^2\times S^2$ via 2nd variation},
\href{https://arxiv.org/abs/2612.15031}{arXiv:2612.15031} (2026).

\bibitem[GG1]{GG26odd} F. Galaz-Garc\'ia,
\emph{Positive sectional curvature on exotic spheres in infinitely many dimensions},
\href{https://arxiv.org/abs/2610.31528}{arXiv:2610.31528} (2026).

\bibitem[GG2]{GG26even} F. Galaz-Garc\'ia,
\emph{Exotic spheres with positive sectional curvature in infinitely many even dimensions},
\href{https://arxiv.org/abs/2612.23477}{arXiv:2612.23477} (2026).

\bibitem[GFL1]{GFL26mixed} S. Guo, E. X. Fang and J. Lu,
\emph{A metric with positive sectional curvature on $S^2\times S^3$},
\href{https://arxiv.org/abs/2608.22133}{arXiv:2608.22133} (2026).

\bibitem[GFL2]{GFL26} S. Guo, E. X. Fang and J. Lu,
\emph{A metric with positive sectional curvature on $S^3\times S^3$},
\href{https://arxiv.org/abs/2609.11980}{arXiv:2609.11980} (2026).

\bibitem[LP]{LP26} X. Li and P. Petersen,
\emph{Positive sectional curvature on products of spheres with
Riemannian submersions onto both factors},
\href{https://arxiv.org/abs/2612.08416v3}{arXiv:2612.08416v3} (2026).

\bibitem[LPD]{LPDeform26} X. Li and P. Petersen,
\href{https://xil0005.github.io/papers/deforming-s2xs2/}
{\emph{Deforming the product metric $S^2(1)\times S^2(1)$ into positive
sectional curvature}}, preprint (2026).

\bibitem[LPR]{LPRound26} X. Li and P. Petersen,
\emph{Deforming the product metric on $S^2\times S^2$ with two fixed round
projections}, preprint (2026).

\bibitem[LLY]{LLY26} K. Liu, Z. Liu and S.-T. Yau,
\emph{Strongly positively curved homotopy spheres from quaternionic gluing},
\href{https://arxiv.org/abs/2612.01142}{arXiv:2612.01142} (2026).

\bibitem[LX]{LX26} K. Liu and H. Xu,
\emph{Positive sectional curvature on $S^6\times S^7$},
\href{https://arxiv.org/abs/2612.20058}{arXiv:2612.20058} (2026).

\bibitem[NW]{NW26} J. Nienhaus and D. Wulle,
\emph{The Hopf conjecture with $T^3$-symmetry},
\href{https://arxiv.org/abs/2610.22173}{arXiv:2610.22173} (2026).

\bibitem[ON]{ON66} B. O'Neill,
\emph{The fundamental equations of a submersion},
Michigan Math. J. \textbf{13} (1966), 459--469.

\bibitem[Wa]{Wal72} N. R. Wallach,
\emph{Compact homogeneous Riemannian manifolds with strictly positive curvature},
\href{https://annals.math.princeton.edu/1972/96-2/p03}{Ann. of Math. (2)
\textbf{96} (1972), 277--295}.

\bibitem[Wi]{Wil06} B. Wilking,
\emph{Positively curved manifolds with symmetry},
\href{https://annals.math.princeton.edu/2006/163-2/p07}{Ann. of Math. (2)
\textbf{163} (2006), 607--668}.

\bibitem[Wu]{Wu26} D. Wulle,
\emph{Positive sectional curvature and circle symmetry on products of spheres},
\href{https://arxiv.org/abs/2612.19318}{arXiv:2612.19318} (2026).
\end{thebibliography}
\end{document}